\documentclass[11pt]{amsart}
\usepackage{mathrsfs}
\usepackage{amsfonts,amssymb,amsmath,amsthm,mathtools}
\usepackage{bm,stmaryrd}
\usepackage{geometry,indentfirst,titletoc,appendix,enumitem}
\usepackage{needspace,changepage,etoolbox}
\usepackage{graphicx,float,booktabs,longtable,array,tikz,xcolor}
\usetikzlibrary{arrows.meta,calc}
\usetikzlibrary{decorations.pathreplacing}
\usepackage{microtype,cite}

\makeatletter
\patchcmd{\@sect}{\@tocwrite{#1}{#8}}{\@tocwrite{#1}{#7}}{}{\PackageError{nls}{Cannot patch displayed section contents}{}}
\patchcmd{\@sect}{\@tocwrite{#1}{#8}}{\@tocwrite{#1}{#7}}{}{\PackageError{nls}{Cannot patch run-in section contents}{}}
\makeatother
\usepackage[colorlinks=true,linkcolor=blue!45!black,citecolor=green!30!black,urlcolor=blue!50!black]{hyperref}
\usepackage[nameinlink,noabbrev]{cleveref}
\allowdisplaybreaks[4]
\setlist[itemize]{leftmargin=1.6em,itemsep=2pt,topsep=4pt,parsep=0pt}
\renewcommand{\Re}{\mathop{\rm Re}\nolimits}
\renewcommand{\Im}{\mathop{\rm Im}\nolimits}
\newcommand{\T}{\mathbb T}
\newcommand{\R}{\mathbb R}
\newcommand{\C}{\mathbb C}
\newcommand{\N}{\mathbb N}
\newcommand{\Z}{\mathbb Z}
\newcommand{\eps}{\varepsilon}
\newcommand{\dd}{\,\mathrm d}
\newcommand{\Id}{I}
\newcommand{\1}{\mathbf1}

\DeclareMathOperator{\supp}{supp}
\DeclareMathOperator{\Op}{Op}
\DeclareMathOperator{\dist}{dist}
\DeclareMathOperator{\diag}{diag}

\newtheorem{theorem}{Theorem}[section]
\newtheorem{proposition}[theorem]{Proposition}
\newtheorem{lemma}[theorem]{Lemma}
\newtheorem{corollary}[theorem]{Corollary}
\theoremstyle{definition}

\theoremstyle{definition}
\newtheorem{remark}[theorem]{Remark}
\numberwithin{equation}{section}
\usepackage{todonotes}

\begin{document}
\title[Small-time global control of NLS]{Small-time global controllability of NLS on torus with localized internal control}

\author{Jingrui Niu}
\address[Jingrui Niu]{Institute for Advanced Study in Mathematics, Harbin Institute of Technology, Harbin 150001, China}
\email{jingrui.niu@hit.edu.cn}

\author{Shengquan Xiang}
\address[Shengquan Xiang]{School of Mathematical Sciences, Peking University, Beijing 100871, China}
\email{shengquan.xiang@math.pku.edu.cn}
\date{}

\begin{abstract}
We prove small-time global controllability of the cubic nonlinear Schrödinger equation on a torus with localized internal control. The main idea is to produce a rapidly decaying reference trajectory through transport and localized damping, and to realize the resulting effective dynamics at discrete times.

The proof combines five main ingredients: a combination of WKB approximation and power series expansion, a high-frequency approach to the return method, a rapidly decaying reference trajectory with phase-induced transport and localized damping, stability of each cycle via normal form and nonlinear smoothing, and propagation and observability of the linearized systems.
\end{abstract}
\hypersetup{pdftitle={Small-time global exact controllability of NLS on torus}}
\maketitle
\setcounter{tocdepth}{1}
\tableofcontents
\section{Introduction and main result}\label{sec:intro}

\subsection{Problem and main result}\label{subsec:intro:main}

Global control of NLS has been obtained by combining stabilization with local controllability.  Dehman--G\'erard--Lebeau \cite{DGL-06} considered NLS on compact surfaces.  On the interval, Laurent \cite{Laurent2010} established global internal controllability of $L^2$ in sufficiently large time, together with local exact controllability near zero established by Rosier and Zhang \cite{RosierZhang2009}. He also proved global controllability and stabilization for the defocusing cubic NLS on three-dimensional compact manifolds in $H^1$ \cite{MR2644360}.  Rosier and Zhang \cite{RZ-10} established local exact controllability for NLS on rectangles. Later, Le Balc'h and Martin~\cite{LeBalchMartin2025} proved uniform global exponential stabilization of the defocusing cubic NLS on $\T^d$ under suitable geometric conditions.
These works explicitly discuss the dependence of the control time on the size of the states. These results motivate the search for small-time global controllability of NLS.

Small-time global approximate controllability has been studied through several complementary constructions. Notably, for bilinear NLS, under a saturation assumption on the controlled potential, Duca--Nersesyan \cite{DucaNersesyan2025} established approximate reachability of phase orbits in arbitrarily small time and, under additional assumptions, approximate control between eigenstates. At the same time, in the semiclassical setting, Coron--Xiang--Zhang \cite{coron-xiang-zhang} obtained small-time approximate control of the physical observables between states with positive quantum densities, combining control of effective equations with a rigorous WKB realization.
Later, Beauchard--Pozzoli \cite{BeauchardPozzoli2025,BPExamples2026} developed the method of  phase and transport operations and obtained small-time approximate controllability constructions for bilinear Schr\"odinger equations.

These developments lead us to ask {\it whether a localized internal control can connect arbitrarily large $L^2$ states of the cubic NLS in arbitrarily small time.}
\vspace{2mm}

Let $\T=\R/(2\pi\Z)$ and let $\omega\subset\T$ be a fixed nonempty open set. We consider the cubic NLS
\begin{equation}\label{eq:intro:nls}
\begin{cases}
i\partial_tu+\partial_x^2u=\lambda|u|^2u+\1_\omega f,&\forall(t,x)\in(0,T)\times\T,\\
u(0,x)=u_0(x),&\forall x\in\T,
\end{cases}
\end{equation}
where $\lambda\in\R$. Both the state and the control are complex-valued. The notation $\1_\omega f$ denotes extension by zero of a function on $(0,T)\times\omega$. The main result is as follows.

\begin{theorem}\label{thm:intro:main}
Let $\lambda\in\R$ and let $\omega\subset\T$ be a nonempty open set. Equation \eqref{eq:intro:nls} is small-time globally exactly controllable.

More precisely, for every $T>0$ and every $u_0,u_1\in L^2(\T;\C)$, there exists $f\in L^2((0,T)\times\omega;\C)$ such that the unique solution of \eqref{eq:intro:nls} satisfies
\begin{equation*}
u\in X_T^{0,b}\subset C([0,T];L^2(\T))\cap L^4((0,T)\times\T)\textrm{ \; and \; }u(T)=u_1,
\end{equation*}
where $X_T^{0,b}$ with $b>1/2$ is the Bourgain space specified in Section~\ref{sec:pre}.
\end{theorem}

We highlight {\it three novel aspects} of our approach. First, we combine WKB approximation and power series expansions with the return method. Second, we construct a rapidly decaying reference trajectory driven by localized damping and phase-induced transport, which the controlled trajectory tracks at discrete times. Third, we establish a refined stability estimate via nonlinear smoothing and normal forms.

In particular, we couple a WKB expansion of the high-frequency wave with a power series expansion of the background to describe their nonlinear interaction with sufficient accuracy. More importantly, this provides a \emph{high-frequency approach to Coron's return method}. The key idea is to design a new type of return trajectory at the level of the leading profiles of the asymptotic expansion, without requiring the full physical state to return to its initial value.

\begin{remark}
The result includes both defocusing and focusing cases. For $\lambda= 0$, this becomes a linear equation \cite{LaurentSurvey2014, Lebeau1992}. For $\lambda\ne 0$, multiplication of the state and control by $\sqrt{|\lambda|}$ reduces equation \eqref{eq:intro:nls} to
\begin{equation}\label{eq:intro:normalized}
i\partial_t u+\partial_x^2 u=\sigma|u|^2u+\1_\omega f \textrm{  \; with }\sigma\in\{-1,+1\}.
\end{equation}
Therefore, we use this normalization and consider equation \eqref{eq:intro:normalized} throughout the proof. 
\end{remark}
\begin{remark}
This result also connects with questions about mixing properties of the randomly forced dispersive equations. In \cite{NLSMixing, CXZ2026, CX-LDP2026}, the locally damped and randomly forced NLS converges exponentially in distribution to a unique invariant measure. We discuss the related mixing results in Section~\ref{subsec:intro:lit}.
\end{remark}

\subsection{Major difficulty, main ingredients, and relation to previous works}\label{subsec:intro:ideas}

\subsubsection{The difficulty of global control in small time with internal control}\label{subsubsec:intro:difficulty}

Small-time global controllability is a central and difficult topic in nonlinear PDE control. Local controllability supplies reachability in a neighborhood of a trajectory mostly based on linear theory, while {\it global controllability} requires a nonlinear viewpoint that reaches such a neighborhood from arbitrarily large data. Moreover, when the time is {\it arbitrarily small}, this global step must be accelerated. 

\subsubsection{Main ingredients and relation to previous works}\label{subsubsec:intro:ingredients}
Our idea is first to design a rapidly decaying reference trajectory through transport and localized damping. We then realize the resulting effective dynamics by combining WKB analysis and power series expansions with the return method. The proof is mainly composed of five ingredients. 

\smallskip
\noindent\emph{(1) A coupled WKB and power series expansion.}
The idea of controlling effective equations and realizing their dynamics through a rigorous WKB approximation was used by Coron--Xiang--Zhang \cite{coron-xiang-zhang} for the semiclassical NLS. With the semiclassical WKB representation
\begin{equation*}
\psi_\hbar=a_\hbar e^{iS_\hbar/\hbar}  \textrm{ \; with }\hbar\rightarrow 0^+,
\end{equation*}
the control problem is first studied for the zeroth- and first-order physical observables. Then, their equations are controlled by the Agrachev--Sarychev method \cite{AS-NS}. The resulting controls are then transferred to the semiclassical equation by a limiting approximation. The corresponding generation of effective directions takes place in the equations for the physical observables.

In our current setting, to see how a localized source can change the background outside $\omega$, we introduce a small parameter $\eps>0$ and the fast time variable $s=t/\eps$. Using the usual  {\it power series expansion} introduced by Coron and Crépeau \cite{Coron-Crepeau-2004}, we can not track the phase very well,
\begin{equation*}
u(\eps s,x)\sim a_0(s,x)+\eps a_1(s,x)+\eps^2 a_2(s,x)\cdots.
\end{equation*}

Thus, the proposed {\it coupled WKB and power series expansion} reads
\begin{equation*}
u(\eps s,x)\sim\sum_{j=0}^{\infty}\eps^{j/2}\sum_{k\in\Z}a_{j,k}(s,x)e^{ik\cdot \frac{S_{\eps}}{\eps}}.
\end{equation*}

However, this approximation is insufficient to control the NLS globally. This motivates us to borrow the ideas from Coron's return method.

\vspace{2mm}
\noindent\emph{(2) A high-frequency approach to the return method.}
Inspired by the return method \cite{Coron-1996-Euler, coron}, we put a {\it leading-order term} in front of a formal expansion:
\begin{equation*}
u(\eps s,x)\sim\eps^{-1/2}a_{-1}(s,x)+a_0(s,x)+\eps a_1(s,x)+\cdots
\end{equation*}
This term can be very large, but we expect $\eps^{-1/2}a_{-1}(0,x)$ to be localized in the control region $\omega$, and return to $\omega$ at the final time. Meanwhile, we expect its influence on higher-order terms, $a_0, a_1$ etc.,  can produce desired motion outside $\omega$ through the free flow. These constraints seem quite demanding.

Fortunately, through a careful construction, we could achieve all these requirements by considering the  coupled WKB and power series expansion and injecting a {\it localized high-frequency wave packet} at the initial time, $i.e.$,
\begin{align*}
u(\eps s,x)&\sim\eps^{-1/2}e^{i\frac{x-s}{\eps}}a_{-1}(s,x)+a_0(s,x)+\eps a_1(s,x)+\cdots\\
a_{-1}(0,x)&\sim h(x) \textrm{ \; with }  h\in C_c^\infty(\omega;\R).
\end{align*}

\begin{remark}
Classically, using the return method, one chooses a reference trajectory along which the linearized system is controllable, such as Euler equations and Navier--Stokes equations \cite{Coron-1996-Euler, Glass2000Euler, Coron-Marbach-Sueur, CMSZ19}. In the viscous Burgers equation \cite{Coron-Xiang-2018}, Marbach combined the return method with boundary layer problems \cite{Marbach-burgers}; Coron and Xiang use feedback to adjust a spatially constant state that transports the remaining error and helps reduce it, which is a stabilization version of the return method (called phantom tracking). In our case, the auxiliary motion is a returning high-frequency wave packet $e^{i (x-s)/\eps}a_{-1}(s,x)$, which is a high-frequency approximate solution rather than a classical reference return trajectory. 
\end{remark}

Here, we quickly show some ``return properties''. Solving the leading-order WKB equations will provide us with (taking $s=\pi$ as the final time):
\begin{itemize}
\item Return of the leading equation for $a_{-1}$:
\begin{equation*}
i(\partial_s+2\partial_x)a_{-1}=\sigma|a_{-1}|^2a_{-1}.
\end{equation*}
This gives the leading profile $a_{-1}(s,x)=h(x-2s)e^{-i\sigma s h^2(x-2s)}$. Then, we can conclude that $\supp a_{-1}(\pi,\cdot)=\supp h\subset\omega$.
\item Return of $a_0$: suppose initially $a_0(0,x)=v_0(x)$, then we have
\begin{equation*}
a_0(s,x)=e^{-i\sigma\psi(s,x)}v_0(x) \textrm{ with }   \psi(s,x)=2\int_0^s h^2(x-2r)\dd r.
\end{equation*}
In addition, if  $\psi(\pi,x)=2\pi M\in2\pi\N$, then we have $a_0(\pi,x)=v_0(x)=a_0(0,x)$. This means the $a_0$ term also returns.
\end{itemize}
We want to point out that later we actually use the expansion in the form:
\begin{equation}
u(\eps s,x)\sim\sum_{j=-1}^{\infty}\eps^{j/2}\sum_{k\in\Z}a_{j,k}(s,x)e^{ik\cdot \frac{x-s}{\eps}},
\end{equation}
that is because we also need to track the superposition of the oscillating phase $i\frac{x-s}{\eps}$. For more details, one can refer to Section~\ref{subsec:derivation of v-eq} and Section~\ref{sec:pkt}.

\vspace{2mm}
\noindent\emph{(3) A rapidly decaying reference trajectory with phase-induced transport and localized damping.}

We would like to deduce a reference target with a rapid transport and localized damping. After removing a constant phase, the reference equation (see Section~\ref{subsec:derivation of v-eq} for its formal derivation) has the form
\begin{equation}\label{eq:intro:target}
\partial_t v=i\partial_x^2v-i\sigma|v|^2v-2\sigma M\partial_xv-iQv-\kappa a_{\rm d}^2v,
\end{equation}
where $a_{\rm d}$ is supported in $\omega$. To produce the transport, we inject a large oscillatory packet in the control region. Based on the WKB analysis,
\begin{equation*}
u(\eps s,x)\sim\eps^{-1/2}e^{i(x-s)/\eps}a_{-1}(s,x)+a_0(s,x).
\end{equation*}
We have the following identity that already appeared in Duca--Nersesyan \cite{DucaNersesyan2025}\footnote{This identity can be found also in \cite{DucaNersesyan2025}. The phase-generation idea due to Duca--Nersesyan \cite{DucaNersesyan2025} gives a related implementation of the Agrachev--Sarychev approach for bilinear NLS.}
\[
ie^{i\sigma\psi}\partial_x^2(e^{-i\sigma\psi}v)=i\partial_x^2v+2\sigma(\partial_x\psi)\partial_xv+\sigma(\partial_x^2\psi)v-i(\partial_x\psi)^2v.
\]
Notice that $\partial_x\psi(s,x)=h^2(x)-h^2(x-2s)$. Integrating in fast time from $s=0$ to $\pi$, the coefficient of $\partial_xv$ accumulated over one cycle is
\[
2\sigma\int_0^\pi\partial_x\psi(s,x)\dd s=2\pi\sigma(h^2(x)-M).
\]
Outside $\omega_0=\supp h$, this reduces to a constant transport term \footnote{Using the notation $X_h=2\pi\sigma(h^2-M).$, we obtain
\begin{equation}\label{eq:intro:transport}
\mathcal T_{X_h}v:=X_h\partial_xv+\frac12(\partial_xX_h)v.
\end{equation}
Those works \cite{BeauchardPozzoli2025, BPExamples2026, BeauchardCarlesPozzoli2026} use phase operations to generate transport and redistribute the modulus of the state. In the present problem the phase must itself be generated by a source localized in physical space.} $-2\pi\sigma M\partial_xv$. This shares a similar spirit with the works \cite{BeauchardPozzoli2025, BPExamples2026, BeauchardCarlesPozzoli2026}. Note that the relation between {\it phase operations and transport} for controllability is first proposed by Beauchard--Pozzoli and is central in their works \cite{BeauchardPozzoli2025, BPExamples2026}.

\vspace{2mm}
\noindent\emph{(4) Nonlinear smoothing, normal forms, and stability of one packet cycle.}

Combining the preceding three parts, we obtain the solution on the time period $[0, \eps\pi]$. The next issue is to iterate the procedure on $[k\eps\pi, (k+1)\eps\pi]$. A direct energy method is insufficient (see Section~\ref{subsec:sk:packet} for details). We instead prove a stability estimate with spatial cutoffs at the initial and final times:
\begin{equation}\label{eq:intro:masked}
\bigl\|\chi_0\mathcal U_{\eps,\sigma}(\pi,0)\chi_1\bigr\|_{L^2\to L^2}\le1+C\eps.
\end{equation}
Here $\chi_0,\chi_1$ are the cutoffs introduced in Section~\ref{subsec:sk:stability} and $\mathcal U_{\eps,\sigma}(s,r)$ is the real-linear propagator of the NLS linearized around the WKB approximation $u_{\eps,\sigma}^{\mathrm{app}}$ constructed in Section~\ref{sec:pkt}. Here we note two points:
\begin{itemize}
\item A direct energy method only provides an upper bound of $C_*>1$, independent of $\eps$. After $N\sim\eps^{-1}$ iterations, this will grow exponentially.
\item We use the ideas from normal form:
\begin{equation*}
\left|\int_0^s e^{i\rho\Psi/\eps}g(\rho)\dd\rho\right|\le\frac{\eps}{|\Psi|}\left(|g(0)|+|g(s)|+\int_0^s|g'(\rho)|\dd\rho\right).
\end{equation*}
We gain $\eps$ in the regime where $\Psi\neq0$ (nonresonant frequencies); see Section~\ref{subsec:lin:normal-forms}. For the resonances ($\Psi=0$), we analyze the interaction between the propagator and the spatial cutoffs, which gives us a gain of $\eps$ based on Egorov's theorem and symbol calculus (see Section~\ref{subsec:lin:near-resonance})
\end{itemize}
\begin{remark}
This analysis is also related to {\it nonlinear smoothing} and to its use in the NLS mixing and stabilization problems by Xiang and his coauthors \cite{NLSMixing, CXZ2026, CX-LDP2026}; see also KdV \cite{KdVMixing}. In both settings, one separates the resonant terms and uses dispersive modulation to obtain a gain on the remainder. 
\end{remark}

\vspace{1mm}
\noindent\emph{(5) Local exact controllability.}

Finally, the control construction must accommodate arbitrary $L^2$ states and finish with local exact controllability. The part of the analysis mainly builds on the propagation and observability framework developed by Laurent in his series of works on the global controllability and stabilization of NLS \cite{Laurent2010, LaurentSurvey2014, MR2644360}.

Suppose that we start from the state $u_0\in L^2$ and aim to arrive at an arbitrarily large target state $u_1\in L^2$. We can therefore accomplish each of the following steps in any given small time:
\begin{itemize}
\item We use the local controllability around the trajectory by Laurent (see Proposition~\ref{prop:rb:bridge}) to drive $u_0$ to a smooth state $v_0\in C^8$.
\item Using our iteration that combines WKB-type power series expansion, the return method, a rapidly decaying reference equation with transport, and stability via nonlinear smoothing, we can steer $v_0\in C^8$ to a state $\widetilde{u}_1\in L^2$ with $\|\widetilde{u}_1\|_{L^2}\ll1$.
\item Again, using the local controllability result due to Laurent (see Lemma~\ref{prop:rb:local-null}), we drive the state from $\widetilde{u}_1$ to $0$.
\item Finally, to connect $0$ and $u_1$, we perform the above steps by reversing the time.
\end{itemize}

\subsection{Related literature}\label{subsec:intro:lit}

The literature on the control of linear Schrödinger and NLS equations and related topics is extensive. Here we only briefly recall the results most closely related to the present work.
\subsubsection{Control of linear Schr\"odinger equations}\label{subsubsec:lit:linear}

Observability and controllability of the linear Schr\"odinger equation have been studied for years. Based on the HUM dues to Lions \cite{Lions-88}, Lebeau \cite{Lebeau1992} first established boundary controllability for the Schr\"odinger equation under GCC, using microlocal propagation. See Laurent's survey \cite{LaurentSurvey2014} on the microlocal approach.

On the torus a sequence of works treats rough potentials and measurable observation sets. Bourgain--Burq--Zworski \cite{BBZ2013} proved observability from any nonempty open subset of $T^2$ for real potentials. Then, Burq--Zworski \cite{BZ2019} established observability for the free equation on $T^2$ from spatial positive measure sets. In another direction, using semiclassical measures, Anantharaman--Maci{\`a} \cite{AM2014} proved observability for the free equation from any open set on $\T^d$, and subsequently Anantharaman--L{\'e}autaud--Maci{\`a} \cite{ALM2016} established observability on the disk.

Observability from spacetime measurable sets has attracted more attention in recent years. Burq--Zhu \cite{BurqZhu2025} developed a sufficient criterion for observability from spacetime measurable sets with bounded potentials. Meanwhile, Niu--Wang--Xiang \cite{NWXKdV2026, NWX-wave} proved observability estimates for periodic dispersive Fourier multipliers on $\T$.

\subsubsection{Bilinear control of Schr\"odinger equations}\label{subsubsec:lit:bilinear}
Bilinear control changes the potential rather than adding a source. In her pioneering work,  Beauchard \cite{Beauchard2005} proved local exact controllability near the ground state of a one-dimensional potential well for sufficiently large times and smooth states. The proof combines the return method, moment theory, and a Nash--Moser theorem. Later, Beauchard--Laurent \cite{BL-10} obtained a simpler proof of the local controllability in $H^3$ in arbitrary positive time under suitable assumptions, using the classical inverse mapping theorem.  See also other related results \cite{BLHigh2017, BN2010}.

For the small-time global approximate controllability, Beauchard--Pozzoli \cite{BPExamples2026} constructed examples in which control of a quadratic potential produces rapid spatial dilations. As illustrated above, their works \cite{BeauchardPozzoli2025, BPExamples2026} and the work with Carles \cite{BeauchardCarlesPozzoli2026} develop phase and transport operations through diffeomorphism actions.

\subsubsection{Internal control and bilinear control of NLS}\label{subsubsec:lit:nonlinear}

For NLS with localized internal controls, Dehman--G\'erard--Lebeau \cite{DGL-06} developed stabilization and control arguments on compact surfaces.  Rosier and Zhang \cite{RZ-10} established local exact controllability for NLS on rectangles.  Subsequently, Laurent \cite{Laurent2010,MR2644360} proved global results on $\T$ and three-dimensional compact manifolds (defocusing cubic case). The latter result uses geometric control, unique continuation, and bilinear dispersive estimates. His one-dimensional result \cite{Laurent2010} is the most direct analytic reference for our local controllability arguments.

Different mechanisms arise for controls with finitely many Fourier modes and bilinear potentials. Sarychev \cite{Sarychev2012} used saturation for cubic NLS with a finite-dimensional Fourier modes, obtaining approximate controllability. Beauchard--Laurent \cite{BL-10} establishes local exact controllability near the ground state for a one-dimensional NLS with bilinear control.
They also studied local exact controllability for the two-dimensional Schr\"odinger--Poisson system through a Neumann boundary condition \cite{BLPoisson2017}. See also \cite{BLT2015}

As illustrated above, Duca--Nersesyan \cite{DucaNersesyan2025} obtained small-time approximate reachability of phase orbits and approximate controllability between eigenstates for bilinear NLS. Their work \cite{DucaNersesyanLocal} also establishes local controllability near ground states for a one-dimensional Dirichlet problem. Later, Beauchard--Carles--Pozzoli \cite{BeauchardCarlesPozzoli2026} proved small-time global approximate controllability for the logarithmic NLS. While, the semiclassical version considered by Coron--Xiang--Zhang \cite{coron-xiang-zhang} controls the zeroth- and first-order physical observables between states with positive quantum densities.

Very recently, for cubic NLS with bilinear control, Nersesyan~\cite{Nersesyan2026Circle,Nersesyan2026NLS2} proved small-time global controllability in sufficiently regular Sobolev spaces; Buffe--Duca--Robert~\cite{BuffeDucaRobert2026} obtained small-time exact control for a class of $H^{1/2+}$ states using singular bilinear potentials. 

\subsubsection{Small-time global controllability problems}
Small-time global controllability is a challenging and central topic in PDE control. Coron's return method provides efficient ways to design such trajectories; see \cite{coron}. Representative examples include the Euler equation \cite{Coron-1996-Euler, Glass2000Euler}, the viscous Burgers equations \cite{Marbach-burgers, Coron-Xiang-2018}, the Navier--Stokes equations \cite{Coron-Marbach-Sueur, CMSZ19, NersesyanRissel2025}, heat flow \cite{CX-2024}, and many other equations. 

The Agrachev--Sarychev approach \cite{AS-NS, Sarychev2012} provides another efficient direction: Fast switching and relaxation, nonlinear saturation/interactions enlarge the effective set of control directions.  This viewpoint is directly relevant to the above mentioned phase-induce/transport/WKB construction arguments discussed above \cite{coron-xiang-zhang, BeauchardPozzoli2025, BeauchardCarlesPozzoli2026, BPExamples2026, DucaNersesyan2025, Nersesyan2026NLS2, Nersesyan2026Circle, BuffeDucaRobert2026}, and is also recently combined with the return method for Navier--Stokes equations with localized and degenerate controls \cite{NersesyanRissel2025}  and Burgers type nonlinearity and singular force \cite{Buffe:hal-05870100}.

For the harmonic map heat flow, Coron--Xiang \cite{CX-2024} proved small-time global exact controllability between harmonic maps in the same homotopy class for compact Riemannian targets. It gives a first positive answer to the open problem of small-time global controllability between steady states of nonlinear parabolic equations.

\subsubsection{Global controllability and stabilization of dispersive and geometric equations}

For dispersive equations, a traditional strategy combines damping global stabilization with local exact controllability. Besides the NLS results above \cite{Laurent2010, LaurentSurvey2014, RZ-10, MR2644360, LeBalchMartin2025, RosierZhang2009}, this relation has been studied for nonlinear wave equations \cite{Dehman-Lebeau-Zuazua,Laurent-2011}, the periodic KdV \cite{Laurent-Rosier-Zhang-kdv, NWXKdV2026}, Benjamin--Ono \cite{Laurent-Linares-Rosier-2015}. In these works, the relevant observability conditions and decay estimates depend on the geometry and on the specific equation.  

Controlled geometric flows of maps have been investigated in the recent years; this topic introduces additional geometric constraints on the states and the trajectories. Krieger--Xiang first proved the semi-global controllability for wave maps from a torus to a sphere in \cite{KX}. Subsequently, Coron--Krieger--Xiang \cite{CKX} improved the result to global controllability. Coron and Xiang further studied global controllability to harmonic maps for the geometric heat flow \cite{CX-2024}. For wave maps with general compact Riemannian target manifolds, the equivalence between global control and homotopy is developed in \cite{WMC}.

\subsubsection{Randomly forced dispersive equations}

Localized dissipation and localized random noise lead to statistical problems such as invariant measures, ergodicity and mixing properties for the randomly forced dispersive equations. 

Liu--Wei--Xiang--Zhang--Zhao \cite{WaveMixing} first obtained exponential mixing for NLW with localized damping and localized random noise. Subsequently, Chen--Xiang--Zhang--Zhao further established  exponential mixing for the locally damped and randomly forced NLS \cite{NLSMixing}, and KdV equations \cite{KdVMixing}; see also the NLS under highly degenerate noise \cite{CXZ2026}, large-deviation principle results on NLS \cite{CX-LDP2026}.

The series use {\it normal form} and {\it nonlinear smoothing} in the analysis of high frequencies and resonance terms. This provides the analytic connection with the current work discussed in Section~\ref{subsec:intro:ideas}.

\subsubsection{Related deterministic and probabilistic NLS results}

NLS have long played a central role in the study of nonlinear dispersive PDEs, and the literature on this topic is extensive. Here we  only recall a few results that are particularly relevant to the present work.
Bourgain's Fourier restriction estimates \cite{Bourgain1993} give the $L^2$ solution framework used throughout the paper. The restriction-space estimates and compactness properties needed for control related problems in this work are developed by Laurent in \cite{Laurent2010}.

Bourgain's work \cite{Bourgain1994, Bourgain1996} on Gibbs measures provides a fundamental connection between dispersive estimates and the statistical theory of NLS. 
A central feature of the construction in \cite{Bourgain1996} is probabilistic nonlinear smoothing: after subtracting the free evolution of the random rough initial data, the nonlinear remainder has positive Sobolev regularity. Deng--Nahmod--Yue~\cite{DengNahmodYue2024} proved Gibbs invariance for Wick-ordered defocusing power nonlinearities on $\T^2$. For random initial data, Burq--Tzvetkov~\cite{BurqTzvetkov2008, BurqTzvetkov2008b} developed a theory for the cubic NLW, and Sun--Tzvetkov~\cite{SunTzvetkov2025} proved almost sure global nonlinear smoothing for NLS on $\T^2$. Garrido--Grande--Kurianski--Staffilani\cite{GGKS-CPAM} obtained large deviations principle for the cubic NLS equation.

Deterministic nonlinear smoothing for NLS is studied, in particular, by Erdo\u{g}an--Tzirakis \cite{ET-13, ET-16} and McConnell \cite{McConnell-22}. In these works, separating the resonant term makes it possible to gain regularity on the remaining nonlinear estimates. For iterated normal form reductions on $\T$, see Guo--Kwon--Oh~\cite{GuoKwonOh2013} for the cubic NLS and Oh--Sosoe--Tzvetkov~\cite{OST-normal-form} for its fourth-order analogue.

\subsection{Organization of the paper}
The rest parts of this paper are organized as follows.  Section~\ref{sec:sketch} gives a detailed outline of our proof. In Section~\ref{sec:pre} we collect some preliminary results (further proved in Appendix~\ref{app:pre:proofs}). Section~\ref{sec:decay} constructs the rapidly decaying reference trajectory. Sections~\ref{sec:pkt} establish the construction of the cycles,  and~\ref{sec:lin} is devoted to the linearized stability for each cycle. Section~\ref{sec:train} iterates these cycles and proves approximate null controllability for smooth initial states. Finally, in Section~\ref{sec:rb} we establish regularizing control and complete the proof of Theorem~\ref{thm:intro:main}.

\section{Outline of the proof}\label{sec:sketch}
In this section, we aim to present the idea of our construction. At the very beginning, for readers' convenience, we shall distinguish {\it two different solutions} used in the construction.
\begin{itemize}
\item $u$ is an {\it actual solution} of the controlled NLS \eqref{eq:intro:normalized}. And $u_\eps$ denotes the fast time {\it rescaled} free solution (after switching off the control) $u_\eps(s,x)=u(\eps s,x)$ satisfying  
\begin{equation*}
i\partial_su_\eps+\eps\partial_x^2u_\eps=\sigma\eps|u_\eps|^2u_\eps.
\end{equation*}
\item $v$ is the smooth \textit{rapidly decaying reference trajectory} satisfying
\begin{equation*}
\partial_t v=i\partial_x^2v-2\sigma M\partial_xv-i\sigma|v|^2v-iQv-\kappa a_{\rm d}^2v,
\end{equation*}
which serves as the background profile in the coupled WKB and power series expansion and is chosen to reach a small neighborhood of zero in small time.
\end{itemize}

\noindent {\bf 2.0.  The general strategy.} 
Our strategy works in two stages. At the first stage, we drive the solution $u$ from a smooth initial state into any given small $L^2$ neighborhood of zero in an arbitrarily short time. To achieve this, we apply the following approach:
\begin{enumerate}
    \item \emph{Prepare the reference trajectory that rapidly decays to zero.} We can choose parameters $M,\kappa$ such that at time $t=S$, there is 
\begin{equation*}
\|v(S)\|_{L^2}\le e^{-\frac{\kappa S}{2\pi}\int_\T a_{\rm d}^2\dd x}\|v_0\|_{L^2}+\frac{C_\kappa}{M}.
\end{equation*}
\item \emph{Design a cycle with local pulses.} We begin by studying the first ``cycle''\footnote{We use the word cycle for each iteration; each cycle is itself composed of several steps.} for $t\in[0,\pi\eps]$. After a local ``pulse'' in $\omega$, we add a localized high-frequency wave packet to the initial state $v_0$. Then, following the free NLS flow, and at the end of the time $\pi\eps$, we could get
\begin{equation*}
\|u(\pi\eps)-v(\pi\eps)\|_{L^2(\T\setminus\omega)}\le C\eps^2.
\end{equation*}
Therefore, we apply a ``reset'' local pulse in $\omega$ such that we arrive at $v(\pi\eps)+O_{L^2}(\eps^2)$ for the next cycle.
\item \emph{Iteration over successive cycles.} Based on a refined stability estimate, we know that, at the end of successive cycles, the controlled solution $u$ follows $v$ closely enough to reach the prescribed neighborhood within the available physical time.
\end{enumerate}

\begin{figure}[htbp]
\centering
\begin{tikzpicture}[
  x=1.08cm,y=1.13cm,font=\small,>=Latex,line cap=round,line join=round,
  axis/.style={draw=axisgray!80,line width=.6pt,->},
  controlled/.style={draw=navy,line width=1.15pt},
  pulse/.style={controlled,-{Stealth[length=2.15mm,width=1.7mm]}},
  action/.style={text=navy,font=\footnotesize,inner sep=1.5pt}
]
\definecolor{navy}{HTML}{193A7B}
\definecolor{gap}{HTML}{A94B13}
\definecolor{ink}{HTML}{171E2B}
\definecolor{reference}{HTML}{00685F}
\definecolor{axisgray}{HTML}{49566D}

\draw[axis] (0,-.10) -- (0,3.48) node[above right,text=ink] {$L^2$ norm};
\draw[axis] (-.05,0) -- (13.70,0) node[right,text=ink] {$t$};

\draw[reference,line width=1.25pt]
  (0,1.64) .. controls (4.433,1.13) and (8.867,.43) .. (13.30,.30)
  coordinate[pos=.03383] (V0) coordinate[pos=.34135] (V1)
  coordinate[pos=.64887] (V2) coordinate[pos=.95639] (V3);

\foreach \index/\offset in {0/.27,1/.36,2/.31,3/.26}{
  \coordinate (U\index) at ($(V\index)+(0,\offset)$);
  \draw[gap,line width=1pt,line cap=butt,dash pattern=on 1.5pt off .85pt]
    ($(V\index)+(0pt,2.5pt)$) -- (U\index);
  \draw[reference,fill=white,line width=.85pt] (V\index) circle (2.1pt);
}

\foreach \start/\finish/\height in {0/1/3.17,1/2/3.04,2/3/2.96}{
  \coordinate (injected) at ($(U\start |- 0,\height)+(.16,0)$);
  \coordinate (before reset) at ($(U\finish |- 0,\height)-(.16,0)$);
  \draw[controlled] (U\start) -- (injected)
    -- node[above,text=navy] {free NLS} (before reset) -- (U\finish);
  \draw[pulse] (U\start) -- ($(U\start)!.66!(injected)$);
  \draw[pulse] (before reset) -- ($(before reset)!.43!(U\finish)$);
  \node[action,right=4.5pt] at ($(U\start)!.60!(injected)$) {inject};
  \node[action,left=4.5pt] at ($(before reset)!.38!(U\finish)$) {reset};
}

\foreach \index in {0,1,2,3}
  \fill[navy,draw=white,line width=.45pt] (U\index) circle (2.3pt);

\node[navy] (solution) at (6.585,1.90) {$\|u(t)\|_{L^2}$};
\draw[navy,->,line width=.65pt] (solution.north) -- (6.585,2.95);
\node[reference] (target) at (2.495,.50)
  {$\|v(t)\|_{L^2}$\, {\footnotesize (fast decay)}};
\draw[reference,->,line width=.65pt] (target.north) -- (2.495,1.23);

\foreach \index in {0,1,2,3}
  \draw[axisgray] (U\index |- 0,0) -- ++(0,-.075);
\foreach \start/\finish/\numbering in {0/1/j,1/2/j+1,2/3/j+2}
  \draw[navy!55] ($(U\start |- 0,-.16)+(.065,0)$)
    -- ($(U\finish |- 0,-.16)-(.065,0)$)
    node[midway,below=2pt,action] (cycle\start) {Cycle $\numbering$};
\foreach \x in {.225,13.15}
  \node[action,anchor=base] at (\x,0 |- cycle0.base) {$\dots$};
\end{tikzpicture}

\caption{Global approximate null controllability.}
\label{fig:proof:flow}
\end{figure}
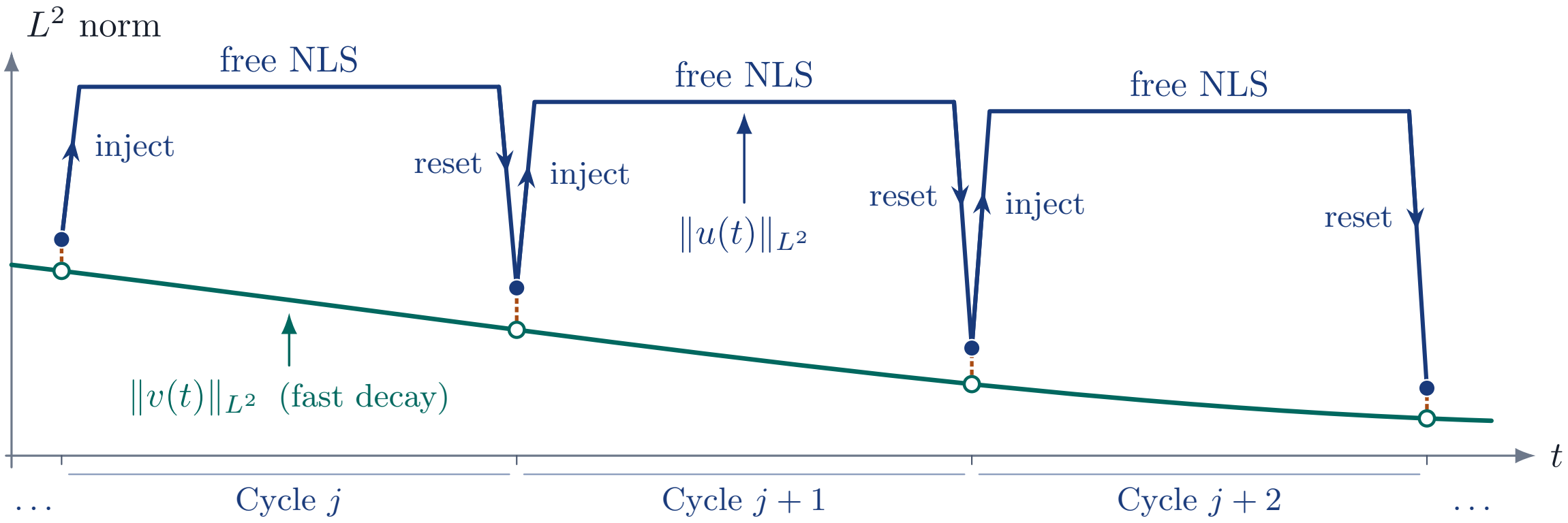

Figure~\ref{fig:proof:flow} illustrates three successive cycles, with the reference trajectory $v$ studied in Sec~\ref{sec:decay}.
The cycle construction is established in Section~\ref{sec:pkt}, and in Section~\ref{sec:lin} we prove the stability estimate needed to control the accumulated error.

Then, at the second stage, we use a regularizing control to steer an arbitrary $L^2$ initial state to a smooth state. The preceding construction brings it close to zero, where local exact controllability allows us to reach zero. Applying the same argument for the time-reversed solution, we drive from zero to the target; see Section~\ref{sec:rb}.

\subsection{The rapidly decaying reference trajectory}\label{subsec:sk:effective}
Let us fix a smooth state $v_0$, a physical time $S>0$, and a target small neighborhood of $0$ in $L^2$. We seek a solution of
\begin{equation}\label{eq:sk:effective}
\partial_t v=i\partial_x^2v-2\sigma M\partial_xv-i\sigma|v|^2v-iQv-\kappa a_{\rm d}^2v  \textrm{ with  }  \;v(0)=v_0,
\end{equation}
where $a_{\rm d}\in C_c^\infty(\omega)$ is real and nonzero. The transport velocity is $2\sigma M$, and $Q$ is a constant. To better track the moving wave packet, we write the solution $v$ in the ``moving frame'' $x=y+2\sigma Mt$:
\begin{equation}\label{eq:sk:moving}
v(t,x)=e^{-iQt}v_M(t,x-2\sigma Mt).
\end{equation}
Thus, the function $v_M$ satisfies
\begin{equation*}
\partial_t v_M=i\partial_y^2 v_M-i\sigma|v_M|^2v_M-\kappa a_{\rm d}^2(y+2\sigma Mt)v_M.
\end{equation*}
Notice that the damping effect now moves rapidly around the circle. Let $\mu=\frac{1}{2\pi}\int_\T a_{\rm d}^2\dd x>0$. Replacing the moving damping by $\kappa\mu$ gives an averaged solution $\widetilde v$, satisfying
\begin{equation*}
\partial_t\widetilde v=i\partial_y^2\widetilde v-i\sigma|\widetilde v|^2\widetilde v-\kappa\mu\widetilde v,
\end{equation*}
whose mass satisfies
\begin{equation}\label{eq:sk:decay}
\|\widetilde v(S)\|_{L^2}=e^{-\kappa\mu S}\|v_0\|_{L^2}.
\end{equation}
For fixed $\kappa$, Section~\ref{sec:decay} proves the averaging approximate estimate\footnote{$C_\kappa$ depends only on $S,\kappa,a_{\rm d}$ and $\|v_0\|_{H^1}$ and is \textit{independent} of $M,Q$ and $\sigma$. We keep tracking the dependence on $\kappa$ and $M$. One can consult Lemma~\ref{lem:decay:averaging} for more details.},
\begin{equation}\label{eq:sk:average}
\sup_{0\le t\le S}\|v_M(t)-\widetilde v(t)\|_{L^2}\le\frac{C_\kappa}{M},
\end{equation}
where $C_\kappa$ is independent of $M$ and $Q$. Since \eqref{eq:sk:moving} preserves the $L^2$ norm, it follows from \eqref{eq:sk:decay} and \eqref{eq:sk:average} that
\begin{equation*}
\|v(S)\|_{L^2}=\|v_M(S)\|_{L^2}\le e^{-\kappa\mu S}\|v_0\|_{L^2}+\frac{C_\kappa}{M}.
\end{equation*}
Then, we first choose $\kappa$ and then a sufficiently large $M\in\N$. Therefore, we obtain the desired decay of the reference trajectory.

\subsection{From one controlled cycle to the reference equation}\label{subsec:derivation of v-eq}
This part is devoted to providing the heuristic of the reference equation. We introduce the fast-time variable $s=t/\eps$. Let $u$ be the solution of \eqref{eq:intro:normalized} with smooth initial state $v_0$, and let $u_\eps$ be the fast-time rescaled solution. We first seek the influence outside $\omega$ of a control supported in $\omega$.
\subsubsection{Formal coupled WKB and power series expansion}
Without control, we could write the \textit{formal} power series expansion for $u_\eps$ as:
\begin{equation*}
u_\eps(s,x)\sim a_0(s,x)+\eps a_1(s,x)+\text{higher-order terms}.
\end{equation*}
Inspired by the idea of {\it the return method} \cite{coron, Coron-euler}, we use the control to insert a ``large'' term of size $\eps^{-1/2}$, which is supported inside $\omega$ at $s=0$. Then, the solution can be formally written as
\begin{equation*}
u_\eps(s,x)\sim\eps^{-1/2}a_{-1}(s,x)+a_0(s,x)+\text{higher-order terms}.
\end{equation*}
We want the injected packet to return to the control region at $s=\pi$, and we use the WKB expansion to determine its effect on the profile $a_0$.

Choose a real profile $h\in C_c^\infty(\omega)$, and denote
\begin{equation}
\omega_0=\supp h,\textrm{ which is a compact set in }\omega.
\end{equation}
\begin{remark}
A fast pulse, switching on for $[0,\delta]$, will inject a localized but large perturbation $g_\eps=\eps^{-1/2}h(x)$, where $h$ is independent of $\eps$. Now we switch off the control and let $v_0+g_\eps$ follow a free evolution under the cubic NLS. We need to analyze the fast time free equation for $u_\eps$: 
\begin{equation}\label{eq:free-fast-eq}
i\partial_su_\eps+\eps\partial_x^2u_\eps=\sigma\eps|u_\eps|^2u_\eps,\;u_\eps(0)=v_0+g_\eps.
\end{equation}
At level of $\eps^{-1/2}$, we obtain:
\begin{equation*}
i\partial_s a_{-1}=\sigma|a_{-1}|^2a_{-1},
\end{equation*}
which leads to the explicit solution
\begin{equation*}
a_{-1}(s,x)=h(x)e^{-i\sigma s|h(x)|^2},\text{ which remains supported in }\omega_0\text{ for any time }s.
\end{equation*}
We want to see the influence of the control outside the control region.  This, together with the WKB used in \cite{coron-xiang-zhang}, motivates us to introduce an extra {\it oscillatory phase} $e^{i\frac{x}{\eps}}$ to the initial profile $g_\eps=\eps^{-1/2}h(x)e^{i\frac{x}{\eps}}$.
\end{remark}
In fact, using the linear Schr\"odinger flow, we have
\begin{equation*}
\left(e^{i\eps s\partial_x^2}(e^{ix/\eps}h)\right)(x)=e^{i(x-s)/\eps}\left(e^{i\eps s\partial_x^2}h\right)(x-2s).
\end{equation*}
Hence, we would like to consider the formal expansion
\begin{equation*}
u_\eps(s,x)\sim\eps^{-1/2}e^{i\frac{x-s}{\eps}}a_{-1}(s,x)+a_0(s,x)+\cdots
\end{equation*}
Meanwhile,  the cubic interaction will give a superposition of the oscillatory phase, $e^{ik\cdot \frac{x}{\eps}}$. For example,
\begin{align*}
\eps|u_\eps|^2u_\eps&\sim\eps^{-1/2}e^{i\frac{x-s}{\eps}}|a_{-1}|^2a_{-1}+2|a_{-1}|^2a_0+\underbrace{e^{2i\frac{x-s}{\eps}}a_{-1}^2\overline{a_0}}_{\text{double oscillatory phase}}\\
&+\eps^{1/2}\left(2e^{i\frac{x-s}{\eps}}|a_0|^2a_{-1}+e^{-i\frac{x-s}{\eps}}a_0^2\overline{a_{-1}}\right)+\eps|a_0|^2a_0.
\end{align*}
In order to justify the approximation, we therefore need to track both the order of $\eps$ and the superposition of the oscillatory phase. Therefore, we introduce the following formal expansion:
\begin{equation}
\begin{cases}
u_\eps(s)\sim \sum_{j=-1}^{\infty}\eps^{j/2}\sum_{k\in\Z}a_{j,k}(s,x)e^{ik\frac{x-s}{\eps}}  \textrm{ with coefficient } a_{j, k} \textrm{ for index } (j, k)   \\
u_\eps(0)\sim v_0+\eps^{-1/2}h(x)e^{i\frac{x}{\eps}}+O(\eps).
\end{cases}
\end{equation}
\begin{itemize}
\item Only coefficients with $j\le5$ can contribute below order $\eps^2$ in the equation\footnote{Because the time derivative in $s$ will produce a $\eps^{-1}$ loss.}.
\item Terms with compact supports inside $\omega$ are harmless. We can deal with them using control.
\end{itemize}
Therefore, we only need to analyze several terms appearing in the expansion.
\subsubsection{Equations for WKB coefficients, and the first two coefficients $a_{-1,1},a_{0,0}$}
Based on this expansion, we track two types of actions. This first one is the linear flow, while the other one is the cubic interaction. Due to the following identity,
\begin{equation*}
(i\partial_s+\eps\partial_x^2)\left(\eps^{j/2}a_{j,k}(s,x)e^{ik\frac{x-s}{\eps}}\right)=\eps^{j/2}e^{ik\frac{x-s}{\eps}}\left(\frac{k-k^2}{\eps}a_{j,k}+i(\partial_s+2k\partial_x)a_{j,k}+\eps\partial_x^2 a_{j,k}\right),
\end{equation*}
the linear action changes the indices as shown in Figure~\ref{fig:pkt:linear-index-shifts}.

For the cubic interaction, we have Figure~\ref{fig:pkt:cubic-index-shifts} to show the change of the index.
\begin{figure}[htbp]
\centering
\begin{minipage}[b]{.47\linewidth}
\centering
\begin{tikzpicture}[
  x=1pt,y=-1pt,font=\small,
  index/.style={inner sep=2pt},
  root index/.style={index,draw=blue!42!black,fill=blue!4,
    rounded corners=3pt,minimum width=44pt,minimum height=22pt},
  branch/.style={draw=blue!42!black,thin,-{Stealth[length=4pt]}},
  operator label/.style={font=\footnotesize,fill=white,inner sep=2pt}
]
\node[root index] (input) at (0,0) {$(j,k)$};
\node[index] (lower) at (-83,60) {$(j-2,k)$};
\node[index] (same)  at (0,60)   {$(j,k)$};
\node[index] (upper) at (83,60)  {$(j+2,k)$};
\draw[branch] (input.south) --
  node[operator label,pos=.66] {$k-k^2$} (lower.north);
\draw[branch] (input.south) --
  node[operator label,pos=.66] {$i(\partial_s+2k\partial_x)$} (same.north);
\draw[branch] (input.south) --
  node[operator label,pos=.66] {$\partial_x^2$} (upper.north);
\end{tikzpicture}
\caption{Action of $i\partial_s+\eps\partial_x^2$.}
\label{fig:pkt:linear-index-shifts}
\end{minipage}\hfill%
\begin{minipage}[b]{.52\linewidth}
\centering
\begin{tikzpicture}[
  x=1pt,y=-1pt,font=\small,
  cub/.style={draw=brown!70!black,thin,-{Stealth[length=4pt]}},
  heading/.style={font=\footnotesize\sffamily,inner sep=0pt},
  entry/.style={inner xsep=2.5pt,inner ysep=1pt}
]
\path (0,-11) (0,67);
\node[entry,anchor=east] (term) at (-8,34)
  {$a_{j_1,k_1}\overline{a_{j_2,k_2}}a_{j_3,k_3}$};
\node[entry,anchor=west] (output) at (8,34)
  {$(2+j_1+j_2+j_3,\,k_1-k_2+k_3)$};
\node[heading,above=5pt] at (term.north) {cubic term};
\node[heading,above=5pt] at (output.north) {index};
\draw[cub] (term.east) -- (output.west);
\end{tikzpicture}
\caption{Action of the cubic interaction.}
\label{fig:pkt:cubic-index-shifts}
\end{minipage}
\end{figure}

To obtain the equation for the coefficients $a_{j,k}$, we need to match the indices $(j,k)$. Let us first derive the equations for $a_{-1,1}$ and $a_{0,0}$, where $a_{-1,1}$ is the leading profile that we rapidly pulsed from the controlled domain, while $a_{0,0}$ tracks the leading profile of the free evolution.
\vspace{1mm}

For the cubic term $\eps|u_\eps|^2u_\eps$, we obtain
\begin{align*}
\eps|u_\eps|^2u_\eps&=\sum_{j=-1}^{\infty}\sum_{k\in\Z}\eps^{j/2}e^{ik\frac{x-s}{\eps}}\sum_{\substack{j_1+j_2+j_3=j-2\\k_1-k_2+k_3=k}}a_{j_1,k_1}\overline{a_{j_2,k_2}}a_{j_3,k_3}\\
&=\underbrace{\eps^{-1/2}e^{i\frac{x-s}{\eps}}|a_{-1,1}|^2a_{-1,1}}_{(-1,1)}+\underbrace{2|a_{-1,1}|^2a_{0,0}}_{(0,0)}+\cdots
\end{align*}
For the left-hand side of \eqref{eq:free-fast-eq}, we have
\begin{equation*}
\begin{aligned}
&(i\partial_s+\eps\partial_x^2)\left(\eps^{-1/2}e^{i\frac{x-s}{\eps}}a_{-1,1}(s,x)+a_{0,0}(s,x)\right)\\
&\quad=\underbrace{\eps^{-1/2}e^{i\frac{x-s}{\eps}}i(\partial_s+2\partial_x)a_{-1,1}}_{(-1,1)}+\underbrace{i\partial_s a_{0,0}}_{(0,0)}+\eps^{1/2}e^{i\frac{x-s}{\eps}}\partial_x^2 a_{-1,1}+\eps\partial_x^2 a_{0,0}.
\end{aligned}
\end{equation*}

Matching the indices for the {\it first two coefficients}, we obtain
\begin{gather*}
\text{For }(-1,1): \;  \;i(\partial_s+2\partial_x)a_{-1,1}=\sigma|a_{-1,1}|^2a_{-1,1}  \textrm{ \; with }  a_{-1,1}(0,x)=h(x);\\
\text{For }(0,0): \;\; i\partial_s a_{0,0}=2\sigma|a_{-1,1}|^2a_{0,0} \textrm{ \; with }  a_{0,0}(0,x)=v_0(x).
\end{gather*}

\begin{itemize}
\item Observe that the first (transport) equation, it is easy to see that $|a_{-1,1}|^2(s,x)=h^2(x-2s)$.
\item Thus, for the second equation, after denoting $\psi(s,x)=2\int_0^s h^2(x-2r)\dd r$, we have
\begin{equation*}
a_{-1,1}(s,x)=h(x-2s)e^{-i\sigma sh^2(x-2s)} \textrm{ \; and \; } a_{0,0}(s,x)=e^{-i\sigma\psi(s,x)}v_0(x).
\end{equation*}
\item At the end of one cycle, $\psi(\pi,x)=2\int_0^{\pi}h^2(x-2r)\dd r=2\pi M$. Choosing $h$ so that $M\in\N$ gives $e^{-2\pi i\sigma M}=1$. This implies the ``return'' of $a_{0, 0}(\pi, x)= v_0(x)$.
\end{itemize}

Hence, at the leading order for $a_{-1,1}$ and $a_{0,0}$, we match both sides of the equation \eqref{eq:free-fast-eq}. For the details, we refer to Section~\ref{sec:pkt} for the full explicit WKB-power series expansion.
\begin{remark}[Support of $a_{j,k}$]
We notice that, as mentioned in Lemma~\ref{lem:pkt:frozen-at-pi}, the coefficients\footnote{Here $\Lambda$ denotes the finite index set of our explicit WKB-power series expansion. See more details for its definition in \eqref{eq:pkt:index-set} in Section~\ref{subsec:pkt:wkb}.} $\{a_{j,k}\}_{k\neq0,(j,k)\in\Lambda}$ remain supported in the same moving set. More precisely, for $k\neq0$,
\begin{equation*}
\supp a_{j,k}(s,\cdot)\subset\omega_0+2s,\quad 0\le s\le\pi.
\end{equation*}
As a consequence, at $s=\pi$, this implies the ``return'' of the support of $a_{j,k}$, for $k\neq0$, that is,
\begin{equation*}
\supp a_{j,k}(\pi,\cdot)\subset\omega_0.
\end{equation*}
\end{remark}
\begin{remark}[The coefficients $a_{2, k}$]
Section~\ref{sec:pkt} carefully treats the remaining coefficients and shows that only $a_{0,0}$ and $a_{2,0}$ contribute outside $\omega_0$ until the order $\eps^{3/2}$ at $s=\pi$. The effect of one cycle outside $\omega_0$ is entirely determined by $a_{2,0}(\pi)$ at first order $O(\eps)$.
\end{remark}

\subsubsection{Generating the transport at level $a_{2,0}$}\label{subsubsec:sk:transport}
Here, we would like to emphasize one important fact: the generating of the ``transport'' in the background plays an important role in our construction.

We determine $a_{2,0}$ by matching at the level $(2,0)$ in \eqref{eq:free-fast-eq}, and obtain
\begin{equation*}
i\partial_s a_{2,0}+\partial_x^2 a_{0,0}=2\sigma|a_{-1,1}|^2a_{2,0}+\sigma|a_{0,0}|^2a_{0,0}+4\sigma\Re\left(a_{1,1}\overline{a_{-1,1}}\right)a_{0,0}+\sigma a_{-1,1}^2\overline{a_{2,2}},
\end{equation*}
with initial data $a_{2,0}(0,x)=0$. Since $\partial_s\psi=2|a_{-1,1}|^2$, multiplying the equation for $a_{2,0}$ by $e^{i\sigma\psi}$ and using $a_{0,0}=e^{-i\sigma\psi}v_0$, we derive that
\begin{equation*}
\partial_s\left(e^{i\sigma\psi}a_{2,0}\right)=i e^{i\sigma\psi}\partial_x^2\left(e^{-i\sigma\psi}v_0\right)-i\sigma|v_0|^2v_0-4i\sigma\Re\left(a_{1,1}\overline{a_{-1,1}}\right)v_0-i\sigma e^{i\sigma\psi}a_{-1,1}^2\overline{a_{2,2}}.
\end{equation*}
To identify the transport term, we use the following identity:
\begin{equation*}
i e^{i\sigma\psi}\partial_x^2\left(e^{-i\sigma\psi}v_0\right)=i\partial_x^2v_0+2\sigma(\partial_x\psi)\partial_xv_0+\left(\sigma\partial_x^2\psi-i(\partial_x\psi)^2\right)v_0.
\end{equation*}
This identity is also used by Duca--Nersesyan \cite{DucaNersesyan2025} and Beauchard--Pozzoli \cite{BeauchardCarlesPozzoli2026}. 
Let us write 
\begin{equation*}
    R(v_0)=\left(\sigma\partial_x^2\psi-i(\partial_x\psi)^2\right)v_0-4i\sigma\Re\left(a_{1,1}\overline{a_{-1,1}}\right)v_0-i\sigma e^{i\sigma\psi}a_{-1,1}^2\overline{a_{2,2}}.
\end{equation*}
This contributes to a constant phase $Q$ outside $\omega_0$ after integration\footnote{The contributions involving $a_{1,1}$ and $a_{2,2}$ cancel there after integration; this is shown in Section~\ref{subsec:pkt:expansion-at-pi}.}. Keeping track of the main terms, we obtain
\begin{equation*}
\partial_s\left(e^{i\sigma\psi}a_{2,0}\right)=i\partial_x^2v_0+2\sigma(\partial_x\psi)\partial_xv_0-i\sigma|v_0|^2v_0+R(v_0).
\end{equation*}
Since $\partial_x\psi(s,x)=h^2(x)-h^2(x-2s)$, integrating in the fast time from $s=0$ to $\pi$, we get
\begin{equation*}
2\sigma\int_0^\pi\partial_x\psi(s,x)\dd s=2\pi\sigma\left(h^2(x)-M\right).
\end{equation*}
Thus, outside the region $\omega_0$, the transport contribution to $a_{2,0}(\pi,x)$ is $-2\pi\sigma M\partial_x v_0(x)$.
\vspace{1mm}

Using $a_{2,0}(0,x)=0$ and $e^{i\sigma\psi(\pi,x)}=1$, we conclude that,
\begin{equation*}
a_{2,0}(\pi,x)=\pi\left(i\partial_x^2v_0-i\sigma|v_0|^2v_0- 2\sigma M\partial_x v_0-iQ v_0\right)(x), \; \; \forall x\notin \omega_0.
\end{equation*}

In conclusion, {\it outside $\omega_0$}, by removing the terms supported inside $\omega_0$, we obtain
\begin{equation}\label{eq:increment-u}
u(\pi\eps)=u_\eps(\pi)=v_0+\pi\eps\left(i\partial_x^2v_0-i\sigma|v_0|^2v_0-2\sigma M\partial_xv_0-iQv_0\right)+O_{L^2}(\eps^2).
\end{equation}
{\it Inside $\omega_0$}, we could also include a localized damping, $i.e.$  $-\pi\eps\kappa a_{\rm d}^2v$ with $\supp a_{\rm d}\subset \omega_0$.

One cycle has physical duration $\pi\eps$. Dividing the first-order increment in \eqref{eq:increment-u} by $\pi\eps$ gives the exterior generator
\begin{equation*}
G_{\rm ext}(v)=i\partial_x^2v-i\sigma|v|^2v-2\sigma M\partial_xv-iQv.
\end{equation*}
Including the localized damping, we obtain the reference equation in physical time $t$,
\begin{equation*}
\partial_t v=G_{\rm ext}(v)-\kappa a_{\rm d}^2v,\quad v(0)=v_0.
\end{equation*}
Since $a_{\rm d}$ is supported in $\omega_0$, the first-order increment of $v$ over $[0,\pi\eps]$ agrees with \eqref{eq:increment-u} on $\T\setminus \omega_0$.

\begin{remark}
For the transport term, we obtain it by the interaction between the phase function and the operator. The damping term is used to decrease the $L^2$ mass of the solution. The rigorous verification of the coupled WKB and power series approximation is presented in Section \ref{sec:pkt}.
\end{remark}

\subsubsection{Compare $u$ and $v$ at time $t=\pi\eps$}\label{sec: u-v-compare-sec2}
By the preceding construction, at least formally, we already obtained an ``approximate solution''
\begin{equation*}
u_{\eps,\sigma}^{\mathrm{app}}(s, x) = \sum_{j=-1}^{5}\eps^{j/2}\sum_{k\text{ finite}}a_{j,k}(s,x)e^{ik\frac{x-s}{\eps}}
\end{equation*}
Then, we can expect this $u_{\eps,\sigma}^{\mathrm{app}}$ satisfies the free NLS equation up to an error order $O(\eps^2)$
\begin{equation*}
\left\|(i\partial_s+\eps\partial_x^2)u_{\eps,\sigma}^{\mathrm{app}}-\sigma\eps|u_{\eps,\sigma}^{\mathrm{app}}|^2u_{\eps,\sigma}^{\mathrm{app}}\right\|_{L^1([0,\pi];L^2(\T))}\le C\eps^2.
\end{equation*}
This has been proved in Proposition~\ref{prop:pkt:cycle}. Then, using this approximate solution, we have the following three steps to show
\begin{enumerate}
\item Prepare $u_{\eps,\sigma}^{\mathrm{app}}$ to approximate $u_\eps$, with initial state $v_0+\eps^{-1/2}h(x)e^{i\frac{x}{\eps}}+O(\eps)$.
\item \emph{Compare $u_\eps$ and $u_{\eps,\sigma}^{\mathrm{app}}$.} Using the WKB approximation and the error estimates, we have
\begin{equation*}
\|u_\eps-u_{\eps,\sigma}^{\mathrm{app}}\|_{L^{\infty}_sL^2_x}\leq C\eps^2.
\end{equation*}
This is proved in Lemma~\ref{lem:pkt:free-comparison}.
\item \emph{Compare $v(\pi\eps)$ and $u_{\eps,\sigma}^{\mathrm{app}}(\pi)$.} Based on the formal analysis, in Section~\ref{subsubsec:sk:transport}, we already see, outside $\omega_0$,
\begin{equation*}
u_{\eps,\sigma}^{\mathrm{app}}(\pi)=v_0+\pi\eps\left(i\partial_x^2v_0-i\sigma|v_0|^2v_0-2\sigma M\partial_xv_0-iQv_0\right)+O_{L^2}(\eps^2)
\end{equation*}
Using the Taylor expansion of $v$,
\begin{equation*}
v(\pi\eps)=v_0+\pi\eps\partial_tv(0)+O_{L^2}(\eps^2).
\end{equation*}
By the equation for $v$ in \eqref{eq:sk:effective}, outside $\omega_0$,
\begin{equation*}
\pi\eps\partial_tv(0)=\pi\eps\left(i\partial_x^2v_0-i\sigma|v_0|^2v_0-2\sigma M\partial_xv_0-iQv_0\right).
\end{equation*}
Then, we could expect that, outside $\omega_0$,
\begin{equation*}
\|v(\pi\eps)-u_{\eps,\sigma}^{\mathrm{app}}(\pi)\|_{L^2(\T\setminus \omega_0)}\le C\eps^2.
\end{equation*}
This has been proved in Lemma~\ref{lem:pkt:reference-comparison}.
\end{enumerate}
Combining all these error estimates, we obtain\footnote{Indeed, in practice we compare $u(t= \pi \eps+ 2\delta)$ and $v(t= \pi \eps)$, the two extra periods $\delta$ come from the fast pulse. It does not affect the analysis, and we omit it to illustrate the ideas better.}
\begin{equation*}
\|v(\pi\eps)-u(\pi\eps)\|_{L^2(\T\setminus \omega_0)}\le C\eps^2.
\end{equation*}

\subsubsection{Design control}
As we mentioned, each of our controlled cycle is divided into three stages:
\begin{itemize}
\item Stage 1: Inject a local high-frequency perturbation $u_{\eps,\sigma}^{\mathrm{app}}(0)-v(0)$ of $v(0)$ by a short pulse.
\item Stage 2: Free NLS evolution.
\item Stage 3: Local reset to $v(\pi\eps)+O_{L^2(\T)}(\eps^2)$ by a second short pulse.
\end{itemize}
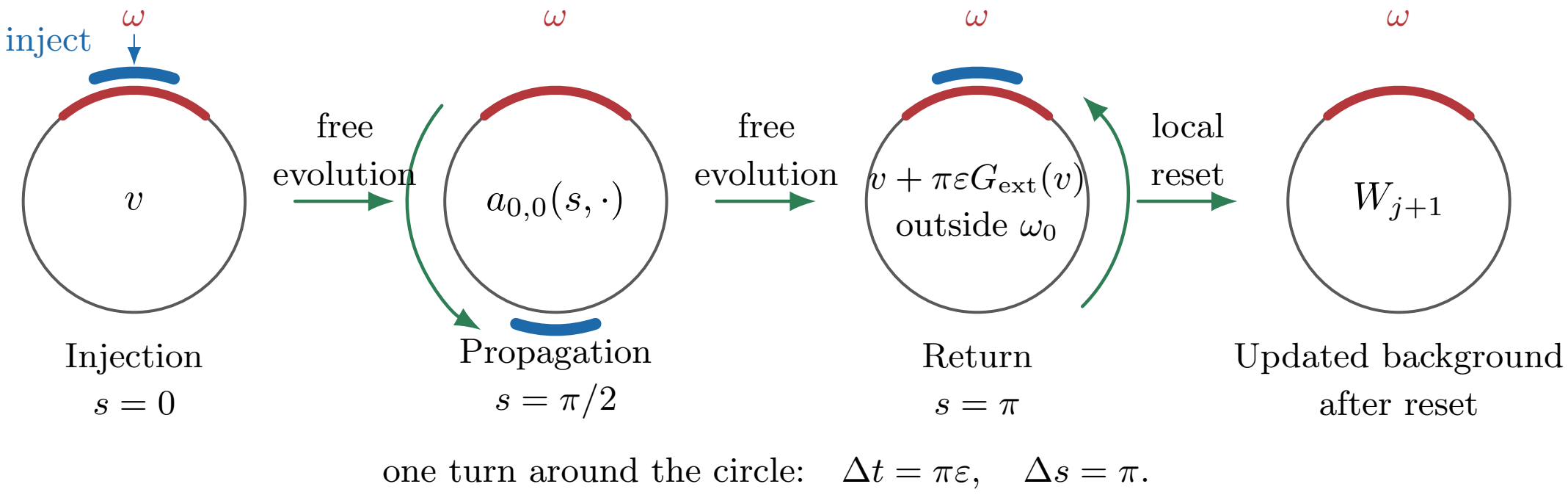
\begin{figure}[htbp]
\centering
\begin{tikzpicture}[font=\small,>=Latex,line cap=round,line join=round]
\definecolor{packetblue}{RGB}{30,105,170}
\definecolor{controlred}{RGB}{180,55,60}
\definecolor{motiongreen}{RGB}{45,125,85}
\foreach \x/\stage in {0/1,3.8/2,7.6/3,11.4/4}{
  \begin{scope}[shift={(\x,0)}]
    \draw[black!65,line width=.75pt] (0,0) circle (1);
    \draw[controlred,line width=2.3pt] (50:1) arc (50:130:1);
    \node[controlred,font=\footnotesize] at (0,1.65) {$\omega$};
  \end{scope}
}
\draw[packetblue,line width=3pt] (72:1.16) arc (72:108:1.16);
\draw[packetblue,->] (0,1.5) -- (0,1.22);
\node[font=\footnotesize,packetblue,anchor=east] at (-.24,1.43) {inject};
\begin{scope}[shift={(3.8,0)}]
  \draw[packetblue,line width=3pt] (252:1.16) arc (252:288:1.16);
  \draw[motiongreen,->,line width=.85pt] (140:1.34) arc (140:240:1.34);
\end{scope}
\begin{scope}[shift={(7.6,0)}]
  \draw[packetblue,line width=3pt] (72:1.16) arc (72:108:1.16);
  \draw[motiongreen,->,line width=.85pt] (315:1.34) arc (315:405:1.34);
\end{scope}
\node[align=center] at (0,0) {$v$};
\node[align=center] at (3.8,0) {$a_{0,0}(s,\cdot)$};
\node[align=center,font=\footnotesize] at (7.6,0) {$v+\pi\eps G_{\rm ext}(v)$\\outside $\omega_0$};
\node[align=center] at (11.4,0) {$W_{j+1}$};
\draw[motiongreen,->,line width=.85pt] (1.45,0) -- (2.35,0);
\draw[motiongreen,->,line width=.85pt] (5.25,0) -- (6.15,0);
\draw[motiongreen,->,line width=.85pt] (9.05,0) -- (9.95,0);
\node[font=\footnotesize,align=center] at (1.9,.47) {free\\evolution};
\node[font=\footnotesize,align=center] at (5.7,.47) {free\\evolution};
\node[font=\footnotesize,align=center] at (9.5,.47) {local\\reset};
\node[align=center,font=\footnotesize] at (0,-1.6) {Injection\\$s=0$};
\node[align=center,font=\footnotesize] at (3.8,-1.6) {Propagation\\$s=\pi/2$};
\node[align=center,font=\footnotesize] at (7.6,-1.6) {Return\\$s=\pi$};
\node[align=center,font=\footnotesize] at (11.4,-1.6) {Updated background\\after reset};
\node[align=center,font=\footnotesize] at (5.7,-2.45)
  {$\text{one turn around the circle:}\quad \Delta t=\pi\eps,\quad \Delta s=\pi.$};
\end{tikzpicture}
\caption{One cycle.}
\label{fig:packet:stages}
\end{figure}

In the preceding section~\ref{sec: u-v-compare-sec2}, we already show that heuristically: in Stage 2, after switching off the control, the solution $u$ and the reference trajectory $v$ are very close at the end of Stage~2 ($s=\pi$) \textit{outside $\omega_0$}.

Now we focus on the two pulse stages: Stages 1 and 3. Let us introduce $\beta\in C^{\infty}_c((0,1);\R)$ with $\int_0^1\beta(r)\dd r=1$.

\smallskip
\noindent\emph{For Stage 1:} Define the following fast pulse:
\begin{equation*}
f_\delta(t,x)=\frac{i}{\delta}\beta\left(\frac{t}{\delta}\right)\left(u_{\eps,\sigma}^{\mathrm{app}}(0)-v(0)\right) \text{ \; for } \forall t\in[0,\delta)
\end{equation*}

\smallskip
\noindent\emph{For Stage 2:} Set the control $f_\delta(t,x)=0$, during the time period $t\in[\delta,\delta+\pi\eps]$. We have free evolution in this stage. We use a time translation $s= (t- \delta)/\eps$ for $u_\eps$ and obtain
\begin{equation*}
i\partial_su_\eps+\eps\partial_x^2u_\eps=\sigma\eps|u_\eps|^2u_\eps  \textrm{ with  }     u_\eps(0)=u_{\eps,\sigma}^{\mathrm{app}}(0),
\end{equation*}

\smallskip
\noindent\emph{For Stage 3:} Choose $\chi_0\in C^\infty(\T;[0,1])$ vanishing in a neighborhood of $\omega_0$, with $\supp(1-\chi_0)\Subset\omega$. On the time period  $\delta+\pi\eps<t<T_\delta=\pi\eps+2\delta$, we select the control as 
\begin{equation*}
f_\delta(t,x)=\frac{i}{\delta}\beta\left(\frac{t-\delta-\pi\eps}{\delta}\right)\Big((1-\chi_0)\big(v(\pi\eps)-u_\eps(\pi)\big)\Big).
\end{equation*}
Therefore, after this local reset, for fixed $\eps$, take $\delta>0$ sufficiently small (see Lemma~\ref{lem:pre:pulse}):
\begin{align*}
\|u(T_\delta)-v(\pi\eps)\|_{L^2(\T)}&\le\underbrace{\left\|u(T_\delta)-\left(\chi_0u_\eps(\pi)+(1-\chi_0)v(\pi\eps)\right)\right\|_{L^2(\T)}}_{\le\eps^2}+\underbrace{\|\chi_0(u_\eps(\pi)-v(\pi\eps))\|_{L^2(\T)}}_{\text{Stage 2}}\\
&\le(C+1)\eps^2.
\end{align*}
\begin{remark}\label{rem:free-flow-notation}
Throughout the paper, we use $\Phi_t^\sigma$ to denote the free NLS flow in physical time $t$. And we use the convention
\begin{equation*}
\Phi_{\eps s}^\sigma(u_0)\text{ is a free NLS solution in the fast time $s$, with initial state }u_0.
\end{equation*}
\end{remark}

\subsection{The iteration of the cycles}\label{subsec:sk:packet}
In Section~\ref{subsec:derivation of v-eq}, we already show the construction of the first cycle for $t\in [0, \pi\eps]$:
\begin{equation*}
v(0)\xrightarrow{\text{one controlled cycle with }f_\delta}v(\pi\eps)+O_{L^2}(\eps^2).
\end{equation*}
Now we want to use the same idea to design the iteration scheme.

Fix a physical time $T>0$ and a target radius $\eta>0$. Choose $S\in (0, T)$ and, as in Section~\ref{subsec:sk:effective}, fix a smooth reference trajectory satisfying $\|v(S)\|_{L^2}<\eta/2$. Now we follow this trajectory through $N=\lfloor S/(\pi\eps)\rfloor$ cycles and then we realize each injection and reset by a short control pulse.
The iteration is constructed as follows. At first, we fix some notations:
\begin{equation*}
\begin{cases}
t_j:=j\pi\eps \textrm{ \; and \; } v_j:=v(t_j),\\
W_j:=\text{the state after $j$ cycles},\\
e_j:=W_j-v_j,\text{ which denotes the error after $j$ cycles}.
\end{cases}
\end{equation*}
Using these notations, the first cycle can be rewritten as:
\begin{equation*}
W_0=v_0\xrightarrow{\text{cycle }1}W_1=v_1+e_1 \textrm{ with  } \|e_1\|_{L^2}\lesssim\eps^2.
\end{equation*}
Initially, we set $W_0=v_0$ and $e_0=0$. Let $u_{\eps,\sigma,j}^{\mathrm{app}}$ be the WKB approximation of Proposition~\ref{prop:pkt:cycle} constructed with reference datum $v_j$.
\vspace{1mm}

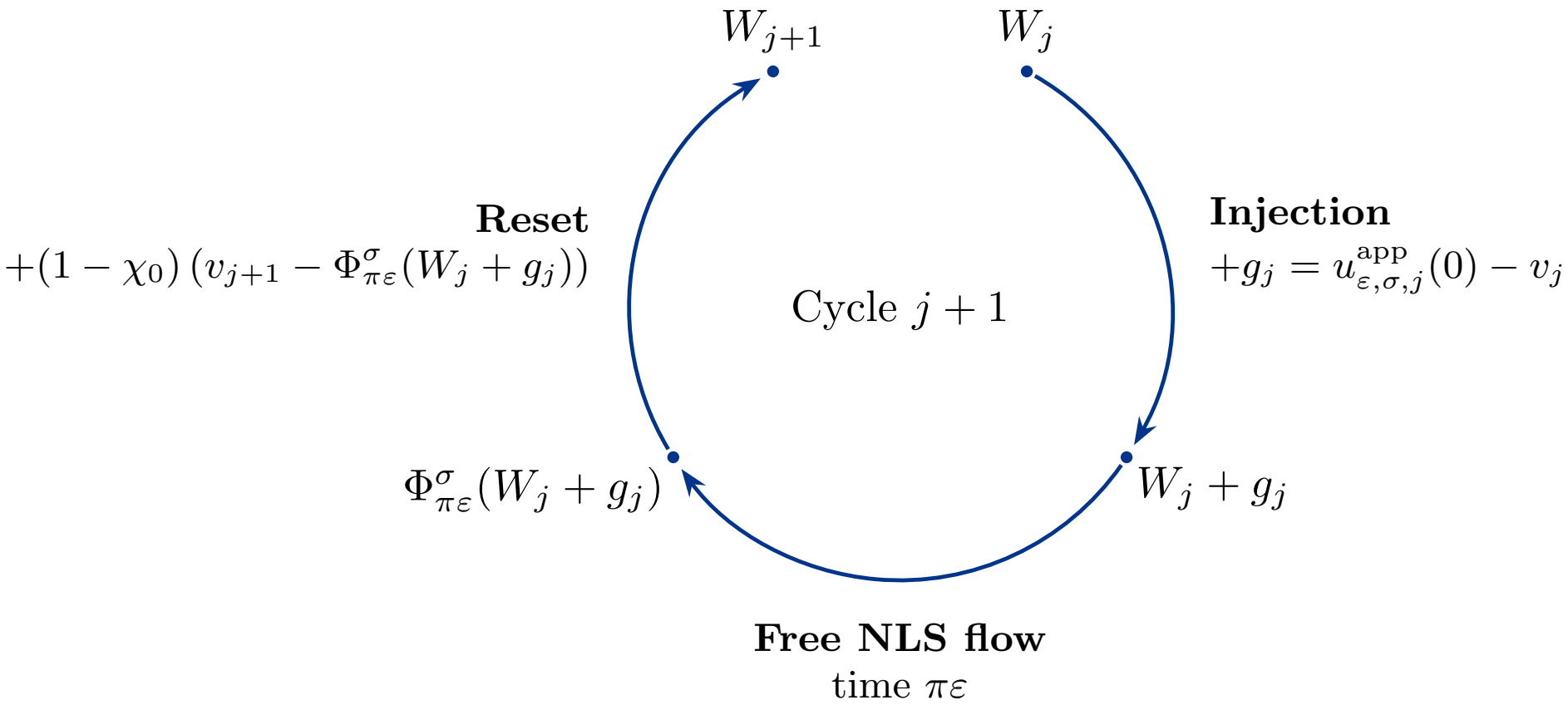
\begin{figure}[htbp]
\centering
\begin{tikzpicture}[
  x=1cm,y=1cm,font=\small,
  cycle arc/.style={draw=blue!45!teal!75!black,line width=.9pt,
    -{Stealth[length=2.2mm,width=1.6mm]}},
  state/.style={inner sep=2pt},
  action/.style={font=\footnotesize,inner sep=1pt},
  stage/.style={font=\footnotesize\bfseries,inner sep=1pt}
]
  \def\CycleRadius{2.15cm}
  \coordinate (start) at (62:\CycleRadius);
  \coordinate (injected) at (-33:\CycleRadius);
  \coordinate (evolved) at (-147:\CycleRadius);
  \coordinate (finish) at (118:\CycleRadius);

  \draw[cycle arc] (60:\CycleRadius)
    arc[start angle=60,end angle=-30,radius=\CycleRadius];
  \draw[cycle arc] (-35:\CycleRadius)
    arc[start angle=-35,end angle=-144,radius=\CycleRadius];
  \draw[cycle arc] (-149:\CycleRadius)
    arc[start angle=-149,end angle=-239,radius=\CycleRadius];

  \foreach \p in {start,injected,evolved,finish}
    \fill[blue!45!teal!75!black] (\p) circle[radius=1.35pt];
  \node[state,above=2pt] at (start) {$W_j$};
  \node[state,above=2pt] at (finish) {$W_{j+1}$};
  \node[state,anchor=north west] at (injected) {$W_j+g_j$};
  \node[state,anchor=north east] at (evolved)
    {$\Phi_{\pi\eps}^{\sigma}(W_j+g_j)$};

  \node at (0,0) {Cycle $j+1$};
  \node[stage,anchor=south west] at (2.42,.58) {Injection};
  \node[action,anchor=north west] at (2.42,.54) {$+g_j= u_{\eps,\sigma,j}^{\mathrm{app}}(0)-v_j$};
  \node[stage,anchor=south east] at (-2.42,.58) {Reset};
  \node[action,anchor=north east] at (-2.42,.54)
    {$+(1-\chi_0)\left(v_{j+1}-\Phi_{\pi\eps}^{\sigma}(W_j+g_j)\right)$};
  \node[stage,anchor=north] at (0,-2.45) {Free NLS flow};
  \node[action,anchor=north] at (0,-2.83) {time $\pi\eps$};
\end{tikzpicture}

\caption{One ideal cycle from $W_j$ to $W_{j+1}$.}
\label{fig:ideal-cycle-intro}
\end{figure}

Now we are in a position to construct the second cycle:
\begin{enumerate}[label=\textbf{Stage \arabic*.},leftmargin=*]
\item After the first cycle, we have the state $W_1=v_1+e_1$. Then at Stage~1,  as in the first cycle, we inject a high-frequency packet
\begin{equation*}
u_{\eps,\sigma,1}^{\mathrm{app}}(0)-v_1.
\end{equation*}
Thus, the initial state for the free evolution stage becomes
\begin{equation*}
W_1+\left(u_{\eps,\sigma,1}^{\mathrm{app}}(0)-v_1\right)= u_{\eps,\sigma,1}^{\mathrm{app}}(0)+e_1.
\end{equation*}
\item Then, we perform the free NLS evolution: 
\begin{equation*}
\Phi_{\eps s}^{\sigma}(u_{\eps,\sigma,1}^{\mathrm{app}}(0)+e_1) \textrm{ with } s\in [0, \pi].
\end{equation*}
\item Finally, we take the local reset similar to the first cycle:
\begin{equation*}
(1-\chi_0)\left(v_2-\Phi_{\pi\eps}^{\sigma}\big(u_{\eps,\sigma,1}^{\mathrm{app}}(0)+e_1\big)\right).
\end{equation*}
After the reset, we obtain the state $W_2$ by
\begin{align*}
W_2&=\Phi_{\pi\eps}^{\sigma}\big(u_{\eps,\sigma,1}^{\mathrm{app}}(0)+e_1\big)+(1-\chi_0)\left(v_2-\Phi_{\pi\eps}^{\sigma}(u_{\eps,\sigma,1}^{\mathrm{app}}(0)+e_1)\right)\\
&=v_2+\chi_0\left(\Phi_{\pi\eps}^{\sigma}\big(u_{\eps,\sigma,1}^{\mathrm{app}}(0)+e_1\big)-v_2\right).
\end{align*}
This indicates that $e_2=\chi_0\left(\Phi_{\pi\eps}^{\sigma}\big(u_{\eps,\sigma,1}^{\mathrm{app}}(0)+e_1\big)-v_2\right)$.
\end{enumerate}
The further cycles $j+1$ can be constructed in the same way (see Figure~\ref{fig:ideal-cycle-intro}). 

We would like to iterate the cycle for $N$ times, where $N\sim\eps^{-1}$. However, to obtain the desired convergence result, there remain {\it two main difficulties}.
\begin{enumerate}
\item Instead of achieving the exact state $v_j$, we only arrive in a neighborhood of $v_j$ after $j$ cycles with $W_j=v_j+e_j$. Thus, we need to estimate the effect of this perturbation $e_j$ over each cycle; this is more complicated than the analysis in the first cycle.
\item Second and more important: for the ease of presenting the ideas, consider the linearized equation \eqref{eq:lin:physical-equation} with initial datum $e_j$ for the moment:
\begin{equation}\label{eq: linearized eq-w-intro}
\left\{\begin{aligned}
i\partial_s w_{\rm lin}+\eps\partial_x^2w_{\rm lin}&=\sigma\eps\left(2|u_{\eps,\sigma,j}^{\mathrm{app}}|^2w_{\rm lin}+\left(u_{\eps,\sigma,j}^{\mathrm{app}}\right)^2\overline{w_{\rm lin}}\right),\\
w_{\rm lin}(0)&=e_j.
\end{aligned}\right.
\end{equation}
Assume that we have the following error estimate
\begin{equation*}
\|\chi_0w_{\rm lin}(\pi)\|_{L^2}\leq C_\eps\|e_j\|_{L^2}.
\end{equation*}
Thus, the error created in cycle $j+1$ passes through $N-1-j$ further cycles, so the accumulated contribution is bounded by
\begin{equation*}
C\eps^2\sum_{k=0}^{N-1}C_\eps^k
\end{equation*}
It is reasonable to obtain a fixed upper bound $C_\eps\le C_*$ with $C_*>1$, independent of $\eps$. But this is insufficient to close the convergence estimate for the iteration, since $C_*^{N-1}$ grows exponentially as $N\to\infty$.

However, as noticed in Remark~\ref{rem: energy-insufficient}, the usual energy estimates and Grönwall's inequality can only ensure an upper bound of $C_*>1$. This requires more refined estimates.
\end{enumerate}

\begin{remark}
If $C_\eps\le1+C_1\eps$, then each factor in the sum is at most $e^{C_1S}$. Since $N\le S/\eps$, the sum of the propagated errors is at most $CS e^{C_1S}\eps$. The next subsection explains the linearized estimate $C_\eps\le1+C_1\eps$. Section~\ref{subsec:lin:nonlinear-reset} handles the nonlinear remainder.
\end{remark}

\subsection{Stability of one cycle}\label{subsec:sk:stability}
As mentioned in the preceding section, to iterate $O(\eps^{-1})$ cycles, we need to provide a good estimate for the error $e_{j+1}$ after reset. As will be presented in \eqref{eq:error-after-reset-est} of Section~\ref{sec:lin}, we aim to prove
\begin{equation}\label{eq: error-est-intro}
\|e_{j+1}\|_{L^2}\le\underbrace{(1+C\eps)\|e_j\|_{L^2}}_{\text{linear estimate}}+\underbrace{C\left(\eps^{1/4}\|e_j\|_{L^2}^2+\eps^{1/2}\|e_j\|_{L^2}^3\right)}_{\text{nonlinear remainder}}+\underbrace{C\eps^2}_{\text{same for each cycle}}.
\end{equation}
\subsubsection{Reduction to $Z_{\rm R}$.}
Based on the iteration scheme, the local reset ensures that $\supp e_j \subset \supp \chi_0$. After $(j+1)$-th cycle, $e_{j+1}$ has the following form
\begin{equation*}
e_{j+1}= \chi_0\left(\Phi_{\pi\eps}^{\sigma}\left(u_{\eps, \sigma,j}^{\mathrm{app}}(0)+ e_j\right)-v_{j+1}\right).
\end{equation*}

Let us introduce an auxiliary solution $w$ as
\begin{equation}\label{eq: free-flow-intro}
w(s)=\Phi_{\eps s}^\sigma\left(u_{\eps,\sigma,j}^{\mathrm{app}}(0)+e_j\right)-u_{\eps,\sigma,j}^{\mathrm{app}}(s) \textrm{\; with \; }  w(0)=e_j,
\end{equation}
Using this $w$, we can now identify the \textit{three types of contributions after the reset} in \eqref{eq: error-est-intro}. With $L_\eps=i\partial_s+\eps\partial_x^2$, we express the equation for $w$ and the linearized equation for $w_{\rm lin}$ (see \eqref{eq: linearized eq-w-intro}):
\begin{equation*}
\begin{cases}
L_\eps w=\sigma\eps\left(2|u_{\eps,\sigma,j}^{\mathrm{app}}|^2w+\left(u_{\eps,\sigma,j}^{\mathrm{app}}\right)^2\overline w\right)+F_2(w)+F_3(w)-\mathcal R_{\eps,\sigma,j},\\
L_\eps w_{\rm lin}=\sigma\eps\left(2|u_{\eps,\sigma,j}^{\mathrm{app}}|^2w_{\rm lin}+\left(u_{\eps,\sigma,j}^{\mathrm{app}}\right)^2\overline{w_{\rm lin}}\right),\\
w(0)= w_{\rm lin}(0)= e_j.
\end{cases}
\end{equation*}
where the terms $F_2(w):=\sigma\eps\left(2u_{\eps,\sigma,j}^{\mathrm{app}}|w|^2+\overline{u_{\eps,\sigma,j}^{\mathrm{app}}}w^2\right)$, $F_3(w):=\sigma\eps|w|^2w$, and\\ $\mathcal R_{\eps,\sigma,j}:=L_\eps u_{\eps,\sigma,j}^{\mathrm{app}}-\eps\sigma|u_{\eps,\sigma,j}^{\mathrm{app}}|^2u_{\eps,\sigma,j}^{\mathrm{app}}$. By the definition of $w$ and $e_{j+1}$, there is
\begin{equation*}
e_{j+1}=\underbrace{\chi_0w_{\rm lin}(\pi)}_{\text{linear part}}+\underbrace{\chi_0(w-w_{\rm lin})(\pi)}_{\text{nonlinear remainder}}+\chi_0\underbrace{\left(u_{\eps,\sigma,j}^{\mathrm{app}}(\pi)-v_{j+1}\right)}_{\text{WKB approximation}}.
\end{equation*}
\begin{itemize}
\item The third term has been considered in Section~\ref{sec: u-v-compare-sec2} (Step (3)) and Lemma~\ref{lem:pkt:reference-comparison}. The second one is treated in Section~\ref{subsec:lin:nonlinear-reset} by Strichartz estimates in Section~\ref{sec:pre}.
\item Therefore, we focus on the first term from the linearized equation on $w_{\rm lin}$.
\end{itemize}

Using the moving frame (a change of variables) $y=x-2s$, it suffices to consider the function $Z(s, y)$.  We further write and consider 
\begin{equation*}
Z_{\rm R}(s,y)=\underbrace{\left(e^{-i(y+s)/\eps}w_{\rm lin}(s,y+2s),e^{i(y+s)/\eps}\overline{w_{\rm lin}(s,y+2s)}\right)^{\mathsf T}}_{=:Z(s,y)}+O_{L^2_y}\left(\eps\|e_j\|_{L^2}\right),
\end{equation*}
which satisfies the following reduced equation:
\begin{equation}\label{eq: intro-zr}
i\partial_s Z_{\rm R}=\left(H_d+\mathcal W_0+\sqrt\eps\,\mathcal W_1\right)Z_{\rm R} \textrm{ with  } Z_{\rm R}(0)=Z(0).
\end{equation}
Here, $H_d=\diag\left(\eps D_y^2+2\sigma h^2,-\eps D_y^2-2\sigma h^2\right)$, with $h$ chosen as in Section~\ref{subsec:derivation of v-eq} and $D_y=-i\partial_y$. $\mathcal W_1$ is defined in \eqref{eq: defi-W-1}. 

Later, we shall use the notation $U_d$ to denote the propagators of $H_d$. Moreover, we denote the propagators of $\eps D_y^2+2\sigma h^2$, and $-\eps D_y^2-2\sigma h^2$ by $U_+$ and $U_-$, respectively.

In this section, we only take $\mathcal W_0$ as an example to present our ideas. More precisely,
\begin{equation*}
\mathcal W_0=\sigma\begin{pmatrix}0&a_{-1,1}^2(s,y+2s)\\-\overline{a_{-1,1}(s,y+2s)}^{\,2}&0\end{pmatrix}.
\end{equation*}

\subsubsection{Normal forms and nonresonant estimates.}
We show how to gain a factor of $\eps$ in the nonresonant part of the Duhamel integral for $\mathcal W_0$.
Let $H_0$ be the free Schr\"odinger operator
\begin{equation*}
H_0=\diag(\eps D_y^2,-\eps D_y^2) \text{ and }
G(s)=H_d-H_0+\mathcal W_0(s)+\sqrt\eps\,\mathcal W_1(s).
\end{equation*}
By Duhamel's formula for \eqref{eq: intro-zr},
\begin{equation*}
e^{isH_0}Z_{\rm R}(s)-Z_{\rm R}(0)
=-i\int_0^s\left(e^{irH_0}G(r)e^{-irH_0}\right)\left(e^{irH_0}Z_{\rm R}(r)\right)\dd r.
\end{equation*}
For ease of notation, we use 
\begin{equation*}
b(r,y)=\sigma a_{-1,1}(r,y+2r)^2, \text{and recall that }M_b\text{ denotes the multiplication by }b.
\end{equation*}
The contribution of $\mathcal W_0(r)$ (in $G(r)$) to the $k$th Fourier coefficient of the Duhamel integral is
\begin{equation} \label{eq:sk:Fourier-representation}
\begin{aligned}
&-i\int_0^s
\left[
e^{irH_0}
\begin{pmatrix}
0&M_{b(r)}\\
-M_{\overline{b(r)}}&0
\end{pmatrix}
e^{-irH_0}
\left(e^{irH_0}Z_{\rm R}(r)\right)
\right]^\wedge(k)\dd r\\
&=-i\int_0^s\sum_{\ell+m=k}
\begin{pmatrix}
0&e^{ir\eps(k^2+\ell^2)}\widehat b(r,m)\\
-e^{-ir\eps(k^2+\ell^2)}\widehat{\overline b}(r,m)&0
\end{pmatrix}
\widehat{e^{irH_0}Z_{\rm R}(r)}(\ell)\dd r.
\end{aligned}
\end{equation}

For $\xi=\eps\ell$ and $k=\ell+m$, we write
$e^{\pm ir\eps(k^2+\ell^2)}=e^{\pm ir\Psi_m(\xi)/\eps}$ with
\begin{equation*}
\Psi_m(\xi)=\eps^2(k^2+\ell^2)=(\xi+\eps m)^2+\xi^2
=\underbrace{2\xi^2}_{\Delta(\xi)}+\eps(2m\xi+\eps m^2).
\end{equation*}

Since we now work with a two-component system for $Z_{\rm R}$, we use the convention $[Z_{\rm R}]_{+}$ to denote the component that corresponds to the operator $\eps D_y^2$, while $[Z_{\rm R}]_{-}$ denotes the component that corresponds to the operator $-\eps D_y^2$.

Using the convention above, we rewrite the right-hand side of \eqref{eq:sk:Fourier-representation}:
\begin{equation*}
\begin{aligned}
-i\int_0^s\sum_{\ell+m=k}
\begin{pmatrix}
e^{ir\eps(k^2+\ell^2)}\widehat b(r,m)\left[\widehat{e^{irH_0}Z_{\rm R}(r)}(\ell)\right]_-\\
-e^{-ir\eps(k^2+\ell^2)}\widehat{\overline b}(r,m)\left[\widehat{e^{irH_0}Z_{\rm R}(r)}(\ell)\right]_+
\end{pmatrix}
\dd r.
\end{aligned}
\end{equation*}
First we deal with the term 
\begin{equation*}
-i\int_0^s\sum_{\ell+m=k}e^{ir\eps(k^2+\ell^2)}\widehat b(r,m)\left[\widehat{e^{irH_0}Z_{\rm R}(r)}(\ell)\right]_-\dd r.
\end{equation*}

We now integrate by parts away from $\xi=0$. The key observation is that integration by parts using only the principal phase $\Delta(\xi)=2\xi^2$ gives the same denominator for every $m$. Indeed, choose an even cutoff $\varphi_0\in C_c^\infty(\R;[0,1])$ equal to $1$ near $0$, and let  $g(r)=\widehat b(r,m)\left[\widehat{e^{irH_0}Z_{\rm R}(r)}(\ell)\right]_-$ for fixed $\ell,m$.
Then we obtain
\begin{equation}\label{eq:sk:nonresonant-ibp}
\begin{aligned}
&-i(1-\varphi_0(\xi))\int_0^s e^{ir\Psi_m(\xi)/\eps}g(r)\dd r\\
&=-\dfrac{\eps(1-\varphi_0(\xi))}{2\xi^2} \int_0^s\left(\partial_r e^{2ir\xi^2/\eps}\right)e^{ir(2m\xi+\eps m^2)}g(r)\dd r\\
&=-\dfrac{\eps(1-\varphi_0(\xi))}{2\xi^2} 
\left[e^{ir\Psi_m(\xi)/\eps}g(r)\right]_{r=0}^{r=s}\\
&\quad + \dfrac{\eps(1-\varphi_0(\xi))}{2\xi^2} \int_0^s e^{ir\Psi_m(\xi)/\eps}
\left(g'(r)+i(2m\xi+\eps m^2)g(r)\right)\dd r.
\end{aligned}
\end{equation}
Here and below, the quotient $(1-\varphi_0(\xi))/(2\xi^2)$ is defined to be zero at $\xi=0$. The second component is treated analogously, with $b$ and $\Psi_m$ replaced by $-\overline b$ and $-\Psi_m$, respectively.
Summing the boundary terms over $\ell+m=k$ gives the normal form correction
\begin{equation*}
\mathcal B_0(r)=-\eps
\begin{pmatrix}0&M_{b(r)}\\M_{\overline{b(r)}}&0\end{pmatrix}
\dfrac{1-\varphi_0(\eps D_y)}{2(\eps D_y)^2},
\quad \sup_{0\le r\le\pi}\|\mathcal B_0(r)\|_{L^2\to L^2}\le C\eps.
\end{equation*}
Moreover, the remaining integrals in \eqref{eq:sk:nonresonant-ibp} are bounded by $C\eps s\|Z_{\rm R}(0)\|_{L^2}$ in $\ell^2_k$.
Indeed, Duhamel's formula and the uniform $L^2$ bound on $G(r)$ give
\begin{equation*}
\partial_r\left(e^{irH_0}Z_{\rm R}(r)\right)=-ie^{irH_0}G(r)Z_{\rm R}(r),\qquad
\left\|e^{irH_0}Z_{\rm R}(r)\right\|_{C^1([0,\pi];L^2)}\le C\|Z_{\rm R}(0)\|_{L^2}.
\end{equation*}
Additionally, the smoothness of $b$ yields
\begin{equation*}
\sum_{m\in\Z}\sup_{0\le r\le\pi}
\left((1+m^2)|\widehat b(r,m)|+|\partial_r\widehat b(r,m)|\right)\le C.
\end{equation*}
The desired estimate follows from Young's convolution inequality after summation over $\ell+m=k$.

Therefore, letting $\mathcal W_0^{\mathrm{res}}=\mathcal W_0\varphi_0(\eps D_y)$ gives 
\begin{equation}\label{eq:sk:nonresonant-w0}
\begin{aligned}
&-i\int_0^s e^{irH_0}\left(\mathcal W_0-\mathcal W_0^{\mathrm{res}}\right)(r)Z_{\rm R}(r)\dd r\\
&\quad=\left[e^{irH_0}\mathcal B_0(r)Z_{\rm R}(r)\right]_{r=0}^{r=s}
+O_{L^2}\left(\eps s\|Z_{\rm R}(0)\|_{L^2}\right).
\end{aligned}
\end{equation}

\vspace{2mm}
Section~\ref{subsec:lin:normal-forms} also treats the nonresonant part of $\sqrt\eps\,\mathcal W_1$ by integration by parts.
Moving the boundary terms to the left as in \eqref{eq:lin:transformed-integral} and applying Gronwall's inequality, we obtain
\begin{equation}
\sup_{0\le s\le\pi}\|U_{Z_{\rm R}}(s,0)-U^{\mathrm{res}}(s,0)\|_{L^2\to L^2}\le C\eps,
\end{equation}
where $U_{Z_{\rm R}}$ and $U^{\mathrm{res}}$ are the propagators generated by
\begin{equation*}
H_d+\mathcal W_0+\sqrt\eps\,\mathcal W_1
\quad\text{and}\quad
H_d+\mathcal W_0^{\mathrm{res}}+\sqrt\eps\,\mathcal W_1^{\mathrm{res}},
\end{equation*}
respectively, with $\mathcal W_1^{\mathrm{res}}$ defined in \eqref{eq: res-part-w-1}. We also define $U_0$ as the propagator of $H_d+\mathcal W_0^{\mathrm{res}}$.

\subsubsection{Estimates near the resonances.}First, we could choose a smooth cutoff $\chi_1\in C^\infty(\T;[0,1])$ such that $\chi_1=1$ on $\supp \chi_0$ and $\chi_1= 0$ near $\omega_0$. In the moving frame,
\begin{equation*}
b(s,y)=\sigma a_{-1,1}(s,y+2s)^2=\sigma h(y)^2e^{-2i\sigma s h(y)^2} \textrm{ with } \supp b(s,\cdot)\subset\omega_0.
\end{equation*}
Set $d_0=\dist(\omega_0,\supp\chi_0\cup\supp\chi_1)>0$ and choose $\varphi_0$ with $\supp\varphi_0\subset[-2c,2c]$ and $8\pi c<d_0$. For $0\le r\le\rho\le\pi$ and $(y,\xi)\in \omega_0\times\supp\varphi_0$,
\begin{equation*}
|2\nu(\rho-r)\xi|\le 4\pi c<d_0\quad\Longrightarrow\quad\chi_1(y-2\nu(\rho-r)\xi)=0,\quad\nu=\pm1.
\end{equation*}
Recalling $U_d=\diag(U_+,U_-)$, by Egorov's formula \eqref{eq:lin:potential-egorov} and symbol composition, we have
\begin{equation*}
M_{b(\rho)}\varphi_0(\eps D_y)\underbrace{U_\nu(\rho,r)M_{\chi_1}U_\nu(r,\rho)}_{\text{Egorov's formula}}=\Op^w_\eps\left(\underbrace{b(\rho,y)\varphi_0(\xi)\chi_1(y-2\nu(\rho-r)\xi)}_{=0}\right)+O_{L^2\to L^2}(\eps).
\end{equation*}
Since $U_\nu(r,\rho)$ is unitary on $L^2$, we have
\begin{equation*}
\|M_{b(\rho)}\varphi_0(\eps D_y)U_\nu(\rho,r)\chi_1\|_{L^2\to L^2}=\|M_{b(\rho)}\varphi_0(\eps D_y)U_\nu(\rho,r)\chi_1 U_\nu(r,\rho)\|_{L^2\to L^2}\le C\eps.
\end{equation*}
The same estimate holds with $b$ replaced by $\overline b$, also with $\chi_0$. Then, we have
\begin{equation*}
\|\mathcal W_0^{\mathrm{res}}(\rho)U_d(\rho,r)\chi_1\|_{L^2\to L^2}+\|\chi_0 U_d(s,\rho)\mathcal W_0^{\mathrm{res}}(\rho)\|_{L^2\to L^2}\le C\eps,\quad 0\le r\le\rho\le s\le\pi.
\end{equation*}
 Then,
\begin{equation*}
(U_0-U_d)(s,r)\chi_1=-i\int_r^s U_0(s,\rho)\mathcal W_0^{\mathrm{res}}(\rho)U_d(\rho,r)\chi_1\dd\rho.
\end{equation*}
It follows that
\begin{equation*}
\|(U_0-U_d)(s,r)\chi_1\|_{L^2\to L^2}+\|\chi_0(U_0-U_d)(s,r)\|_{L^2\to L^2}\le C\eps(s-r)
\end{equation*}
Lemma~\ref{lem:lin:localized-duhamel} also includes the contribution of $\sqrt\eps\,\mathcal W_1^{\mathrm{res}}$ between the cutoffs $\chi_0$ and $\chi_1$. Combining this lemma with the normal form estimate \eqref{eq:lin:resonant-solution}, we obtain
\begin{equation}\label{eq: u-z-r-est-intro}
\|\chi_0(U_{Z_{\rm R}}-U_d)(\pi,0)\chi_1\|_{L^2\to L^2}\le C\eps.
\end{equation}
\begin{remark}
Including the contribution of $\sqrt\eps\,\mathcal W_1^{\mathrm{res}}$ is based on a useful observation (see Section~\ref{subsec:lin:scalar-subsection} for more details). For the term that has resonance away from zero in $\mathcal W_1^{\mathrm{res}}$, for example, $e^{-i(y+s)/\eps}M_{a_{-1,1}a_{0,0}}\varphi_0(\eps D_y-1)$. Its resonant frequency is close to $1$. For each Fourier mode $e^{i\ell y}$, we have
\begin{align*}
e^{-i(y+s)/\eps}\varphi_0(\eps D_y-1)e^{i\ell y}&=e^{-is/\eps}\varphi_0(\eps\ell-1)e^{i(\ell-\eps^{-1})y}\\
&=\varphi_0(\eps D_y)\left(e^{-i(y+s)/\eps}e^{i\ell y}\right).
\end{align*}
Thus multiplication by $e^{-i(y+s)/\eps}$ shifts the frequency $\xi$ to $\xi-1$, taking the resonance at $\xi=1$ to zero. Since this multiplication by $e^{-i(y+s)/\eps}$ commutes with $M_{a_{-1,1}a_{0,0}}$, we obtain
\begin{equation*}
e^{-i(y+s)/\eps}M_{a_{-1,1}a_{0,0}}\varphi_0(\eps D_y-1)f=\underbrace{M_{a_{-1,1}a_{0,0}}\varphi_0(\eps D_y)}_{\text{same form as in }\mathcal W_0^{\mathrm{res}}}\left(e^{-i(y+s)/\eps}f\right).
\end{equation*}
\end{remark}
Using \eqref{eq: u-z-r-est-intro} and the unitarity of $U_d$, we get
\begin{align*}
\|\chi_0 Z_{\rm R}(\pi)\|_{L^2}&=\|\chi_0 U_{Z_{\rm R}}(\pi,0)\chi_1 Z_{\rm R}(0)\|_{L^2}\\
&\le\|\chi_0 U_d(\pi,0)\chi_1 Z_{\rm R}(0)\|_{L^2}+C\eps\|Z_{\rm R}(0)\|_{L^2}\\
&\le(1+C\eps)\|Z_{\rm R}(0)\|_{L^2}.
\end{align*}
At $s=\pi$, we have
\begin{equation}
\|\chi_0 w_{\rm lin}(\pi)\|_{L^2}\le\frac{1}{\sqrt{2}}\|\chi_0 Z_{\rm R}(\pi)\|_{L^2}+C\eps\|e_j\|_{L^2}\le(1+C\eps)\|e_j\|_{L^2}.
\end{equation}

\subsection{Approximate null controllability}\label{subsec:sk:train}
Armed with the stability estimates for each cycle, by iterating the cycles we obtain global approximate null controllability. Fix a smooth initial state $v_0$, a time $T>0$, and small $\eta>0$. Choose $S\in (0, T)$. By Section~\ref{subsec:sk:effective}, we may first choose $\kappa$ and then $M\in\N$ so that the reference trajectory starting from $v_0$ satisfies $\|v(S)\|_{L^2}<\eta/2$. For $\eps=1/n$, take $N=\lfloor S/(\pi\eps)\rfloor$ cycles as in Section~\ref{subsec:sk:packet}. Recall that
\begin{equation*}
t_j=j\pi\eps,\quad v_j=v(t_j),\quad e_j=W_j-v_j, \textrm{ \; and \; } e_0=0.
\end{equation*}
Whenever $\|e_j\|_{L^2}\le\eps^{3/4}$, the nonlinear terms in \eqref{eq: error-est-intro} satisfy
\begin{equation*}
\eps^{1/4}\|e_j\|_{L^2}^2\le\eps\|e_j\|_{L^2} \textrm{ \; and \; }   \eps^{1/2}\|e_j\|_{L^2}^3\le\eps^2\|e_j\|_{L^2}.
\end{equation*}
Thus, we obtain
\begin{equation}\label{eq: est-e-j}
\|e_{j+1}\|_{L^2}\le(1+C\eps)\|e_j\|_{L^2}+C\eps^2.
\end{equation}

If $\|e_k\|_{L^2}\le\eps^{3/4}$ for $0\le k<j$, iterating \eqref{eq: est-e-j} from $e_0=0$ yields
\begin{equation*}
\|e_j\|_{L^2}\le C\eps^2\sum_{k=0}^{j-1}(1+C\eps)^k\le Cj\eps^2 e^{Cj\eps}\le B_S\eps,\quad 1\le j\le N,
\end{equation*}
where $B_S$ is independent of $\eps$, because $N\eps\le S/\pi$. For $n= 1/\eps$ sufficiently large, there is $B_S\eps\le\eps^{3/4}$, so by induction, we conclude that
\begin{equation*}
\max_{0\le j\le N}\|e_j\|_{L^2}\le B_S\eps.
\end{equation*}

 Now we set
\begin{equation*}
    C_S=1+B_S+\pi\sup_{0\le t\le S}\|\partial_t v(t)\|_{L^2},
\end{equation*} 
and take $n$ large enough that $\eps^2<T-S$ and $C_S\eps<\eta/2$.

For $\eps=1/n$, let $u_n$ be the solution of the controlled NLS starting from $v_0$ under the $2N$ pulses, and let $T_n$ be the time at which the last pulse ends. By Proposition~\ref{prop:pre:finite}, we can choose the pulse width so that $T_n<T$ and $\|u_n(T_n)-W_N\|_{L^2}<\eps^2$. As a consequence, we have
\begin{align*}
\|u_n(T_n)-v(S)\|_{L^2}&\le\|u_n(T_n)-W_N\|_{L^2}+\|e_N\|_{L^2}+\|v_N-v(S)\|_{L^2}\\
&\le\eps^2+\|e_N\|_{L^2}+\pi\eps\sup_{0\le t\le S}\|\partial_t v(t)\|_{L^2}\le C_S\eps.
\end{align*}
With zero control after $T_n$, $\|u_n(T)\|_{L^2}=\|u_n(T_n)\|_{L^2}\le C_S\eps+\|v(S)\|_{L^2}<\eta$.

\subsection{Exact controllability for $L^2$ data}\label{subsec:sk:exact-control}

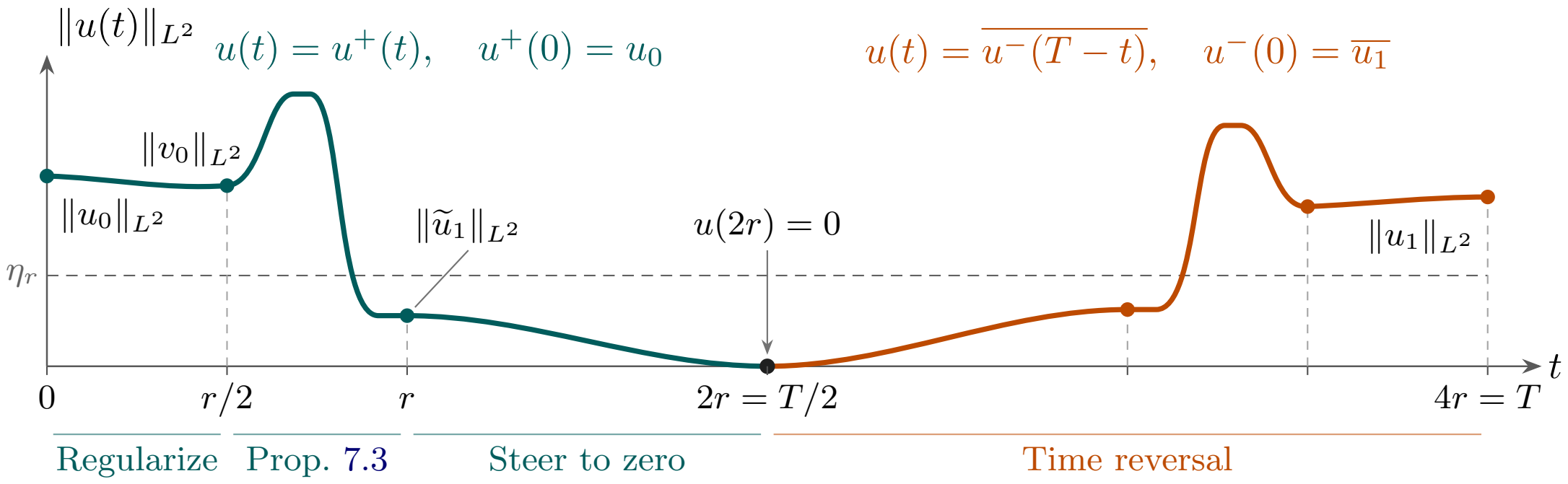
\begin{figure}[htbp]
\centering
\begin{tikzpicture}[
  x=1.65cm,y=0.8cm,font=\small,
  axis/.style={draw=black!65,line width=.47pt,-{Stealth[length=1.8mm]}},
  guide/.style={draw=black!35,dash pattern=on 2.3pt off 2pt},
  trajectory/.style={line width=1.35pt,line cap=round,line join=round},
  tick/.style={font=\footnotesize,inner sep=1.7pt},
  phase/.style={font=\footnotesize,inner sep=1pt}
]
\colorlet{forward}{teal!72!black}
\colorlet{reverse}{orange!78!red!74!black}

\coordinate (initial) at (0,2.18);
\coordinate (smooth) at (1,2.07);
\coordinate (small) at (2,.58);
\coordinate (zero) at (4,0);
\coordinate (reverse small) at (6,.65);
\coordinate (reverse smooth) at (7,1.83);
\coordinate (target) at (8,1.94);

\draw[axis] (0,0) -- (0,3.57) node[above right,inner sep=2pt] {$\|u(t)\|_{L^2}$};
\draw[axis] (0,0) -- (8.30,0) node[right,inner sep=1.5pt] {$t$};
\draw[black!62,densely dashed] (0,1.04) node[left,tick] {$\eta_r$} -- (8,1.04);
\foreach \point in {smooth,small,reverse small,reverse smooth,target}
  \draw[guide] (\point |- zero) -- (\point);

\draw[trajectory,forward]
  (initial) .. controls (.34,2.16) and (.65,2.02) .. (smooth)
  .. controls (1.20,2.10) and (1.22,3.12) .. (1.37,3.12)
  -- (1.46,3.12)
  .. controls (1.64,3.12) and (1.60,.58) .. (1.84,.58)
  -- (small)
  .. controls (2.68,.58) and (3.32,0) .. (zero);
\draw[trajectory,reverse]
  (zero) .. controls (4.68,0) and (5.32,.65) .. (reverse small)
  -- (6.16,.65)
  .. controls (6.40,.65) and (6.36,2.76) .. (6.54,2.76)
  -- (6.63,2.76)
  .. controls (6.78,2.76) and (6.80,1.80) .. (reverse smooth)
  .. controls (7.35,1.86) and (7.66,1.94) .. (target);

\foreach \point in {initial,smooth,small}
  \fill[forward] (\point) circle (1.9pt);
\foreach \point in {reverse small,reverse smooth,target}
  \fill[reverse] (\point) circle (1.9pt);
\fill[black!88] (zero) circle (2pt);

\node[below right=2pt,yshift=-2.5pt,tick] at (initial) {$\|u_0\|_{L^2}$};
\node[above=3pt,xshift=-9pt,tick] at (smooth) {$\|v_0\|_{L^2}$};
\node[tick] (small label) at (2.34,1.61) {$\|\widetilde{u}_1\|_{L^2}$};
\draw[black!55,thin,shorten >=3pt] (small label.south) -- (small);
\node[tick] (zero label) at (4,1.61) {$u(2r)=0$};
\draw[black!55,thin,-{Stealth[length=1.4mm]},shorten >=3pt] (zero label.south) -- (zero);
\node[below left=2pt,yshift=-2.5pt,tick] at (target) {$\|u_1\|_{L^2}$};
\node[forward] at (2.18,3.63) {$u(t)=u^+(t),\quad u^+(0)=u_0$};
\node[reverse] at (6,3.63) {$u(t)=\overline{u^-(T-t)},\quad u^-(0)=\overline{u_1}$};

\foreach \x in {0,1,2,4,6,7,8}
  \draw[black!68] (\x,0) -- (\x,-.10);
\foreach \x/\labeltext in {0/0,1/{r/2},2/r,4/{2r=T/2},8/{4r=T}}
  \node[tick,anchor=base] at (\x,-.48) {$\labeltext$};

\foreach \start/\stop/\action in {0/1/Regularize,1/2/{Prop.~\ref{prop:train:null}},2/4/Steer to zero}
  \draw[forward!55] (\start+.035,-.78) -- (\stop-.035,-.78)
    node[midway,below=2pt,phase,text=forward] {\action};
\draw[reverse!55] (4.035,-.78) -- (7.965,-.78)
  node[midway,below=2pt,phase,text=reverse] {Time reversal};
\end{tikzpicture}
\caption{Exact controllability scheme.}
\label{fig:sk:exact-splicing}
\end{figure}

In this part, we closely follow Laurent's local null controllability results (Lemma~\ref{prop:rb:local-null}). Fix $T>0$ and $u_0,u_1\in L^2(\T)$. Set $r=T/4$ and $\eta_r>0$ (given by Lemma~\ref{prop:rb:local-null}).
\begin{itemize}
\item For each $u_0\in L^2(\T)$, $\Phi_{r/2}^\sigma(u_0)$ denotes the free NLS solution starts from $u_0$. We first steer $u_0$ to a smooth state $v_0\in B_{L^2(\T)}(\Phi_{r/2}^\sigma(u_0),\rho_0)$ at time $r/2$. This is guaranteed by Proposition~\ref{prop:rb:bridge}.
\item Starting from $v_0$ at time $r/2$, the preceding section can ensure that we can arrive at a state $\widetilde{u}_1=u(r)$ with $\|u(r)\|_{L^2}<\eta_r$ (see Proposition~\ref{prop:train:null}).
\item Laurent's local null controllability result then gives a control on $(r,2r)$ such that $u(2r)=0$. Thus the trajectory from $u_0$ reaches zero state at time $T/2$.
\item Apply the same construction to $\overline{u_1}$ to obtain a trajectory $u^-$ with $u^-(0)=\overline{u_1}$ and $u^-(T/2)=0$. By the standard reversing the time by $t\mapsto T-t$, we can construct a control and a trajectory from $u_0$ to $u_1$ (see Figure~\ref{fig:sk:exact-splicing}).
\end{itemize}

\section{Preliminaries}\label{sec:pre}
This section is devoted to introducing some basic preliminaries that will be used later. In particular, we collect three classic ingredients that would be helpful for our later analysis: 
\begin{itemize}
\item the classic Bourgain spaces and associated estimates, and the well-posedness theory for the controlled trajectories;
\item Strichartz estimates on the fast time scale, which control the rough errors in Section~\ref{sec:train};
\item finite-pulse construction, which realizes a finite sequence of local translations by controls of positive duration.
\end{itemize}

\subsection{Bourgain spaces and the solution class}
Let $D_x=-i\partial_x$, $S(t)=e^{it\partial_x^2}$ and $N(u)=|u|^2u$. For $\sigma\in\{-1,0,1\}$, we consider
\begin{equation}\label{eq:pre:signed-equation}
i\partial_tu+\partial_x^2u=\sigma N(u)+F,\quad u(0)=u_0.
\end{equation}
For a control $f$ on $(0,T)\times\omega$, we take $F=\1_\omega f$, its extension by zero. We denote the free nonlinear flow by $\Phi_t^\sigma$ (as in Remark~\ref{rem:free-flow-notation}).

With the Fourier convention $e^{-i(t\zeta+kx)}$ and $\langle\xi\rangle=(1+|\xi|^2)^{1/2}$, set
\begin{equation}\label{eq:pre:bourgain}
\|u\|_{X^{r,b}}^2=\sum_{k\in\Z}\int_{\R}\langle k\rangle^{2r}\langle\zeta+k^2\rangle^{2b}|\widehat u(\zeta,k)|^2\dd\zeta.
\end{equation}
For an interval $J\subset\R$, we equip $X_J^{r,b}$ with the restriction norm
\begin{equation*}
\|u\|_{X_J^{r,b}}=\inf\left\{\|U\|_{X^{r,b}(\R\times\T)}:U\in X^{r,b}(\R\times\T),\quad U|_{J\times\T}=u\right\}.
\end{equation*}
For $T>0$, we write $X_T^{r,b}:=X_{(0,T)}^{r,b}$. Throughout the paper we take
\begin{equation*}
b=\frac{9}{16},\quad b'=\frac38,\quad\alpha=1-b-b'=\frac{1}{16}.
\end{equation*}
The two foundational estimates needed for the local well-posedness theory are the following.
\begin{lemma}\label{lem:pre:bourgain-input}
For every $u\in X^{0,3/8}$,
\begin{equation}\label{eq:pre:l4}
\|u\|_{L^4(\R\times\T)}\le C\|u\|_{X^{0,3/8}}
\end{equation}
holds. If $0<b'<1/2<b$, $b+b'\le1$, and $\psi\in C_c^\infty(\R)$ is fixed, then for $0<\ell\le1$ and $g\in H^{-b'}(\R)$,
\begin{equation}\label{eq:pre:temporal-input}
\left\|\psi(t/\ell)\int_0^t g(r)\dd r\right\|_{H^b(\R)}\le C_\psi\ell^{1-b-b'}\|g\|_{H^{-b'}(\R)}.
\end{equation}
\end{lemma}
Bourgain proved the periodic-time version of \eqref{eq:pre:l4} in \cite[Proposition~2.6, (2.7)]{Bourgain1993} (see also the monograph\cite[Proposition~2.13]{Tao2006Dispersive}). 
For the restriction to a time interval, see \cite{Laurent2010}.

\begin{lemma}\label{lem:pre:local-estimates}
Let $J$ be an interval of length $0<\ell\le1$ and $t_*\in\{\inf J,\sup J\}$. Uniformly in $J$,
\begin{align}
\|S(t-t_*)g\|_{X_J^{0,b}}&\le C\|g\|_{L^2},\label{eq:pre:bourgain-free}\\
\left\|\int_{t_*}^t S(t-r)F(r)\dd r\right\|_{X_J^{0,b}}&\le C\ell^\alpha\|F\|_{X_J^{0,-b'}},\label{eq:pre:bourgain-duhamel}\\
\|u\|_{C(\overline J;L^2)}+\|u\|_{L^4(J\times\T)}&\le C\|u\|_{X_J^{0,b}},\label{eq:pre:bourgain-embeddings}\\
\|F\|_{X_J^{0,-b'}}&\le C\|F\|_{L^{4/3}(J\times\T)}.\label{eq:pre:dual-l4}
\end{align}
\end{lemma}

The estimates follow the linear estimates in \cite[proof of Theorem~2.1]{Laurent2010}. In particular, the cubic estimates of \cite[Lemma~0.3, (0.6)--(0.7)]{Laurent2010} read
\begin{align}
\|N(u)\|_{X_J^{0,-b'}}&\le C\|u\|_{X_J^{0,b}}^3,\label{eq:pre:cubic-source}\\
\|N(u)-N(v)\|_{X_J^{0,-b'}}&\le C\left(\|u\|_{X_J^{0,b}}^2+\|v\|_{X_J^{0,b}}^2\right)\|u-v\|_{X_J^{0,b}}.\label{eq:pre:cubic-difference}
\end{align}

\begin{proposition}\label{prop:pre:wellposed}
For $T>0$, $u_0\in L^2(\T)$ and $F\in L^2((0,T)\times\T)$, \eqref{eq:pre:signed-equation} has a unique solution in $X_T^{0,b}$. The solution map $(u_0,F)\mapsto u\in X_T^{0,b}$ is continuously Fr\'echet differentiable over $\R$ and Lipschitz on bounded sets of data. For $0\le t\le T$,
\begin{equation}\label{eq:pre:mass-forced}
\|u(t)\|_{L^2}\le\|u_0\|_{L^2}+\int_0^t\|F(r)\|_{L^2}\dd r.
\end{equation}
For $F=0$, $\Phi_t^\sigma$ is a continuous group on $L^2(\T)$ and preserves the $L^2$ norm.
\end{proposition}

The global well-posedness can be proved following \cite[Theorem~2.1]{Laurent2010}.  
To show the solution map is $C^1$, one can first show the local solution map is $C^1$ by the implicit function theorem (cf.~the proof of \cite[Corollary~5.6]{LinaresPonce2015}), and then glue the local solution maps by a partition of unity in time (cf.~\cite[Lemma~1.5]{Laurent2010}).

\subsection{Strichartz estimates in fast time}
Fix $L>0$, $I=[s_0,s_1]$ with $|I|\le L$, and $0<\eps\le\min(1,L^{-1})$. On $\mathcal X_\eps(I)=C(I;L^2(\T))\cap L^4(I\times\T)$ use the norm
\begin{equation}\label{eq:pre:scaled-norm}
\|z\|_{\mathcal X_\eps(I)}=\|z\|_{L^\infty(I;L^2)}+\eps^{1/8}\|z\|_{L^4(I\times\T)}.
\end{equation}
Define $\mathcal D_\eps F(s)=\int_{s_0}^s S(\eps(s-r))F(r)\dd r$. We use this short notation sometimes for simplicity of the presentation.

\begin{lemma}\label{lem:pre:scaled}
There exists $C_L$ independent of $I$ and $\eps$ such that
\begin{align}
\|S(\eps(s-s_0))g\|_{\mathcal X_\eps(I)}&\le C_L\|g\|_{L^2},\label{eq:pre:homogeneous}\\
\left\|\int_{s_0}^s S(\eps(s-r))F(r)\dd r\right\|_{\mathcal X_\eps(I)}&\le C_L\|F\|_{L^1(I;L^2)},\label{eq:pre:source-l1}\\
\left\|\int_{s_0}^s S(\eps(s-r))F(r)\dd r\right\|_{\mathcal X_\eps(I)}&\le C_L\eps^{-1/8}\|F\|_{L^{4/3}(I\times\T)}.\label{eq:pre:source-l43}
\end{align}
\end{lemma}

The proof in Appendix~\ref{app:pre:scaled} derives the powers of $\eps$ from \eqref{eq:pre:l4}. The distinction between the two source norms will be used in Section~\ref{sec:lin} for the quadratic and cubic terms in the error equation.

\begin{lemma}\label{lem:pre:forced-linear}
Suppose $\|V_1\|_{L^\infty(I\times\T)}+\|V_2\|_{L^\infty(I\times\T)}\le K$. For $z_0\in L^2(\T)$, $F_2\in L^1(I;L^2)$ and $F_3\in L^{4/3}(I\times\T)$, the equation
\begin{equation*}
i\partial_s z+\eps\partial_x^2z=V_1z+V_2\overline z+F_2+F_3,\quad z(s_0)=z_0,
\end{equation*}
has a unique solution in $\mathcal X_\eps(I)$, with
\begin{equation}\label{eq:pre:perturbed-estimate}
\|z\|_{\mathcal X_\eps(I)}\le C_{K,L}\left(\|z_0\|_{L^2}+\|F_2\|_{L^1(I;L^2)}+\eps^{-1/8}\|F_3\|_{L^{4/3}(I\times\T)}\right).
\end{equation}
\end{lemma}

The proof in Appendix~\ref{app:pre:scaled} applies Lemma~\ref{lem:pre:scaled} on subintervals whose lengths depend only on $K$ and $L$.

\subsection{Local translations and finite compositions}
In this section, we first show that a short pulse approximates a local translation in $L^2(\T)$, which will be used to design our control. Then, we extend this approximation to finite compositions of free evolutions, local translations and resets.
\begin{lemma}\label{lem:pre:pulse}
Let $z,g\in L^2(\T)$ with $g=0$ almost everywhere outside $\omega$. Fix a real $\beta\in C_c^\infty(0,1)$ with $\int_0^1\beta(r)\dd r=1$. For $\delta>0$, let $u_\delta$ solve \eqref{eq:pre:signed-equation} with initial state $z$ and local control
\begin{equation}\label{eq:pre:pulse-control}
f_\delta(t,x)=i\delta^{-1}\beta(t/\delta)g(x),\quad 0<t<\delta.
\end{equation}
Let $\mathcal P_{\delta,g}(z)$ denote the value of $u_\delta$ at time $t=\delta$. Then
\begin{equation*}
\lim_{\delta\to0^+}\|\mathcal P_{\delta,g}(z)-z-g\|_{L^2}=0.
\end{equation*}
For fixed $g$ and $R>0$, the maps $\mathcal P_{\delta,g}$ are Lipschitz on $\{\|z\|_{L^2}\le R\}$ with a uniform constant for all sufficiently small $\delta$. The cost of one pulse is
\begin{equation}\label{eq:pre:pulse-cost}
\|f_\delta\|_{L^2((0,\delta)\times\omega)}^2=\delta^{-1}\|\beta\|_{L^2(0,1)}^2\|g\|_{L^2}^2.
\end{equation}
\end{lemma}

For the proof, including the Lipschitz bound uniform in $\delta$, see Appendix~\ref{app:pre:pulses}.
\begin{remark}
By Lemma~\ref{lem:pre:pulse}, we know that we can approximate a local translation for a fixed initial datum $z$ by a control pulse $f_\delta$. Later, we want to iterate this process. For example, consider two successive local translations
\begin{equation*}
z_0\mapsto z_1=z_0+g_1\mapsto z_2=z_1+g_2.
\end{equation*}
After the first pulse, we reach $\mathcal P_{\delta,g_1}(z_0)$, which is close to $z_1$. For the second translation, we start from the initial state $\mathcal P_{\delta,g_1}(z_0)$. Thus, we aim to control
\begin{align*}
\|\mathcal P_{\delta,g_2}(\mathcal P_{\delta,g_1}(z_0))-z_1-g_2\|_{L^2}&\le \|\mathcal P_{\delta,g_2}(\mathcal P_{\delta,g_1}(z_0))-\mathcal P_{\delta,g_2}(z_1)\|_{L^2}+\|\mathcal P_{\delta,g_2}(z_1)-z_1-g_2\|_{L^2}\\
&\le\underbrace{C\|\mathcal P_{\delta,g_1}(z_0)-z_1\|_{L^2}}_{\mathcal P_{\delta,g_2} \text{ is Lipschitz}}+\underbrace{\|\mathcal P_{\delta,g_2}(z_1)-z_1-g_2\|_{L^2}}_{\to 0,\text{ by Lemma~\ref{lem:pre:pulse}}}.
\end{align*}
So the Lipschitz condition is sufficient.
\end{remark}

\begin{proposition}\label{prop:pre:finite}
Let $\{z_j\}_{j=0}^J$ be a finite sequence in $L^2(\T)$ constructed as follows. Starting from $z_0\in L^2(\T)$, for each $1\le j\le J$, we obtain $z_j$ from $z_{j-1}$ by one of the following three operations:
\begin{enumerate}
\item Free evolution:
\[
z_j=\Phi_{\ell_j}^{\sigma}(z_{j-1}),\quad \ell_j\ge0.
\]
\item Local translation:
\[
z_j=z_{j-1}+g_j,\quad g_j\in L^2(\T),\quad \supp g_j\subset\omega.
\]
\item Local reset:
\[
z_j=q_jz_{j-1}+(1-q_j)w_j,
\]
where $w_j\in L^2(\T)$ and $q_j\in C^\infty(\T;[0,1])$ satisfies $\supp(1-q_j)\subset\omega$.
\end{enumerate}
Let $T_{\rm free}$ denote the total duration of the free evolutions and let $m\ge1$ be the total number of local translations and resets. Then for every $\eta,\gamma>0$, there exists $0<\delta<\gamma/m$ and $f_\delta \in L^2((0,T_\delta) \times \omega)$ such that
\begin{equation*}
	\|u_\delta(T_\delta)-z_J\|_{L^2}<\eta.
\end{equation*}
Here $T_\delta = T_{\rm free} + m\delta$ and $u_\delta$ solves \eqref{eq:pre:signed-equation} with initial state $z_0$ and control $f_\delta$.
\end{proposition}

Indeed, we construct $f_\delta$ by keeping each free evolution unchanged and replacing each local translation or reset by a pulse of the form \eqref{eq:pre:pulse-control} with profile $z_j-z_{j-1}$ and duration $\delta$. Under this construction, Proposition~\ref{prop:pre:finite} follows by induction on $j$ from Lemma~\ref{lem:pre:pulse}, including its uniform Lipschitz estimate, and the continuity of the free flow.
\begin{remark}
The role of Proposition~\ref{prop:pre:finite} is to separate the analysis of the \textit{ideal}\footnote{Here ``ideal'' means that both the local translation and the local reset are performed exactly and instantaneously.} iteration from the construction of the control. As explained in Section~\ref{subsec:sk:packet}, our strategy relies on the iteration of cycles, each consisting of a local translation, a free evolution and a local reset.

\vspace{2mm}
\textit{Ideally}, starting from $z_j$, we perform the following three operations:
\begin{equation*}
z_j\xrightarrow[\text{local translation}]{\text{``instantaneous''}}z_j+g_j\xrightarrow{\text{free evolution}}\Phi_{\ell_j}^{\sigma}(z_j+g_j)\xrightarrow[\text{local reset}]{\text{``instantaneous''}}q_j\Phi_{\ell_j}^{\sigma}(z_j+g_j)+(1-q_j)w_j.
\end{equation*}

\vspace{2mm}
Suppose that the \textit{ideal} iteration reaches the desired state $z_J$ after finitely many cycles. By Proposition~\ref{prop:pre:finite}, we can then replace each local translation and reset by a control pulse of the form \eqref{eq:pre:pulse-control}. Choosing the common pulse width $\delta$ sufficiently small, we can reach a state arbitrarily close to $z_J$ in $L^2(\T)$.

Therefore, in Section~\ref{sec:lin}, we can focus on the construction and stability of a single ideal cycle and postpone the construction of the control for the full iteration until Section~\ref{sec:train}.
\end{remark}

\subsection{Symbols and operators}
Let $M_A$ denote multiplication by $A$, and $p(y,\xi)=\sum_{m\in\Z}p_m(\xi)e^{imy}$ be a symbol. For $g\in C^\infty(\T)$, we define the semiclassical Weyl quantization $\Op^w_\eps(p)$ by
\begin{equation*}
\widehat{\Op^w_\eps(p)g}(k)=\sum_{\ell\in\Z}p_{k-\ell}\left(\frac{\eps(k+\ell)}{2}\right)\widehat{g}(\ell),\quad k\in\Z,
\end{equation*}
where $\widehat g(\ell)$ denotes the $\ell$-th Fourier coefficient of $g$. In particular, $\Op^w_\eps(A(y))=M_A$ and $\Op^w_\eps(\varphi(\xi))=\varphi(\eps D_y)$. For bounded continuous $p_m$ with $\sum_m\|p_m\|_{L^\infty}<\infty$, Schur's test gives\footnote{$\Op^w_\eps(p)$ extends uniquely to a bounded operator on $L^2(\T)$ by density.}
\begin{equation*}
\|\Op^w_\eps(p)\|_{L^2\to L^2}\le\sum_m\|p_m\|_{L^\infty}.
\end{equation*}

\begin{lemma}\label{lem:lin:composition}
Let $p(y,\xi)=\sum_{m\in\Z}p_m(\xi)e^{imy}$ and $b(y,\xi)=\sum_{j\in\Z}b_j(\xi)e^{ijy}$. Assume they are locally absolutely continuous in $\xi$ and satisfy
\begin{gather}
\sum_m\|p_m\|_{L^\infty}+\sum_j\|b_j\|_{L^\infty}<\infty,\text{ and }\notag\\
\sum_{m,j}\left(|j|\|\partial_\xi p_m\|_{L^\infty}\|b_j\|_{L^\infty}+|m|\|p_m\|_{L^\infty}\|\partial_\xi b_j\|_{L^\infty}\right)<\infty.\label{eq:lin:composition-seminorm}
\end{gather}
Then
\begin{equation}\label{eq:lin:composition-formula}
\Op^w_\eps(p)\Op^w_\eps(b)=\Op^w_\eps(pb)+O_{L^2\to L^2}(\eps),
\end{equation}
where the norm of the error is bounded by $\eps/2$ times the sum in \eqref{eq:lin:composition-seminorm}. For multiplication by $A(y)=\sum_j A_j e^{ijy}$, one has
\begin{equation}\label{eq:lin:multiplier-commutator}
\|[M_A,\Op^w_\eps(p)]\|_{L^2\to L^2}\le\eps\left(\sum_j|j|\,|A_j|\right)\left(\sum_m\|\partial_\xi p_m\|_{L^\infty}\right)
\end{equation}
whenever these sums are finite.
\end{lemma}

The proof can be found in Appendix~\ref{app:pre:weyl}.

\section{Rapid decay of the reference trajectory $v$ with transport and damping}\label{sec:decay}
In this section, we establish the rapid decay of the reference trajectory $v$.
Let us recall the reference equation \eqref{eq:sk:effective},
\begin{equation}\label{eq:decay:equation}
\partial_t v=i\partial_x^2 v-2\sigma M\partial_x v-i\sigma|v|^2v-iQv-\kappa a_{\rm d}^2v, \quad v(0)=v_0,
\end{equation}
for some smooth initial datum $v_0 \in C^\infty(\T)$, $\kappa>0$, $M \in \N$ and $Q \in \R$.
Here $a_{\rm d} \in C^\infty_c(\omega)$ is a nonzero real function with
\begin{equation}\label{eq:decay:profiles}
\mu=\frac{1}{2\pi}\int_\T a_{\rm d}^2(x)\dd x>0.
\end{equation}
We aim to prove the following decay property for $v$.

\begin{proposition}\label{prop:decay:small}
Fix $\sigma\in\{-1,1\}$, $a_{\rm d} \neq 0 \in C^\infty_c(\omega)$, $v_0\in C^\infty(\T)$, $S>0$, and $\eta_{\rm ref}>0$. There exist $\kappa>0$ and $M\in\N$ such that, for any $Q \in \R$, the reference equation \eqref{eq:decay:equation} has a smooth solution on $[0,S]$ satisfying $\|v(S)\|_{L^2}<\frac{2\eta_{\rm ref}}{3}$.
\end{proposition}
 
To study the decay property, we introduce two auxiliary solutions:
\begin{align*}
v_M(t,y)&=e^{iQt}v(t,y+2\sigma Mt),\\
\partial_t\widetilde v&=i\partial_y^2\widetilde v-i\sigma|\widetilde v|^2\widetilde v-\kappa\mu\widetilde v,\quad\widetilde v(0)=v_0.
\end{align*}
It is easy to observe that $\|v(t)\|_{L^2(\T)}=\|v_M(t)\|_{L^2(\T)}$. 
This section is organized as follows:
\begin{itemize}
\item In Section~\ref{sec:decay:sobolev}, we present the well-posedness result for $v$ and $v_M$ and establish the spatial Sobolev estimates used later (see Lemma~\ref{lem:decay:uniform-sobolev}).
\item In Section~\ref{sec:decay:damping}, we compare $v_M$ and $\widetilde v$ in Lemma~\ref{lem:decay:averaging}:
\begin{equation*}
\sup_{0\le t\le S}\|v_M(t)-\widetilde v(t)\|_{L^2}\le\frac{C_\kappa}{M},
\end{equation*}
where $C_\kappa$ depends on $\kappa$, $v_0$, $S$ and $a_{\rm d}$, but is independent of $M$ and $Q$.
\item In Section~\ref{sec:decay:close}, we conclude the decay property by the following estimate.
\begin{equation*}
\|v(t)\|_{L^2}\leq\|\widetilde v(t)\|_{L^2}+\|v_M(t)-\widetilde v(t)\|_{L^2}\le e^{-\kappa\mu t}\|v_0\|_{L^2}+\frac{C_\kappa}{M}.
\end{equation*}
\end{itemize}

\subsection{Sobolev estimates uniform in $M$}\label{sec:decay:sobolev}
As in \eqref{eq:sk:moving}, set
\begin{equation}\label{eq:decay:coordinates}
v_M(t,y)=e^{iQt}v(t,y+2\sigma Mt).
\end{equation}
Then \eqref{eq:decay:equation} in the moving frame reads
\begin{equation}\label{eq:decay:moving}
\partial_t v_M=i\partial_y^2v_M-i\sigma|v_M|^2v_M-\kappa a_{\rm d}^2(y+2\sigma Mt)v_M \textrm{ with  }  v_M(0)=v_0.
\end{equation}

In this part, we aim to prove the uniform spatial Sobolev estimates with respect to $M$.
\begin{lemma}\label{lem:decay:uniform-sobolev}
Fix $S>0$, $\kappa\ge0$, and a real $a_{\rm d}\in C^\infty(\T)$. For every $v_0\in H^1(\T)$, $M>0$, and $\sigma\in\{-1,1\}$, equation \eqref{eq:decay:moving} has a unique solution $v_M\in C([0,S];H^1(\T))$. There exists a constant $C_1>0$, depending only on $S,\kappa,a_{\rm d}$ and $\|v_0\|_{H^1}$, such that
\begin{equation}\label{eq:decay:uniform-H1}
\sup_{0\le t\le S}\|v_M(t)\|_{H^1}\le C_1.
\end{equation}
If $v_0\in H^m(\T)$ for an integer $m\ge1$, then $v_M\in C([0,S];H^m(\T))$ and
\begin{equation*}
\sup_{0\le t\le S}\|v(t)\|_{H^m}=\sup_{0\le t\le S}\|v_M(t)\|_{H^m}\le C_m\|v_0\|_{H^m},
\end{equation*}
where $C_m$ depends only on $m,S,\kappa,a_{\rm d}$ and $\|v_0\|_{H^1}$. Both bounds are independent of $M,Q$, and $\sigma$.

For fixed $M,Q$, if $v_0\in H^4(\T)$, then $v\in C^1([0,S];H^2(\T))\cap C^2([0,S];L^2(\T))$.
In particular, smooth initial data give a smooth reference trajectory on $[0,S]$.
\end{lemma}
Before presenting the proof, we make some preparations. The focusing case needs more attention since the focusing energy is not coercive by itself. Thus, we start with a modified coercive energy, which depends on the mass of the solution.
\begin{lemma}\label{lem:decay:coercivity}
Fix $R\ge0$ and set $C_R=R^6/4+R^4/(8\pi)$. For $\sigma\in\{-1,1\}$, define
\begin{equation}\label{eq:decay:signed-energy}
E_\sigma(z)=\frac12\|\partial_x z\|_{L^2}^2+\frac{\sigma}{4}\|z\|_{L^4}^4.
\end{equation}
Then every $z\in H^1(\T)$ with $\|z\|_{L^2}\le R$ satisfies
\begin{equation}\label{eq:decay:shifted-energy}
F_\sigma(z):=E_\sigma(z)+C_R+1\ge1+\frac14\|\partial_x z\|_{L^2}^2.
\end{equation}
\end{lemma}
This lemma can be proved by the one-dimensional interpolation inequality \cite[(1.14), p.~372]{Ghidaglia1988},
\begin{equation*}
\|z\|_{L^\infty}^2\le\frac{R^2}{2\pi}+2R\|\partial_x z\|_{L^2}.
\end{equation*}
Then, it is easy to see
\begin{equation*}
\|z\|_{L^4}^4\le\|z\|_{L^2}^2\|z\|_{L^\infty}^2\le\frac{R^4}{2\pi}+2R^3\|\partial_x z\|_{L^2}.
\end{equation*}
We also include an elementary proof in Appendix~\ref{app:pre:other}.

Now we are in a position to prove Lemma~\ref{lem:decay:uniform-sobolev}.

\begin{proof}[Proof of Lemma~\ref{lem:decay:uniform-sobolev}]
We show the statements one by one.

\vspace{2mm}
\noindent\emph{Existence, uniqueness, and continuous dependence on the initial data.}
Fix an integer $m\ge1$ and $z_0 \in H^m(\T)$. We consider the mapping
\begin{equation*}
(\Gamma z)(t)=e^{it\partial_y^2}z_0-\int_{0}^t e^{i(t-r)\partial_y^2}\left(i\sigma|z(r)|^2z(r)+\kappa a_{\rm d}^2(\cdot+2\sigma Mr)z(r)\right)\dd r
\end{equation*}
on the closed ball
\begin{equation*}
	\left\{  z \in C([0, \ell]; H^m(\T)) \colon \|z\|_{L^\infty_t H^m_y} \le 2 \|z_0\|_{H^m}  \right\}.
\end{equation*} 
Since $H^m(\T)$ is an algebra, for $z,w$ in this ball we have
\begin{align*}
\|\Gamma z\|_{L^\infty_t H^m_y} &\le \|z_0\|_{H^m} +C_m \ell \left( \|z\|_{L^\infty_t H^m_y}^2 + \kappa\|a_{\rm d}^2\|_{H^m}\right) \|z\|_{L^\infty_t H^m_y}, \\
\|\Gamma z-\Gamma w\|_{L^\infty_t H^m_y} &\le C_m\ell\left(\|z\|_{L^\infty_t H^m_y}^2 + \|w\|_{L^\infty_t H^m_y}^2 + \kappa\|a_{\rm d}^2\|_{H^m}\right)\|z-w\|_{L^\infty_t H^m_y}.
\end{align*}
Hence, for sufficiently small $\ell$, $\Gamma$ is a contraction on the closed ball. The local well-posedness then follows from the contraction mapping theorem. To obtain a global solution, it suffices to bound $\|v_M(t)\|_{H^m}$ on each finite time interval.

\bigskip
\noindent\emph{The $H^1$ estimate.}
Taking the real $L^2$ inner product of \eqref{eq:decay:moving} with $v_M$ gives
\begin{equation}
\frac{\mathrm d}{\mathrm dt}\|v_M(t)\|_{L^2}^2=-2\kappa\int_\T a_{\rm d}^2(y+2\sigma Mt)|v_M(t,y)|^2\dd y\le0.
\end{equation}
Set $R=\|v_0\|_{L^2}$ and $F(t)=F_\sigma(v_M(t))$ with this choice of $R$. By Lemma~\ref{lem:decay:coercivity},
\begin{equation}\label{eq:decay:mass-bound}
\|v_M(t)\|_{L^2}\le R,\quad F(t)\ge1+\frac14\|\partial_y v_M(t)\|_{L^2}^2.
\end{equation}
For smooth $v_M$, integrating by parts and using the equation \eqref{eq:decay:moving}, we get
\begin{equation*}
\frac{\dd}{\dd t}E_\sigma(v_M)=\kappa\Re\int_\T a_{\rm d}^2v_M\,\overline{\partial_y^2v_M}\dd y-\sigma\kappa\int_\T a_{\rm d}^2|v_M|^4\dd y.
\end{equation*}
Integrating the first term by parts once more, we obtain
\begin{align*}
\Re\int_\T a_{\rm d}^2v_M\,\overline{\partial_y^2v_M}\dd y&=-\int_\T a_{\rm d}^2|\partial_yv_M|^2\dd y-2\Re\int_\T a_{\rm d}(\partial_y a_{\rm d})v_M\,\overline{\partial_yv_M}\dd y\\
&=-\|\partial_y(a_{\rm d}v_M)\|_{L^2}^2+\|(\partial_y a_{\rm d})v_M\|_{L^2}^2.
\end{align*}
Since $F(t)=E_\sigma(v_M(t))+C_R+1$, this gives
\begin{equation}\label{eq:decay:energy}
F'(t)=-\kappa\|\partial_y(a_{\rm d}v_M)\|_{L^2}^2+\kappa\|(\partial_y a_{\rm d})v_M\|_{L^2}^2-\sigma\kappa\int_\T a_{\rm d}^2|v_M|^4\dd y.
\end{equation}
Here $a_{\rm d}$ and its derivative are evaluated at $y+2\sigma Mt$. By the Sobolev embedding $H^1(\T)\hookrightarrow L^\infty(\T)$ and the bound \eqref{eq:decay:mass-bound}, we obtain
\begin{equation*}
F'(t)\le\kappa C_{R,a_{\rm d}}\big(1+\|v_M\|_{H^1}^2\big)\le\kappa C_{R,a_{\rm d}}F(t),
\end{equation*}
where $C_{R,a_{\rm d}}$ is independent of $M$. Then, Gronwall's inequality yields
\begin{equation*}
\|v_M(t)\|_{H^1}^2\le R^2+4F_\sigma(v_0)e^{\kappa C_{R,a_{\rm d}}t}.
\end{equation*}
Since $F_\sigma(v_0)\le F_{+1}(v_0)$, this proves the bound in \eqref{eq:decay:uniform-H1} for either sign.

\bigskip
\noindent\emph{Higher regularity.}
For each integer $m\ge1$, due to the Leibniz rule and the one-dimensional Gagliardo–Nirenberg inequality, we get
\begin{equation}\label{eq:decay:tame}
\||z|^2z\|_{H^m}\le C_m\|z\|_{L^\infty}^2\|z\|_{H^m}.
\end{equation}
Thus, the standard $H^m$ energy estimate gives
\begin{equation}\label{eq:decay:higher-growth}
\frac{\mathrm d}{\mathrm dt}\|v_M\|_{H^m}^2\le C_m\left(\|v_M\|_{L^\infty}^2+\kappa\|a_{\rm d}^2\|_{W^{m,\infty}}\right)\|v_M\|_{H^m}^2.
\end{equation}
By \eqref{eq:decay:uniform-H1} and $H^1(\T)\hookrightarrow L^\infty(\T)$, we obtain the desired $H^m$ bound by Gronwall's inequality. 
By density and local continuous dependence, these bounds extend to \(H^m\) initial data and yield existence on \([0,S]\) by the continuation criterion.
Since \eqref{eq:decay:coordinates} preserves the $H^m$ norm at each fixed time, the same bounds hold for $v$.

Finally, for fixed $M,Q$ and $v_0\in H^4(\T)$, equation~\eqref{eq:decay:equation} admits $v\in C^1([0,S];H^2(\T))\cap C^2([0,S];L^2(\T))$. For smooth initial data, iteration gives $v\in C^\infty([0,S]\times\T)$.
\end{proof}

\subsection{Compare $v_M$ with $\widetilde v$}\label{sec:decay:damping}
Let $\widetilde v$ solve the averaged equation
\begin{equation}\label{eq:decay:averaged}
\partial_t\widetilde v=i\partial_y^2\widetilde v-i\sigma|\widetilde v|^2\widetilde v-\kappa\mu\widetilde v,\quad\widetilde v(0)=v_0.
\end{equation}
The next lemma compares $v_M$ with $\widetilde v$.
\begin{lemma}\label{lem:decay:averaging}
Fix $S>0$, $\kappa\ge0$ and $v_0\in H^1(\T)$, and let $\mu$ be given by \eqref{eq:decay:profiles}. For $\sigma\in\{-1,1\}$ and $M\ge1$, let $v_M$ solve \eqref{eq:decay:moving}. Then,
\begin{equation}\label{eq:decay:averaging-bound}
\sup_{0\le t\le S}\|v_M(t)-\widetilde v(t)\|_{L^2}\le\frac{C_\kappa}{M},
\end{equation}
where $C_\kappa$ depends only on $S,\kappa,a_{\rm d}$ and $\|v_0\|_{H^1}$ and is independent of $M,Q$ and $\sigma$.
\end{lemma}

\begin{proof}
Since $a_{\rm d}^2-\mu$ has zero mean, there is a unique real periodic function $B$ such that
\begin{equation*}
\partial_y B=a_{\rm d}^2-\mu,\quad\int_\T B(y)\dd y=0.
\end{equation*}
We define
\begin{equation*}
r(t,y)=-\frac{\kappa}{2\sigma M}B(y+2\sigma Mt),\quad z_M=e^{-r}v_M.
\end{equation*}
By its definition above, we have
\begin{equation}\label{eq:decay:corrector-bounds}
\partial_t r(t,y)=-\kappa\left(a_{\rm d}^2(y+2\sigma Mt)-\mu\right),\;\|r(t)\|_{W^{2,\infty}}=\frac{\kappa}{2M}\|B\|_{W^{2,\infty}}.
\end{equation}
In particular, $-\kappa a_{\rm d}^2(y+2\sigma Mt)-\partial_t r=-\kappa\mu$. Since $z_M=e^{-r}v_M$,
\begin{align*}
e^{-r}\partial_t(e^rz_M)&=\partial_tz_M+(\partial_t r)z_M,\\
e^{-r}\partial_y^2(e^rz_M)&=\partial_y^2z_M+2(\partial_y r)\partial_yz_M+\left(\partial_y^2r+(\partial_y r)^2\right)z_M,\\
e^{-r}|e^rz_M|^2e^rz_M&=e^{2r}|z_M|^2z_M.
\end{align*}
Using the equation \eqref{eq:decay:moving} for $v_M$, 
\begin{equation}\label{eq:decay:transformed}
\partial_t z_M=i\partial_y^2z_M-i\sigma|z_M|^2z_M-\kappa\mu z_M+\mathcal R_{\sigma,M},
\end{equation}
where
\begin{equation*}
\mathcal R_{\sigma,M}=2i(\partial_y r)\partial_y z_M+i\left(\partial_y^2 r+(\partial_y r)^2\right)z_M-i\sigma(e^{2r}-1)|z_M|^2z_M.
\end{equation*}

Lemma~\ref{lem:decay:uniform-sobolev} applies both to $v_M$ and to $\widetilde v$. Since $\partial_y z_M=e^{-r}(\partial_yv_M-(\partial_y r)v_M)$ and $M\ge1$, \eqref{eq:decay:corrector-bounds} gives
\begin{align*}
\|z_M(t)\|_{H^1}&\le e^{\|r(t)\|_{L^\infty}}\left(1+\|\partial_y r(t)\|_{L^\infty}\right)\|v_M(t)\|_{H^1}\\
&\le e^{\frac{\kappa}{2}\|B\|_{L^\infty}}\left(1+\frac{\kappa}{2}\|\partial_y B\|_{L^\infty}\right)\|v_M(t)\|_{H^1}.
\end{align*}
Hence
\begin{equation*}
\sup_{0\le t\le S}\left(\|z_M(t)\|_{H^1}+\|\widetilde v(t)\|_{H^1}\right)\le C_\kappa.
\end{equation*}
Using $H^1(\T)\hookrightarrow L^\infty(\T)$ and $|e^s-1|\le e^{|s|}|s|$, we obtain, at each $t\in[0,S]$,
\begin{align*}
\|\mathcal R_{\sigma,M}(t)\|_{L^2}&\le2\|\partial_y r\|_{L^\infty}\|\partial_y z_M\|_{L^2}+\left(\|\partial_y^2r\|_{L^\infty}+\|\partial_y r\|_{L^\infty}^2\right)\|z_M\|_{L^2}\\
&+\|e^{2r}-1\|_{L^\infty}\|z_M\|_{L^\infty}^2\|z_M\|_{L^2}\le\frac{C_\kappa}{M},\\
\|z_M(0)-v_0\|_{L^2}&=\left\|\left(e^{\kappa B/(2\sigma M)}-1\right)v_0\right\|_{L^2}\le\frac{C_\kappa}{M}.
\end{align*}

It remains to compare \eqref{eq:decay:transformed} with \eqref{eq:decay:averaged}. Since $\|e^{-\kappa\mu t}e^{it\partial_y^2}f\|_{L^2}=e^{-\kappa\mu t}\|f\|_{L^2}\le\|f\|_{L^2}$ for $t\ge0$ and 
\begin{equation*}
\left\| |z_M|^2z_M-|\widetilde v|^2 \widetilde v \right\|_{L^2_y} \le 3 \left( \|z_M\|_{L^\infty_y}^2 + \|\widetilde v\|_{L^\infty_y}^2 \right) \|z_M - \widetilde v\|_{L^2_y},
\end{equation*}
the Duhamel formula gives
\begin{equation*}
\|z_M(t)-\widetilde v(t)\|_{L^2}\le\|z_M(0)-v_0\|_{L^2}+\int_0^t\|\mathcal R_{\sigma,M}(s)\|_{L^2}\dd s+C_\kappa\int_0^t\|z_M(s)-\widetilde v(s)\|_{L^2}\dd s.
\end{equation*} 
Hence, Gronwall's inequality on $[0,S]$ yields $\sup_{0\le t\le S}\|z_M(t)-\widetilde v(t)\|_{L^2}\le C_\kappa/M$. Finally, $v_M=e^rz_M$ and \eqref{eq:decay:corrector-bounds} give
\begin{equation*}
\|v_M(t)-\widetilde v(t)\|_{L^2}\le\|e^{r(t)}-1\|_{L^\infty}\|z_M(t)\|_{L^2}+\|z_M(t)-\widetilde v(t)\|_{L^2}\le\frac{C_\kappa}{M}
\end{equation*}
uniformly for $0\le t\le S$.
\end{proof}

\subsection{Complete proof of Proposition~\ref{prop:decay:small}}\label{sec:decay:close}
\begin{proof}[Proof of Proposition~\ref{prop:decay:small}]
Taking the real $L^2$ inner product of \eqref{eq:decay:averaged} with $\widetilde v$ and integrating by parts on $\T$, we obtain
\begin{align*}
\frac12\frac{\dd}{\dd t}\|\widetilde v(t)\|_{L^2}^2&=\Re\left(-i\|\partial_y\widetilde v(t)\|_{L^2}^2-i\sigma\|\widetilde v(t)\|_{L^4}^4\right)-\kappa\mu\|\widetilde v(t)\|_{L^2}^2\\
&=-\kappa\mu\|\widetilde v(t)\|_{L^2}^2.
\end{align*}
This yields that
\begin{equation}\label{eq:decay:mean-mass}
\|\widetilde v(S)\|_{L^2}=e^{-\kappa\mu S}\|v_0\|_{L^2}.
\end{equation}
By \eqref{eq:decay:coordinates} and Lemma~\ref{lem:decay:averaging}, we obtain
\begin{equation*}
\|v(S)\|_{L^2}=\|v_M(S)\|_{L^2}\le\|\widetilde v(S)\|_{L^2}+\|v_M(S)-\widetilde v(S)\|_{L^2}\le e^{-\kappa\mu S}\|v_0\|_{L^2}+\frac{C_\kappa}{M}.
\end{equation*}
Since $\mu S>0$, choose $\kappa>0$ such that $e^{-\kappa\mu S}\|v_0\|_{L^2}<\eta_{\rm ref}/3$. With $\kappa$ fixed, choose $M\in\N$, $M\ge1$, such that $C_\kappa/M<\eta_{\rm ref}/3$. Then $\|v(S)\|_{L^2}<2\eta_{\rm ref}/3$, as claimed.
\end{proof}

\section{Construction of the iterated cycles via WKB and the return method}\label{sec:pkt}
This section is devoted to constructing the first cycle with the initial state $v(0)$. At the end of this section, we shall see its construction in Section~\ref{sec:pkt:control}. 
Throughout this section, we fix a real function $h\in C_c^\infty(\omega)$ normalized so that $\int_{\T} h^2(x) \dd x \in 2\pi \N$, and let $\omega_0=\supp h \Subset \omega$.
Define
\begin{equation}\label{eq:defi-M-Q}
M=\frac{1}{2\pi}\int_{\T}h^2(x)\dd x\in\N,\qquad Q=\frac{1}{2\pi}\int_{\T}h^4(x)\dd x.
\end{equation}
The main result in this section is the following one.
\begin{proposition}\label{prop:pkt:first-cycle-control}
Let $v$ be a smooth solution of \eqref{eq:decay:equation}, with $\supp a_{\rm d}\subset \omega_0$ and $M, Q$ defined as in \eqref{eq:defi-M-Q}.
There exists $C>0$ such that, for every sufficiently large $n$ and $\eps=1/n$, one can choose $0<2\delta<\eps^2$ and a control $f_\delta\in L^2((0,T_\delta)\times\omega)$, where $T_\delta=\pi\eps+2\delta$, with the following property. The control consists of two pulses of duration $\delta$ separated by a free interval of duration $\pi\eps$. The solution of \eqref{eq:intro:normalized} starting from $u(0)=v(0)$ satisfies
\begin{equation*}
\|u(T_\delta)-v(\pi\eps)\|_{L^2(\T)}\le C\eps^2.
\end{equation*}
\end{proposition}

To prove this proposition, we design our control cycle in three stages.
\begin{enumerate}
\item \textbf{Stage 1: Inject a local high-frequency perturbation\footnote{The precise form is $u_{\eps,\sigma}^{\mathrm{app}}(0)-v(0)$ as shown in \eqref{eq:pkt:initial-local} of Proposition~\ref{prop:pkt:cycle}.} of $v(0)$ by a short pulse.}
\item \textbf{Stage 2: Free NLS evolution.}
\item \textbf{Stage 3: Local reset to $v(\pi\eps)+O_{L^2(\T)}(\eps^2)$ by a short pulse.}
\end{enumerate}

During Stage~2, we use the fast time $s=(t-\delta)/\eps$ and denote the free NLS evolution by $u_\eps(s, x)$ with 
\begin{equation*}
	u_\eps(0) = v(0) + \text{the local high-frequency perturbation in Stage 1}.
\end{equation*}
To achieve the local reset in Stage~3, it suffices to analyze $v(\pi \eps) - u_\eps(\pi)$ outside $\omega_0$.
Subsequently, we seek a formal WKB expansion of the form:
\begin{equation*}
u_\eps(s,x)\sim\sum_{j=-1}^{\infty}\eps^{j/2}\sum_{k\in\Z}a_{j,k}(s,x)e^{ik\theta},\quad\theta=(x-s)/\eps.
\end{equation*}
Here $j/2$ is the power of $\eps$ and $k$ denotes the superposition of the oscillating phase.
Indeed, our approach is divided into three steps:
\begin{enumerate}
\item We construct a WKB approximate solution $u_{\eps,\sigma}^{\mathrm{app}}$ up to the error order $O(\eps^2)$.
\item We estimate the error between $u_\eps(\pi)$ and $u_{\eps,\sigma}^{\mathrm{app}}(\pi)$.
\item Outside $\omega_0$, we estimate the error between $v(\pi\eps)$ and $u_{\eps,\sigma}^{\mathrm{app}}(\pi)$.
\end{enumerate}
Then it is easy to draw our conclusion:
\begin{equation*}
\|u_\eps(\pi)-v(\pi\eps)\|_{L^2(\T \setminus \omega_0)}\le C\eps^2.
\end{equation*}

For the ease of presentation, we recall and introduce the following notations in Table~\ref{tab:notation-5}.

\begin{table}[H]
\centering
\small
\begin{tabular}{@{}p{0.3\linewidth}p{0.45\linewidth}@{}}
\toprule
Notation & Meaning\\
\midrule
$s=(t-\delta)/\eps$ & Fast time during Stage~2, with $0\le s\le\pi$.\\
$\theta=(x-s)/\eps$ & Fast phase.\\
$L_\eps=i\partial_s+\eps\partial_x^2$ & Linear operator in fast time.\\
$D_k=\partial_s+2k\partial_x$ & Transport operator for $a_{j,k}$.\\
$M,Q$ & Spatial averages defined in \eqref{eq:defi-M-Q}.\\
$u_{\eps,\sigma}^{\mathrm{app}}$ & Finite WKB approximation.\\
\bottomrule
\end{tabular}
\caption{Notation used in Section~\ref{sec:pkt}}
\label{tab:notation-5}
\end{table}

The following proposition is the main result of Stage 2. 
It follows directly from Lemmas~\ref{lem:pkt:wkb} and \ref{lem:pkt:frozen-at-pi}.
\begin{proposition}\label{prop:pkt:cycle}
Fix $h,\omega_0,M,Q$ as in \eqref{eq:defi-M-Q}. For every $R>0$, there exists a constant $C=C(R,h)$ such that the following properties hold for every $v\in H^4(\T)$ with $\|v\|_{H^4(\T)}\le R$, every $\sigma\in\{-1,1\}$ and every $\eps=1/n$ with $n\ge1$.

The finite WKB expansion $u_{\eps,\sigma}^{\mathrm{app}}$ in \eqref{eq:pkt:ansatz}, constructed with frozen datum $v$, satisfies
\begin{equation*}
\begin{aligned}
\left\|L_\eps u_{\eps,\sigma}^{\mathrm{app}}-\sigma\eps|u_{\eps,\sigma}^{\mathrm{app}}|^2u_{\eps,\sigma}^{\mathrm{app}}\right\|_{L^1([0,\pi];L^2(\T))}&\le C\eps^2,\\
\sqrt\eps\,\|u_{\eps,\sigma}^{\mathrm{app}}\|_{L^\infty([0,\pi]\times\T)}&\le C.
\end{aligned}
\end{equation*}
It also has the following properties.
\begin{enumerate}
\item At $s=0$, the perturbation is supported in $\omega_0$ and has the error estimate,
\begin{equation}\label{eq:pkt:initial-local}
\begin{aligned}
\supp\left(u_{\eps,\sigma}^{\mathrm{app}}(0)-v\right)&\subset \omega_0,\\
\left\|u_{\eps,\sigma}^{\mathrm{app}}(0)-v-\eps^{-1/2}h(x)e^{ix/\eps}\right\|_{L^2(\T)}&\le C\eps.
\end{aligned}
\end{equation}

\item At $s=\pi$, there exists a function $\widetilde{G}_{\eps,\sigma}^v$ supported in $\omega_0$ such that
\begin{equation*}
u_{\eps,\sigma}^{\mathrm{app}}(\pi)
=
v+\eps G_{h,\sigma}(v) + \widetilde{G}_{\eps,\sigma}^v,
\end{equation*}
where
\begin{equation}\label{eq:pkt:generator}
\begin{aligned}
G_{h,\sigma}(v)&=i\pi\partial_x^2v-i\sigma\pi|v|^2v+2\sigma\pi(h^2-M)\partial_xv+\sigma\pi\partial_x(h^2)v\\
&-i\left(\frac{\pi}{2}h^4-2\pi Mh^2+\pi Q-\frac{\pi^2}{2}\partial_x(h^4)\right)v.
\end{aligned}
\end{equation}
In particular, on $\T\setminus \omega_0$,
\begin{equation*}
\begin{aligned}
u_{\eps,\sigma}^{\mathrm{app}}(\pi)
&=
v+\pi\eps G_{\rm ext}(v),\\
G_{\rm ext}(v)&=i\partial_x^2v-i\sigma|v|^2v-2\sigma M\partial_xv-iQv.
\end{aligned}
\end{equation*}

\item For $0\le s\le\pi$, the approximation has the form
\begin{equation*}
u_{\eps,\sigma}^{\mathrm{app}}(s,x)=\eps^{-1/2}a_{-1,1}(s,x)e^{i\theta}+a_{0,0}(s,x)+r_{\eps,\sigma}(s,x),
\end{equation*}
where $\theta=(x-s)/\eps$ and $\|r_{\eps,\sigma}\|_{L^\infty([0,\pi]\times\T)}\le C\sqrt\eps$. The leading coefficients are
\begin{align*}
a_{-1,1}(s,x)&=h(x-2s)e^{-i\sigma s h(x-2s)^2},\\
a_{0,0}(s,x)&=e^{-i\sigma\psi(s,x)}v(x),
\end{align*}
with $\psi(s,x)=2\int_0^s h(x-2r)^2\dd r$. If $v\in C^6(\T)$, they satisfy
\begin{equation*}
\|a_{-1,1}\|_{C^1([0,\pi];C^6(\T))}+\|a_{0,0}\|_{C^1([0,\pi];C^6(\T))}\le C_h\left(1+\|v\|_{C^6(\T)}\right).
\end{equation*}
\end{enumerate}
\end{proposition}

\subsection{Construction of the WKB approximation}\label{subsec:pkt:wkb}
We define the index set $\Lambda$ for $(j,k)$
\begin{equation}\label{eq:pkt:index-set}
\Lambda=\{(-1,1),(0,0),(1,1),(2,0),(2,2),(3,-1),(3,1),(4,2),(5,-1),(5,3)\}.
\end{equation}
The next lemma allows us to construct a WKB approximate solution of the form
\begin{equation}\label{eq:pkt:ansatz}
u_{\eps,\sigma}^{\mathrm{app}}(s,x)=\sum_{(j,k)\in\Lambda}\eps^{j/2}a_{j,k}(s,x)e^{ik\theta}
\end{equation}
with an error of order $O(\eps^2)$.
\begin{lemma}\label{lem:pkt:wkb}
Fix $R>0$, a frozen datum $v\in H^4(\T)$ with $\|v\|_{H^4}\le R$, and real $h\in C_c^\infty(\omega)$. For each $\sigma\in\{-1,1\}$ there exists a constant $C=C(R,h)$ and coefficients $\{a_{j,k}\}_{(j,k)\in\Lambda}$, with $a_{-1,1}(0)=h$, $a_{0,0}(0)=v$, and $a_{j,k}(0)=0$ for $j>0$ and $k=0,1$ such that the finite sum $u_{\eps,\sigma}^{\mathrm{app}}$ in \eqref{eq:pkt:ansatz} satisfies
\begin{equation*}
\begin{aligned}
\|L_\eps u_{\eps,\sigma}^{\mathrm{app}}-\sigma\eps|u_{\eps,\sigma}^{\mathrm{app}}|^2u_{\eps,\sigma}^{\mathrm{app}}\|_{L^1([0,\pi];L^2(\T))}&\le C\eps^2,\\
\sqrt\eps\|u_{\eps,\sigma}^{\mathrm{app}}\|_{L^\infty([0,\pi]\times\T)}&\le C.
\end{aligned}
\end{equation*}
\end{lemma}
\begin{proof}
\noindent\textbf{Step 0: Preparations.}

We start by recalling the action of the linear operator $L_\eps$ on $\eps^{j/2}a_{j,k}e^{ik\theta}$:
\begin{equation*}
L_\eps\left(\eps^{j/2}a_{j,k}e^{ik\theta}\right)=\eps^{j/2}e^{ik\theta}\left(\frac{k-k^2}{\eps}a_{j,k}+iD_k a_{j,k}+\eps\partial_x^2 a_{j,k}\right).
\end{equation*}
We aim to construct an approximate solution $u_{\eps,\sigma}^{\mathrm{app}}\sim\sum_{m,k}\eps^{m/2} a_{m,k} e^{ik\theta}$ of the free NLS flow
\begin{equation}\label{eq: freeNLS-sec5}
L_\eps u_\eps=\sigma\eps|u_\eps|^2u_\eps.
\end{equation}
Indeed, taking the formal expansion in both sides of \eqref{eq: freeNLS-sec5} and matching the coefficients of $\eps^{m/2} e^{ik\theta}$ yields
\begin{equation}\label{eq:pkt:index-matching}
(k-k^2)a_{m+2,k}+iD_k a_{m,k}+\partial_x^2 a_{m-2,k}=\sigma\sum_{\substack{j_1+j_2+j_3=m-2\\k_1-k_2+k_3=k}}a_{j_1,k_1}\overline{a_{j_2,k_2}}a_{j_3,k_3}.
\end{equation}
We apply a convention $a_{j,k}=0$ for $j<-1$. At the initial time, let $a_{-1,1}(0)=h$, $a_{0,0}(0)=v$.
Then, we set
\begin{equation*}
a_{j,k}\equiv0,\quad j\not\equiv k\pmod 2.
\end{equation*}
Indeed, this additional condition is consistent with the matching equations \eqref{eq:pkt:index-matching}.
Both the actions by the linear operator and the cubic interaction preserve this relation (as in Fig.~\ref{fig:pkt:linear-cubic-shifts}).
\begin{itemize}
\item $L_\eps$ keeps $k$ unchanged and shifts $j$ by $-2$, $0$ or $2$.
\item if $j_\ell\equiv k_\ell\pmod 2$, through cubic interaction, we have
\begin{equation*}
m=2+j_1+j_2+j_3\equiv k_1+k_2+k_3\equiv k_1-k_2+k_3=k\pmod 2.
\end{equation*}
\end{itemize}

\begin{figure}[H]
\centering
\begin{tikzpicture}[x=1pt,y=-1pt,font=\small,
heading/.style={font=\small\bfseries,anchor=west,inner sep=0pt},
textlabel/.style={font=\footnotesize\sffamily,inner sep=0pt},
index/.style={inner sep=0pt},
lin/.style={draw=blue!42!black,thin},
cub/.style={draw=brown!70!black,thin},
tip/.style={-{Stealth[length=4pt]}}]
\node[heading] at (2,9) {(a) Linear operator};
\node[index] at (119,9) {$L_\eps$};
\begin{scope}[
tree root/.style={draw=blue!42!black,fill=blue!4,rounded corners=3pt, minimum width=44pt,minimum height=20pt,inner sep=2pt},
tree label/.style={font=\footnotesize,fill=white,inner sep=1.5pt}]
\node[tree root] (input) at (99,34) {$(j,k)$};
\node[inner sep=2pt] (lower) at (32,94) {$(j-2,k)$};
\node[inner sep=2pt] (same) at (99,94) {$(j,k)$};
\node[inner sep=2pt] (upper) at (166,94) {$(j+2,k)$};
\draw[lin,tip] (input.south) -- node[tree label,pos=.62] {$k-k^2$} (lower.north);
\draw[lin,tip] (input.south) -- node[tree label,pos=.62] {$iD_k$} (same.north);
\draw[lin,tip] (input.south) -- node[tree label,pos=.62] {$\partial_x^2$} (upper.north);
\end{scope}
\draw[black!28,thin] (209,2) -- (209,103);
\node[heading] at (222,9) {(b) Cubic interaction};
\node[index] at (359,9) {$\eps|u_\eps|^2u_\eps$};
\node[index] at (245,34) {$a_{j_1,k_1}$};
\node[index] at (314,34) {$\overline{a_{j_2,k_2}}$};
\node[index] at (384,34) {$a_{j_3,k_3}$};
\foreach \x in {245,314,384} {\draw[cub] (\x,45) -- (\x,50);}
\draw[cub] (245,50) -- (384,50);
\draw[cub,tip] (314,50) -- (314,61);
\draw[cub,rounded corners=3pt,fill=brown!5] (231,64) rectangle (397,102);
\node[index] at (314,75) {$m=2+j_1+j_2+j_3$};
\node[index] at (314,90) {$k=k_1-k_2+k_3$};
\end{tikzpicture}
\caption{Both actions preserve $j\equiv k\pmod 2$.}
\label{fig:pkt:linear-cubic-shifts}
\end{figure}
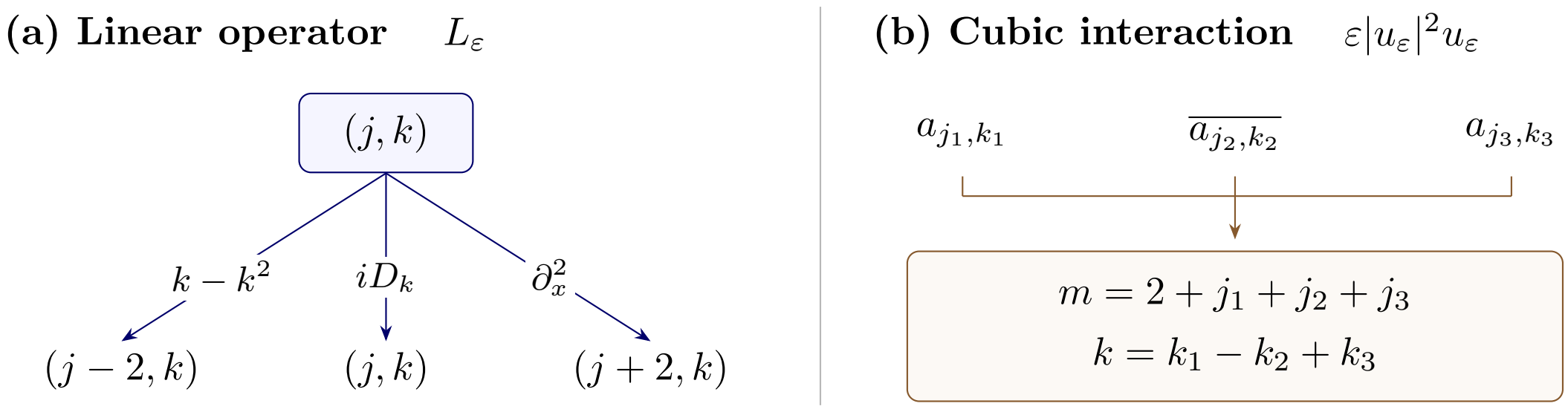

To obtain a WKB approximate solution $u_{\eps,\sigma}^{\mathrm{app}}$ with error order $O(\eps^2)$, we need to trace the order $m\le3$ in \eqref{eq:pkt:index-matching}.
\begin{enumerate}
\item At $m<-1$, the cubic term in \eqref{eq:pkt:index-matching} vanishes. Hence, matching $m=-3,-2$ gives $a_{-1,k},a_{0,k}=0$ for $k\neq0,1$ respectively. Since $a_{j,k}\equiv0$ for $j\not\equiv k\pmod 2$, $a_{-1,1}$ and $a_{0,0}$ are the only possibly nonzero coefficients with $m\leq0$.
\item At $m=-1$, it forces $j_1=j_2=j_3=-1$. By \eqref{eq:pkt:index-matching}, we have
\begin{equation*}
(k-k^2)a_{1,k}+iD_k a_{-1,k}=\sigma\sum_{k_1-k_2+k_3=k} a_{-1,k_1}\overline{a_{-1,k_2}}a_{-1,k_3}.
\end{equation*}
At the right-hand side, it only allows $k_1=k_2=k_3=1$, which gives
\begin{equation*}
iD_1a_{-1,1}=\sigma|a_{-1,1}|^2a_{-1,1}.
\end{equation*}
For $k\neq1$, we also have $(k-k^2)a_{1,k}=0$. Thus at $m=1$, we only have one possibly nonzero coefficient $a_{1,1}$, since $a_{1,0}$ is deleted by $1\not\equiv0\pmod 2$.
\item At $m=0$, cubic terms give that $j_1+j_2+j_3=-2$. The order triple is $(-1,-1,0)$ up to permutation. The frequency triples $(1,1,0)$ and $(0,1,1)$ give $k=0$, while $(1,0,1)$ gives $k=2$. By \eqref{eq:pkt:index-matching} again, we have
\begin{equation*}
i\partial_sa_{0,0}=2\sigma|a_{-1,1}|^2a_{0,0},\quad-2a_{2,2}=\sigma a_{-1,1}^2\overline{a_{0,0}}.
\end{equation*}
This also implies that $a_{2,k}=0$ for $k\neq0,2$.
\item At $m=1$, by the second step, $a_{1,k}=0$ for $k\neq1$. By \eqref{eq:pkt:index-matching}, $j_1+j_2+j_3=-1$, which gives two solutions: $(-1,-1,1)$ and $(-1,0,0)$ up to permutation. All permutations of $(-1,-1,1)$ give $k=1$. The order triples $(-1,0,0)$ and $(0,0,-1)$ also give $k=1$. Collecting these terms yields
\begin{equation*}
iD_1a_{1,1}+\partial_x^2a_{-1,1}=\sigma\left(2|a_{-1,1}|^2a_{1,1}+a_{-1,1}^2\overline{a_{1,1}}+2|a_{0,0}|^2a_{-1,1}\right).
\end{equation*}
The remaining order triple $(0,-1,0)$ has frequencies $(0,1,0)$ and gives $k=-1$. Since $a_{1,-1}=a_{-1,-1}=0$, \eqref{eq:pkt:index-matching} gives
\begin{equation*}
-2a_{3,-1}=\sigma a_{0,0}^2\overline{a_{-1,1}}.
\end{equation*}
Moreover, $a_{3,k}=0$ for $k\neq\pm1$.
\item At $m=2$, according to the third step, we already have $a_{2,2}$. In this case, $j_1+j_2+j_3=0$. Up to permutation, we have $(-1,-1,2)$, $(-1,0,1)$, and $(0,0,0)$. Then, we get $k=0,2$. For $k=0$, by \eqref{eq:pkt:index-matching}, we have
\begin{equation*}
\begin{aligned}
i\partial_sa_{2,0}+\partial_x^2a_{0,0}&=2\sigma|a_{-1,1}|^2a_{2,0}+\sigma a_{-1,1}^2\overline{a_{2,2}}\\
&\quad+2\sigma a_{-1,1}\overline{a_{1,1}}a_{0,0}+2\sigma a_{1,1}\overline{a_{-1,1}}a_{0,0}+\sigma|a_{0,0}|^2a_{0,0}.
\end{aligned}
\end{equation*}
For $k=2$, using \eqref{eq:pkt:index-matching}, we have
\begin{equation*}
-2a_{4,2}+iD_2 a_{2,2}=\sigma\left(a_{-1,1}^2\overline{a_{2,0}}+2|a_{-1,1}|^2a_{2,2}+2a_{-1,1}\overline{a_{0,0}}a_{1,1}\right).
\end{equation*}
\item At $m=3$, we already know $a_{2,2}$ from the step $m=0$ and $a_{3,-1}$ from the step $m=1$. Since $j_1+j_2+j_3=1$, the possible triples are $(-1,-1,3)$, $(-1,0,2)$, $(-1,1,1)$, and $(0,0,1)$ up to permutation. Then, we can have $k=-1,1,3$. For $k=1$, by \eqref{eq:pkt:index-matching}, we obtain
\begin{equation*}
\begin{aligned}
iD_1a_{3,1}+\partial_x^2a_{1,1}={}&\sigma\left(2|a_{-1,1}|^2a_{3,1}+a_{-1,1}^2\overline{a_{3,1}}\right)\\
&+2\sigma\left(a_{-1,1}\overline{a_{2,0}}a_{0,0}+a_{-1,1}\overline{a_{0,0}}a_{2,0}+a_{0,0}\overline{a_{-1,1}}a_{2,2}\right)\\
&+\sigma\left(2|a_{1,1}|^2a_{-1,1}+a_{1,1}^2\overline{a_{-1,1}}+2|a_{0,0}|^2a_{1,1}\right).
\end{aligned}
\end{equation*}
For $k=-1$, we have $a_{1,-1}=0$, so \eqref{eq:pkt:index-matching} gives
\begin{equation*}
\begin{aligned}
-2a_{5,-1}+iD_{-1}a_{3,-1}={}&\sigma\left(2|a_{-1,1}|^2a_{3,-1}+2a_{0,0}\overline{a_{-1,1}}a_{2,0}\right)\\
&+\sigma\left(2a_{-1,1}\overline{a_{2,2}}a_{0,0}+a_{0,0}^2\overline{a_{1,1}}\right).
\end{aligned}
\end{equation*}
For $k=3$, since $a_{3,3}=a_{1,3}=0$, we obtain
\begin{equation*}
-6a_{5,3}=\sigma\left(a_{-1,1}^2\overline{a_{3,-1}}+2a_{-1,1}\overline{a_{0,0}}a_{2,2}\right).
\end{equation*}
\end{enumerate}
In summary, we have to track the coefficients
\begin{equation*}
a_{-1,1},a_{0,0},a_{1,1},a_{2,0},a_{3,1},a_{2,2},a_{3,-1},a_{4,2},a_{5,-1},a_{5,3}.
\end{equation*}
This determines the index set $\Lambda$:
\begin{equation*}
\Lambda=\{(-1,1),(0,0),(1,1),(2,0),(2,2),(3,-1),(3,1),(4,2),(5,-1),(5,3)\}.
\end{equation*}
Collecting the coefficients determined above, we obtain the finite WKB approximation
\begin{equation*}
\begin{aligned}
u_{\eps,\sigma}^{\mathrm{app}}=&\eps^{-1/2}a_{-1,1}e^{i\theta}+a_{0,0}+\eps^{1/2}a_{1,1}e^{i\theta}+\eps\left(a_{2,0}+a_{2,2}e^{2i\theta}\right)\\
+&\eps^{3/2}\left(a_{3,-1}e^{-i\theta}+a_{3,1}e^{i\theta}\right)+\eps^2a_{4,2}e^{2i\theta}+\eps^{5/2}\left(a_{5,-1}e^{-i\theta}+a_{5,3}e^{3i\theta}\right).
\end{aligned}
\end{equation*}

\begin{remark}
As shown above, the matching system \eqref{eq:pkt:index-matching} can be formally solved successively in $m$. 
Indeed, at order $m$, $a_{m,k}$ is already determined by matching at order $m-2$ for $k\neq0,1$. Hence matching at order $m$ gives
\begin{itemize}
\item For $k=0,1,m\geq0$, the only cubic terms involving coefficients of index $m$ are
\begin{equation*}
|a_{-1,1}|^2a_{m,k},\text{ and } a_{-1,1}^2\overline{a_{m,2-k}}.
\end{equation*}
Since the remaining terms are already known, we obtain an evolution (transport for $k=1$) equation for $a_{m,k}$.
\item For $k\neq0,1$, the algebraic equation determines $a_{m+2,k}$.
\end{itemize}
By setting initial value $a_{-1,1}(0)=h$, $a_{0,0}(0)=v$ and $a_{m,k}(0)=0$ for $m>0$ and $k=0,1$, we can solve the system \eqref{eq:pkt:index-matching} order by order.
\end{remark}

\smallskip
\noindent\textbf{Step 1. The resonant case $k=0,1$.}
Since $k-k^2=0$, the matching equation \eqref{eq:pkt:index-matching} reduces to
\begin{equation*}
iD_ka_{m,k}+\partial_x^2a_{m-2,k}=\sigma\sum_{\substack{j_1+j_2+j_3=m-2\\k_1-k_2+k_3=k}}a_{j_1,k_1}\overline{a_{j_2,k_2}}a_{j_3,k_3}.
\end{equation*}

Thus, for $k=0,1$, until $m=3$, we have the following $a_{j,k}$ to be decided.
\begin{equation*}
a_{-1,1},\quad a_{0,0},\quad a_{1,1},\quad a_{2,0},\quad a_{3,1}.
\end{equation*}
\begin{enumerate}
\item At order $m=-1$, we solve the equation for $a_{-1,1}$:
\begin{equation}\label{eq:pkt:carrier-equation}
iD_1a_{-1,1}=\sigma|a_{-1,1}|^2a_{-1,1}.
\end{equation}
For this simple transport equation, we know that
\begin{equation*}
D_1|a_{-1,1}|^2=0,\quad a_{-1,1}(0,x)=h(x),
\end{equation*}
which implies that $|a_{-1,1}|^2(s,x)=h^2(x-2s)$. Then, we have
\begin{equation}\label{eq:pkt:leading-carrier}
a_{-1,1}(s,x)=h(x-2s)e^{-i\sigma s h(x-2s)^2}.
\end{equation}
\item At order $m=0$, we have
\begin{equation*}
i\partial_sa_{0,0}=2\sigma|a_{-1,1}|^2a_{0,0}.
\end{equation*}
Using the fact that $|a_{-1,1}|^2(s,x)=h^2(x-2s)$ and $a_{0,0}(0,x)=v(x)$, we have
\begin{equation*}
i\partial_sa_{0,0}=2\sigma h^2(x-2s)a_{0,0},
\end{equation*}
which implies that
\begin{equation}\label{eq:pkt:leading-background}
a_{0,0}(s,x)=e^{-i\sigma\psi(s,x)}v(x),\quad\psi(s,x)=2\int_0^s h(x-2r)^2\dd r.
\end{equation}
\item At order $m=1$, we solve the transport equation for $a_{1,1}$.
\begin{equation}\label{eq:pkt:A}
iD_1a_{1,1}+\partial_x^2a_{-1,1}=\sigma\left(2|a_{-1,1}|^2a_{1,1}+a_{-1,1}^2\overline{a_{1,1}}+2|a_{0,0}|^2a_{-1,1}\right),\quad a_{1,1}(0, x) = 0.
\end{equation}
For $k\in\Z$, define the primitive along the characteristics of $D_k$ by
\begin{equation*}
(J_kf)(s,x)=\int_0^s f(r,x-2k(s-r))\dd r.
\end{equation*}
Then $D_k(J_kf)=f$ and $(J_kf)(0,x)=0$. 
Since $a_{3,1}$ also satisfies a similar transport equation with initial value $a_{3,1}(0, x) = 0$, we consider a general form
\begin{equation*}
iD_1w=\sigma\left(2|a_{-1,1}|^2w+a_{-1,1}^2\overline{w}\right)+f,\quad w(0,x)=0.
\end{equation*}
Set $q(s,x)=\sigma h(x-2s)^2$. Since $D_1q=0$ and $a_{-1,1}=h(x-2s)e^{-isq}$, we have
\begin{equation*}
iD_1\left(e^{isq}w\right)=2q\Re\left(e^{isq}w\right)+e^{isq}f.
\end{equation*}
Taking imaginary parts and using the zero initial value gives $\Re(e^{isq}w)=J_1(\Im(e^{isq}f))$. Using $J_1(qg)=qJ_1g$, we obtain
\begin{equation}\label{eq:pkt:carrier-primitive}
w=-ie^{-isq}\left[J_1\left(e^{isq}f\right)+2qJ_1^2\left(\Im\left(e^{isq}f\right)\right)\right],
\end{equation}
where $J_1^2=J_1\circ J_1$. In particular,
\begin{equation*}
\begin{aligned}
a_{1,1}=&-ie^{-isq}J_1\left(e^{isq}\left(2\sigma|a_{0,0}|^2a_{-1,1}-\partial_x^2a_{-1,1}\right)\right)\\
&-2iqe^{-isq}J_1^2\left(\Im\left(e^{isq}\left(2\sigma|a_{0,0}|^2a_{-1,1}-\partial_x^2a_{-1,1}\right)\right)\right).
\end{aligned}
\end{equation*}
\item At order $m=2$, we solve the evolution equation for $a_{2, 0}$.
	Since $\partial_s\psi=2|a_{-1,1}|^2$ and $a_{2,0}(0,x)=0$, using $a_{0,0}=e^{-i\sigma\psi}v$ and $2(J_0\partial_x\psi)(s,x)=2s h(x)^2-\psi(s,x)$, we obtain
\begin{equation*}
\begin{aligned}
e^{i\sigma\psi}a_{2,0}=&is\left(\partial_x^2v-\sigma|v|^2v\right)+\sigma\left(2s h^2-\psi\right)\partial_xv\\
&+vJ_0\left(\sigma\partial_x^2\psi-i(\partial_x\psi)^2-4i\sigma\Re\left(a_{1,1}\overline{a_{-1,1}}\right)\right)\\
&-i\sigma J_0\left(e^{i\sigma\psi}a_{-1,1}^2\overline{a_{2,2}}\right).
\end{aligned}
\end{equation*}
Here $a_{2,2}$ is already known from matching at $(m,k)=(0,2)$.
\item At order $m=3$, the equation for $a_{3,1}$ has the same homogeneous part as that for $a_{1,1}$, with a different forcing
\begin{equation*}
\begin{aligned}
f&=-\partial_x^2a_{1,1}+2\sigma a_{-1,1}\left(\overline{a_{0,0}}a_{2,0}+\overline{a_{2,0}}a_{0,0}\right)+2\sigma a_{0,0}\overline{a_{-1,1}}a_{2,2}\\
&\quad+\sigma\left(2a_{-1,1}|a_{1,1}|^2+a_{1,1}^2\overline{a_{-1,1}}+2|a_{0,0}|^2a_{1,1}\right).
\end{aligned}
\end{equation*}
Since $a_{3,1}(0,x)=0$, formula \eqref{eq:pkt:carrier-primitive} gives $a_{3,1}$.
\end{enumerate}

\smallskip
\noindent\textbf{Step 2. The nonresonant case $k\neq0,1$.}
We collect here the explicit formulas for the five coefficients with nonresonant index
\begin{equation*}
a_{2,2},\quad a_{3,-1},\quad a_{4,2},\quad a_{5,-1},\textrm{ and } a_{5,3}.
\end{equation*}
Solving the algebraic equations in Step~0 successively and using $a_{0,0}=e^{-i\sigma\psi}v$ from \eqref{eq:pkt:leading-background}, we obtain
\begin{align*}
a_{2,2}&=-\frac{\sigma}{2}e^{i\sigma\psi}a_{-1,1}^2\overline v,\\
a_{3,-1}&=-\frac{\sigma}{2}e^{-2i\sigma\psi}v^2\overline{a_{-1,1}},\\
a_{4,2}&=\frac{i}{2}D_2a_{2,2}-\frac{\sigma}{2}a_{-1,1}^2\overline{a_{2,0}}+e^{i\sigma\psi}\overline v\left(\frac12|a_{-1,1}|^2a_{-1,1}^2-\sigma a_{-1,1}a_{1,1}\right),\\
a_{5,-1}&=\frac{i}{2}D_{-1}a_{3,-1}-\sigma e^{-i\sigma\psi}v\overline{a_{-1,1}}a_{2,0}+e^{-2i\sigma\psi}v^2\left(|a_{-1,1}|^2\overline{a_{-1,1}}-\frac{\sigma}{2}\overline{a_{1,1}}\right),\\
a_{5,3}&=\frac14 e^{2i\sigma\psi}a_{-1,1}^3\overline v^{\,2}.
\end{align*}

\smallskip
\noindent\textbf{Step 3. Regularity and the error estimates.}
In this step, we aim to prove
\begin{equation*}
\begin{aligned}
\left\|L_\eps u_{\eps,\sigma}^{\mathrm{app}}-\sigma\eps|u_{\eps,\sigma}^{\mathrm{app}}|^2u_{\eps,\sigma}^{\mathrm{app}}\right\|_{L_s^1L_x^2}&\le C\eps^2,\\
\left\|u_{\eps,\sigma}^{\mathrm{app}}-\eps^{-1/2}a_{-1,1}e^{i\theta}-a_{0,0}\right\|_{L^\infty_{s,x}}&\le C\sqrt\eps.
\end{aligned}
\end{equation*}
The second estimate yields $\sqrt\eps\|u_{\eps,\sigma}^{\mathrm{app}}\|_{L^\infty_{s,x}}\le C$. To estimate the error in the equation, we first bound $\{a_{j,k}\}_{(j,k)\in\Lambda}$ and their derivatives.

Fix $R>0$ and assume $\|v\|_{H^4(\T)}\le R$. Let $\eps=1/n$ with $n$ a positive integer. For nonnegative integers $p,r$, write $C_s^pH_x^r=C^p([0,\pi];H^r(\T))$ and $C_sH_x^r=C_s^0H_x^r$, with
\begin{equation*}
\|a\|_{C_s^pH_x^r}=\sum_{\ell=0}^p\sup_{0\le s\le\pi}\|\partial_s^\ell a(s,\cdot)\|_{H^r(\T)}.
\end{equation*}
Then, we have the following lemma.
\begin{lemma}\label{lem:pkt:regularity}
Let $a_{j,k}$ be the coefficients in \eqref{eq:pkt:ansatz}. For every $p,r\in\N$, there exists a nonnegative integer $N=N(p,r)$ such that, for every $R>0$, the following estimates hold with a constant $C=C_{p,r}\left(R,\|h\|_{C^N(\T)}\right)$ for all $v\in H^4(\T)$ satisfying $\|v\|_{H^4(\T)}\le R$.
\begin{gather*}
\|a_{-1,1}\|_{C_s^pH_x^r}\le C,\\
\|a_{1,1}\|_{C_sH_x^4}+\|a_{1,1}\|_{C_s^1H_x^3}\le C,\\
\|a_{3,1}\|_{C_sH_x^2}+\|a_{3,1}\|_{C_s^1H_x^1}\le C,\\
\|a_{2,0}\|_{C_s^1H_x^2}+\|a_{4,2}\|_{C_s^1H_x^2}+\|a_{5,-1}\|_{C_s^1H_x^2}\le C,\\
\|a_{0,0}\|_{C_s^2H_x^4}+\|a_{2,2}\|_{C_s^2H_x^4}+\|a_{3,-1}\|_{C_s^2H_x^4}+\|a_{5,3}\|_{C_s^2H_x^4}\le C.
\end{gather*}
The bound is uniform in $\eps$.
\end{lemma}
We postpone its proof and admit it for the moment.

To prove the $O(\eps^2)$ error bound, it suffices to check that every coefficient of $\eps^{m/2}$ with $m<4$ vanishes. 

Define $\mathcal R_{\eps,\sigma}:=L_\eps u_{\eps,\sigma}^{\mathrm{app}}-\sigma\eps|u_{\eps,\sigma}^{\mathrm{app}}|^2u_{\eps,\sigma}^{\mathrm{app}}$. 
By direct computation, we obtain\footnote{In the following expansion, we use the convention that $a_{j,k}=0$ if $(j,k)\notin\Lambda$ for the ease of presentation.}
\begin{equation*}
\begin{aligned}
&\mathcal R_{\eps,\sigma}=\underbrace{\eps^{-3/2}\sum_{k\in\Z}e^{ik\theta}(k-k^2)a_{-1,k}}_{m=-3}+\underbrace{\eps^{-1}\sum_{k\in\Z}e^{ik\theta}(k-k^2)a_{0,k}}_{m=-2}\\
&+\underbrace{\sum_{\substack{-1\le m\le3\\k\in\Z}}\eps^{m/2}e^{ik\theta}\left((k-k^2)a_{m+2,k}+iD_ka_{m,k}+\partial_x^2a_{m-2,k}-\sigma\sum_{\substack{j_1+j_2+j_3=m-2\\k_1-k_2+k_3=k}}a_{j_1,k_1}\overline{a_{j_2,k_2}}a_{j_3,k_3}\right)}_{m=-1,0,1,2,3}\\
&+\underbrace{\sum_{\substack{(j,k)\in\Lambda\\j\ge4}}\eps^{j/2}e^{ik\theta}iD_ka_{j,k}}_{m=j\ge4}+\underbrace{\sum_{\substack{(j,k)\in\Lambda\\j\ge2}}\eps^{1+j/2}e^{ik\theta}\partial_x^2a_{j,k}}_{m=j+2\ge4}-\underbrace{\sigma\mathcal N_{\ge2}}_{m=j_1+j_2+j_3+2\ge4},
\end{aligned}
\end{equation*}
where $\mathcal N_{\ge2}$ is defined by
\begin{equation*}
\mathcal N_{\ge2}=\sum_{\substack{(j_\ell,k_\ell)\in\Lambda,\ell=1,2,3\\j_1+j_2+j_3\ge2}}\eps^{1+(j_1+j_2+j_3)/2}e^{i(k_1-k_2+k_3)\theta}a_{j_1,k_1}\overline{a_{j_2,k_2}}a_{j_3,k_3}.
\end{equation*}
By our previous construction, the coefficient of $\eps^{m/2}e^{ik\theta}$ vanishes for every $m<4$. Hence, we derive that
\begin{equation*}
\mathcal R_{\eps,\sigma}=\sum_{\substack{(j,k)\in\Lambda\\j\ge4}}\eps^{j/2}e^{ik\theta}iD_ka_{j,k}+\sum_{\substack{(j,k)\in\Lambda\\j\ge2}}\eps^{1+j/2}e^{ik\theta}\partial_x^2a_{j,k}-\sigma\mathcal N_{\ge2}.
\end{equation*}
Therefore, the remaining terms are of the order $\eps^{2}$ with $m\ge4$.

By Lemma~\ref{lem:pkt:regularity} and $H^2(\T)\hookrightarrow L^\infty(\T)$, there is a constant $C$ that is uniform for $\Lambda$ and independent of $\eps$ such that we have the following estimates:
\begin{align*}
\|D_ka_{j,k}\|_{C_sL_x^2}&\le\|\partial_s a_{j,k}\|_{C_sL_x^2}+2|k|\|\partial_x a_{j,k}\|_{C_sL_x^2}\le C,\\
\|\partial_x^2a_{j,k}\|_{C_sL_x^2}&\le\|a_{j,k}\|_{C_sH_x^2}\le C,\\
\|a_{j_1,k_1}\overline{a_{j_2,k_2}}a_{j_3,k_3}\|_{C_sL_x^2}&\le\|a_{j_1,k_1}\|_{C_sL_x^\infty}\|a_{j_2,k_2}\|_{C_sL_x^2}\|a_{j_3,k_3}\|_{C_sL_x^\infty}\le C.
\end{align*}
Here and below, $C$ may change from line to line but is independent of $\eps$. Since $|e^{ik\theta}|=1$, we deduce that
\begin{equation*}
\begin{aligned}
\|\mathcal R_{\eps,\sigma}\|_{L_s^1L_x^2}&=\int_0^\pi\|\mathcal R_{\eps,\sigma}(s)\|_{L_x^2}\dd s\\
&\le\pi C\left(\sum_{\substack{(j,k)\in\Lambda\\j\ge4}}\eps^{j/2}+\sum_{\substack{(j,k)\in\Lambda\\j\ge2}}\eps^{1+j/2}+\sum_{\substack{(j_\ell,k_\ell)\in\Lambda,\ell=1,2,3\\j_1+j_2+j_3\ge2}}\eps^{1+(j_1+j_2+j_3)/2}\right)\\
&\le C\eps^2.
\end{aligned}
\end{equation*}

Finally, we turn to estimate
\begin{equation*}
u_{\eps,\sigma}^{\mathrm{app}}-\eps^{-1/2}a_{-1,1}e^{i\theta}-a_{0,0}=\sum_{\substack{(j,k)\in\Lambda\\j\ge1}}\eps^{j/2}a_{j,k}e^{ik\theta}.
\end{equation*}
Due to the direct bound $\|\eps^{j/2}a_{j,k}e^{ik\theta}\|_{L^{\infty}_{s,x}}\leq\eps^{j/2}\|a_{j,k}\|_{L^{\infty}_{s,x}}$, we derive that
\begin{equation*}
\left\|u_{\eps,\sigma}^{\mathrm{app}}-\eps^{-1/2}a_{-1,1}e^{i\theta}-a_{0,0}\right\|_{L^\infty_{s,x}}\le\sum_{\substack{(j,k)\in\Lambda\\j\ge1}}\eps^{j/2}\|a_{j,k}\|_{L^\infty_{s,x}}.
\end{equation*}
For $\eps\in(0,1]$, we have $\eps^{j/2}\le\sqrt\eps$. By $H^2(\T)\hookrightarrow L^\infty(\T)$ and Lemma~\ref{lem:pkt:regularity}, we know that
\begin{equation*}
\left\|u_{\eps,\sigma}^{\mathrm{app}}-\eps^{-1/2}a_{-1,1}e^{i\theta}-a_{0,0}\right\|_{L^\infty_{s,x}}\le C\sqrt\eps\sum_{\substack{(j,k)\in\Lambda\\j\ge1}}\|a_{j,k}\|_{C_sH_x^2}\le C\sqrt\eps.
\end{equation*}
Consequently,
\begin{equation*}
\sqrt\eps\|u_{\eps,\sigma}^{\mathrm{app}}\|_{L^\infty_{s,x}}\le\|a_{-1,1}\|_{L^\infty_{s,x}}+\sqrt\eps\|a_{0,0}\|_{L^\infty_{s,x}}+C\eps\le C.
\end{equation*}
For the application of Proposition~\ref{thm:lin:reset}, if $v\in C^6(\T)$, then \eqref{eq:pkt:leading-carrier} and \eqref{eq:pkt:leading-background} give
\begin{equation*}
\|a_{-1,1}\|_{C_s^1C_x^6}+\|a_{0,0}\|_{C_s^1C_x^6}\le C_h\left(1+\|v\|_{C^6(\T)}\right).
\end{equation*}
\end{proof}
Now we are in a position to prove Lemma~\ref{lem:pkt:regularity}.
\begin{proof}[Proof of Lemma~\ref{lem:pkt:regularity}]
For $a_{-1,1}$, we have the explicit formula:
\begin{equation*}
a_{-1,1}(s,x)=h(x-2s)e^{-i\sigma s h(x-2s)^2},\text{ where }h\in C^{\infty}_c(\omega,\R).
\end{equation*}
It is easy to derive that
\begin{equation*}
\|a_{-1,1}\|_{C_s^pH_x^r}\le C_{p,r}\left(\|h\|_{C^{p+r}(\T)}\right).
\end{equation*}
Similar cases hold for $a_{0,0},a_{2,2},a_{3,-1}$, and $a_{5,3}$. The explicit formulas are as follows
\begin{equation*}
a_{0,0}=e^{-i\sigma\psi}v,a_{2,2}=-\frac{\sigma}{2}e^{i\sigma\psi}a_{-1,1}^2\overline v,a_{3,-1}=-\frac{\sigma}{2}e^{-2i\sigma\psi}\overline{a_{-1,1}}v^2,a_{5,3}=\frac14e^{2i\sigma\psi}a_{-1,1}^3\overline v^{\,2},
\end{equation*}
where $\psi(s,x)=2\int_0^sh(x-2r)^2\dd r$. So we have
\begin{equation*}
\|e^{i\sigma\psi}\|_{C_s^2C_x^4}\le C\left(\|h\|_{C^5(\T)}\right).
\end{equation*}
For $g\in H^4(\T)$ and $f\in C_s^2C_x^4$, the Leibniz rule gives
\begin{equation*}
\|\partial_x^d\partial_s^\ell(fg)\|_{L_x^2}\le\sum_{q=0}^d\binom{d}{q}\|\partial_x^q\partial_s^\ell f\|_{L_x^\infty}\|\partial_x^{d-q}g\|_{L_x^2},
\end{equation*}
which implies that
\begin{equation*}
\|fg\|_{C_s^2H_x^4}\le C\|f\|_{C_s^2C_x^4}\|g\|_{H^4}.
\end{equation*}
Applying this estimate to the four explicit formulas and using $\|v^2\|_{H^4}\le C\|v\|_{H^4}^2$ ($H^4(\T)$ is an algebra), we find
\begin{equation*}
\begin{aligned}
\|a_{0,0}\|_{C_s^2H_x^4}+\|a_{2,2}\|_{C_s^2H_x^4}&\le C\left(\|h\|_{C^6(\T)}\right)\|v\|_{H^4},\\
\|a_{3,-1}\|_{C_s^2H_x^4}+\|a_{5,3}\|_{C_s^2H_x^4}&\le C\left(\|h\|_{C^6(\T)}\right)\|v\|_{H^4}^2.
\end{aligned}
\end{equation*}
Since $\|v\|_{H^4}\le R$, it follows that
\begin{equation*}
\|a_{0,0}\|_{C_s^2H_x^4}+\|a_{2,2}\|_{C_s^2H_x^4}+\|a_{3,-1}\|_{C_s^2H_x^4}+\|a_{5,3}\|_{C_s^2H_x^4}\le C.
\end{equation*}

Consider the following equation for $f\in C_sH_x^\ell,\ell\ge2$,
\begin{equation*}
iD_1w=\sigma\left(2|a_{-1,1}|^2w+a_{-1,1}^2\overline w\right)+f,\quad w(0,x)=0.
\end{equation*}
This is the equation for $a_{1,1}$ and $a_{3,1}$ with different source terms $f$. Using this equation, we obtain
\begin{equation*}
w(s,y+2s)=-i\int_0^s\left(\sigma\left(2|a_{-1,1}|^2w+a_{-1,1}^2\overline w\right)+f\right)(r,y+2r)\dd r.
\end{equation*}
Taking the $H^\ell$ norm, we have
\begin{equation*}
\begin{aligned}
\|w(s)\|_{H^\ell}&=\|w(s,\cdot+2s)\|_{H^\ell}\\
&\le\int_0^s\left(\left\|\left(2|a_{-1,1}|^2w+a_{-1,1}^2\overline w\right)(r)\right\|_{H^\ell}+\|f(r)\|_{H^\ell}\right)\dd r\\
&\le\int_0^s\left(C_h\|w(r)\|_{H^\ell}+\|f(r)\|_{H^\ell}\right)\dd r.
\end{aligned}
\end{equation*}
Using Gronwall's inequality, we obtain
\begin{equation*}
\|w(s)\|_{H^\ell}\le\int_0^s e^{C_h(s-r)}\|f(r)\|_{H^\ell}\dd r\le\pi e^{\pi C_h}\|f\|_{C_sH_x^\ell},
\end{equation*}
which implies $w\in C_sH_x^\ell$. Then,
\begin{equation*}
\begin{aligned}
\|D_1w\|_{C_sH_x^\ell}&\le2\||a_{-1,1}|^2w\|_{C_sH_x^\ell}+\|a_{-1,1}^2\overline w\|_{C_sH_x^\ell}+\|f\|_{C_sH_x^\ell}\\
&\le C_\ell\|a_{-1,1}\|_{C_sC_x^\ell}^2\|w\|_{C_sH_x^\ell}+\|f\|_{C_sH_x^\ell}\le C_h\|f\|_{C_sH_x^\ell}.
\end{aligned}
\end{equation*}
Notice the identity $\partial_s w=D_1w-2\partial_xw$. Then,
\begin{equation*}
\|\partial_s w\|_{C_sH_x^{\ell-1}}\le\|D_1w\|_{C_sH_x^\ell}+2\|w\|_{C_sH_x^\ell}\le C_h\|f\|_{C_sH_x^\ell}.
\end{equation*}
Combining the estimates for $w$ and $\partial_s w$ yields
\begin{equation*}
\|w\|_{C_sH_x^\ell}+\|w\|_{C_s^1H_x^{\ell-1}}\le C_h\|f\|_{C_sH_x^\ell}.
\end{equation*}
Now let us apply this estimate to $a_{1,1}$ and $a_{3,1}$.

For $w=a_{1,1}$, $f=2\sigma|a_{0,0}|^2a_{-1,1}-\partial_x^2a_{-1,1}$. Thanks to the bounds for $a_{-1,1}$ and $a_{0,0}$, we have
\begin{equation*}
\|a_{1,1}\|_{C_sH_x^4}+\|a_{1,1}\|_{C_s^1H_x^3}\le C_h\|2\sigma|a_{0,0}|^2a_{-1,1}-\partial_x^2a_{-1,1}\|_{C_sH_x^4}\le C.
\end{equation*}

For $w=a_{3,1}$, the source term is
\begin{equation*}
\begin{aligned}
f&=-\partial_x^2a_{1,1}+2\sigma a_{-1,1}\left(\overline{a_{0,0}}a_{2,0}+\overline{a_{2,0}}a_{0,0}\right)+2\sigma a_{0,0}\overline{a_{-1,1}}a_{2,2}\\
&\quad+\sigma\left(2a_{-1,1}|a_{1,1}|^2+a_{1,1}^2\overline{a_{-1,1}}+2|a_{0,0}|^2a_{1,1}\right).
\end{aligned}
\end{equation*}
This $f$ is bounded in $C_sH^2_x$, provided that $a_{2,0}$ is bounded in $C_sH^2_x$. So we have
\begin{equation*}
\|a_{3,1}\|_{C_sH_x^2}+\|a_{3,1}\|_{C_s^1H_x^1}\le C_h\|f\|_{C_sH_x^2}\le C.
\end{equation*}

It remains to show that $a_{2,0}$ is bounded in $C_sH^2_x$. The equation for $a_{2,0}$ is
\begin{equation*}
i\partial_s a_{2,0}-2\sigma|a_{-1,1}|^2a_{2,0}=-\partial_x^2a_{0,0}+\sigma a_{-1,1}^2\overline{a_{2,2}}+4\sigma\Re\left(a_{1,1}\overline{a_{-1,1}}\right)a_{0,0}+\sigma|a_{0,0}|^2a_{0,0}.
\end{equation*}
The right-hand side belongs to $C_sH_x^2$. By Gronwall's inequality, we have $\|a_{2,0}\|_{C_sH_x^2}\le C$. Using the equation, we have
\begin{equation*}
\|a_{2,0}\|_{C_s^1H_x^2}\le C.
\end{equation*}

Finally, the two remaining algebraic equations for $a_{4,2}$ and $a_{5,-1}$ read
\begin{equation*}
\begin{aligned}
-2a_{4,2}+iD_2a_{2,2}&=\sigma\left(a_{-1,1}^2\overline{a_{2,0}}+2|a_{-1,1}|^2a_{2,2}+2a_{-1,1}\overline{a_{0,0}}a_{1,1}\right),\\
-2a_{5,-1}+iD_{-1}a_{3,-1}&=2\sigma\left(|a_{-1,1}|^2a_{3,-1}+a_{0,0}\overline{a_{-1,1}}a_{2,0}\right)+\sigma\left(2a_{-1,1}\overline{a_{2,2}}a_{0,0}+a_{0,0}^2\overline{a_{1,1}}\right).
\end{aligned}
\end{equation*}
The right-hand side is bounded in $C_s^1H_x^2$. Hence
\begin{equation*}
\|a_{4,2}\|_{C_s^1H_x^2}+\|a_{5,-1}\|_{C_s^1H_x^2}\le C.
\end{equation*}
\end{proof}

\subsection{Comparison between $u_\eps$ and $u_{\eps,\sigma}^{\mathrm{app}}$}\label{subsec:pkt:exact-comparison}
\begin{lemma}\label{lem:pkt:free-comparison}
Let $u_{\eps,\sigma}^{\mathrm{app}}$ be the approximation of Lemma~\ref{lem:pkt:wkb} and let $u_\eps$ be the exact free solution to
\begin{equation*}
L_\eps u_\eps=\sigma\eps|u_\eps|^2u_\eps,
\end{equation*}
with $u_\eps(0)=u_{\eps,\sigma}^{\mathrm{app}}(0)$. For sufficiently small $\eps=1/n$,
\begin{equation}\label{eq:pkt:exact-comparison}
\sup_{0\le s\le\pi}\|u_\eps(s)-u_{\eps,\sigma}^{\mathrm{app}}(s)\|_{L^2(\T)}\le C\eps^2,
\end{equation}
where $C$ is independent of $\eps$.
\end{lemma}
\begin{proof}
Let $w=u_\eps-u_{\eps,\sigma}^{\mathrm{app}}$ and recall that $\mathcal R_{\eps,\sigma}=L_\eps u_{\eps,\sigma}^{\mathrm{app}}-\sigma\eps|u_{\eps,\sigma}^{\mathrm{app}}|^2u_{\eps,\sigma}^{\mathrm{app}}$. Therefore, the equation for $w$ reads as follows.
\begin{equation*}
L_\eps w=2\sigma\eps|u_{\eps,\sigma}^{\mathrm{app}}|^2w+\sigma\eps\left(u_{\eps,\sigma}^{\mathrm{app}}\right)^2\overline w+\sigma\eps\left(2u_{\eps,\sigma}^{\mathrm{app}}|w|^2+\overline{u_{\eps,\sigma}^{\mathrm{app}}}w^2\right)+\sigma\eps|w|^2w-\mathcal R_{\eps,\sigma},
\end{equation*}
with the initial data $w(0,x)=0$. By Lemma~\ref{lem:pkt:wkb}, we have
\begin{equation*}
3\eps\|u_{\eps,\sigma}^{\mathrm{app}}\|_{L^\infty}^2\le C,\text{ and }\|\mathcal R_{\eps,\sigma}\|_{L^1_sL^2_x}\le C\eps^2.
\end{equation*}
Fix $s\in[0,\pi]$ and let $I=[0,s]$. Recall from \eqref{eq:pre:scaled-norm} that $\mathcal X_\eps(I)=C(I;L^2(\T))\cap L^4(I\times\T)$ with norm
\begin{equation*}
\|w\|_{\mathcal X_\eps(I)}=\|w\|_{L^\infty(I;L^2)}+\eps^{1/8}\|w\|_{L^4(I\times\T)}.
\end{equation*}
In particular, $\|w\|_{L^4(I\times\T)}\le\eps^{-1/8}\|w\|_{\mathcal X_\eps(I)}$. Since $|I|\le\pi$ and $\|u_{\eps,\sigma}^{\mathrm{app}}\|_{L^\infty}\le C\eps^{-1/2}$, H\"older's inequality gives
\begin{align*}
\left\|\eps\left(2u_{\eps,\sigma}^{\mathrm{app}}|w|^2+\overline{u_{\eps,\sigma}^{\mathrm{app}}}w^2\right)\right\|_{L^1(I;L^2)}&\le3|I|^{1/2}\eps\|u_{\eps,\sigma}^{\mathrm{app}}\|_{L^\infty}\|w\|_{L^4(I\times\T)}^2\\
&\le C\eps^{1/4}\|w\|_{\mathcal X_\eps(I)}^2,\\
\eps^{-1/8}\left\|\eps|w|^2w\right\|_{L^{4/3}(I\times\T)}&=\eps^{7/8}\|w\|_{L^4(I\times\T)}^3\le\eps^{1/2}\|w\|_{\mathcal X_\eps(I)}^3.
\end{align*}
The coefficients $2\sigma\eps|u_{\eps,\sigma}^{\mathrm{app}}|^2$ and $\sigma\eps(u_{\eps,\sigma}^{\mathrm{app}})^2$ are uniformly bounded in $L^\infty$. Applying \eqref{eq:pre:perturbed-estimate} and using $\|\mathcal R_{\eps,\sigma}\|_{L^1(I;L^2)}\le C\eps^2$, we obtain
\begin{equation*}
\|w\|_{\mathcal X_\eps(I)}\le C_0\eps^2+C_1\eps^{1/4}\|w\|_{\mathcal X_\eps(I)}^2+C_1\eps^{1/2}\|w\|_{\mathcal X_\eps(I)}^3,
\end{equation*}
where $C_0$ and $C_1$ are independent of $s$ and $\eps$.

Choose $\eps$ small enough such that $C_1(\eps^{1/4}+\eps^{1/2})\le1/2$ and $2C_0\eps^2<1$. Then, if $\|w\|_{\mathcal X_\eps(I)}\le1$, the preceding estimate yields 
\begin{equation*}
\|w\|_{\mathcal X_\eps(I)}\le C_0\eps^2+\tfrac12\|w\|_{\mathcal X_\eps(I)},
\end{equation*}
which implies that $\|w\|_{\mathcal X_\eps(I)}\le2C_0\eps^2<1$.

By Proposition~\ref{prop:pre:wellposed}, the map $s\mapsto\|w\|_{\mathcal X_\eps([0,s])}$ is continuous and vanishes at $s=0$. Suppose that $\|w\|_{\mathcal X_\eps([0,s_*])}=1$ for some $s_*\in(0,\pi]$. Applying the preceding estimate with $I=[0,s_*]$, we obtain
\begin{equation*}
1=\|w\|_{\mathcal X_\eps([0,s_*])}\le2C_0\eps^2<1.
\end{equation*}
This is a contradiction. Thus, $\|w\|_{\mathcal X_\eps([0,s])}<1$ holds for every $s\in[0,\pi]$. Applying the same estimate on $I=[0,\pi]$, we have
\begin{equation*}
\|w\|_{\mathcal X_\eps([0,\pi])}\le2C_0\eps^2,
\end{equation*}
which proves \eqref{eq:pkt:exact-comparison}.
\end{proof}

\subsection{Comparison between $v$ and $u_{\eps,\sigma}^{\mathrm{app}}$ at fast time $\pi$}\label{subsec:pkt:exterior-comparison}
\begin{lemma}\label{lem:pkt:reference-comparison}
Let $v$ be the smooth solution in Proposition \ref{prop:pkt:first-cycle-control} with $v(0)=v_0$ and take $u_{\eps,\sigma}^{\mathrm{app}}$ in Lemma \ref{lem:pkt:wkb} with frozen datum $v_0$. Then $u_{\eps, \sigma}^{\rm app}$ satisfies \eqref{eq:pkt:initial-local} and $u_{\eps,\sigma}^{\mathrm{app}}(\pi)=v_0+\pi\eps G_{\rm ext}(v_0)$ on $\T\setminus \omega_0$.
Moreover,
\begin{equation}\label{eq:pkt:reference-comparison}
\|u_{\eps,\sigma}^{\mathrm{app}}(\pi)-v(\pi\eps)\|_{L^2(\T\setminus \omega_0)}\le\frac{(\pi\eps)^2}{2}\sup_{0\le t\le\pi\eps}\|\partial_t^2v(t)\|_{L^2(\T)}.
\end{equation}
\end{lemma}
To derive the estimate \eqref{eq:pkt:reference-comparison} in Lemma~\ref{lem:pkt:reference-comparison}, we first compute $u^{\rm app}_{\eps, \sigma}(\pi)$ for general frozen datum $v \in H^4(\T)$ and $h \in C_c^\infty(\omega)$.
We then apply this formula with $v(0)$ and a normalized $h$ such that $M \in \N$, which is stated in the following lemma.
Indeed, for any nonzero real $h_0\in C_c^\infty(\omega)$ and any positive integer $m$, the choice
\begin{equation*}
h=\left(\frac{2\pi m}{\int_\T h_0^2\dd x}\right)^{1/2}h_0
\end{equation*}
gives $M=m \in \N$.
\begin{lemma}\label{lem:pkt:frozen-at-pi}
Let $v\in H^4(\T)$ be the frozen datum in Lemma \ref{lem:pkt:wkb}, and let $\omega_0=\supp h$. For every $(j,k)\in\Lambda$ with $k\ne0$ and every $s\in[0,\pi]$, we have
\begin{equation*}
\supp a_{j,k}(s,\cdot)\subset \omega_0+2s.
\end{equation*}
In addition, for $a_{0,0}$ and $a_{2,0}$, we have
\begin{equation*}
a_{0,0}(\pi)=e^{-2\pi i\sigma M}v,\;a_{2,0}(\pi)=e^{-2\pi i\sigma M}G_{h,\sigma}(v),
\end{equation*}
where $G_{h,\sigma}$ is given by \eqref{eq:pkt:generator}. 

Consequently, $u_{\eps, \sigma}^{\rm app}$ satisfies \eqref{eq:pkt:initial-local} and there exists $\widetilde{G}_{\eps,\sigma}^v$ supported in $\omega_0$ such that
\begin{equation*}
u_{\eps,\sigma}^{\mathrm{app}}(\pi)=e^{-2\pi i\sigma M}\left(v+\eps G_{h,\sigma}(v)\right)+\widetilde{G}_{\eps,\sigma}^v.
\end{equation*}
In particular, on $\T\setminus \omega_0$,
\begin{equation*}
u_{\eps,\sigma}^{\mathrm{app}}(\pi)=e^{-2\pi i\sigma M}\left[v+\pi\eps\left(i\partial_x^2v-i\sigma|v|^2v-2\sigma M\partial_xv-iQv\right)\right].
\end{equation*}
\end{lemma}

\subsubsection{Proof of Lemma~\ref{lem:pkt:frozen-at-pi}}\label{subsec:pkt:expansion-at-pi}

\begin{proof}[Proof of Lemma~\ref{lem:pkt:frozen-at-pi}]
\noindent\textbf{Step 1. Support of $\{a_{j,k}\}_{(j,k)\in\Lambda}$ with $k\neq0$.}
We show that every coefficient in \eqref{eq:pkt:ansatz} with $k\ne0$ satisfies
\begin{equation*}
\supp a_{j,k}(s,\cdot)\subset \omega_0+2s,\text{ for }0\leq s\leq\pi.
\end{equation*}
We need to consider $8$ terms, which can be regrouped into three cases.
\begin{itemize}
\item For $a_{-1,1},a_{2,2},a_{3,-1}$, and $a_{5,3}$, we see the support property directly from their explicit formulas.
\item For $a_{1,1},a_{3,1}$, we use their transport equations.
\item For $a_{4,2},a_{5,-1}$, we use their algebraic equations.
\end{itemize}
We present case by case.

\smallskip
\noindent\emph{Case $1$: $a_{-1,1},a_{2,2},a_{3,-1}, a_{5,3}$.}

For $x\notin \omega_0+2s$, we know that $h(x-2s)=0$ and all derivatives of $h$ vanish at this point. 
Using $a_{-1,1}(s,x)=h(x-2s)e^{-i\sigma s h(x-2s)^2}$, we have
\begin{equation*}
a_{-1,1}(s,x)=\partial_x^2a_{-1,1}(s,x)=0.
\end{equation*}
At the same point, the explicit formulas give
\begin{equation*}
a_{2,2}=-\frac{\sigma}{2}e^{i\sigma\psi}\underbrace{a_{-1,1}^2}_{=0}\overline v=0,\;a_{3,-1}=-\frac{\sigma}{2}e^{-2i\sigma\psi}v^2\underbrace{\overline{a_{-1,1}}}_{=0}=0,\;a_{5,3}=\frac14 e^{2i\sigma\psi}\underbrace{a_{-1,1}^3}_{=0}\overline v^{\,2}=0.
\end{equation*}

\smallskip
\noindent\emph{Case $2$: $a_{1,1},a_{3,1}$.}

For $a_{1,1}$, we have the equation:
\begin{equation*}
i(\partial_s+2\partial_x)a_{1,1}+\partial_x^2a_{-1,1}=\sigma\left(2|a_{-1,1}|^2a_{1,1}+a_{-1,1}^2\overline{a_{1,1}}+2|a_{0,0}|^2a_{-1,1}\right).
\end{equation*}
Fix $y\notin \omega_0$. Then, we have
\begin{equation*}
i\frac{\dd}{\dd s}a_{1,1}(s,y+2s)=0.
\end{equation*}
Since $a_{1,1}(0,y)=0$, we have $a_{1,1}(s,y+2s)=0$ for every $y\notin \omega_0$. Thus $\partial_x^2a_{1,1}$ also vanishes outside $\omega_0+2s$.

For $a_{3,1}$, we have the equation
\begin{equation*}
\begin{aligned}
i(\partial_s+2\partial_x)a_{3,1}+\partial_x^2a_{1,1}&=\sigma\left(2|a_{-1,1}|^2a_{3,1}+a_{-1,1}^2\overline{a_{3,1}}\right)\\
&+2\sigma\left(a_{-1,1}a_{0,0}\overline{a_{2,0}}+a_{-1,1}a_{2,0}\overline{a_{0,0}}+a_{0,0}a_{2,2}\overline{a_{-1,1}}\right)\\
&+\sigma\left(2|a_{1,1}|^2a_{-1,1}+a_{1,1}^2\overline{a_{-1,1}}+2|a_{0,0}|^2a_{1,1}\right).
\end{aligned}
\end{equation*}
For $y\notin \omega_0$, we have $y+2s\notin \omega_0+2s$, and
\begin{equation*}
a_{-1,1}(s,y+2s)=a_{1,1}(s,y+2s)=(\partial_x^2a_{1,1})(s,y+2s)=0.
\end{equation*}
As a consequence, we obtain
\begin{equation*}
i\frac{\dd}{\dd s}a_{3,1}(s,y+2s)=i(D_1a_{3,1})(s,y+2s)=0.
\end{equation*}
Hence $a_{3,1}(s,y+2s)=a_{3,1}(0,y)=0$ for every $y\notin \omega_0$, which proves $\supp a_{3,1}(s,\cdot)\subset \omega_0+2s$.

\smallskip
\noindent\emph{Case $3$: $a_{4,2},a_{5,-1}$.}

For these two coefficients, we have
\begin{align*}
a_{4,2}&=\frac{i}{2}D_2a_{2,2}-\frac{\sigma}{2}a_{-1,1}^2\overline{a_{2,0}}+e^{i\sigma\psi}\overline v\left(\frac12|a_{-1,1}|^2a_{-1,1}^2-\sigma a_{-1,1}a_{1,1}\right),\\
a_{5,-1}&=\frac{i}{2}D_{-1}a_{3,-1}-\sigma e^{-i\sigma\psi}v\,a_{2,0}\overline{a_{-1,1}}+e^{-2i\sigma\psi}v^2\left(|a_{-1,1}|^2\overline{a_{-1,1}}-\frac{\sigma}{2}\overline{a_{1,1}}\right).
\end{align*}
Fix $y\notin \omega_0$. Since $\omega_0$ is closed, $a_{2,2}$ and $a_{3,-1}$ vanish in a neighborhood of $(s,y+2s)$ in $[0,\pi]\times\T$. Using also $a_{-1,1}(s,y+2s)=a_{1,1}(s,y+2s)=0$, we obtain
\begin{align*}
a_{4,2}(s,y+2s)&=\frac{i}{2}(D_2a_{2,2})(s,y+2s)=0,\\
a_{5,-1}(s,y+2s)&=\frac{i}{2}(D_{-1}a_{3,-1})(s,y+2s)=0.
\end{align*}
In summary, we conclude that $\supp a_{j,k}(s,\cdot)\subset \omega_0+2s$ for every $(j,k)\in\Lambda$ with $k\ne0$.

At $s=0$, we have $a_{-1,1}(0)=h$, $a_{0,0}(0)=v$ and $a_{1,1}(0)=a_{2,0}(0)=0$. Thus
\begin{equation*}
u_{\eps,\sigma}^{\mathrm{app}}(0,x)-v(x)-\eps^{-1/2}h(x)e^{ix/\eps}=\sum_{\substack{(j,k)\in\Lambda\\j\ge2,k\ne0}}\eps^{j/2}a_{j,k}(0,x)e^{ikx/\eps}.
\end{equation*}
Thanks to the support property and Lemma~\ref{lem:pkt:regularity}, we conclude \eqref{eq:pkt:initial-local},
\begin{align*}
\supp\left(u_{\eps,\sigma}^{\mathrm{app}}(0)-v\right)&\subset \omega_0,\\
\left\|u_{\eps,\sigma}^{\mathrm{app}}(0)-v-\eps^{-1/2}h e^{ix/\eps}\right\|_{L^2}&\le\eps\sum_{\substack{(j,k)\in\Lambda\\j\ge2,k\ne0}}\|a_{j,k}(0)\|_{L^2}\le C\eps.
\end{align*}
At $s=\pi$, \textit{outside $\omega_0$}, we have $u_{\eps,\sigma}^{\mathrm{app}}(\pi)=a_{0,0}(\pi,x)+\eps a_{2,0}(\pi,x)$.

\smallskip
\noindent\textbf{Step 2. Dealing with $\Re(\overline{a_{-1,1}}a_{1,1})$.} We observe the equation for $a_{2,0}$, and notice that it involves $a_{1,1}$ only through the term $\Re(\overline{a_{-1,1}}a_{1,1})$:
\begin{equation*}
i\partial_sa_{2,0}+\partial_x^2a_{0,0}=2\sigma|a_{-1,1}|^2a_{2,0}+\sigma a_{-1,1}^2\overline{a_{2,2}}+4\sigma\Re\left(a_{1,1}\overline{a_{-1,1}}\right)a_{0,0}+\sigma|a_{0,0}|^2a_{0,0},
\end{equation*}
with initial condition $a_{2,0}(0,x)=0$. Instead of using the explicit formula for $a_{1,1}$, we can compute $\Re\left(a_{1,1}\overline{a_{-1,1}}\right)$ more directly. We first derive a transport equation for $\Re\left(a_{1,1}\overline{a_{-1,1}}\right)$. By \eqref{eq:pkt:carrier-equation} and \eqref{eq:pkt:A}, we have
\begin{equation*}
\begin{aligned}
D_1(\overline{a_{-1,1}}a_{1,1})&=\overline{D_1a_{-1,1}}a_{1,1}+\overline{a_{-1,1}}D_1a_{1,1}\\
&=-i\sigma|a_{-1,1}|^2\left(\overline{a_{-1,1}}a_{1,1}+a_{-1,1}\overline{a_{1,1}}\right)-2i\sigma|a_{0,0}|^2|a_{-1,1}|^2+i\overline{a_{-1,1}}\partial_x^2 a_{-1,1}\\
&=-2i\sigma|a_{-1,1}|^2\Re\left(\overline{a_{-1,1}}a_{1,1}\right)-2i\sigma|a_{0,0}|^2|a_{-1,1}|^2+i\overline{a_{-1,1}}\partial_x^2 a_{-1,1}.
\end{aligned}
\end{equation*}
Taking the real part, we get
\begin{equation*}
D_1\Re\left(a_{1,1}\overline{a_{-1,1}}\right)=-\Im(\overline{a_{-1,1}}\partial^2_x a_{-1,1}).
\end{equation*}
Using the identity $\overline{a_{-1,1}}\partial^2_x a_{-1,1}=\partial_x(\overline{a_{-1,1}}\partial_x a_{-1,1})-|\partial_xa_{-1,1}|^2$, we get
\begin{equation*}
D_1\Re\left(a_{1,1}\overline{a_{-1,1}}\right)=-\partial_x\Im(\overline{a_{-1,1}}\partial_x a_{-1,1}),\quad\Re\left(a_{1,1}\overline{a_{-1,1}}\right)(0,x)=0.
\end{equation*}
Taking $\rho=h^2$, by \eqref{eq:pkt:leading-carrier}, $a_{-1,1}(s,x)=h(x-2s)e^{-i\sigma s\rho(x-2s)}$, we compute
\begin{equation*}
\Im(\overline{a_{-1,1}}\partial_x a_{-1,1})(s,x)=-\sigma s(\rho\partial_x\rho)(x-2s),
\end{equation*}
which implies that $\frac{\dd}{\dd s}\Re\left(a_{1,1}\overline{a_{-1,1}}\right)(s,y+2s)=\sigma s\,\partial_x(\rho\,\partial_x\rho)(y)$. Then,
\begin{equation*}
\Re\left(a_{1,1}\overline{a_{-1,1}}\right)(s,x)=\frac{1}{2}\sigma s^2\partial_x(\rho\,\partial_x\rho)(x-2s),\text{ where }\rho=h^2.
\end{equation*}
In Step 3, we will use this formula to get $a_{2,0}(\pi,x)$.

\smallskip
\noindent\textbf{Step 3. $a_{0,0}(\pi,x)$ and $a_{2,0}(\pi,x)$.}
For $a_{0,0}$, it is clear that we have the explicit formula:
\begin{equation*}
a_{0,0}(s,x)=e^{-i\sigma\psi(s,x)}v(x),\quad\psi(s,x)=2\int_0^s h(x-2r)^2\dd r.
\end{equation*}
Hence, $a_{0,0}(\pi,x)=e^{-2\pi i\sigma M}v(x)$. Now we focus on $a_{2,0}$, which satisfies
\begin{equation*}
i\partial_sa_{2,0}-2\sigma|a_{-1,1}|^2a_{2,0}=-\partial_x^2a_{0,0}+\sigma a_{-1,1}^2\overline{a_{2,2}}+4\sigma\Re\left(a_{1,1}\overline{a_{-1,1}}\right)a_{0,0}+\sigma|a_{0,0}|^2a_{0,0}.
\end{equation*}
Using $\partial_s\psi=2|a_{-1,1}|^2$, $a_{2,2}=-\frac{\sigma}{2}e^{i\sigma\psi}a_{-1,1}^2\overline v$, and $a_{0,0}(s,x)=e^{-i\sigma\psi(s,x)}v(x)$, we have
\begin{equation*}
\partial_s\left(e^{i\sigma\psi}a_{2,0}\right)=ie^{i\sigma\psi}\partial_x^2\left(e^{-i\sigma\psi}v\right)+\frac{i}{2}|a_{-1,1}|^4v-4i\sigma\Re\left(a_{1,1}\overline{a_{-1,1}}\right)v-i\sigma|v|^2v.
\end{equation*}
We expand\footnote{Similar as in Duca--Nersesyan~\cite{DucaNersesyan2025}.} $ie^{i\sigma\psi}\partial_x^2\left(e^{-i\sigma\psi}v\right)$:
\begin{equation*}
ie^{i\sigma\psi}\partial_x^2\left(e^{-i\sigma\psi}v\right)=i\partial_x^2v+2\sigma(\partial_x\psi)\partial_x v+\left(\sigma\partial_x^2\psi-i(\partial_x\psi)^2\right)v.
\end{equation*}
Then, we obtain
\begin{equation*}
\begin{aligned}
\partial_s(e^{i\sigma\psi}a_{2,0})&=i\partial_x^2v+2\sigma(\partial_x\psi)\partial_x v-i\sigma|v|^2v\\
&+\left(\sigma\partial_x^2\psi-i(\partial_x\psi)^2-4i\sigma\Re\left(a_{1,1}\overline{a_{-1,1}}\right)+\frac{i}{2}\rho(x-2s)^2\right)v.
\end{aligned}
\end{equation*}
The initial value is $a_{2,0}(0,x)=0$. Recall $M$ and $Q$ in \eqref{eq:defi-M-Q}:
\begin{equation*}
M=\frac{1}{2\pi}\int_{\T}\rho(x)\dd x,\text{ and }Q=\frac{1}{2\pi}\int_{\T}\rho^2(x)\dd x.
\end{equation*}
From \eqref{eq:pkt:leading-background} we have $\psi(\pi,x)=2\pi M$ and $\partial_x\psi(s,x)=\rho(x)-\rho(x-2s)$. Integrating from $s=0$ to $\pi$, we obtain
\begin{align*}
\int_0^\pi\partial_x\psi(s,x)\dd s&=\pi(\rho(x)-M),&\int_0^\pi\partial_x^2\psi(s,x)\dd s&=\pi\partial_x\rho(x),\\
\int_0^\pi(\partial_x\psi(s,x))^2\dd s&=\pi\left(\rho(x)^2-2M\rho(x)+Q\right),&\int_0^\pi\rho(x-2s)^2\dd s&=\pi Q.
\end{align*}
The remaining term is $-4i\sigma\Re\left(a_{1,1}\overline{a_{-1,1}}\right)v$. Integrations by parts twice, we derive that
\begin{align*}
\int_0^\pi\Re\left(a_{1,1}\overline{a_{-1,1}}\right)\dd s&=\int_0^\pi\frac{1}{2}\sigma s^2\partial_x(\rho\,\partial_x\rho)(x-2s)\dd s\\
&=\frac{\sigma}{16}\int_0^\pi s^2\partial_s^2\left(\rho(x-2s)^2\right)\dd s\\
&=\sigma\left(-\frac{\pi^2}{4}\rho(x)\partial_x\rho(x)-\frac{\pi}{8}\rho(x)^2+\frac{\pi Q}{8}\right).
\end{align*}
As a consequence, the coefficient before $v$ is
\begin{equation*}
\begin{aligned}
&\int_0^\pi\left(\sigma\partial_x^2\psi-i(\partial_x\psi)^2-4i\sigma\Re\left(a_{1,1}\overline{a_{-1,1}}\right)+\frac{i}{2}\rho(x-2s)^2\right)\dd s\\
&=\sigma\pi\partial_x\rho(x)-i\left(\frac{\pi}{2}\rho(x)^2-2\pi M\rho(x)+\pi Q-\pi^2\rho(x)\partial_x\rho(x)\right).
\end{aligned}
\end{equation*}
Therefore, we have
\begin{equation*}
\begin{aligned}
e^{2\pi i\sigma M}a_{2,0}(\pi,x)&=i\pi\partial_x^2v(x)-i\sigma\pi|v(x)|^2v(x)+2\sigma\pi\left(\rho(x)-M\right)\partial_xv(x)\\
&+\sigma\pi\partial_x\rho(x)v(x)-i\left(\frac{\pi}{2}\rho(x)^2-2\pi M\rho(x)+\pi Q-\pi^2\rho(x)\partial_x\rho(x)\right)v(x).
\end{aligned}
\end{equation*}
Recall $G_{h,\sigma}$ as in \eqref{eq:pkt:generator}, we have $e^{2\pi i\sigma M}a_{2,0}(\pi,x)=G_{h,\sigma}(v)(x)$. At $s=\pi$,
\begin{equation*}
a_{0,0}(\pi)+\eps a_{2,0}(\pi)=e^{-2\pi i\sigma M}\left(v+\eps G_{h,\sigma}(v)\right).
\end{equation*}
Let
\begin{equation*}
\widetilde{G}_{\eps,\sigma}^v(x)=\sum_{\substack{(j,k)\in\Lambda\\k\ne0}}\eps^{j/2}a_{j,k}(\pi,x)e^{ik\theta(\pi,x)}.
\end{equation*}
By Step~1, every term in this sum is supported in $\omega_0+2\pi=\omega_0$. The finite expansion therefore gives
\begin{equation*}
u_{\eps,\sigma}^{\mathrm{app}}(\pi)=e^{-2\pi i\sigma M}\left(v+\eps G_{h,\sigma}(v)\right)+\widetilde{G}_{\eps,\sigma}^v.
\end{equation*}
Finally, for $x\notin \omega_0$, we have $\widetilde{G}_{\eps,\sigma}^v(x)=\rho(x)=\partial_x\rho(x)=0$. Hence
\begin{equation*}
u_{\eps,\sigma}^{\mathrm{app}}(\pi,x)=e^{-2\pi i\sigma M}\left(v(x)+\pi\eps\left(i\partial_x^2v(x)-i\sigma|v(x)|^2v(x)-2\sigma M\partial_xv(x)-iQv(x)\right)\right).
\end{equation*}
This proves Lemma~\ref{lem:pkt:frozen-at-pi}.
\end{proof}

\subsubsection{Proof of Lemma~\ref{lem:pkt:reference-comparison}}\label{subsec:pkt:reference-comparison}
\begin{proof}[Proof of Lemma~\ref{lem:pkt:reference-comparison}]
Applying Lemma~\ref{lem:pkt:frozen-at-pi} with $v_0=v(0)$, we obtain \eqref{eq:pkt:initial-local} and
\begin{equation*}
u_{\eps,\sigma}^{\mathrm{app}}(\pi)=v_0+\pi\eps G_{\rm ext}(v_0)\quad\text{on }\T\setminus \omega_0.
\end{equation*}
Since $\supp a_{\rm d}\subset \omega_0$, we have $\partial_t v(0)=G_{\rm ext}(v_0)$ on $\T\setminus \omega_0$.
By Taylor's formula, on $\T\setminus \omega_0$, we obtain
\begin{equation*}
v(\pi\eps)-u_{\eps,\sigma}^{\mathrm{app}}(\pi)=\int_0^{\pi\eps}(\pi\eps-t)\partial_t^2v(t)\dd t.
\end{equation*}
Taking the $L^2(\T\setminus \omega_0)$ norm yields \eqref{eq:pkt:reference-comparison}.
\end{proof}

\subsection{Design the control}\label{sec:pkt:control}
\begin{proof}[Proof of Proposition~\ref{prop:pkt:first-cycle-control}]
Fix $\eps=1/n$ with $n$ sufficiently large, and take $u_{\eps,\sigma}^{\mathrm{app}}$ with frozen datum $v(0)$. For each pulse width $\delta>0$, let $u$ denote the solution of \eqref{eq:intro:normalized} with $u(0)=v(0)$ and the control $f_\delta$ specified below.

\begin{enumerate}[label=\textbf{Stage \arabic*.},leftmargin=*]
\item Set $g_0=u_{\eps,\sigma}^{\mathrm{app}}(0)-v(0)$. By \eqref{eq:pkt:initial-local}, we have $\supp g_0\subset \omega_0\Subset\omega$.

Choose a real function $\beta\in C_c^\infty(0,1)$ with $\int_0^1\beta(r)\dd r=1$. On $0<t<\delta$, take
\begin{equation*}
f_\delta(t,x)=\frac{i}{\delta}\beta\left(\frac{t}{\delta}\right)g_0(x).
\end{equation*}
Since $v(0)+g_0=u_{\eps,\sigma}^{\mathrm{app}}(0)$, Lemma~\ref{lem:pre:pulse} gives
\begin{equation*}
\lim_{\delta\to0^+}\|u(\delta)-u_{\eps,\sigma}^{\mathrm{app}}(0)\|_{L^2(\T)}=0.
\end{equation*}

\item Set $f_\delta=0$ on $(\delta,\delta+\pi\eps)$. Let $\Phi_t^\sigma$ denote the free NLS flow in physical time $t$. Here we use the convention
\begin{equation*}
\Phi_{\eps s}^\sigma(u_0)\text{ is a free NLS solution in the fast time $s$, with initial state }u_0.
\end{equation*}
In the fast time $s=(t-\delta)/\eps$, the actual and free solutions satisfy
\begin{equation*}
u(\delta+\eps s)=\Phi_{\eps s}^{\sigma}(u(\delta)),\;u_\eps(s)=\Phi_{\eps s}^{\sigma}(u_{\eps,\sigma}^{\mathrm{app}}(0)).
\end{equation*}
By Stage~1 and continuity of $\Phi_{\pi\eps}^{\sigma}$ in $L^2(\T)$,
\begin{equation*}
\lim_{\delta\to0^+}\|u(\delta+\pi\eps)-u_\eps(\pi)\|_{L^2(\T)}=0.
\end{equation*}

\item Choose $\chi_0\in C^\infty(\T;[0,1])$ vanishing near $\omega_0$, with $\supp(1-\chi_0)\Subset\omega$. Let
\begin{equation*}
\widetilde g_0=(1-\chi_0)(v(\pi\eps)-u_\eps(\pi)).
\end{equation*}
On $\delta+\pi\eps<t<T_\delta=\pi\eps+2\delta$, take
\begin{equation*}
f_\delta(t,x)=\frac{i}{\delta}\beta\left(\frac{t-\delta-\pi\eps}{\delta}\right)\widetilde g_0(x).
\end{equation*}
Due to the cutoff of $\chi_0$, we have $\supp(f_\delta(t,\cdot))\subset\omega$ for $\delta+\pi\eps<t<\pi\eps+2\delta$. Fix $\eps$. By Lemma~\ref{lem:pre:pulse}, its uniform local Lipschitz estimate, and Stage~2, for all sufficiently small $\delta>0$ we have
\begin{equation*}
\| u(T_\delta) - ( u_\eps(\pi) + (1-\chi_0)(v(\pi\eps) - u_\eps(\pi)) ) \|_{L^2(\T)}\le \eps^2.
\end{equation*}
Since $0\le\chi_0\le1$ and $\chi_0=0$ near $\omega_0$, Lemmas~\ref{lem:pkt:free-comparison} and~\ref{lem:pkt:reference-comparison} give
\begin{equation*}
\begin{aligned}
\|u(T_\delta)-v(\pi\eps)\|_{L^2(\T)}&\le\eps^2+\|\chi_0(u_\eps(\pi)-v(\pi\eps))\|_{L^2(\T)} \\
&\le\eps^2+\|u_\eps(\pi)-v(\pi\eps)\|_{L^2(\T\setminus \omega_0)} \\
&\le \eps^2 + \|u_\eps(\pi)-u_{\eps,\sigma}^{\mathrm{app}}(\pi)\|_{L^2(\T)}+ \|u_{\eps,\sigma}^{\mathrm{app}}(\pi)-v(\pi\eps)\|_{L^2(\T\setminus \omega_0)} \\
&\le(C+1)\eps^2.
\end{aligned}
\end{equation*}
\end{enumerate}

Choose $\delta=\delta(\eps)>0$ sufficiently small so that $2\delta<\eps^2$ and the estimate in Stage~3 holds.
Since both pulse profiles belong to $L^2(\T)$ and are supported in $\omega$, we have $f_\delta\in L^2((0,T_\delta)\times\omega)$.
\end{proof}

In summary, we construct our control as follows in $t\in[0,T_\delta]$, where $T_\delta=\pi\eps+2\delta$ and $\beta\in C_c^\infty(0,1)$ with $\int_0^1\beta(r)\dd r=1$. Set
\begin{equation*}
g_0=u_{\eps,\sigma}^{\mathrm{app}}(0)-v(0),\;\widetilde g_0=(1-\chi_0)\left(v(\pi\eps)-u_\eps(\pi)\right).
\end{equation*}
For $0<t<T_\delta$, define
\begin{equation}\label{eq: control-design}
f_\delta(t,x)=\begin{cases}
\dfrac{i}{\delta}\beta\left(\dfrac{t}{\delta}\right)g_0(x),&0<t<\delta,\\
0,&\delta\le t\le\delta+\pi\eps,\\
\dfrac{i}{\delta}\beta\left(\dfrac{t-\delta-\pi\eps}{\delta}\right)\widetilde g_0(x),&\delta+\pi\eps<t<T_\delta.
\end{cases}
\end{equation}

\section{Normal forms, nonlinear smoothing, and stability over each cycle}\label{sec:lin}
\setcounter{subsection}{-1}
In Section~\ref{sec:pkt}, we design the control function $f_\delta$ in \eqref{eq: control-design} and construct the first cycle with three stages: injection, free evolution, and local reset. Then, for the controlled solution $u$ to \eqref{eq:intro:normalized} with $f_\delta$ as control and initial datum $v(0)$, we have, at $t=T_\delta=\pi\eps+2\delta$, as mentioned in Proposition~\ref{prop:pkt:first-cycle-control}:
\begin{equation*}
\|u(T_\delta)-v(\pi\eps)\|_{L^2}\lesssim\eps^2.
\end{equation*}

Throughout this section, $h$ denotes the same normalized smooth real function with $\omega_0 = \supp h \Subset \omega$ as in Section~\ref{sec:pkt}. 
We fix two smooth cutoffs $\chi_0,\chi_1\in C^\infty(\T;[0,1])$ as in Section~\ref{subsec:sk:stability} such that
\begin{equation}\label{eq:lin:cutoffs}
\begin{aligned}
&\chi_0=0 \quad\text{near } \omega_0,\quad \supp(1-\chi_0)\Subset\omega,\\
&\chi_1=0 \quad\text{near } \omega_0,\quad \chi_1=1 \quad\text{on } \supp\chi_0.
\end{aligned}
\end{equation}
Our main goal in this section is the following error estimate for a localized perturbation.
\begin{proposition}\label{prop:lin:perturbed-cycle}
Let $v, u^{\rm app}_{\eps,\sigma}$ be as in Lemma~\ref{lem:pkt:reference-comparison}.
Suppose that $v$ exists on $[0,S]$ for some $S>0$ and that
\begin{equation*}
\|v(0)\|_{C^6(\T)}+\sup_{0\le t\le S}\|\partial_t^2v(t)\|_{L^2(\T)}\le R
\end{equation*}
for some $R>0$.

There exist $C>0$ and $n_0\in\N$, depending only on $R$, $h$, $\chi_0$ and $\chi_1$, such that, for every $\eps=1/n$ with $n\ge n_0$ and $\pi\eps\le S$, and every $v_{\rm err}\in L^2(\T)$ satisfying $\|v_{\rm err}\|_{L^2}\le1$ and $\chi_1v_{\rm err}=v_{\rm err}$, the error after the reset satisfies
\begin{multline}\label{eq:error-after-reset-est}
\left\|\chi_0 \Big(\Phi_{\pi\eps}^{\sigma}\left(u_{\eps,\sigma}^{\mathrm{app}}(0)+v_{\textrm{err}}\right)- v(\pi\eps) \Big) \right\|_{L^2}\\
\le(1+C\eps)\|v_{\textrm{err}}\|_{L^2}+C\left(\eps^2+\eps^{1/4}\|v_{\textrm{err}}\|_{L^2}^2+\eps^{1/2}\|v_{\textrm{err}}\|_{L^2}^3\right),
\end{multline}
where $\Phi_t^\sigma$ denotes the free NLS flow in physical time $t$.
\end{proposition}

Let $w(s)=\Phi_{\eps s}^{\sigma}\left(u_{\eps,\sigma}^{\mathrm{app}}(0)+v_{\textrm{err}}\right)-u_{\eps,\sigma}^{\mathrm{app}}(s)$, and let $w_{\rm lin}$ solve the homogeneous linearized equation \eqref{eq:lin:physical-equation} of $w$ in the fast time $s\in[0,\pi]$:
\begin{equation*}
L_\eps w_{\rm lin}=\sigma\eps\left(2|u_{\eps,\sigma}^{\mathrm{app}}|^2w_{\rm lin}+\left(u_{\eps,\sigma}^{\mathrm{app}}\right)^2\overline{w_{\rm lin}}\right),\quad w_{\rm lin}(0)=v_{\textrm{err}}.
\end{equation*}

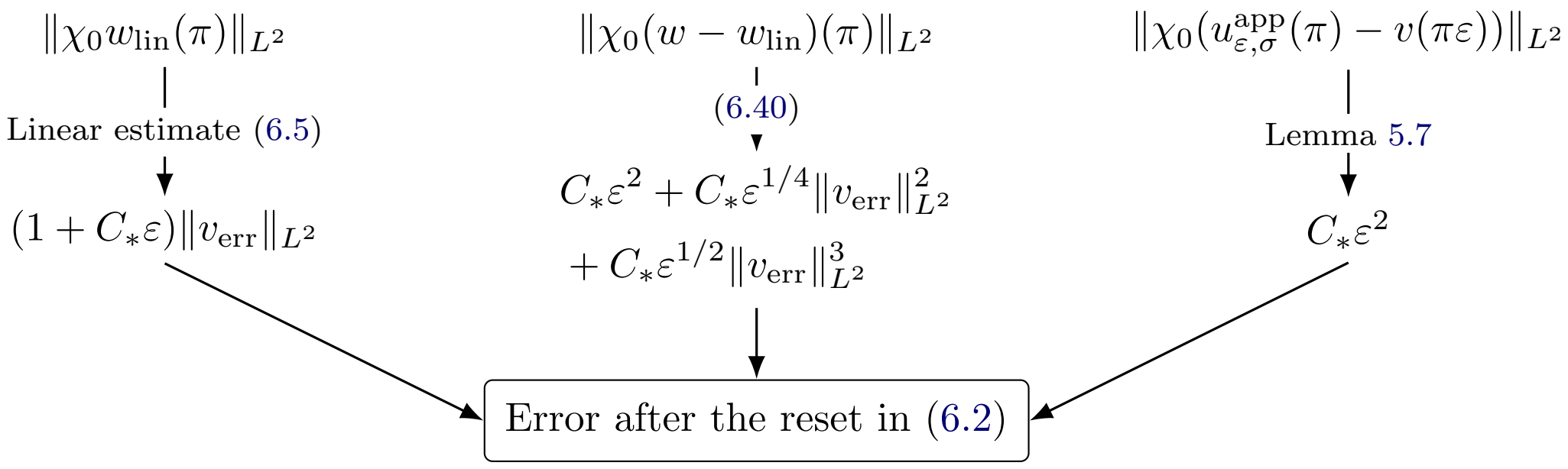
\begin{figure}[htbp]
\centering
\begin{tikzpicture}[
x={0.32\linewidth},y=1cm,>=Latex,
proofnode/.style={font=\small,align=center,inner sep=3pt},
proofnote/.style={font=\scriptsize,align=center,fill=white,inner sep=2pt},
proofarrow/.style={->,semithick}]
\node[proofnode] (linear) at (-1,0) {$\|\chi_0w_{\rm lin}(\pi)\|_{L^2}$};
\node[proofnode] (nonlinear) at (0,0) {$\|\chi_0(w-w_{\rm lin})(\pi)\|_{L^2}$};
\node[proofnode] (wkb) at (1,0) {$\|\chi_0(u_{\eps,\sigma}^{\mathrm{app}}(\pi)-v(\pi\eps))\|_{L^2}$};
\node[proofnode] (linearbound) at (-1,-1.7) {$(1+C_*\eps)\|v_{\textrm{err}}\|_{L^2}$};
\node[proofnode] (nonlinearbound) at (0,-1.7) {$\begin{aligned}&C_*\eps^2+C_*\eps^{1/4}\|v_{\textrm{err}}\|_{L^2}^2\\&{}+C_*\eps^{1/2}\|v_{\textrm{err}}\|_{L^2}^3\end{aligned}$};
\node[proofnode] (wkbbound) at (1,-1.7) {$C_*\eps^2$};
\draw[proofarrow] (linear.south) -- node[proofnote] {Linear estimate \eqref{eq:lin:reset-bound}} (linearbound.north);
\draw[proofarrow] (nonlinear.south) -- node[proofnote] {\eqref{eq:lin:nonlinear-terminal}} (nonlinearbound.north);
\draw[proofarrow] (wkb.south) -- node[proofnote] {Lemma~\ref{lem:pkt:reference-comparison}} (wkbbound.north);
\node[proofnode,draw,rounded corners=2pt,inner sep=5pt] (reset) at (0,-3.35) {Error after the reset in \eqref{eq:error-after-reset-est}};
\draw[proofarrow] (linearbound.south) -- (reset.west);
\draw[proofarrow] (nonlinearbound.south) -- (reset.north);
\draw[proofarrow] (wkbbound.south) -- (reset.east);
\end{tikzpicture}
\caption{The three errors in the proof of Proposition~\ref{prop:lin:perturbed-cycle}.}
\label{fig:lin:proof-structure}
\end{figure}

\begin{figure}[htbp]
\centering
\begin{tikzpicture}[
x=\linewidth,y=1cm,>=Latex,
proofnode/.style={font=\small,align=center,inner sep=2pt,outer sep=0pt},
proofnote/.style={font=\scriptsize,above,inner sep=1pt},
proofline/.style={semithick},
proofarrow/.style={->,semithick}]
\node[proofnode,anchor=west] (w) at (0,0) {Sections~\ref{subsec:lin:preparations}--\ref{subsec:lin:doubled-subsection}:\enspace $w$};
\node[proofnode] (wlin) at (0.27,0) {$w_{\rm lin}$};
\node[proofnode] (zlin) at (0.52,0) {$\begin{gathered}z_{\rm lin}(s,y)\\[-2pt]=e^{-i(y+s)/\eps}w_{\rm lin}(s,y+2s)\end{gathered}$};
\node[proofnode] (Z) at (0.77,0) {$Z=\begin{pmatrix}z_{\rm lin}\\\overline{z_{\rm lin}}\end{pmatrix}$};
\node[proofnode,anchor=east] (ZRtop) at (1,0) {$Z_{\rm R}$};
\draw[proofarrow] (w.east) -- (wlin.west);
\draw[proofarrow] (wlin.east) -- (zlin.west);
\draw[proofarrow] (zlin.east) -- (Z.west);
\draw[proofarrow] (Z.east) -- node[proofnote] {omit $\eps R_\eps$} (ZRtop.west);
\begin{scope}[yshift=-1.9cm]
\node[proofnode,anchor=west] (ZR) at (0,0) {$Z_{\rm R}$};
\node[proofnode] (nf) at (0.22,0) {Normal form reductions\\[-1pt]$\mathcal B_0,\mathcal B_1$\\[-1pt]{\scriptsize Sections~\ref{subsec:lin:first-normal-subsection}--\ref{subsec:lin:second-normal-subsection}}};
\node[proofnode] (nr) at (0.52,0.58) {\emph{Nonresonant terms}\\[-1pt]{\scriptsize\eqref{eq:lin:second-normal-generator}}};
\node[proofnode] (res) at (0.52,-0.58) {\emph{Nearly resonant terms}\\[-1pt]{\scriptsize Lemma~\ref{lem:lin:localized-duhamel}}};
\node[proofnode,anchor=east] (bound) at (1,0) {$\|\chi_0w_{\rm lin}(\pi)\|_{L^2}$\\[-1pt]$\le(1+C_*\eps)\|v_{\textrm{err}}\|_{L^2}$};
\coordinate (split) at (0.36,0);
\coordinate (join) at (0.68,0);
\draw[proofarrow] (ZR.east) -- (nf.west);
\draw[proofline] (nf.east) -- (split);
\draw[proofarrow] (split) |- (nr.west);
\draw[proofarrow] (split) |- (res.west);
\draw[proofline] (nr.east) -| (join);
\draw[proofline] (res.east) -| (join);
\draw[proofarrow] (join) -- (bound.west);
\end{scope}
\end{tikzpicture}
\caption{Proof of the linear estimate \eqref{eq:lin:reset-bound}.}
\label{fig:lin:linear-proof-chain}
\end{figure}
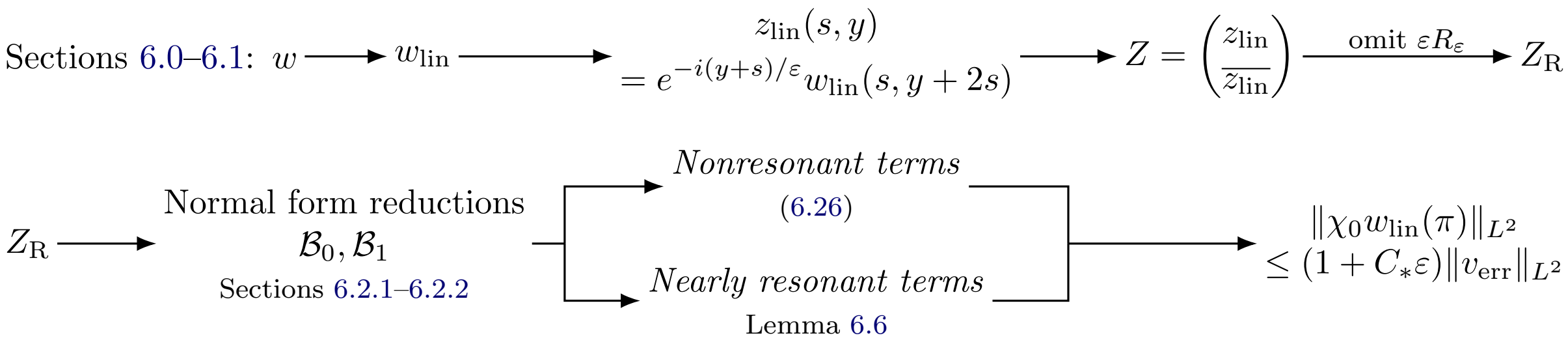

Then the error after the reset in \eqref{eq:error-after-reset-est} becomes $\chi_0 \big( w(\pi) + u^{\rm app}_{\eps, \sigma}(\pi) - v(\pi \eps) \big)$, which can be decomposed as
\begin{equation*}
\begin{aligned}
\chi_0 \big( w(\pi) + u^{\rm app}_{\eps,\sigma}(\pi) - v(\pi \eps) \big)&=\underbrace{\chi_0w_{\rm lin}(\pi)}_{\text{linear evolution of the initial perturbation}}\\
&+\underbrace{
\chi_0 \big( w(\pi) - w_{\rm lin}(\pi) \big)}_{\text{contribution of the WKB equation error and the nonlinearity of $w$}}\\
&\quad+\underbrace{\chi_0\left(u_{\eps,\sigma}^{\mathrm{app}}(\pi)-v(\pi\eps)\right)}_{\text{same error as in Section~\ref{sec:pkt}}}.
\end{aligned}
\end{equation*}
Figure~\ref{fig:lin:proof-structure} shows how the three terms in the preceding decomposition are estimated. Figure~\ref{fig:lin:linear-proof-chain} outlines the proof of the linear estimate \eqref{eq:lin:reset-bound}.

We organize this section in the following way:
\begin{itemize}
\item In Sections~\ref{subsec:lin:preparations} and~\ref{subsec:lin:doubled-subsection}, we reduce our analysis from $w$ to the linearized system $Z_{\rm R}$.
\item In Section~\ref{subsec:lin:one-node}, we compute the principal phases to identify the \textit{resonances} and the nonresonant frequencies.
\item In Section~\ref{subsec:lin:normal-forms}, we use two normal form corrections (see Lemma~\ref{lem:lin:resonant-reduction}) to gain $\eps$ in the error estimates away from \textit{resonances}.
\item In Section~\ref{subsec:lin:near-resonance}, based on two useful observations in Section~\ref{subsec:lin:scalar-subsection}, we gain $\eps$ from the interaction between the propagator and the spatial cutoff.
\item In Sections~\ref{subsec:lin:near-resonance} and~\ref{subsec:lin:nonlinear-reset}, we complete the proofs of Propositions~\ref{thm:lin:reset} and~\ref{prop:lin:perturbed-cycle}, respectively.
\end{itemize}

\subsection{Preparations}\label{subsec:lin:preparations}
Before we enter the discussion of the proof of Proposition~\ref{prop:lin:perturbed-cycle}, we first present the construction of our control cycle.

\smallskip
\noindent\emph{Construction of one control cycle.}

As we mentioned, we use the same idea as in Section~\ref{sec:pkt} to design a three-stage control cycle with initial value $v(0) + v_{\rm err}$ instead of $v(0)$.
\begin{enumerate}[label=\textbf{Stage \arabic*.},leftmargin=*]
\item Taking a pulse control, we inject $u_{\eps,\sigma}^{\mathrm{app}}(0)-v(0)$.
After this injection, we have the initial datum for Stage~2
\begin{equation*}
\left(v(0)+v_{\textrm{err}}\right)+\left(u_{\eps,\sigma}^{\mathrm{app}}(0)-v(0)\right)=u_{\eps,\sigma}^{\mathrm{app}}(0)+v_{\textrm{err}}.
\end{equation*}

\item Switching off the control, we have the free evolution in the fast time $s$:
\begin{equation*}
u_\eps(s)=\Phi_{\eps s}^{\sigma}(u_{\eps,\sigma}^{\mathrm{app}}(0)+v_{\textrm{err}}),\quad s\in[0,\pi].
\end{equation*}

\item Taking reset by adding $(1-\chi_0)(v(\pi\eps)-u_\eps(\pi))$, the state after the reset is
\begin{equation*}
\chi_0\Phi_{\pi\eps}^{\sigma}\left(u_{\eps,\sigma}^{\mathrm{app}}(0)+v_{\textrm{err}}\right)+(1-\chi_0)v(\pi\eps).
\end{equation*}
\end{enumerate}
Hence, \eqref{eq:error-after-reset-est} provides the error estimate after the reset.

\smallskip
\noindent\emph{Linearized solution.}
Fix $R>0$ and let $v$ be any reference trajectory satisfying the assumptions of Proposition~\ref{prop:lin:perturbed-cycle}.
Throughout the rest of this section, unless otherwise stated, the constants $C$ and $C_*$ may change from line to line and depend only on $R$, $h$, $\chi_0$ and $\chi_1$.

For the exact free solution $u_\eps(s):=\Phi_{\eps s}^{\sigma}(u_{\eps,\sigma}^{\mathrm{app}}(0)+v_{\textrm{err}})$ and its WKB approximation, we introduce
\begin{equation*}
w=u_\eps-u_{\eps,\sigma}^{\mathrm{app}},\quad\mathcal R_{\eps,\sigma}=L_\eps u_{\eps,\sigma}^{\mathrm{app}}-\sigma\eps|u_{\eps,\sigma}^{\mathrm{app}}|^2u_{\eps,\sigma}^{\mathrm{app}}.
\end{equation*}
Lemma~\ref{lem:pkt:free-comparison} treats $w(0)=0$. Here we are interested in the case with $w(0)=v_{\textrm{err}}\in L^2(\T)$. We observe that $w$ satisfies the following equation:
\begin{equation}\label{eq:lin:cubic-error}
L_\eps w=\sigma\eps\left(2|u_{\eps,\sigma}^{\mathrm{app}}|^2w+\left(u_{\eps,\sigma}^{\mathrm{app}}\right)^2\overline w\right)+\sigma\eps\left(2u_{\eps,\sigma}^{\mathrm{app}}|w|^2+\overline{u_{\eps,\sigma}^{\mathrm{app}}}w^2+|w|^2w\right)-\mathcal R_{\eps,\sigma}.
\end{equation}
Since $\|v(0)\|_{H^4} \lesssim \|v(0)\|_{C^6} \le R$, Proposition~\ref{prop:pkt:cycle} gives $\|\mathcal R_{\eps,\sigma}\|_{L^1_sL^2_x}\le C\eps^2$.

We start by analyzing the linearized part for $w$. Let $w_{\rm lin}$ solve the homogeneous linearized equation:
\begin{equation}\label{eq:lin:physical-equation}
L_\eps w_{\rm lin}=\sigma\eps\left(2|u_{\eps,\sigma}^{\mathrm{app}}|^2w_{\rm lin}+\left(u_{\eps,\sigma}^{\mathrm{app}}\right)^2\overline{w_{\rm lin}}\right),\quad w_{\rm lin}(0)=v_{\textrm{err}}.
\end{equation}
Later we will come back to estimate the quadratic and cubic terms in \eqref{eq:lin:cubic-error}.

\smallskip
\noindent\emph{Direct energy estimates are insufficient.}
\begin{remark}\label{rem: energy-insufficient}
A direct energy estimate for $w_{\rm lin}$ is insufficient for the iteration. Taking the imaginary part of the $L^2$ inner product of \eqref{eq:lin:physical-equation} with $w_{\rm lin}$ gives
\begin{equation*}
\frac{\dd}{\dd s}\|w_{\rm lin}(s)\|_{L^2}^2=2\sigma\eps\Im\int_{\T}\left(u_{\eps,\sigma}^{\mathrm{app}}\right)^2\overline{w_{\rm lin}}^{\,2}\dd x.
\end{equation*}
Since $w_{\rm lin}(0)=v_{\textrm{err}}$, Gronwall's inequality yields
\begin{equation*}
\|w_{\rm lin}(\pi)\|_{L^2}\le\exp\left(|\sigma|\eps\int_0^\pi\|u_{\eps,\sigma}^{\mathrm{app}}(s)\|_{L^\infty}^2\dd s\right)\|v_{\textrm{err}}\|_{L^2}.
\end{equation*}
By Proposition~\ref{prop:pkt:cycle}, the quantity $\eps\|u_{\eps,\sigma}^{\mathrm{app}}\|_{L^\infty([0,\pi]\times\T)}^2$ is uniformly bounded. Thus, using $0\le\chi_0\le1$, the above Gr\"onwall estimate gives only
\begin{equation*}
\|\chi_0w_{\rm lin}(\pi)\|_{L^2}\le C_*\|v_{\textrm{err}}\|_{L^2},
\end{equation*}
where $C_*>1$ is independent of $\eps$. For the iteration, we need the sharper bound as follows:
\begin{equation*}
\|\chi_0w_{\rm lin}(\pi)\|_{L^2}\le(1+C_*\eps)\|v_{\textrm{err}}\|_{L^2},
\end{equation*}
after increasing $C_*$ if necessary. Indeed, after $N=\lfloor S/(\pi\eps)\rfloor$ cycles, $C_*^N$ diverges as $\eps\to0$. However, $(1+C_*\eps)^N\le e^{C_*\eps N}\le e^{C_*S/\pi}$.
\end{remark}

\smallskip
\noindent\emph{Key linear estimates.}

The linear contribution to the error after the reset in \eqref{eq:error-after-reset-est} is $\chi_0w_{\rm lin}(\pi)$. Let $\mathcal U_{\eps,\sigma}(s,r)$ denote the real-linear propagator of \eqref{eq:lin:physical-equation}.

\begin{proposition}[Linear estimates]\label{thm:lin:reset}
Let $v, u^{\rm app}_{\eps, \sigma}$ be as in Proposition~\ref{prop:lin:perturbed-cycle}. 
Set $d_0=\dist(\omega_0, \supp\chi_1)>0$. 
For every $\eps=1/n$ with $n\in\N$, every $\sigma\in\{-1,1\}$ and every $v_{\textrm{err}}\in L^2(\T)$ satisfying $\chi_1v_{\textrm{err}}=v_{\textrm{err}}$, the solution of \eqref{eq:lin:physical-equation} satisfies
\begin{equation}\label{eq:lin:reset-bound}
\|\chi_0w_{\rm lin}(\pi)\|_{L^2}=\|\chi_0\mathcal U_{\eps,\sigma}(\pi,0)v_{\textrm{err}}\|_{L^2}\le(1+C_*\eps)\|v_{\textrm{err}}\|_{L^2}.
\end{equation}
The constant $C_*$ depends only on $h$, $\chi_0$, $\chi_1$, $d_0$ and an upper bound for $\|v(0)\|_{C^6(\T)}$.
\end{proposition}

\subsection{The linearized equation in the moving frame}\label{subsec:lin:doubled-subsection}
In this part, we introduce the following invertible transform $\mathcal G_s$ to put the solution into the moving frame $y=x-2s$.
\begin{equation}\label{eq:lin:carrier-frame}
(\mathcal G_s f)(x)=e^{i(x-s)/\eps}f(x-2s),\quad(\mathcal G_s^{-1}g)(y)=e^{-i(y+s)/\eps}g(y+2s).
\end{equation}
Since $\eps=1/n$, the phase factor is periodic in $x$, and $\mathcal G_s$ is unitary on $L^2(\T)$. For a smooth function $z=z(s,y)$, due to direct computation, we have
\begin{equation*}
\begin{aligned}
i\partial_s(\mathcal G_s z)&=\mathcal G_s\left(\eps^{-1}z+i\partial_s z-2i\partial_y z\right),\\
\eps\partial_x^2(\mathcal G_s z)&=\mathcal G_s\left(-\eps^{-1}z+2i\partial_y z+\eps\partial_y^2z\right).
\end{aligned}
\end{equation*}
As a consequence, we obtain
\begin{equation*}
L_\eps(\mathcal G_s z)=\mathcal G_s\left(i\partial_s z+\eps\partial_y^2z\right).
\end{equation*}

Let $z_{\rm lin}=\mathcal G_s^{-1}w_{\rm lin}$ and $\widetilde u_{\eps,\sigma}^{\mathrm{app}}=\mathcal G_s^{-1}u_{\eps,\sigma}^{\mathrm{app}}$. Consequently, \eqref{eq:lin:physical-equation} becomes
\begin{equation*}
\left\{\begin{aligned}
(i\partial_s+\eps\partial_y^2)z_{\rm lin}&=\sigma\eps\left(2|\widetilde u_{\eps,\sigma}^{\mathrm{app}}|^2z_{\rm lin}+\left(\widetilde u_{\eps,\sigma}^{\mathrm{app}}\right)^2\overline{z_{\rm lin}}\right),\\
z_{\rm lin}(0,y)&=e^{-i\frac{y}{\eps}}v_{\textrm{err}}(y).
\end{aligned}\right.
\end{equation*}
At $s=\pi$, the translation by $2\pi$ is the identity on $\T$, so $w_{\rm lin}(\pi,x)=(-1)^ne^{inx}z_{\rm lin}(\pi,x)$. 
In particular,
\begin{equation*}
\|\chi_0w_{\rm lin}(\pi)\|_{L^2}=\|\chi_0z_{\rm lin}(\pi)\|_{L^2}.
\end{equation*}
Therefore, we may estimate the error after the reset entirely in the moving frame.

We begin with defining $E_\pm(s,y)=e^{\pm i(y+s)/\eps}$. By Proposition~\ref{prop:pkt:cycle}, the two leading WKB coefficients in $\widetilde u_{\eps,\sigma}^{\mathrm{app}}$ with $v(0)$ satisfy
\begin{equation*}
\begin{aligned}
a_{-1,1}(s,y+2s)&=h(y)e^{-i\sigma s h(y)^2},\\
a_{0,0}(s,y+2s)&=e^{-i\sigma\psi(s,y+2s)}v(0,y+2s).
\end{aligned}
\end{equation*}
In particular, under this moving frame, $y\mapsto a_{-1,1}(s,y+2s)$ is supported in $\omega_0$ throughout the cycle. Applying $\mathcal G_s^{-1}$ to the WKB expansion, we have
\begin{equation*}
\widetilde u_{\eps,\sigma}^{\mathrm{app}}(s,y)=\eps^{-1/2}a_{-1,1}(s,y+2s)+E_-(s,y)a_{0,0}(s,y+2s)+\widetilde r_{\eps,\sigma}(s,y),
\end{equation*}
where $\|\widetilde r_{\eps,\sigma}\|_{L^\infty([0,\pi]\times\T)}\le C_*\sqrt\eps$. In the following formulas, $a_{-1,1}$ and $a_{0,0}$ are evaluated at $(s,y+2s)$. Recall that $|a_{-1,1}(s,y+2s)|^2=h(y)^2$. 
Expanding the two coefficients in the equation for $z_{\rm lin}$ up to order $O(\eps)$, we obtain
\begin{equation*}
\begin{aligned}
2\sigma\eps|\widetilde u_{\eps,\sigma}^{\mathrm{app}}|^2&=2\sigma h^2+2\sigma\sqrt\eps\left(E_+a_{-1,1}\overline{a_{0,0}}+E_-\overline{a_{-1,1}}a_{0,0}\right)+O_{L^\infty}(\eps),\\
\sigma\eps\left(\widetilde u_{\eps,\sigma}^{\mathrm{app}}\right)^2&=\sigma a_{-1,1}^2+2\sigma\sqrt\eps E_-a_{-1,1}a_{0,0}+O_{L^\infty}(\eps).
\end{aligned}
\end{equation*}

Adjoining the conjugate equation and writing $Z=(Z_+,Z_-)^{\mathsf T}=(z_{\rm lin},\overline{z_{\rm lin}})^{\mathsf T}$, we obtain
\begin{equation}\label{eq:lin:doubled-equation}
i\partial_s Z=\left(H_d+\mathcal W_0+\sqrt\eps\,\mathcal W_1+\eps R_\eps\right)Z,\quad\sup_{0\le s\le\pi}\|R_\eps(s)\|_{L^2\to L^2}\le C_*.
\end{equation}
Write $D_y=-i\partial_y$ and $M_Af=Af$. The free operator is $H_0=\diag(\eps D_y^2,-\eps D_y^2)$, and the diagonal operator is
\begin{equation*}
H_d=\diag\left(\eps D_y^2+2\sigma h^2,-\eps D_y^2-2\sigma h^2\right).
\end{equation*}
The real potential $2\sigma h^2$ gives a unitary diagonal propagator $U_d(s,r)$ on $L^2(\T;\C^2)$. The two coupling matrices $\mathcal W_0$ and $\mathcal W_1$ are defined by
\begin{equation}\label{eq: defi-W-0}
\mathcal W_0=\sigma\begin{pmatrix}0&a_{-1,1}^2\\-\overline{a_{-1,1}}^{\,2}&0\end{pmatrix}
\end{equation}
and
\begin{equation}\label{eq: defi-W-1}
\mathcal W_1=2\sigma E_+\begin{pmatrix}a_{-1,1}\overline{a_{0,0}}&0\\-\overline{a_{-1,1}a_{0,0}}&-a_{-1,1}\overline{a_{0,0}}\end{pmatrix}+2\sigma E_-\begin{pmatrix}\overline{a_{-1,1}}a_{0,0}&a_{-1,1}a_{0,0}\\0&-\overline{a_{-1,1}}a_{0,0}\end{pmatrix}.
\end{equation}
Notice that every nonzero entry of $\mathcal W_0$ and $\mathcal W_1$ contains $a_{-1,1}$ or its conjugate. Therefore, they are supported in $\omega_0$ in the moving frame. By part~(3) of Proposition~\ref{prop:pkt:cycle}, the coefficients $a_{-1,1}$ and $a_{0,0}$ belong to $C_s^1C_x^6$. Their explicit formulas \eqref{eq:pkt:leading-carrier} and \eqref{eq:pkt:leading-background} give
\begin{equation*}
\|a_{-1,1}\|_{C_s^1C_x^6}\le C_*,\quad\|a_{0,0}\|_{C_s^1C_x^6}\le C_*\|v(0)\|_{C^6(\T)},
\end{equation*}
where $C_*$ depends only on $h$. After evaluation at $(s,y+2s)$, for $j\in\{0,1\}$ and integers $0\le k\le6-j$, direct computation provides that
\begin{equation*}
\begin{aligned}
\left\|\partial_s^j\partial_y^k\left(a_{-1,1}^2\right)\right\|_{L^\infty([0,\pi]\times\T)}&\le C_*,\\
\left\|\partial_s^j\partial_y^k\left(a_{-1,1}a_{0,0}\right)\right\|_{L^\infty([0,\pi]\times\T)}+\left\|\partial_s^j\partial_y^k\left(a_{-1,1}\overline{a_{0,0}}\right)\right\|_{L^\infty([0,\pi]\times\T)}&\le C_*\|v(0)\|_{C^6(\T)}.
\end{aligned}
\end{equation*}

It remains to check that $\eps R_\eps$ can be omitted at the precision required in \eqref{eq:lin:reset-bound}.
\begin{lemma}\label{lem: reduced-system}
Let $Z$ solve \eqref{eq:lin:doubled-equation}, and let $Z_{\rm R}$ solve the reduced system
\begin{equation}\label{eq: reduced system}
i\partial_s Z_{\rm R}=\left(H_d+\mathcal W_0+\sqrt\eps\,\mathcal W_1\right)Z_{\rm R},\quad Z_{\rm R}(0)=Z(0).
\end{equation}
Denote the corresponding propagators by $U_Z(s,r)$ and $U_{Z_{\rm R}}(s,r)$, respectively. Then, for $0\le r\le s\le\pi$,
\begin{equation*}
\|U_Z(s,r)-U_{Z_{\rm R}}(s,r)\|_{L^2\to L^2}\le C_*\eps(s-r).
\end{equation*}
In particular,
\begin{equation*}
\sup_{0\le s\le\pi}\|Z(s)-Z_{\rm R}(s)\|_{L^2}\le C_*\eps\|Z(0)\|_{L^2}.
\end{equation*}
\end{lemma}

\begin{proof}
In general, for a bounded time-dependent operator $G$, let $U_{H_d+G}(s,r)$ denote the propagator of $H_d+G$. Duhamel's formula gives
\begin{equation*}
U_{H_d+G}(s,r)=U_d(s,r)-i\int_r^s U_d(s,\rho)G(\rho)U_{H_d+G}(\rho,r)\dd\rho.
\end{equation*}
Since $U_d(s,r)$ is unitary, Gronwall's inequality yields
\begin{equation*}
\|U_{H_d+G}(s,r)\|_{L^2\to L^2}\le\exp\left(\int_r^s\|G(\rho)\|_{L^2\to L^2}\dd\rho\right).
\end{equation*}
By the bounds on $\mathcal W_0$, $\mathcal W_1$ and $R_\eps$, there exists a constant $C_*>0$, independent of $\eps$ and $\sigma$, such that for all $0\le r\le s\le\pi$,
\begin{align*}
\|U_Z(s,r)\|_{L^2\to L^2}&\le\exp\left(\int_r^s\left\|\mathcal W_0(\rho)+\sqrt\eps\,\mathcal W_1(\rho)+\eps R_\eps(\rho)\right\|_{L^2\to L^2}\dd\rho\right)\le C_*,\\
\|U_{Z_{\rm R}}(s,r)\|_{L^2\to L^2}&\le\exp\left(\int_r^s\left\|\mathcal W_0(\rho)+\sqrt\eps\,\mathcal W_1(\rho)\right\|_{L^2\to L^2}\dd\rho\right)\le C_*.
\end{align*}
Treating $\eps R_\eps Z$ as a source term in the reduced equation, Duhamel's formula gives
\begin{equation*}
U_Z(s,r)-U_{Z_{\rm R}}(s,r)=-i\eps\int_r^s U_{Z_{\rm R}}(s,\rho)R_\eps(\rho)U_Z(\rho,r)\dd\rho.
\end{equation*}
Using the uniform bounds for $U_{Z_{\rm R}}$, $U_Z$ and $R_\eps$, we obtain
\begin{equation*}
\|U_Z(s,r)-U_{Z_{\rm R}}(s,r)\|_{L^2\to L^2}\le C_*\eps(s-r).
\end{equation*}
Since $Z_{\rm R}(0)=Z(0)$, taking $r=0$ gives
\begin{equation*}
\|Z(s)-Z_{\rm R}(s)\|_{L^2}=\left\|\left(U_Z(s,0)-U_{Z_{\rm R}}(s,0)\right)Z(0)\right\|_{L^2}\le C_*\eps s\|Z(0)\|_{L^2}.
\end{equation*}
The second estimate follows by taking the supremum over $0\le s\le\pi$.
\end{proof}
Therefore, it suffices to work with $Z_{\rm R}$ to prove \eqref{eq:lin:reset-bound}.

\subsection{Normal form reduction}\label{subsec:lin:normal-forms}

Let $Z_{\rm R}$ solve \eqref{eq: reduced system}. 
Recall $H_0=\diag(\eps D_y^2,-\eps D_y^2)$ and let
\begin{equation*}
G(r)=H_d-H_0+\mathcal W_0(r)+\sqrt\eps\,\mathcal W_1(r).
\end{equation*}
Then $i\partial_s Z_{\rm R}(s)=(H_0+G(s))Z_{\rm R}(s)$.
Applying Duhamel's formula, we obtain
\begin{equation}\label{eq:duhamel-nu}
\begin{aligned}
e^{isH_0}Z_{\rm R}(s)-Z_{\rm R}(0)&=-i\int_0^s e^{irH_0}G(r)Z_{\rm R}(r)\dd r\\
&=-i\int_0^s\left(e^{irH_0}G(r)e^{-irH_0}\right)\left(e^{irH_0}Z_{\rm R}(r)\right)\dd r.
\end{aligned}
\end{equation}
Since $H_0$ is diagonal, for $\nu,\mu\in\{+1,-1\}$ we have
\begin{equation*}
\begin{aligned}
\left(e^{irH_0}G(r)e^{-irH_0}\right)_{\nu\mu}&=\left(e^{irH_0}\right)_{\nu\nu}G_{\nu\mu}(r)\left(e^{-irH_0}\right)_{\mu\mu}\\
&=e^{i\nu r\eps D_y^2}G_{\nu\mu}(r)e^{-i\mu r\eps D_y^2}.
\end{aligned}
\end{equation*}
Thus, taking the $k$th Fourier coefficient in \eqref{eq:duhamel-nu} gives, for each $\nu\in\{+1,-1\}$,
\begin{equation*}
\begin{aligned}
&\left[\widehat{e^{isH_0}Z_{\rm R}(s)}(k)-\widehat{Z_{\rm R}(0)}(k)\right]_\nu\\
&\quad=-i\sum_{\mu=\pm1}\int_0^s\left[e^{i\nu r\eps D_y^2}G_{\nu\mu}(r)e^{-i\mu r\eps D_y^2}\left(e^{irH_0}Z_{\rm R}(r)\right)_\mu\right]^{\wedge}(k)\dd r.
\end{aligned}
\end{equation*}

Recall that $H_d - H_0 = \diag\left(2\sigma h^2, -2\sigma h^2\right)$. By \eqref{eq: defi-W-0} and \eqref{eq: defi-W-1}, each summand in $G_{\nu\mu}(r)$ is a multiplication operator of the form
\begin{equation*}
\begin{aligned}
\left(\eps^{|\eta|/2}E_\eta(r)M_{A(r)}g\right)(y)&=\eps^{|\eta|/2}E_\eta(r,y)A(r,y)g(y),\\
E_\eta(r,y)&=e^{i\eta(y+r)/\eps},\quad \eta\in\{0,+1,-1\}.
\end{aligned}
\end{equation*}
Here $E_0=1$, $E_{+1}=E_+$ and $E_{-1}=E_-$. 
Recall $n\eps = 1$ and let
\begin{equation*}
A(r,y)=\sum_{m\in\Z}A_m(r)e^{imy},\quad A_m(r)=\frac{1}{2\pi}\int_{\T}A(r,y)e^{-imy}\dd y.
\end{equation*}
The contribution of a term $\eps^{|\eta|/2}E_\eta M_A$ in $G_{\nu\mu}$ is
\begin{equation}\label{eq:lin:coupling-integral}
\begin{aligned}
&-i\eps^{|\eta|/2}\int_0^s\left[e^{i\nu r\eps D_y^2}E_\eta(r)M_{A(r)}e^{-i\mu r\eps D_y^2}\left(e^{irH_0}Z_{\rm R}(r)\right)_\mu\right]^{\wedge}(k)\dd r\\
&\quad=-i\eps^{|\eta|/2}\int_0^s\sum_{\ell+m+\eta n=k}e^{i\nu r\eps k^2}e^{i\eta r/\eps}e^{-i\mu r\eps\ell^2}A_m(r)\left[\widehat{e^{irH_0}Z_{\rm R}(r)}(\ell)\right]_\mu\dd r\\
&\quad=-i\eps^{|\eta|/2}\int_0^s\sum_{\ell+m+\eta n=k}e^{\frac{ir}{\eps}\left(\nu(\eps\ell+\eta+\eps m)^2-\mu(\eps\ell)^2+\eta\right)}A_m(r)\left[\widehat{e^{irH_0}Z_{\rm R}(r)}(\ell)\right]_\mu\dd r\\
&\quad=-i\eps^{|\eta|/2}\int_0^s\sum_{\ell+m+\eta n=k}e^{ir\Psi_m(\eps\ell)/\eps}A_m(r)\left[\widehat{e^{irH_0}Z_{\rm R}(r)}(\ell)\right]_\mu\dd r,
\end{aligned}
\end{equation}
where the exact phase function is
\begin{equation}\label{eq:lin:shifted-phase}
\Psi_m(\xi)=\nu(\xi+\eta+\eps m)^2-\mu\xi^2+\eta.
\end{equation}

\smallskip
In general, for a nonzero real number $\Psi$ and a smooth function $f \in C^\infty_c(\R)$, integration by parts helps us gain an extra $\eps$ as
\[
	\int_\R e^{ir\Psi/\eps} f(r) \dd r= \frac{\eps}{i\Psi} \int_\R \partial_r(e^{ir\Psi/\eps})  f(r) \dd r= - \frac{\eps}{i\Psi} \int_\R e^{ir\Psi/\eps} f'(r) \dd r.
\]
However, our phase function here may have zeros and the zeros depend on $m$.
To overcome this difficulty, instead of analyzing the zeros of $\Psi_m$, we only track the zeros of its principal part $\Delta = \Psi_0$.
This is because
\begin{equation*} 
\Psi_m(\xi) - \Delta(\xi) = \eps(2\nu m(\xi+\eta) + \nu\eps m^2).
\end{equation*}

In the remainder of this subsection, we first analyze the zeros of $\Delta$ for each term $\eps^{|\eta|/2}E_\eta M_A$ in $G_{\nu\mu}$.
Next, we split the frequency into the resonant part and the nonresonant part.
Finally, we take the normal form transform to reduce the system to the resonant part.

\subsubsection{Principal phases and their zeros}\label{subsec:lin:first-normal-subsection}\label{subsec:lin:one-node}

We collect the principal phases of the terms $\eps^{|\eta|/2}E_\eta M_A$ in each entry $G_{\nu\mu}(r)$. For $\xi=\eps\ell$, setting $m=0$ in \eqref{eq:lin:shifted-phase} gives
\begin{equation}\label{eq:lin:vertex-phase}
\begin{aligned}
\Delta(\xi)=\Psi_0(\xi)&=\nu(\xi+\eta)^2-\mu\xi^2+\eta\\
&=(\nu-\mu)\xi^2+2\nu\eta\xi+\nu\eta^2+\eta.
\end{aligned}
\end{equation}
In the formulas below, $a_{-1,1}$ and $a_{0,0}$ are evaluated at $(r,y+2r)$.

\begin{itemize}
\item \emph{The diagonal potential $H_d-H_0$.}
Here $\mu=\nu$ and $\eta=0$, so
\begin{equation*}
(H_d-H_0)_{\nu\nu}=M_{2\nu\sigma h^2},\quad\Delta(\xi)=\nu\xi^2-\nu\xi^2=0\quad\text{for all }\xi\in\R.
\end{equation*}
We therefore keep this potential in $H_d$.

\item \emph{The two terms of $\mathcal W_0$.}
By \eqref{eq: defi-W-0},
\begin{equation*}
(\mathcal W_0)_{+-}=M_{\sigma a_{-1,1}^2},\quad(\mathcal W_0)_{-+}=-M_{\sigma\overline{a_{-1,1}}^{\,2}}.
\end{equation*}
Here $\eta=0$ and $\mu=-\nu$. Thus
\begin{equation*}
\Delta(\xi)=2\nu\xi^2=
\begin{cases}
2\xi^2,&(\nu,\mu)=(+1,-1),\\
-2\xi^2,&(\nu,\mu)=(-1,+1),
\end{cases}
\quad\{\xi\in\R:\Delta(\xi)=0\}=\{0\}.
\end{equation*}

\item \emph{The six terms of $\sqrt\eps\,\mathcal W_1$.}
In \eqref{eq: defi-W-1}, each diagonal entry contains two terms with $\eta=\pm1$. For $\mu=\nu$, \eqref{eq:lin:vertex-phase} gives
\begin{equation*}
\Delta(\xi)=2\nu\eta\xi+\nu+\eta=\begin{cases}
2(\xi+\eta),&\eta=\nu,\\
-2\xi,&\eta=-\nu.
\end{cases}
\end{equation*}
In the two off-diagonal entries, $\mu=-\nu$ and $\eta=-\nu$, so
\begin{equation*}
\Delta(\xi)=2\nu\xi^2+2\nu\eta\xi+\nu+\eta=2\nu\xi(\xi+\eta).
\end{equation*}
Each row of Table~\ref{tab:lin:resonance-table} gives one term $\sqrt\eps\,E_\eta M_A$ in $G_{\nu\mu}$.
\end{itemize}

\begin{table}[H]
\centering
\small
\renewcommand{\arraystretch}{1.2}
\begin{tabular*}{0.9\linewidth}{@{\extracolsep{\fill}}ccccc@{}}
\toprule
$(\nu,\mu)$ & $\eta$ & $A$ & $\Delta(\xi)$ & $\{\xi\in\R:\Delta(\xi)=0\}$\\
\midrule
$(+1,+1)$ & $+1$ & $2\sigma a_{-1,1}\overline{a_{0,0}}$ & $2(\xi+1)$ & $\{-1\}$\\
$(+1,+1)$ & $-1$ & $2\sigma\overline{a_{-1,1}}a_{0,0}$ & $-2\xi$ & $\{0\}$\\
$(-1,-1)$ & $+1$ & $-2\sigma a_{-1,1}\overline{a_{0,0}}$ & $-2\xi$ & $\{0\}$\\
$(-1,-1)$ & $-1$ & $-2\sigma\overline{a_{-1,1}}a_{0,0}$ & $2(\xi-1)$ & $\{1\}$\\
\midrule
$(+1,-1)$ & $-1$ & $2\sigma a_{-1,1}a_{0,0}$ & $2\xi(\xi-1)$ & $\{0,1\}$\\
$(-1,+1)$ & $+1$ & $-2\sigma\overline{a_{-1,1}a_{0,0}}$ & $-2\xi(\xi+1)$ & $\{-1,0\}$\\
\bottomrule
\end{tabular*}
\caption{Coefficients, principal phases and zeros for the six terms of $\sqrt\eps\,\mathcal W_1$.}
\label{tab:lin:resonance-table}
\end{table}

\subsubsection{Normal form transform}\label{subsec:lin:second-normal-subsection}

To separate the resonant and nonresonant frequencies, we first choose $c\in(0,1/8)$ depending only on $d_0$ such that $8\pi c<d_0$, where $d_0>0$ is the distance defined in Proposition~\ref{thm:lin:reset}.

Fix an even function $\varphi_0\in C_c^\infty(\R;[0,1])$ with
\begin{equation*}
\varphi_0(\xi)=1\quad\text{for }|\xi|\le c,\quad\supp\varphi_0\subset[-2c,2c].
\end{equation*}
For each term $\eps^{|\eta|/2}E_\eta M_A$ in $\mathcal W_0+\sqrt\eps\,\mathcal W_1$, set
\begin{equation*}
\mathcal R=\{\xi \in \R:\Delta(\xi)=0\},\quad\varphi_\lambda(\xi)=\varphi_0(\xi-\lambda),\quad\varphi(\xi)=\sum_{\lambda\in\mathcal R}\varphi_\lambda(\xi).
\end{equation*}
Therefore the corresponding term in \eqref{eq:lin:coupling-integral} becomes
\begin{equation*}
	-i\eps^{|\eta|/2}\int_0^s\sum_{\ell+m+\eta n=k}\big( \varphi(\eps \ell) + (1 - \varphi(\eps \ell)) \big)e^{ir\Psi_m(\eps\ell)/\eps}A_m(r)\left[\widehat{e^{irH_0}Z_{\rm R}(r)}(\ell)\right]_\mu\dd r.
\end{equation*}
We call the first term the resonant term. By the Fourier expansion in \eqref{eq:lin:coupling-integral}, the resonant term corresponds to
\begin{equation*}
\eps^{|\eta|/2}E_\eta(r)M_{A(r)}\varphi(\eps D_y).
\end{equation*}
In particular, both terms of $\mathcal W_0$ have $\mathcal R=\{0\}$, so
\begin{equation*}
\mathcal W_0^{\mathrm{res}}=\mathcal W_0\varphi_0(\eps D_y).
\end{equation*}
For $\mathcal W_1$, Table~\ref{tab:lin:resonance-table} gives
\begin{equation}\label{eq: res-part-w-1}
\begin{aligned}
\mathcal W_1^{\mathrm{res}}&=2\sigma E_+\begin{pmatrix}
M_{a_{-1,1}\overline{a_{0,0}}}\varphi_{-1}(\eps D_y)&0\\
-M_{\overline{a_{-1,1}a_{0,0}}}(\varphi_{-1}+\varphi_0)(\eps D_y)&-M_{a_{-1,1}\overline{a_{0,0}}}\varphi_0(\eps D_y)
\end{pmatrix}\\[4pt]
&\quad+2\sigma E_-\begin{pmatrix}
M_{\overline{a_{-1,1}}a_{0,0}}\varphi_0(\eps D_y)&M_{a_{-1,1}a_{0,0}}(\varphi_0+\varphi_1)(\eps D_y)\\
0&-M_{\overline{a_{-1,1}}a_{0,0}}\varphi_1(\eps D_y)
\end{pmatrix}.
\end{aligned}
\end{equation}

\vspace{2mm}

We now use the normal form transform to deal with the nonresonant terms. Fix $\ell,m\in\Z$ with $\ell+m+\eta n=k$ and let
\begin{equation*}
r_\Delta(\xi)=\dfrac{1-\varphi(\xi)}{\Delta(\xi)},\quad g(r)=A_m(r)\left[\widehat{e^{irH_0}Z_{\rm R}(r)}(\ell)\right]_\mu.
\end{equation*}
Here we set $r_\Delta(\xi)=0$ for $\xi\in\mathcal R$, so that $r_\Delta$ is bounded and continuous on $\R$.
By \eqref{eq:duhamel-nu}, $r\mapsto e^{irH_0}Z_{\rm R}(r)$ belongs to $C^1([0,\pi];L^2(\T;\C^2))$ and
\begin{equation}\label{eq:lin:interaction-derivative}
\partial_r\left(e^{irH_0}Z_{\rm R}(r)\right)=-ie^{irH_0}G(r)Z_{\rm R}(r).
\end{equation}
Since $A_m\in C^1([0,\pi])$, we have $g\in C^1([0,\pi])$. 

With $\xi=\eps\ell$, integration by parts gives
\begin{equation*}
\begin{aligned}
&-i\eps^{|\eta|/2}(1-\varphi(\xi))\int_0^s e^{ir\Psi_m(\xi)/\eps}g(r)\dd r\\
&=-i\eps^{|\eta|/2}(1-\varphi(\xi)) \int_0^s e^{ir\Delta(\xi)/\eps}\left(e^{ir(\Psi_m(\xi)-\Delta(\xi))/\eps}g(r)\right)\dd r\\
&=-\eps^{1+|\eta|/2}r_\Delta(\xi)\int_0^s\left(\partial_r e^{ir\Delta(\xi)/\eps}\right)e^{ir(\Psi_m(\xi)-\Delta(\xi))/\eps}g(r)\dd r\\
&=-\eps^{1+|\eta|/2}r_\Delta(\xi)\left[e^{ir\Psi_m(\xi)/\eps}g(r)\right]_{r=0}^{r=s}\\
&\quad+\eps^{1+|\eta|/2}r_\Delta(\xi)\int_0^s e^{ir\Psi_m(\xi)/\eps}\left(g'(r)+i\frac{\Psi_m(\xi)-\Delta(\xi)}{\eps}g(r)\right)\dd r.
\end{aligned}
\end{equation*}
Summing the boundary terms over $\ell+m+\eta n=k$ gives
\begin{equation}\label{eq:lin:normal-boundary}
-\eps^{1+|\eta|/2}\left[\sum_{\ell+m+\eta n=k}e^{ir\Psi_m(\xi)/\eps}A_m(r)r_\Delta(\xi)\left[\widehat{e^{irH_0}Z_{\rm R}(r)}(\ell)\right]_\mu\right]_{r=0}^{r=s}.
\end{equation}
Applying the Fourier identity in \eqref{eq:lin:coupling-integral} and commuting $r_\Delta(\eps D_y)$ with $e^{-i\mu r\eps D_y^2}$, we can rewrite \eqref{eq:lin:normal-boundary} as
\begin{equation*}
\begin{aligned}
&-\eps^{1+|\eta|/2}\left[\left(e^{i\nu r\eps D_y^2}E_\eta(r)M_{A(r)}e^{-i\mu r\eps D_y^2}r_\Delta(\eps D_y)\left(e^{irH_0}Z_{\rm R}(r)\right)_\mu\right)^\wedge(k)\right]_{r=0}^{r=s}\\
&=\left[\left(e^{i\nu r\eps D_y^2}L(r)(Z_{\rm R}(r))_\mu\right)^\wedge(k)\right]_{r=0}^{r=s},
\end{aligned}
\end{equation*}
where
\begin{equation}\label{eq:lin:normal-correction}
L(r)=-\eps^{1+|\eta|/2}E_\eta(r)M_{A(r)}r_\Delta(\eps D_y).
\end{equation}

We sum the corrections \eqref{eq:lin:normal-correction} associated with each term $\eps^{|\eta|/2}E_\eta M_A$ in $\mathcal W_0+\sqrt\eps\,\mathcal W_1$.
For $\mathcal W_0$, set
\begin{equation*}
b(r,y)=\sigma a_{-1,1}(r,y+2r)^2,\quad r_0(\xi)=r_{2\xi^2}(\xi)=
\begin{cases}
\dfrac{1-\varphi_0(\xi)}{2\xi^2},&\xi\ne0,\\[4pt]
0,&\xi=0.
\end{cases}
\end{equation*}
Since $r_{-2\xi^2}=-r_0$, the entries $M_b$ and $-M_{\overline b}$ give
\begin{equation}\label{eq: defi-B-0}
\mathcal B_0=-\eps
\begin{pmatrix}
0&M_b r_0(\eps D_y)\\
M_{\overline b}r_0(\eps D_y)&0
\end{pmatrix}.
\end{equation}
For $\sqrt\eps\,\mathcal W_1$, substituting the six pairs $(A,\Delta)$ from Table~\ref{tab:lin:resonance-table} into \eqref{eq:lin:normal-correction} gives
\begin{equation}\label{eq: defi-B-1}
\begin{aligned}
\mathcal B_1&=-2\sigma\eps^{3/2}E_+\begin{pmatrix}
M_{a_{-1,1}\overline{a_{0,0}}}r_{2(\xi+1)}(\eps D_y)&0\\
-M_{\overline{a_{-1,1}a_{0,0}}}r_{-2\xi(\xi+1)}(\eps D_y)&-M_{a_{-1,1}\overline{a_{0,0}}}r_{-2\xi}(\eps D_y)
\end{pmatrix}\\[3pt]
&\quad-2\sigma\eps^{3/2}E_-\begin{pmatrix}
M_{\overline{a_{-1,1}}a_{0,0}}r_{-2\xi}(\eps D_y)&M_{a_{-1,1}a_{0,0}}r_{2\xi(\xi-1)}(\eps D_y)\\
0&-M_{\overline{a_{-1,1}}a_{0,0}}r_{2(\xi-1)}(\eps D_y)
\end{pmatrix}.
\end{aligned}
\end{equation}
Here, for example, $r_{2(\xi+1)}$ denotes $r_\Delta$ with $\Delta(\xi)=2(\xi+1)$.
Thus, with $\mathcal B=\mathcal B_0+\mathcal B_1$, the sum of all the boundary terms in \eqref{eq:duhamel-nu} is
\begin{equation*}
\left[e^{irH_0}\mathcal B(r)Z_{\rm R}(r)\right]_{r=0}^{r=s}.
\end{equation*}

\vspace{2mm}

In the remaining integral, we write
\begin{equation*}
\begin{aligned}
g'(r)+i\frac{\Psi_m(\xi)-\Delta(\xi)}{\eps}g(r)&=A_m(r)\left[\widehat{\partial_r(e^{irH_0}Z_{\rm R}(r))}(\ell)\right]_\mu\\
&\quad+\left(\partial_r A_m(r)+i\frac{\Psi_m(\xi)-\Delta(\xi)}{\eps}A_m(r)\right)\left[\widehat{e^{irH_0}Z_{\rm R}(r)}(\ell)\right]_\mu.
\end{aligned}
\end{equation*}

\noindent\emph{The derivative of $e^{irH_0}Z_{\rm R}(r)$.}
Applying the Fourier identity in \eqref{eq:lin:coupling-integral} and using \eqref{eq:lin:normal-correction} and \eqref{eq:lin:interaction-derivative}, we obtain
\begin{align*}
&\eps^{1+|\eta|/2}\int_0^s\sum_{\ell+m+\eta n=k}e^{ir\Psi_m(\xi)/\eps}A_m(r)r_\Delta(\xi)\left[\widehat{\partial_r(e^{irH_0}Z_{\rm R}(r))}(\ell)\right]_\mu\dd r\\
&=-\int_0^s\left(e^{i\nu r\eps D_y^2}L(r)e^{-i\mu r\eps D_y^2}\left[\partial_r(e^{irH_0}Z_{\rm R}(r))\right]_\mu\right)^\wedge(k)\dd r\\
&=i\int_0^s\left(e^{i\nu r\eps D_y^2}L(r)\left[G(r)Z_{\rm R}(r)\right]_\mu\right)^\wedge(k)\dd r.
\end{align*}
Summing over the terms in $\mathcal W_0+\sqrt\eps\,\mathcal W_1$, we obtain
\begin{equation*}
-\int_0^s e^{irH_0}\mathcal B(r)e^{-irH_0}\partial_r(e^{irH_0}Z_{\rm R}(r))\dd r=i\int_0^s e^{irH_0}\mathcal B(r)G(r)Z_{\rm R}(r)\dd r.
\end{equation*}

\noindent\emph{The derivatives of $A_m(r)$ and $e^{ir(\Psi_m(\xi)-\Delta(\xi))/\eps}$.}
Using $\widehat{\partial_y A(r)}(m)=imA_m(r)$ and $\widehat{\partial_y^2 A(r)}(m)=-m^2A_m(r)$, we find
\begin{equation*}
\begin{aligned}
\partial_r A_m(r)+i\frac{\Psi_m(\xi)-\Delta(\xi)}{\eps}A_m(r)&=\partial_r A_m(r)+2i\nu m(\xi+\eta)A_m(r)+i\nu\eps m^2 A_m(r)\\
&=\widehat{\partial_r A(r)}(m)+2\nu(\xi+\eta)\widehat{\partial_y A(r)}(m)\\
&\quad-i\nu\eps\widehat{\partial_y^2 A(r)}(m).
\end{aligned}
\end{equation*}
Here $(\xi+\eta)r_\Delta(\xi)$ acts on the input frequency $\ell$. More precisely, for $f\in L^2(\T)$,
\begin{equation*}
\left[(\eps D_y+\eta)r_\Delta(\eps D_y)f\right]^\wedge(\ell)=(\eps\ell+\eta)r_\Delta(\eps\ell)\widehat f(\ell).
\end{equation*}
Applying the Fourier identity in \eqref{eq:lin:coupling-integral} to each of the three terms gives
\begin{align*}
&\eps^{1+|\eta|/2}\int_0^s\sum_{\ell+m+\eta n=k}e^{ir\Psi_m(\xi)/\eps}r_\Delta(\xi)\left(\partial_r A_m(r)+i\frac{\Psi_m(\xi)-\Delta(\xi)}{\eps}A_m(r)\right)\left[\widehat{e^{irH_0}Z_{\rm R}(r)}(\ell)\right]_\mu\dd r\\
&=-i\int_0^s\left(e^{i\nu r\eps D_y^2}\mathcal E_{\nu\mu}^{(\eta)}(r)(Z_{\rm R}(r))_\mu\right)^\wedge(k)\dd r,
\end{align*}
where
\begin{equation}\label{eq:lin:normal-error}
\mathcal E_{\nu\mu}^{(\eta)}=\eps^{1+|\eta|/2}E_\eta\left(iM_{\partial_r A}+2i\nu M_{\partial_y A}(\eps D_y+\eta)+\nu\eps M_{\partial_y^2 A}\right)r_\Delta(\eps D_y).
\end{equation}
Accordingly, set
\begin{equation*}
\begin{aligned}
\mathcal E_0&=
\begin{pmatrix}
0&\mathcal E_{+-}^{(0)}\\
\mathcal E_{-+}^{(0)}&0
\end{pmatrix},\quad
\mathcal E_1=
\begin{pmatrix}
\mathcal E_{++}^{(+1)}+\mathcal E_{++}^{(-1)}&\mathcal E_{+-}^{(-1)}\\
\mathcal E_{-+}^{(+1)}&\mathcal E_{--}^{(+1)}+\mathcal E_{--}^{(-1)}
\end{pmatrix}, \quad
\mathcal E=\mathcal E_0+\mathcal E_1.
\end{aligned}
\end{equation*}

\vspace{2mm}
The formulas for $\Delta$ in Section~\ref{subsec:lin:first-normal-subsection} give $|\Delta(\xi)|\ge 2c^2$ whenever $1-\varphi(\xi)\ne0$ and $|\Delta(\xi)|\ge|\xi|$ for $|\xi|\ge2$.
Hence
\begin{equation}\label{eq:lin:principal-multipliers}
\begin{gathered}
\sup_{\xi\in\R}(1+|\xi+\eta|)|r_\Delta(\xi)|\le C_c,\\
|(\Psi_m(\xi)-\Delta(\xi))r_\Delta(\xi)|\le 2\eps|m|\,|(\xi+\eta)r_\Delta(\xi)|+\eps^2m^2|r_\Delta(\xi)|\le C_c\eps\big(|m|+\eps m^2\big).
\end{gathered}
\end{equation}
Together with \eqref{eq:lin:interaction-derivative} and the regularity of $A$ established in Section~\ref{subsec:lin:doubled-subsection}, these bounds justify interchanging summation and time integration in $L^2(\T)$ throughout the preceding calculation.

We now define
\begin{equation*}
\begin{aligned}
G^{\mathrm{res}} = H_d-H_0+\mathcal W_0^{\mathrm{res}}+\sqrt\eps\,\mathcal W_1^{\mathrm{res}},\quad G_{\rm nr}= G-G^{\mathrm{res}}.
\end{aligned}
\end{equation*}
The preceding integration by parts gives
\begin{equation*}
\begin{aligned}
-i\int_0^s e^{irH_0}G_{\rm nr}(r)Z_{\rm R}(r)\dd r=\left[e^{irH_0}\mathcal B(r)Z_{\rm R}(r)\right]_{r=0}^{r=s}-i\int_0^s e^{irH_0}(\mathcal E-\mathcal BG)(r)Z_{\rm R}(r)\dd r.
\end{aligned}
\end{equation*}
Substituting this identity into \eqref{eq:duhamel-nu} and moving the boundary term to the left, we obtain
\begin{equation}\label{eq:lin:transformed-integral}
\begin{aligned}
&\left[e^{irH_0}(I-\mathcal B(r))Z_{\rm R}(r)\right]_{r=0}^{r=s}\\
&=-i\int_0^s e^{irH_0}G^{\mathrm{res}}(r)Z_{\rm R}(r)\dd r-i\int_0^s e^{irH_0}(\mathcal E-\mathcal BG)(r)Z_{\rm R}(r)\dd r\\
&=-i\int_0^s e^{irH_0} G^{\mathrm{res}}(r)T(r) Z_{\rm R}(r)\dd r-i\int_0^s e^{irH_0} J(r) Z_{\rm R}(r)\dd r,
\end{aligned}
\end{equation}
where
\begin{equation*}
T=I-\mathcal B,\quad J=\mathcal E+G^{\mathrm{res}}\mathcal B-\mathcal BG.
\end{equation*}

\subsubsection{Reduction to the resonant system}\label{subsec:lin:transformed-equation}
We compare $Z_{\rm R}$ with the solution of the resonant system with the same initial datum. All operator norms below are taken on $L^2(\T;\C^2)$ for matrices and on $L^2(\T)$ for their entries.

\begin{lemma}\label{lem:lin:resonant-reduction}
Let $Z_{\rm R}$ solve \eqref{eq: reduced system} with $Z_{\rm R}(0)\in L^2(\T;\C^2)$, and let $Z^{\mathrm{res}}$ solve
\begin{equation}\label{eq:lin:resonant-system}
\left\{\begin{aligned}
i\partial_s Z^{\mathrm{res}}&=(H_0+G^{\mathrm{res}})Z^{\mathrm{res}}=\left(H_d+\mathcal W_0^{\mathrm{res}}+\sqrt\eps\,\mathcal W_1^{\mathrm{res}}\right)Z^{\mathrm{res}},\\
Z^{\mathrm{res}}(0)&=Z_{\rm R}(0).
\end{aligned}\right.
\end{equation}
Then
\begin{equation}\label{eq:lin:resonant-solution}
\sup_{0\le s\le\pi}\|Z_{\rm R}(s)-Z^{\mathrm{res}}(s)\|_{L^2}\le C_*\eps\|Z_{\rm R}(0)\|_{L^2}.
\end{equation}
In particular, if $U^{\mathrm{res}}(s,r)$ denotes the propagator of \eqref{eq:lin:resonant-system}, then
\begin{equation}\label{eq:lin:second-normal-generator}
\sup_{0\le s\le\pi}\|U_Z(s,0)-U^{\mathrm{res}}(s,0)\|_{L^2\to L^2}\le C_*\eps,
\end{equation}
where $U_Z$ is the propagator of \eqref{eq:lin:doubled-equation} and $C_*$ is independent of $\eps=1/n$ and $\sigma\in\{-1,1\}$.
\end{lemma}

\begin{proof}
We first estimate $\mathcal B$ and $J$ in \eqref{eq:lin:transformed-integral}. For the coefficients $A$ in \eqref{eq: defi-W-0} and Table~\ref{tab:lin:resonance-table}, differentiation at fixed $y$ gives
\begin{equation*}
\begin{aligned}
\partial_r\big(a_{-1,1}(r,y+2r)^2\big)&=2a_{-1,1}D_1a_{-1,1},\\
\partial_r\big(a_{-1,1}(r,y+2r)a_{0,0}(r,y+2r)\big)&=(D_1a_{-1,1})a_{0,0}+a_{-1,1}D_1a_{0,0},
\end{aligned}
\end{equation*}
where $D_1=\partial_s+2\partial_x$ and the right-hand sides are evaluated at $(r,y+2r)$. Since $D_1\overline{a_{j,k}}=\overline{D_1a_{j,k}}$, the bounds in Section~\ref{subsec:lin:doubled-subsection} yield
\begin{equation*}
\sup_{0\le r\le\pi}\left(\|A(r)\|_{L^\infty}+\|\partial_r A(r)\|_{L^\infty}+\|\partial_y A(r)\|_{L^\infty}+\|\partial_y^2 A(r)\|_{L^\infty}\right)\le C_*.
\end{equation*}
Since $|E_\eta|=1$, $0\le\varphi\le1$ and $\|H_d-H_0\|_{L^2\to L^2}=2\|h\|_{L^\infty}^2$, we obtain
\begin{equation*}
\begin{aligned}
\|\eps^{|\eta|/2}E_\eta M_A\varphi(\eps D_y)\|_{L^2\to L^2}&\le\eps^{|\eta|/2}\|A\|_{L^\infty}\|\varphi\|_{L^\infty}\le C_*,\\
\sup_{0\le r\le\pi}\left(\|G(r)\|_{L^2\to L^2}+\|G^{\mathrm{res}}(r)\|_{L^2\to L^2}\right)&\le C_*.
\end{aligned}
\end{equation*}

For each $\eta\in\{0,+1,-1\}$, it follows from \eqref{eq:lin:normal-correction}, \eqref{eq:lin:normal-error} and \eqref{eq:lin:principal-multipliers} that
\begin{align*}
\|L(r)\|_{L^2\to L^2}&\le\eps^{1+|\eta|/2}\|A(r)\|_{L^\infty}\|r_\Delta\|_{L^\infty}\le C_*\eps^{1+|\eta|/2},\\
\|\mathcal E_{\nu\mu}^{(\eta)}(r)\|_{L^2\to L^2}&\le\eps^{1+|\eta|/2}\Big(2\|\partial_y A(r)\|_{L^\infty}\|(\xi+\eta)r_\Delta(\xi)\|_{L^\infty_\xi}\\
&\qquad+\big(\|\partial_r A(r)\|_{L^\infty}+\eps\|\partial_y^2 A(r)\|_{L^\infty}\big)\|r_\Delta\|_{L^\infty}\Big)\\
&\le C_*\eps^{1+|\eta|/2}.
\end{align*}
Summing first over the two terms with $\eta=0$ and then over the six terms with $|\eta|=1$, we obtain
\begin{equation*}
\begin{aligned}
\sup_{0\le r\le\pi}\left(\|\mathcal B_0(r)\|_{L^2\to L^2}+\|\mathcal E_0(r)\|_{L^2\to L^2}\right)&\le C_*\eps,\\
\sup_{0\le r\le\pi}\left(\|\mathcal B_1(r)\|_{L^2\to L^2}+\|\mathcal E_1(r)\|_{L^2\to L^2}\right)&\le C_*\eps^{3/2}.
\end{aligned}
\end{equation*}
In particular, for $0\le r\le\pi$,
\begin{equation*}
\begin{aligned}
\|J(r)\|_{L^2\to L^2}&\le\|\mathcal E(r)\|_{L^2\to L^2}+\left(\|G^{\mathrm{res}}(r)\|_{L^2\to L^2}+\|G(r)\|_{L^2\to L^2}\right)\|\mathcal B(r)\|_{L^2\to L^2}\\
&\le C_*(\eps+\eps^{3/2})\le C_*\eps.
\end{aligned}
\end{equation*}

\vspace{2mm}

We now compare $TZ_{\rm R}$ with $Z^{\mathrm{res}}$. 
By \eqref{eq:lin:resonant-system},
\begin{equation*}
e^{isH_0}Z^{\mathrm{res}}(s)-Z_{\rm R}(0)=-i\int_0^s e^{irH_0}G^{\mathrm{res}}(r)Z^{\mathrm{res}}(r)\dd r.
\end{equation*}
Comparing this identity with \eqref{eq:lin:transformed-integral}, we have
\begin{equation*}
\begin{aligned}
e^{isH_0}\big(T(s)Z_{\rm R}(s)-Z^{\mathrm{res}}(s)\big)&=-\mathcal B(0)Z_{\rm R}(0)\\
&\quad-i\int_0^s e^{irH_0}G^{\mathrm{res}}(r)\big(T(r)Z_{\rm R}(r)-Z^{\mathrm{res}}(r)\big)\dd r\\
&\quad-i\int_0^s e^{irH_0}J(r)Z_{\rm R}(r)\dd r.
\end{aligned}
\end{equation*}
By the proof of Lemma~\ref{lem: reduced-system},
\begin{equation*}
\sup_{0\le r\le\pi}\|Z_{\rm R}(r)\|_{L^2}\le\sup_{0\le r\le\pi}\|U_{Z_{\rm R}}(r,0)\|_{L^2\to L^2}\|Z_{\rm R}(0)\|_{L^2}\le C_*\|Z_{\rm R}(0)\|_{L^2}.
\end{equation*}
Using the unitarity of $e^{isH_0}$ and the bounds above, we obtain
\begin{align*}
&\|T(s)Z_{\rm R}(s)-Z^{\mathrm{res}}(s)\|_{L^2}\\
&\le\|\mathcal B(0)\|_{L^2\to L^2}\|Z_{\rm R}(0)\|_{L^2}+\int_0^s\|J(r)\|_{L^2\to L^2}\|Z_{\rm R}(r)\|_{L^2}\dd r\\
&\quad+\int_0^s\|G^{\mathrm{res}}(r)\|_{L^2\to L^2}\|T(r)Z_{\rm R}(r)-Z^{\mathrm{res}}(r)\|_{L^2}\dd r\\
&\le C_*\eps\|Z_{\rm R}(0)\|_{L^2}+C_*\int_0^s\|T(r)Z_{\rm R}(r)-Z^{\mathrm{res}}(r)\|_{L^2}\dd r.
\end{align*}
Gronwall's inequality yields
\begin{equation*}
\sup_{0\le s\le\pi}\|T(s)Z_{\rm R}(s)-Z^{\mathrm{res}}(s)\|_{L^2}\le C_*\eps\|Z_{\rm R}(0)\|_{L^2}.
\end{equation*}
Recalling $T=I-\mathcal B$, we conclude that
\begin{equation*}
\begin{aligned}
\|Z_{\rm R}(s)-Z^{\mathrm{res}}(s)\|_{L^2}&\le\|T(s)Z_{\rm R}(s)-Z^{\mathrm{res}}(s)\|_{L^2}+\|\mathcal B(s)\|_{L^2\to L^2}\|Z_{\rm R}(s)\|_{L^2}\\
&\le C_*\eps\|Z_{\rm R}(0)\|_{L^2}.
\end{aligned}
\end{equation*}
This proves \eqref{eq:lin:resonant-solution}.

\vspace{2mm}

Since $Z_{\rm R}(0)$ is arbitrary and
\begin{equation*}
Z_{\rm R}(s)-Z^{\mathrm{res}}(s)=\big(U_{Z_{\rm R}}(s,0)-U^{\mathrm{res}}(s,0)\big)Z_{\rm R}(0),
\end{equation*}
taking the supremum over $\|Z_{\rm R}(0)\|_{L^2}=1$ gives
\begin{equation*}
\sup_{0\le s\le\pi}\|U_{Z_{\rm R}}(s,0)-U^{\mathrm{res}}(s,0)\|_{L^2\to L^2}\le C_*\eps.
\end{equation*}
Finally, Lemma~\ref{lem: reduced-system} gives
\begin{equation*}
\begin{aligned}
\|U_Z(s,0)-U^{\mathrm{res}}(s,0)\|_{L^2\to L^2}&\le\|U_Z(s,0)-U_{Z_{\rm R}}(s,0)\|_{L^2\to L^2}\\
&\quad+\|U_{Z_{\rm R}}(s,0)-U^{\mathrm{res}}(s,0)\|_{L^2\to L^2}\\
&\le C_*\eps s+C_*\eps\le C_*\eps,
\end{aligned}
\end{equation*}
which proves \eqref{eq:lin:second-normal-generator}.
\end{proof}

For $\chi_1 Z(0)=Z(0)$, \eqref{eq:lin:second-normal-generator} implies
\begin{equation*}
\begin{aligned}
\|\chi_0 Z(\pi)\|_{L^2}&\le\|\chi_0 U^{\mathrm{res}}(\pi,0)\chi_1 Z(0)\|_{L^2}+C_*\eps\|Z(0)\|_{L^2}\\
&\le\left(1+C_*\eps+\|\chi_0(U^{\mathrm{res}}(\pi,0)-U_d(\pi,0))\chi_1\|_{L^2\to L^2}\right)\|Z(0)\|_{L^2},
\end{aligned}
\end{equation*}
where we used $\|\chi_0U_d(\pi,0)\chi_1\|_{L^2\to L^2}\le1$. Thus it remains to analyze \eqref{eq:lin:normal-propagator-comparison}.

\subsection{Estimates near resonance}\label{subsec:lin:near-resonance}
The goal of this subsection is to analyze the resonant propagator $U^{\rm res}$ defined in Lemma~\ref{lem:lin:resonant-reduction}.
Recall $U_d(s,r) = e^{-i(s-r)H_d}$ is the unitary propagator.
The following lemma shows that, under spatial cutoffs $\chi_0$ and $\chi_1$, the difference between $U^{\rm res}$ and $U_d$ is $O(\eps)$.

\begin{lemma}\label{lem:lin:localized-duhamel}
Let $U^{\mathrm{res}},U_d$ be the propagators of $H_d+\mathcal W_0^{\mathrm{res}}+\sqrt\eps\,\mathcal W_1^{\mathrm{res}}$ and $H_d$, respectively. Then
\begin{equation}\label{eq:lin:normal-propagator-comparison}
\|\chi_0(U^{\mathrm{res}}(\pi,0)-U_d(\pi,0))\chi_1\|_{L^2\to L^2}\le C_*\eps
\end{equation}
uniformly in $\eps=1/n$ and $\sigma\in\{-1,1\}$. The norm is the operator norm on $L^2(\T;\C^2)$.
\end{lemma}

\begin{proof}[Proof of Proposition~\ref{thm:lin:reset} assuming Lemma~\ref{lem:lin:localized-duhamel}]
Since $\chi_1v_{\textrm{err}}=v_{\textrm{err}}$, we have $\chi_1 Z(0)=Z(0)$.
Inserting \eqref{eq:lin:normal-propagator-comparison} into the bound for $\|\chi_0 Z(\pi)\|_{L^2}$ at the end of Section~\ref{subsec:lin:transformed-equation} and using \eqref{eq:lin:carrier-frame} at $s=0,\pi$, we obtain
\begin{equation*}
\begin{aligned}
\|\chi_0w_{\rm lin}(\pi)\|_{L^2}&=\|\chi_0z_{\rm lin}(\pi)\|_{L^2}=2^{-1/2}\|\chi_0 Z(\pi)\|_{L^2}\\
&\le 2^{-1/2}(1+C_*\eps)\|Z(0)\|_{L^2}=(1+C_*\eps)\|v_{\textrm{err}}\|_{L^2}.
\end{aligned}
\end{equation*}
\end{proof}

\needspace{4\baselineskip}
We divide the proof of Lemma~\ref{lem:lin:localized-duhamel} into three parts.
\begin{itemize}
\item In Section~\ref{subsec:lin:scalar-subsection}, we reduce the analysis to the frequency near $0$.
\item In Section~\ref{subsec:lin:egorov-subsection}, we establish a propagation lemma near the zero frequency.
\item We complete the proof of Lemma~\ref{lem:lin:localized-duhamel} in Section~\ref{subsec:lin:duhamel-subsection}.
\end{itemize}

\subsubsection{From the resonant terms to zero frequency localization: two useful observations}\label{subsec:lin:scalar-subsection}
In this part, our analysis is based on two observations of the coupling structure of $\mathcal W_0^{\mathrm{res}}$ and $\mathcal W_1^{\mathrm{res}}$.
\begin{enumerate}
\item Each nonzero entry of $\mathcal W_0^{\mathrm{res}}$ has the form $M_A\varphi_0(\eps D_y)$, which has already been localized near zero frequency.
\item For a term $E_\eta M_A$ of $\mathcal W_1$, each root of its principal phase belongs to $\{0,-\eta\}$. Accordingly, we write
\begin{equation*}
\mathcal W_1^{\mathrm{res}}=\mathcal W_{1,0}^{\mathrm{res}}+\mathcal W_{1,\mathrm{sh}}^{\mathrm{res}},
\end{equation*}
where the two parts correspond to the roots $\xi=0$ and $\xi=-\eta$ in Table~\ref{tab:lin:resonance-table}. We have the following formulas:

\smallskip
\noindent\emph{--~Frequencies near zero.}
Collecting the terms with cutoff $\varphi_0(\eps D_y)$ gives
\begin{equation}\label{eq:lin:res-input}
\mathcal W_{1,0}^{\mathrm{res}}=2\sigma\diag(E_-,E_+)\begin{pmatrix}M_{\overline{a_{-1,1}}a_{0,0}}&M_{a_{-1,1}a_{0,0}}\\-M_{\overline{a_{-1,1}a_{0,0}}}&-M_{a_{-1,1}\overline{a_{0,0}}}\end{pmatrix}\varphi_0(\eps D_y).
\end{equation}

\smallskip
\noindent\emph{--~Frequencies near zero after the shift by $E_{\pm}$.}
The remaining terms have cutoff $\varphi_{-1}(\eps D_y)$ for $E_+$ and $\varphi_1(\eps D_y)$ for $E_-$. Collecting these terms gives
\begin{equation*}
\begin{aligned}
\mathcal W_{1,\mathrm{sh}}^{\mathrm{res}}&:=2\sigma E_+\begin{pmatrix}M_{a_{-1,1}\overline{a_{0,0}}}&0\\-M_{\overline{a_{-1,1}a_{0,0}}}&0\end{pmatrix}\varphi_{-1}(\eps D_y)\\
&\quad+2\sigma E_-\begin{pmatrix}0&M_{a_{-1,1}a_{0,0}}\\0&-M_{\overline{a_{-1,1}}a_{0,0}}\end{pmatrix}\varphi_1(\eps D_y).
\end{aligned}
\end{equation*}
Notice that
\begin{equation*}
E_\eta e^{i\ell y}=e^{i\eta s/\eps}e^{i(\ell+\eta n)y},\quad\eps(\ell+\eta n)=\eps\ell+\eta,\text{ where }\eps=1/n.
\end{equation*}
Thus $E_+$ shifts frequencies near $-1$ to frequencies near zero, and $E_-$ does the same for frequencies near $1$. We have the following identities:
\begin{equation*}
E_+\varphi_{-1}(\eps D_y)=\varphi_0(\eps D_y)E_+,\quad E_-\varphi_1(\eps D_y)=\varphi_0(\eps D_y)E_-.
\end{equation*}
As $E_\eta$ commutes with multiplication by each coefficient, for example, we have
\begin{equation*}
E_+M_{a_{-1,1}\overline{a_{0,0}}}\varphi_{-1}(\eps D_y)=M_{a_{-1,1}\overline{a_{0,0}}}\varphi_0(\eps D_y)E_+.
\end{equation*}
The same argument applies to the other three terms.
As a consequence, we obtain
\begin{equation}\label{eq:lin:res-output}
\mathcal W_{1,\mathrm{sh}}^{\mathrm{res}}=2\sigma\begin{pmatrix}M_{a_{-1,1}\overline{a_{0,0}}}&M_{a_{-1,1}a_{0,0}}\\-M_{\overline{a_{-1,1}a_{0,0}}}&-M_{\overline{a_{-1,1}}a_{0,0}}\end{pmatrix}\varphi_0(\eps D_y)\diag(E_+,E_-).
\end{equation}
Here the zero-frequency cutoff acts immediately after the shift.
\end{enumerate}
Therefore, we concentrate only on the near-zero-frequency case.

\subsubsection{Propagation of modes near zero frequency}\label{subsec:lin:egorov-subsection}
Write $U_d=\diag(U_+,U_-)$, where $U_\nu(s,r)$ is generated by $\nu(\eps D_y^2+2\sigma M_{h^2})$. Each $U_\nu(s,r)$ is unitary on $L^2(\T)$.

The next two lemmas are stated for a general spatial cutoff. We shall apply them to the two cutoffs in \eqref{eq:lin:normal-propagator-comparison}.

\begin{lemma}\label{lem:lin:cutoff-egorov}
Let $\chi\in C^\infty(\T;\R)$, $\nu\in\{-1,1\}$, and $r,s\in[0,\pi]$. For the free evolution,
\begin{equation}\label{eq:lin:free-egorov}
e^{i\nu(s-r)\eps D_y^2}M_{\chi}e^{-i\nu(s-r)\eps D_y^2}=\Op^w_\eps\left(\chi(y+2\nu(s-r)\xi)\right).
\end{equation}
For the evolution with potential,
\begin{equation}\label{eq:lin:potential-egorov}
\left\|U_\nu(s,r)^*M_{\chi}U_\nu(s,r)-\Op^w_\eps\left(\chi(y+2\nu(s-r)\xi)\right)\right\|_{L^2\to L^2}\le C_*\eps|s-r|^2,
\end{equation}
where $C_*$ depends only on $\|\chi\|_{C^3(\T)}$ and $\|h^2\|_{C^3(\T)}$.
\end{lemma}

\begin{proof}
In the Fourier basis, the $(k,\ell)$ entry on either side of \eqref{eq:lin:free-egorov} is
\begin{equation*}
\widehat{\chi}(k-\ell)e^{i\nu(s-r)\eps(k^2-\ell^2)}=\widehat{\chi}(k-\ell)e^{2i\nu(s-r)(k-\ell)\frac{\eps(k+\ell)}{2}}.
\end{equation*}
For the evolution with potential, let
\begin{equation*}
B(\rho)=e^{i\nu(s-\rho)\eps D_y^2}M_{\chi}e^{-i\nu(s-\rho)\eps D_y^2}.
\end{equation*}
Since $\partial_\rho B=-i[\nu\eps D_y^2,B]$ on $H^2(\T)$,
\begin{equation*}
\partial_\rho\left(U_\nu(\rho,r)^*B(\rho)U_\nu(\rho,r)\right)=2i\sigma\nu U_\nu(\rho,r)^*[M_{h^2},B(\rho)]U_\nu(\rho,r).
\end{equation*}
The $m$th Fourier coefficient of the symbol of $B(\rho)$ is $\widehat{\chi}(m)e^{2i\nu(s-\rho)m\xi}$. By \eqref{eq:lin:multiplier-commutator},
\begin{align*}
\|[M_{h^2},B(\rho)]\|_{L^2\to L^2}&\le2\eps|s-\rho|\left(\sum_j|j|\,|\widehat{h^2}(j)|\right)\left(\sum_m|m|\,|\widehat{\chi}(m)|\right)\\
&\le C_*\eps|s-\rho|.
\end{align*}
Using $B(s)=M_{\chi}$ and the unitarity of $U_\nu$, we obtain
\begin{equation*}
\|U_\nu(s,r)^*M_{\chi}U_\nu(s,r)-B(r)\|_{L^2\to L^2}\le C_*\eps\int_{\min(r,s)}^{\max(r,s)}|s-\rho|\dd\rho=\tfrac12 C_*\eps|s-r|^2.
\end{equation*}
By density, the estimate holds on $L^2(\T)$ in either time direction.
\end{proof}

\begin{lemma}\label{lem:lin:low-velocity}
Let $\chi\in C^\infty(\T;\R)$ satisfy $\dist(\supp\chi,\omega_0)\ge d_0/2$. Let $A\in C^6(\T;\C)$ be supported in $\omega_0$, and let $\varphi_0\in C_c^\infty(\R)$ be supported in $[-2c,2c]$, with $8\pi c<d_0$. Then there exists a constant $C_*>0$, depending only on $\chi$, $h$, $\varphi_0$, and an upper bound for $\|A\|_{C^6(\T)}$, such that, for all $r,s\in[0,\pi]$, $\nu,\sigma\in\{-1,1\}$, and $\eps=1/n$ with $n\in\N$,
\begin{align}
\|M_\chi U_\nu(s,r)M_A\varphi_0(\eps D_y)\|_{L^2\to L^2}&\le C_*\eps,\label{eq:lin:outgoing-low}\\
\|M_A\varphi_0(\eps D_y)U_\nu(s,r)M_\chi\|_{L^2\to L^2}&\le C_*\eps.\label{eq:lin:incoming-low}
\end{align}
\end{lemma}

\begin{proof}
To prove \eqref{eq:lin:outgoing-low}, since $U_\nu(s,r)$ is unitary, we have
\begin{equation*}
\|M_\chi U_\nu(s,r)M_A\varphi_0(\eps D_y)\|_{L^2\to L^2}=\|U_\nu(s,r)^*M_\chi U_\nu(s,r)M_A\varphi_0(\eps D_y)\|_{L^2\to L^2}.
\end{equation*}
By \eqref{eq:lin:potential-egorov} and the composition formula in \eqref{eq:lin:composition-formula}, we know that
\begin{equation*}
U_\nu(s,r)^*M_{\chi}U_\nu(s,r)M_A\varphi_0(\eps D_y)=\Op^w_\eps\left(\chi(y+2\nu(s-r)\xi)A(y)\varphi_0(\xi)\right)+O_{L^2\to L^2}(\eps).
\end{equation*}
Indeed, in \eqref{eq:lin:composition-seminorm}, the conditions are satisfied by the bounds below
\begin{equation*}
\sum_j(1+|j|)|\widehat A(j)|\le C_*\|A\|_{C^6(\T)},\quad\left|\partial_\xi\left(\widehat{\chi}(m)e^{2i\nu(s-r)m\xi}\right)\right|\le2\pi|m|\,|\widehat{\chi}(m)|.
\end{equation*}
On $\supp A\times\supp\varphi_0$ one has $y\in \omega_0$ and $|\xi|\le2c$. Thus
\begin{equation*}
\dist\left(y+2\nu(s-r)\xi,\omega_0\right)\le2|s-r|\,|\xi|\le4\pi c<d_0/2.
\end{equation*}
It follows that $\chi(y+2\nu(s-r)\xi)A(y)\varphi_0(\xi)=0$ for every $(y,\xi)$, which proves \eqref{eq:lin:outgoing-low}.

For \eqref{eq:lin:incoming-low}, the proof is very similar.
\begin{equation*}
\|M_A\varphi_0(\eps D_y)U_\nu(s,r)M_\chi\|_{L^2\to L^2}=\|M_A\varphi_0(\eps D_y)U_\nu(s,r)M_\chi U_\nu(r,s)\|_{L^2\to L^2}.
\end{equation*}
Applying \eqref{eq:lin:potential-egorov} with $r$ and $s$ exchanged and using \eqref{eq:lin:composition-formula}, we obtain
\begin{equation*}
M_A\varphi_0(\eps D_y)U_\nu(s,r)M_\chi U_\nu(r,s)=\Op^w_\eps\left(A(y)\varphi_0(\xi)\chi(y-2\nu(s-r)\xi)\right)+O_{L^2\to L^2}(\eps),
\end{equation*}
which gives a proof of \eqref{eq:lin:incoming-low}.
\end{proof}

In fact, one can change the order of $M_A$ and $\varphi_0(\eps D_y)$.
\begin{corollary}\label{cor:lin:low-velocity-reordered}
Under the assumptions of Lemma~\ref{lem:lin:low-velocity}, there exists a constant $C_*>0$ with the same dependence such that
\begin{align*}
\|M_\chi U_\nu(s,r)\varphi_0(\eps D_y)M_A\|_{L^2\to L^2}&\le C_*\eps,\\
\|\varphi_0(\eps D_y)M_AU_\nu(s,r)M_\chi\|_{L^2\to L^2}&\le C_*\eps.
\end{align*}
\end{corollary}

\begin{proof}
By \eqref{eq:lin:multiplier-commutator}, we have the commutator estimate
\begin{equation*}
\|[M_A,\varphi_0(\eps D_y)]\|_{L^2\to L^2}\le\eps\|\varphi_0'\|_{L^\infty}\sum_{j\in\Z}|j|\,|\widehat A(j)|\le C_*\eps,
\end{equation*}
which, together with Lemma~\ref{lem:lin:low-velocity}, implies the desired estimates.
\end{proof}

\subsubsection{Proof of Lemma~\ref{lem:lin:localized-duhamel}}\label{subsec:lin:duhamel-subsection}
We split the proof into two cases:

\smallskip
\noindent\emph{The coupling through $\mathcal W_0^{\mathrm{res}}$.}
Let $U_0$ be the propagator of $H_d+\mathcal W_0^{\mathrm{res}}$. By Duhamel's formula, we have
\begin{align*}
U_0(s,r)&=U_d(s,r)-i\int_r^s U_d(s,s_1)\mathcal W_0^{\mathrm{res}}(s_1)U_0(s_1,r)\dd s_1,\\
U^{\mathrm{res}}(s,r)&=U_d(s,r)-i\int_r^s U_d(s,s_1)\left(\mathcal W_0^{\mathrm{res}}(s_1)+\sqrt\eps\,\mathcal W_1^{\mathrm{res}}(s_1)\right)U^{\mathrm{res}}(s_1,r)\dd s_1.
\end{align*}
By Proposition~\ref{prop:pkt:cycle}(3), we have the uniform bounds on the two coupling matrices. Then, there exists a constant $C>0$, independent of $\eps$ and $\sigma$ (this constant may change from line to line), such that
\begin{equation*}
\sup_{0\le s_1\le\pi}\left(\|\mathcal W_0^{\mathrm{res}}(s_1)\|+\|\mathcal W_1^{\mathrm{res}}(s_1)\|\right)\le C.
\end{equation*}
Duhamel's formula and Gr\"onwall's inequality give
\begin{equation*}
\sup_{0\le r\le s\le\pi}\left(\|U_0(s,r)\|+\|U^{\mathrm{res}}(s,r)\|\right)\le C.
\end{equation*}
The coefficients $A(s_1,\cdot)$ in both matrices are supported in $\omega_0$ and uniformly bounded in $C_y^6(\T)$.
For the entries $M_A\varphi_0(\eps D_y)$ of $\mathcal W_0^{\mathrm{res}}$, apply \eqref{eq:lin:outgoing-low} with $\chi_0$ and \eqref{eq:lin:incoming-low} with $\chi_1$. For $0\le r\le s_1\le s\le\pi$, this gives
\begin{equation*}
\|\chi_0U_d(s,s_1)\mathcal W_0^{\mathrm{res}}(s_1)\|+\|\mathcal W_0^{\mathrm{res}}(s_1)U_d(s_1,r)\chi_1\|\le C_*\eps.
\end{equation*}
In each of the following Duhamel formulas, $U_d$ is placed next to the spatial cutoff.
\begin{align}
\chi_0(U_0-U_d)(s,r)&=-i\int_r^s\chi_0U_d(s,s_1)\mathcal W_0^{\mathrm{res}}(s_1)U_0(s_1,r)\dd s_1,\label{eq:lin:duhamel-left}\\
(U_0-U_d)(s,r)\chi_1&=-i\int_r^s U_0(s,s_1)\mathcal W_0^{\mathrm{res}}(s_1)U_d(s_1,r)\chi_1\dd s_1.\label{eq:lin:duhamel-right}
\end{align}
It follows that
\begin{equation*}
\|\chi_0(U_0-U_d)(s,r)\|+\|(U_0-U_d)(s,r)\chi_1\|\le C_*\eps(s-r).
\end{equation*}

\smallskip
\noindent\emph{The coupling through $\sqrt\eps\,\mathcal W_1^{\mathrm{res}}$.}
Applying Duhamel's formula twice, we have
\begin{equation}\label{eq:lin:dyson-once}
\begin{aligned}
U^{\mathrm{res}}(s,r)&=U_0(s,r)-i\sqrt\eps\int_r^s U_0(s,s_1)\mathcal W_1^{\mathrm{res}}(s_1)U_0(s_1,r)\dd s_1+R_2(s,r),\\
R_2(s,r)&=-\eps\int_r^s\int_r^{s_1}U_0(s,s_1)\mathcal W_1^{\mathrm{res}}(s_1)U_0(s_1,s_2)\mathcal W_1^{\mathrm{res}}(s_2)U^{\mathrm{res}}(s_2,r)\dd s_2\dd s_1.
\end{aligned}
\end{equation}
The two factors of $\sqrt\eps$ and the uniform operator bounds yield
\begin{equation*}
\|R_2(s,r)\|\le C_*\eps\int_r^s\int_r^{s_1}\dd s_2\dd s_1=\tfrac12 C_*\eps(s-r)^2.
\end{equation*}

Now we focus on $-i\sqrt\eps\int_r^s U_0(s,s_1)\mathcal W_1^{\mathrm{res}}(s_1)U_0(s_1,r)\dd s_1+R_2(s,r)$. At each $s_1\in[0,\pi]$, we have
\begin{align*}
&\chi_0U_0(\pi,s_1)\mathcal W_1^{\mathrm{res}}(s_1)U_0(s_1,0)\chi_1-\chi_0U_d(\pi,s_1)\mathcal W_1^{\mathrm{res}}(s_1)U_d(s_1,0)\chi_1\\
=&\chi_0(U_0-U_d)(\pi,s_1)\mathcal W_1^{\mathrm{res}}(s_1)U_0(s_1,0)\chi_1+\chi_0U_d(\pi,s_1)\mathcal W_1^{\mathrm{res}}(s_1)(U_0-U_d)(s_1,0)\chi_1.
\end{align*}
By \eqref{eq:lin:duhamel-left}, we have
\begin{align*}
&\|\chi_0(U_0-U_d)(\pi,s_1)\mathcal W_1^{\mathrm{res}}(s_1)U_0(s_1,0)\chi_1\|_{L^2\to L^2}\\
\le&\|\chi_0(U_0-U_d)(\pi,s_1)\|_{L^2\to L^2}\|\mathcal W_1^{\mathrm{res}}(s_1)\|_{L^2\to L^2}\|U_0(s_1,0)\|_{L^2\to L^2}\|\chi_1\|_{L^\infty}\le C_*\eps(\pi-s_1).
\end{align*}
Similarly, by \eqref{eq:lin:duhamel-right},
\begin{equation*}
\|\chi_0U_d(\pi,s_1)\mathcal W_1^{\mathrm{res}}(s_1)(U_0-U_d)(s_1,0)\chi_1\|\le C_*\eps s_1.
\end{equation*}
For each term of $(\mathcal W_1^{\mathrm{res}})_{\nu\mu}(s_1)$, apply Lemma~\ref{lem:lin:low-velocity} in two cases based on the observation in Section~\ref{subsec:lin:scalar-subsection}:
\begin{itemize}
\item For terms in $\mathcal W_{1,0}^{\mathrm{res}}$ (defined in \eqref{eq:lin:res-input}), \eqref{eq:lin:incoming-low} gives
\begin{equation*}
\|E_\eta M_A\varphi_0(\eps D_y)U_\mu(s_1,0)\chi_1\|\le C_*\eps.
\end{equation*}
\item For terms in $\mathcal W_{1,\mathrm{sh}}^{\mathrm{res}}$ (defined in \eqref{eq:lin:res-output}), after the shift by $E_\eta$,
\begin{equation*}
E_\eta M_A\varphi_{-\eta}(\eps D_y)=M_A\varphi_0(\eps D_y)E_\eta.
\end{equation*}
Then, \eqref{eq:lin:outgoing-low} gives
\begin{equation*}
\|\chi_0U_\nu(\pi,s_1)M_A\varphi_0(\eps D_y)E_\eta\|\le C_*\eps.
\end{equation*}
\end{itemize}
Summing over the entries and roots, we deduce that
\begin{equation*}
\|\chi_0U_d(\pi,s_1)\mathcal W_1^{\mathrm{res}}(s_1)U_d(s_1,0)\chi_1\|\le C_*\eps.
\end{equation*}
Consequently, we obtain, for $0\le s_1\le\pi$,
\begin{equation*}
\|\chi_0U_0(\pi,s_1)\mathcal W_1^{\mathrm{res}}(s_1)U_0(s_1,0)\chi_1\|_{L^2\to L^2}\le C_*\eps+C_*\eps(\pi-s_1)+C_*\eps s_1=C_*(1+\pi)\eps.
\end{equation*}
Therefore, we obtain
\begin{equation}\label{eq:lin:first-dyson-masked}
\left\|\sqrt\eps\int_0^\pi\chi_0U_0(\pi,s_1)\mathcal W_1^{\mathrm{res}}(s_1)U_0(s_1,0)\chi_1\dd s_1\right\|\le C_*\eps^{3/2}.
\end{equation}
Finally, applying $\chi_0$ on the left and $\chi_1$ on the right of \eqref{eq:lin:dyson-once} at $(s,r)=(\pi,0)$ gives
\begin{equation*}
\|\chi_0(U^{\mathrm{res}}-U_d)(\pi,0)\chi_1\|\le\|\chi_0(U_0-U_d)(\pi,0)\chi_1\|+C_*\eps^{3/2}+\|R_2(\pi,0)\|\le C_*\eps.
\end{equation*}

\subsection{The nonlinear error after the reset}\label{subsec:lin:nonlinear-reset}

\begin{proof}[Proof of Proposition~\ref{prop:lin:perturbed-cycle}]
During the free evolution stage,
\begin{equation*}
u_\eps(s)=\Phi_{\eps s}^{\sigma}\left(u_{\eps,\sigma}^{\mathrm{app}}(0)+v_{\textrm{err}}\right),\quad w(s)=u_\eps(s)-u_{\eps,\sigma}^{\mathrm{app}}(s).
\end{equation*}
In particular, $w(0)=w_{\rm lin}(0)=v_{\textrm{err}}$. We first bound $w$ on the whole cycle and then estimate $w-w_{\rm lin}$.

For $0<s\le\pi$, set $X(s)=\|w\|_{\mathcal X_\eps([0,s])}$. Recall from \eqref{eq:pre:scaled-norm} that
\begin{equation*}
\|w\|_{\mathcal X_\eps([0,s])}=\|w\|_{L^\infty([0,s];L^2)}+\eps^{1/8}\|w\|_{L^4([0,s]\times\T)}.
\end{equation*}
Write the quadratic and cubic terms in \eqref{eq:lin:cubic-error} as
\begin{equation*}
F_2(w)=\sigma\eps\left(2u_{\eps,\sigma}^{\mathrm{app}}|w|^2+\overline{u_{\eps,\sigma}^{\mathrm{app}}}w^2\right),\quad F_3(w)=\sigma\eps|w|^2w.
\end{equation*}
Then, $w$ satisfies the equation:
\begin{equation}\label{eq: sec-6-w}
L_\eps w=\sigma\eps\left(2|u_{\eps,\sigma}^{\mathrm{app}}|^2w+\left(u_{\eps,\sigma}^{\mathrm{app}}\right)^2\overline w\right)+F_2(w)+F_3(w)-\mathcal R_{\eps,\sigma}.
\end{equation}
Since $\|v(0)\|_{H^4}\lesssim R$, Proposition~\ref{prop:pkt:cycle} gives
\begin{equation*}
\sqrt\eps\|u_{\eps,\sigma}^{\mathrm{app}}\|_{L^\infty}\le C_*,\quad\|\mathcal R_{\eps,\sigma}\|_{L^1([0,\pi];L^2)}\le C_*\eps^2.
\end{equation*}
Thus both coefficients of the linearized equation are uniformly bounded. By H\"older's inequality and $\|w\|_{L^4([0,s]\times\T)}\le\eps^{-1/8}X(s)$,
\begin{align*}
\|F_2(w)\|_{L^1([0,s];L^2)}&\le3s^{1/2}\eps\|u_{\eps,\sigma}^{\mathrm{app}}\|_{L^\infty}\|w\|_{L^4([0,s]\times\T)}^2\le C_*\eps^{1/4}X(s)^2,\\
\eps^{-1/8}\|F_3(w)\|_{L^{4/3}([0,s]\times\T)}&=\eps^{7/8}\|w\|_{L^4([0,s]\times\T)}^3\le\eps^{1/2}X(s)^3.
\end{align*}
Applying \eqref{eq:pre:perturbed-estimate} to the equation of $w$ in \eqref{eq: sec-6-w}, with $F_2(w)-\mathcal R_{\eps,\sigma}$ in $L^1([0,s];L^2)$ and $F_3(w)$ in $L^{4/3}([0,s]\times\T)$, we can get
\begin{equation*}
X(s)\le A\left(\|v_{\textrm{err}}\|_{L^2}+\eps^2+\eps^{1/4}X(s)^2+\eps^{1/2}X(s)^3\right),
\end{equation*}
for some $A\ge1$ depending only on $R$ and $h$. By Proposition~\ref{prop:pre:wellposed} and \eqref{eq:pre:scaled-norm}, $X$ extends continuously to $s=0$ with $X(0)=\|v_{\textrm{err}}\|_{L^2}\le1$. 
Fix $B_*=4A$ and choose $n_0\in\N$ sufficiently large so that, for every $n\ge n_0$ and $\eps=1/n$,
\begin{equation*}
\pi\eps\le1,\quad A\left(\eps^{1/4}B_*+\eps^{1/2}B_*^2\right)\le\frac12.
\end{equation*}
As long as $X(s)\le B_*$, the preceding inequality gives
\begin{equation*}
X(s)\le2A\left(\|v_{\textrm{err}}\|_{L^2}+\eps^2\right)<B_*.
\end{equation*}
Continuity therefore gives
\begin{equation}\label{eq:lin:nonlinear-spacetime}
\|w\|_{\mathcal X_\eps([0,\pi])}\le2A\left(\|v_{\textrm{err}}\|_{L^2}+\eps^2\right).
\end{equation}
Considering the equation for $w-w_{\rm lin}$, we obtain
\begin{equation*}
\left\{\begin{aligned}
&L_\eps(w-w_{\rm lin})=\sigma\eps\left(2|u_{\eps,\sigma}^{\mathrm{app}}|^2(w-w_{\rm lin})+\left(u_{\eps,\sigma}^{\mathrm{app}}\right)^2\overline{w-w_{\rm lin}}\right)+F_2(w)+F_3(w)-\mathcal R_{\eps,\sigma},\\
&(w-w_{\rm lin})(0)=0.
\end{aligned}\right.
\end{equation*}
Applying \eqref{eq:pre:perturbed-estimate} and \eqref{eq:lin:nonlinear-spacetime}, we have
\begin{equation}\label{eq:lin:nonlinear-terminal}
\begin{aligned}
\|(w-w_{\rm lin})(\pi)\|_{L^2}&\le C_*\left(\eps^2+\eps^{1/4}X(\pi)^2+\eps^{1/2}X(\pi)^3\right)\\
&\le C_*\left(\eps^2+\eps^{1/4}\|v_{\textrm{err}}\|_{L^2}^2+\eps^{1/2}\|v_{\textrm{err}}\|_{L^2}^3\right).
\end{aligned}
\end{equation}

It remains to compare the state after the reset with $v(\pi\eps)$. Their difference is
\begin{equation*}
\chi_0\left(u_\eps(\pi)-v(\pi\eps)\right)=\chi_0w_{\rm lin}(\pi)+\chi_0(w-w_{\rm lin})(\pi)+\chi_0\left(u_{\eps,\sigma}^{\mathrm{app}}(\pi)-v(\pi\eps)\right).
\end{equation*}
By \eqref{eq:lin:reset-bound},
\begin{equation*}
\|\chi_0w_{\rm lin}(\pi)\|_{L^2}\le(1+C_*\eps)\|v_{\textrm{err}}\|_{L^2}.
\end{equation*}
Since $0\le\chi_0\le1$, \eqref{eq:lin:nonlinear-terminal} gives
\begin{align*}
\|\chi_0(w-w_{\rm lin})(\pi)\|_{L^2}&\le\|(w-w_{\rm lin})(\pi)\|_{L^2}\\
&\le C_*\left(\eps^2+\eps^{1/4}\|v_{\textrm{err}}\|_{L^2}^2+\eps^{1/2}\|v_{\textrm{err}}\|_{L^2}^3\right).
\end{align*}
Since $\chi_0$ vanishes on $\omega_0$, Lemma~\ref{lem:pkt:reference-comparison} gives
\begin{align*}
\|\chi_0\left(u_{\eps,\sigma}^{\mathrm{app}}(\pi)-v(\pi\eps)\right)\|_{L^2}&\le\|u_{\eps,\sigma}^{\mathrm{app}}(\pi)-v(\pi\eps)\|_{L^2(\T\setminus \omega_0)}\\
&\le\frac{(\pi\eps)^2}{2}\sup_{0\le t\le\pi\eps}\|\partial_t^2v(t)\|_{L^2}
\le \frac{\pi^2R}{2} \eps^2.
\end{align*}
Combining the three estimates yields \eqref{eq:error-after-reset-est} with a constant $C$ depending only on $R$, $h$, $\chi_0$ and $\chi_1$.
\end{proof}

\section{Iteration of cycles and approximate null controllability}\label{sec:train}
This section is devoted to constructing the iteration scheme. 
We now iterate the cycle constructed in Section~\ref{sec:pkt} along a smooth reference trajectory $v$.

Before we present the main result of this section, we recall some notation. Fix $S>0$, $\sigma\in\{-1,1\}$ and a real normalized $h\in C_c^\infty(\omega)$ as in Section~\ref{sec:pkt}. 
Let $\omega_0=\supp h$ and let $M,Q$ be the averages in \eqref{eq:defi-M-Q}. 
Fix $\kappa\ge0$ and a real $a_{\rm d}\in C_c^\infty(\omega)$ with $\supp a_{\rm d}\subset \omega_0$.

\begin{proposition}\label{thm:train:theorem}
Let $v\in C^\infty([0,S]\times\T)$ solve the reference equation \eqref{eq:decay:equation}.
\begin{equation*}
\partial_t v=i\partial_x^2v-2\sigma M\partial_xv-i\sigma|v|^2v-iQv-\kappa a_{\rm d}^2v.
\end{equation*}
For every sufficiently large integer $n$, set $\eps=1/n$ and $N=\lfloor S/(\pi\eps)\rfloor$. There exist a time $T_n\in(N\pi\eps,N\pi\eps+\eps^2)$ and a control $f_n\in L^2((0,T_n)\times\omega)$ such that the solution $u_n$ of \eqref{eq:intro:normalized} with $u_n(0)=v(0)$ and control $f_n$ satisfies
\begin{equation}\label{eq:train:conclusion}
\|u_n(T_n)-v(S)\|_{L^2}\le C_S\eps,
\end{equation}
where $C_S>0$ is independent of $n$.
Moreover, the control $f_n$ consists of $N$ cycles, each involving two local pulses separated by a free evolution of duration $\pi\eps$.
\end{proposition}

\subsection{The iteration scheme}

Let $\eps=1/n$ and $N=\lfloor S/(\pi\eps)\rfloor$. Set $t_j=j\pi\eps$ and $v_j=v(t_j)$ for $0\le j\le N$, and choose $\chi_0,\chi_1$ as in \eqref{eq:lin:cutoffs}. For each $0\le j<N$, let $u_{\eps,\sigma,j}^{\mathrm{app}}$ be the WKB approximation of Proposition~\ref{prop:pkt:cycle} constructed with the frozen datum $v_j$. Starting from $W_0=v_0$, we define the iterated scheme:
\begin{equation}\label{eq:train:iteration}
\begin{aligned}
W_{j+1}=\chi_0 \Phi_{\pi\eps}^{\sigma} \big(W_j + u_{\eps,\sigma,j}^{\mathrm{app}}(0)-v_j \big)+ (1-\chi_0) v_{j+1}.
\end{aligned}
\end{equation}
Indeed, in cycle $j+1$, we add $u_{\eps,\sigma,j}^{\mathrm{app}}(0)-v_j$ to $W_j$ and let the solution evolve freely for time $\pi\eps$. 
The reset then adds
\begin{equation*}
(1-\chi_0) \left( v_{j+1} - \Phi_{\pi\eps}^{\sigma} \big( W_j + u_{\eps,\sigma,j}^{\mathrm{app}}(0)-v_j \big) \right)
\end{equation*}
to the state reached by the free evolution. By \eqref{eq:pkt:initial-local} and $\supp(1-\chi_0)\subset\omega$, both additions are supported in $\omega$.

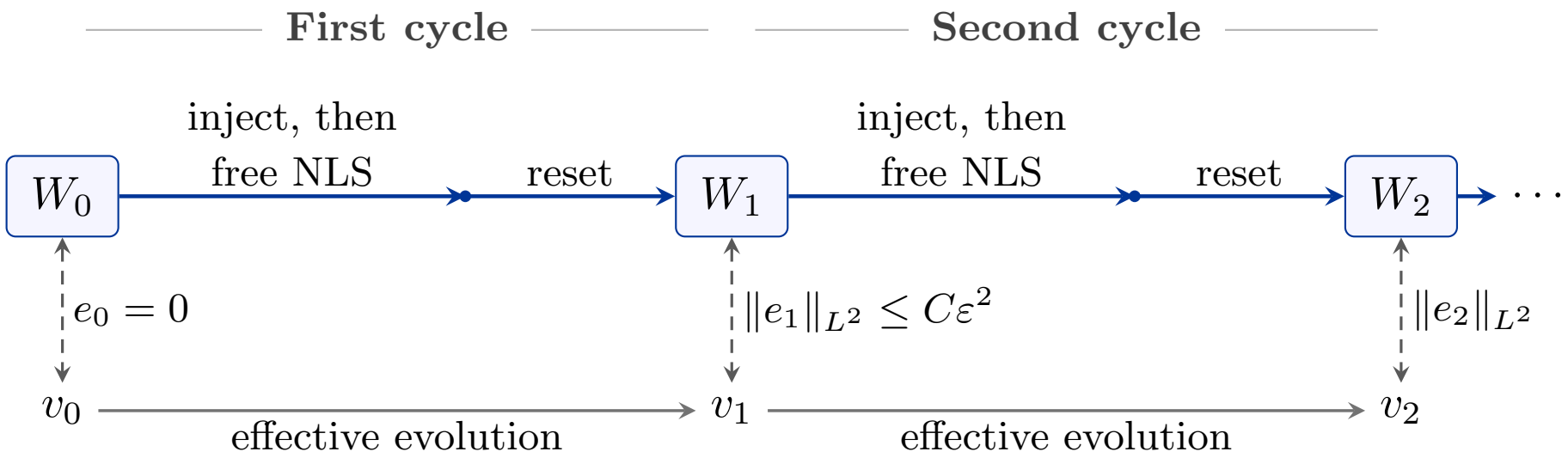
\begin{figure}[htbp]
\centering
\begin{tikzpicture}[
  x=1cm,y=1cm,>=stealth,font=\small,
  state/.style={draw=blue!48!teal!80!black,fill=blue!4,
                rounded corners=2pt,minimum width=.86cm,minimum height=.62cm},
  endpoint/.style={inner sep=3pt},
  flow/.style={->,line width=.85pt,draw=blue!48!teal!80!black},
  ref/.style={->,line width=.65pt,draw=black!55},
  gap/.style={<->,densely dashed,line width=.6pt,draw=black!65},
  action/.style={font=\footnotesize,align=center,inner sep=2pt},
  heading/.style={font=\footnotesize\bfseries,text=black!75,fill=white,inner xsep=5pt}
]
  \node[state] (w0) at (0,0) {$W_0$};
  \coordinate (y0) at (3.10,0);
  \node[state] (w1) at (5.15,0) {$W_1$};
  \coordinate (y1) at (8.25,0);
  \node[state] (w2) at (10.30,0) {$W_2$};
  \node[endpoint] (more) at (11.38,0) {$\cdots$};

  \draw[black!30] (.18,1.28) -- node[heading] {First cycle} (4.97,1.28);
  \draw[black!30] (5.33,1.28) -- node[heading] {Second cycle} (10.12,1.28);
  \draw[flow] (w0) -- node[above,action] {inject, then\\free NLS} (y0);
  \draw[flow] (y0) -- node[above,action] {reset} (w1);
  \draw[flow] (w1) -- node[above,action] {inject, then\\free NLS} (y1);
  \draw[flow] (y1) -- node[above,action] {reset} (w2);
  \fill[blue!48!teal!80!black] (y0) circle (.045) (y1) circle (.045);
  \draw[flow] (w2) -- (more);

  \node[endpoint] (v0) at (0,-1.65) {$v_0$};
  \node[endpoint] (v1) at (5.15,-1.65) {$v_1$};
  \node[endpoint] (v2) at (10.30,-1.65) {$v_2$};
  \draw[ref] (v0) -- node[below,action] {effective evolution} (v1);
  \draw[ref] (v1) -- node[below,action] {effective evolution} (v2);
  \draw[gap] (w0.south) -- node[right,action] {$e_0=0$} (v0.north);
  \draw[gap] (w1.south) -- node[right,action] {$\|e_1\|_{L^2}\le C\eps^2$} (v1.north);
  \draw[gap] (w2.south) -- node[right,action] {$\|e_2\|_{L^2}$} (v2.north);
\end{tikzpicture}
\caption{Iteration of the ideal cycles. Here $e_j=W_j-v_j$.}
\end{figure}

\begin{lemma}\label{lem:train:iteration-error}
Under the assumptions of Proposition~\ref{thm:train:theorem}, there exist $B_S>0$ and $n_0\in\N$ such that, for every $n\ge n_0$, the states defined by \eqref{eq:train:iteration} satisfy
\begin{equation}\label{eq:train:ideal-global}
\max_{0\le j\le N}\|W_j-v_j\|_{L^2}\le B_S\eps.
\end{equation}
\end{lemma}

\begin{proof}
We define $e_j=W_j-v_j$. By \eqref{eq:train:iteration}, the free evolution in cycle $j+1$ starts from
\begin{equation*}
W_j + u_{\eps,\sigma,j}^{\mathrm{app}}(0) - v_j= u_{\eps,\sigma,j}^{\mathrm{app}}(0) + e_j.
\end{equation*}
Using the reset formula gives
\begin{equation*}
e_{j+1}=W_{j+1}-v_{j+1}=\chi_0\left(\Phi_{\pi\eps}^{\sigma}\left(u_{\eps,\sigma,j}^{\mathrm{app}}(0)+e_j\right)-v_{j+1}\right).
\end{equation*}
Thus $\supp e_{j+1}\subset\supp\chi_0$ for $0\le j<N$. Since $e_0=0$ and $\chi_1=1$ on $\supp\chi_0$, we have $\chi_1e_j=e_j$ for every $0\le j\le N$.

Set
\begin{equation*}
R=1+\sup_{0\le t\le S}\|v(t)\|_{C^6}+\sup_{0\le t\le S}\|\partial_t^2v(t)\|_{L^2},
\end{equation*} 
and choose the corresponding $C_0>0, n_1 \in \N$ as $C, n_0$ in Proposition~\ref{prop:lin:perturbed-cycle}.
Fix $n \ge n_1$ such that $\pi \eps \le S$ with $\eps = 1/n$.
Suppose that $\|e_k\|_{L^2} \le \eps^{3/4} \le 1$ for $0\le k \le j<N$.
Then Proposition~\ref{prop:lin:perturbed-cycle} with $v_{\textrm{err}}=e_j$ and the reference trajectory $t\mapsto v(t_j+t)$ yields
\begin{equation}\label{eq:train:recurrence}
\begin{aligned}
	\|e_{j+1}\|_{L^2} &\le (1+C_0\eps)\|e_j\|_{L^2}+C_0\left(\eps^2+\eps^{1/4}\|e_j\|_{L^2}^2+\eps^{1/2}\|e_j\|_{L^2}^3\right) \\
	&\le (1+3C_0\eps)\|e_j\|_{L^2} + C_0 \eps^2 \\
	&\le C_0\eps^2\sum_{k=0}^{j}(1+3C_0\eps)^k\le \eps (1+3C_0\eps)^{\frac{S}{\pi \eps}} \le B_S\eps.
\end{aligned}
\end{equation}
Here $B_S$ depends only on $C_0$ and $S$.
In the last line, we apply Proposition~\ref{prop:lin:perturbed-cycle} to estimate $\|e_k\|_{L^2}$ for $1 \le k \le j$ with the uniform constant $C_0$.
Since $e_0=0$, it suffices to choose $n_0 \ge n_1$ such that $n_0^{-1/4} B_S \le 1$ to close the argument.
\end{proof}

\subsection{Proof of Proposition~\ref{thm:train:theorem}}
Fix $n$ large enough that $N\ge1$ and \eqref{eq:train:ideal-global} holds.
We apply Proposition~\ref{prop:pre:finite} to realize the iteration $\{W_j\}$ by local controls. Indeed, we introduce the sequence $\{z_j\}_{j=0}^{3N}$ with $z_0=W_0$ and, for $0\le j<N$,
\begin{equation*}
\begin{aligned}
z_{3j+1}&=z_{3j}+u_{\eps,\sigma,j}^{\mathrm{app}}(0)-v_j,\quad\supp\big(u_{\eps,\sigma,j}^{\mathrm{app}}(0)-v_j\big)\subset\omega,\\
z_{3j+2}&=\Phi_{\pi\eps}^{\sigma}(z_{3j+1}),\\
z_{3j+3}&=\chi_0z_{3j+2}+(1-\chi_0)v_{j+1}.
\end{aligned}
\end{equation*}
These three steps correspond to a local translation, a free evolution and a local reset, respectively.
By \eqref{eq:train:iteration}, we have
\begin{equation*}
z_{3j}=W_j,\quad 0\le j\le N.
\end{equation*}
Hence, applying the construction in the proof of Proposition~\ref{prop:pre:finite} with $m=2N$, $T_{\rm free}=N\pi\eps$ and $\eta=\gamma=\eps^2$, we can construct a control $f_n \in L^2((0,T_n)\times\omega)$ with $T_n\in(N\pi\eps,N\pi\eps+\eps^2)$ such that
\begin{equation*}
\| u_{n}(T_n)-W_N \|_{L^2}<\eps^2.
\end{equation*}
Here $u_n$ solves \eqref{eq:pre:signed-equation} with initial datum $v_0$ and control $f_n$.

Since $v_N=v(t_N)$ and $0\le S-t_N<\pi\eps$, \eqref{eq:train:ideal-global} yields
\begin{align*}
\|u_n(T_n)-v(S)\|_{L^2}&\le\|u_n(T_n)-W_N\|_{L^2}+\|e_N\|_{L^2}+\|v_N-v(S)\|_{L^2}\\
&\le\eps^2+B_S\eps+\int_{t_N}^S\|\partial_t v(t)\|_{L^2}\dd t\\
&\le\left(1+B_S+\pi\sup_{0\le t\le S}\|\partial_t v(t)\|_{L^2}\right)\eps.
\end{align*}
This proves \eqref{eq:train:conclusion}.

\subsection{Approximate null controllability for smooth initial data}

\begin{proposition}\label{prop:train:null}
Let $\sigma\in\{-1,1\}$. For every $v_0\in C^\infty(\T)$, $T>0$ and $\eta>0$, there exists a control $f\in L^2((0,T)\times\omega)$ such that the solution of \eqref{eq:intro:normalized} with $u(0)=v_0$ satisfies $\|u(T)\|_{L^2}<\eta$.
\end{proposition}

\begin{proof}
Fix a nonzero $a_{\rm d} \in C^\infty_c(\omega)$ supported in a proper subinterval of $\omega$. 
Set $S=T/2$ and $\eta_{\rm ref}=3\eta/4$. Proposition~\ref{prop:decay:small} then gives $\kappa>0$ and $M\in\N$ such that for any $Q \in \R$, the solution $v$ of \eqref{eq:decay:equation} with initial datum $v_0$ satisfies
\begin{equation*}
\|v(S)\|_{L^2}<\frac{2\eta_{\rm ref}}{3}=\frac{\eta}{2}.
\end{equation*}
For this $M$, we choose $h_M \in C^{\infty}_c(\omega;\R)$ such that $h_M=1$ on a neighborhood of $\supp a_{\rm d}$ and
\begin{equation*}
\frac{1}{2\pi}\int_\T h_M^2(x)\dd x = M.
\end{equation*}
Define $Q = Q(h_M)=\frac{1}{2\pi} \int_\T h_M^4(x)\dd x$ as in \eqref{eq:defi-M-Q}. 
In Proposition~\ref{thm:train:theorem}, take $n$ large enough that $\eps=1/n$ satisfies $C_S\eps<\eta/2$ and $\eps^2<T-S$. 
Hence $T_n < N\pi\eps+\eps^2 \le S+\eps^2<T$.
By \eqref{eq:train:conclusion},
\begin{align*}
\|u_n(T_n)\|_{L^2} \le \|u_n(T_n)-v(S)\|_{L^2}+\|v(S)\|_{L^2}<C_S\eps+\frac{\eta}{2}<\eta.
\end{align*}
Extend $f_n$ by zero to $(0,T)$. Then
\begin{equation*}
u(T)=\Phi_{T-T_n}^{\sigma}\left(u_n(T_n)\right),\quad\|u(T)\|_{L^2}=\|u_n(T_n)\|_{L^2}<\eta
\end{equation*}
by conservation of the $L^2$ norm under the free flow.
\end{proof}

\section{Global exact controllability in small time}\label{sec:rb}
In this section, we complete the proof of our main theorem~\ref{thm:intro:main}.

Proposition~\ref{prop:train:null} gives approximate null controllability for smooth initial data. To use it for $u_0\in L^2(\T)$, we use two steps.
\begin{itemize}
\item We first prove that every state in a neighborhood of $\Phi_{T_0}^\sigma(u_0)$ is reachable from $u_0$ at time $T_0$ in Proposition~\ref{prop:rb:bridge}.
\item This neighborhood must contain a smooth state. Proposition~\ref{prop:train:null} has brought that smooth state into a small $L^2$ neighborhood of zero. Then, we apply the local null controllability theorem of Laurent~\cite[Theorem~3.2]{Laurent2010} to drive it exactly to $0$ in Section~\ref{sec: null-control}.
\end{itemize}
By reversing the time, we can achieve the global exact controllability at the end of this section.

Throughout the section, $T_0>0$, $I=(0,T_0)$, and $P=i\partial_t+\partial_x^2$. The control region $\omega\subset\T$ is nonempty and open.

\subsection{Local reachability along a fixed free trajectory}
\begin{proposition}\label{prop:rb:bridge}
Fix $\sigma\in\{-1,1\}$, $T_0>0$ and $u_0\in L^2(\T)$. Let $u^f$ denote the solution of \eqref{eq:pre:signed-equation} with $u^f(0)=u_0$ and $F=\1_\omega f$. There exist $\rho_0>0$ and a map\footnote{Here and below, $C^1$ means continuously Fr\'echet differentiable with the complex function spaces regarded as real Banach spaces.}
\begin{equation*}
\mathcal K\in C^1_{\R}\left(B_{L^2(\T)}\left(\Phi_{T_0}^\sigma(u_0),\rho_0\right);L^2((0,T_0)\times\omega;\C)\right)
\end{equation*}
such that $\mathcal K\left(\Phi_{T_0}^\sigma(u_0)\right)=0$ and for every $v\in B_{L^2(\T)}\left(\Phi_{T_0}^\sigma(u_0),\rho_0\right)$, we have
\begin{equation*}
u^{\mathcal K(v)}(T_0)=v.
\end{equation*}
Here $B_{L^2(\T)}\left(\Phi_{T_0}^\sigma(u_0),\rho_0\right)$ is a ball centered at $\Phi_{T_0}^\sigma(u_0)$ of radius $\rho_0$ in $L^2(\T)$.
\end{proposition}

The proof uses the following result for fixed coefficients. We use $b=9/16$ and $b'=3/8$ from Section~\ref{sec:pre}.

\begin{lemma}\label{lem:rb:adjoint}
Let $A,B\in L^2(I\times\T)$. For $f\in L^2(I\times\omega)$, let $z\in X_I^{0,b}$ be the solution of
\begin{equation*}
Pz=Az+B\overline z+\1_\omega f,\quad z(0)=0.
\end{equation*}
The bounded real-linear map (range operator)
\begin{equation*}
R_{A,B}:L^2(I\times\omega)\rightarrow L^2(\T),\quad R_{A,B}f=z(T_0),
\end{equation*}
has a bounded real-linear right inverse $R_{\rm HUM}:L^2(\T)\to L^2(I\times\omega)$.
\end{lemma}
\begin{proof}
Using the observability in Proposition~\ref{prop:rb:observability} and the classic Hilbert uniqueness method, we know that $R_{A,B}R_{A,B}^*$ is coercive and therefore invertible. Then, $R_{\rm HUM}=R_{A,B}^*(R_{A,B}R_{A,B}^*)^{-1}$. More details are shown at the end of Appendix~\ref{app:rb:proofs}.
\end{proof}

\begin{proof}[Proof of Proposition~\ref{prop:rb:bridge}]
Let $u(t)=\Phi_t^\sigma(u_0)$ and define the endpoint map
\begin{equation*}
\mathcal E\colon L^2(I\times\omega)\rightarrow L^2(\T),\quad\mathcal E(f):=u^f(T_0).
\end{equation*}
By Proposition~\ref{prop:pre:wellposed}, $\mathcal E$ is $C^1$ and, for any $g\in L^2(I\times\omega)$, $D\mathcal E(0)[g]=z(T_0)$, where $z\in X_I^{0,b}$ solves
\begin{equation*}
Pz=2\sigma|u|^2z+\sigma u^2\overline z+\1_\omega g,\quad z(0)=0.
\end{equation*}
Since $u\in L^4(I\times\T)$, both $A:=2\sigma|u|^2$ and $B:=\sigma u^2$ belong to $L^2(I\times\T)$.
Thus $D\mathcal E(0)=R_{A,B}$ has a bounded real-linear right inverse $R_{\rm HUM}$ by Lemma~\ref{lem:rb:adjoint}.

Therefore, $(\mathcal E\circ R_{\rm HUM})(0)=u(T_0)$ and $D(\mathcal E\circ R_{\rm HUM})(0) = R_{A,B}R_{\rm HUM}=\Id_{L^2(\T)}$.
By the inverse function theorem, $\mathcal E \circ R_{\rm HUM}$ is a $C^1$ diffeomorphism on some small ball centered at $0$.
Let $\mathcal K = R_{\rm HUM} \circ (\mathcal E \circ R_{\rm HUM})^{-1}$. 
Then $\mathcal K$ is well-defined on some neighborhood of $u(T_0)$ such that $\mathcal K(u(T_0))=0$ and for any $v$ sufficiently close to $u(T_0)$, 
\begin{equation*}
u^{\mathcal K(v)}(T_0)=\mathcal E(\mathcal K(v))=(\mathcal E\circ R_{\rm HUM})\bigl((\mathcal E\circ R_{\rm HUM})^{-1}(v)\bigr)=v. \qedhere
\end{equation*}
\end{proof}

\subsection{Null controllability for $L^2$ initial data}\label{sec: null-control}

In a neighborhood of $0$, we have the following local null controllability result. Laurent proves it for each sign with a control in $C([0,r];L^2(\T))$ supported in $(0,r)\times\omega$. Taking the smaller of the two radii gives $\eta_r$.

\begin{lemma}[{\cite[Theorem~3.2]{Laurent2010}}]\label{prop:rb:local-null}
For each $r>0$ there exists $\eta_r>0$ such that, for either $\sigma\in\{-1,1\}$ and every $u_0\in L^2(\T)$ with $\|u_0\|_{L^2}<\eta_r$, a control in $L^2((0,r)\times\omega)$ takes $u_0$ to zero at time $r$.
\end{lemma}

Using this lemma, we prove null controllability for arbitrary $L^2$ initial data.

\begin{lemma}\label{lem:rb:global-null}
Let $\sigma\in\{-1,1\}$. For every $r>0$ and $u_0\in L^2(\T)$, there exists $f\in L^2((0,2r)\times\omega)$ such that the solution of \eqref{eq:pre:signed-equation} with $F=\1_\omega f$ satisfies
\begin{equation*}
u^f(0)=u_0,\quad u^f(2r)=0.
\end{equation*}
\end{lemma}

\begin{proof}
Fix $r>0$ and let $\eta_r>0$ be given by Lemma~\ref{prop:rb:local-null}.
\begin{itemize}
\item On $(0,r/2)$, apply Proposition~\ref{prop:rb:bridge} with $T_0=r/2$. By density, choose
\begin{equation*}
v_0\in C^\infty(\T)\cap B_{L^2(\T)}\left(\Phi_{r/2}^\sigma(u_0),\rho_0\right).
\end{equation*}
Taking $f=\mathcal K(v_0)$ on this interval gives
\begin{equation*}
u^f(0)=u_0,\quad u^f(r/2)=v_0.
\end{equation*}
\item On $(r/2,r)$, apply Proposition~\ref{prop:train:null} to $v_0$ with duration $r/2$ and $\eta_r$ to obtain
\begin{equation*}
\|u^f(r)\|_{L^2}<\eta_r.
\end{equation*}
\item On $(r,2r)$, Lemma~\ref{prop:rb:local-null} applied to the initial state $u^f(r)$ gives a control such that
\begin{equation*}
u^f(2r)=0.
\end{equation*}
\end{itemize}
Together, these controls define $f\in L^2((0,2r)\times\omega)$.
\end{proof}

\subsection{From null to exact controllability}\label{subsec:final}

\begin{proof}[Proof of Theorem~\ref{thm:intro:main}]
For $\lambda\ne0$, the normalization in Section~\ref{subsec:intro:main} reduces the problem to \eqref{eq:intro:normalized}.

Applying Lemma~\ref{lem:rb:global-null} with $r=T/4$ to $u_0$ and $\overline{u_1}$, we obtain two trajectories: $u^+$ with control $g_0$ and $u^{-}$ with control $g_1$.
Since $u^+(T/2)=u^-(T/2)=0$, we can join the two trajectories as in Figure~\ref{fig:sk:exact-splicing} by setting
\begin{equation}\label{eq:final:reversal}
(u(t),f(t))=
\begin{cases}
\bigl(u^+(t),g_0(t)\bigr),&0<t<T/2,\\
\bigl(\overline{u^-(T-t)},\overline{g_1(T-t)}\bigr),&T/2<t<T.
\end{cases}
\end{equation}
Observe that time reversal combined with complex conjugation preserves \eqref{eq:intro:normalized} and the Bourgain norm.
Thus, by uniqueness in Proposition~\ref{prop:pre:wellposed}, $u=u^f\in X_T^{0,b}$ and $u(T)=\overline{u^-(0)}=u_1$.

Finally, for $\lambda=0$, apply \cite[Theorem~2.1]{RosierZhang2009} with $s=0$ and a nonzero real cutoff in $C_c^\infty(\omega)$. This gives $f\in L^2((0,T)\times\omega)$ such that
\begin{equation*}
Pu=\1_\omega f,\quad u(0)=u_0,\quad u(T)=u_1.
\end{equation*}
By Proposition~\ref{prop:pre:wellposed} with $\sigma=0$, $u\in X_T^{0,b}$.
\end{proof}

\appendix
\section{Proofs of the preliminary estimates}\label{app:pre:proofs}
From Section~\ref{app:pre:scaled} to \ref{app:pre:weyl}, we include proofs in Section~\ref{sec:pre}. In Section~\ref{app:pre:other}, we include the proof of Lemma~\ref{lem:decay:coercivity}, which has been postponed in the manuscript.

\subsection{Linear estimates in fast time}\label{app:pre:scaled}

\begin{proof}[Proof of Lemma~\ref{lem:pre:scaled}]
\textbf{Step 1. The homogeneous estimate.} Choose $\eta\in C_c^\infty(\R)$ such that $\eta=1$ on $[0,1]$. For $0<\ell\le1$, we have
\begin{equation*}
\widehat{\eta(t/\ell)S(t)g}(\zeta,k)=\widehat{\eta(\cdot/\ell)}(\zeta+k^2)\widehat g(k)=\ell\widehat\eta\left(\ell(\zeta+k^2)\right)\widehat g(k).
\end{equation*}
In \eqref{eq:pre:bourgain}, set $\tau=\ell(\zeta+k^2)$. Since $\langle\tau/\ell\rangle\le\ell^{-1}\langle\tau\rangle$, by Plancherel's identity, we have
\begin{equation*}
\begin{aligned}
\|\eta(t/\ell)S(t)g\|_{X^{0,3/8}}^2&=\ell\sum_{k\in\Z}|\widehat g(k)|^2\int_\R\langle\tau/\ell\rangle^{3/4}|\widehat\eta(\tau)|^2\dd\tau\\
&\le C\ell^{1/4}\|\eta\|_{H^{3/8}(\R)}^2\|g\|_{L^2}^2.
\end{aligned}
\end{equation*}
It follows from \eqref{eq:pre:l4} that
\begin{equation}\label{eq:pre:short-l4}
\|S(t)g\|_{L^4([0,\ell]\times\T)}\le C\ell^{1/8}\|g\|_{L^2}.
\end{equation}
Define $T_{\eps}:=S(\eps(s-s_0))$. Taking $\ell=\eps|I|\le\eps L\le1$ in \eqref{eq:pre:short-l4} and setting $t=\eps(s-s_0)$, we obtain
\begin{equation*}
\begin{aligned}
\|S(\eps(s-s_0)) g\|_{L^4(I\times\T)}&=\eps^{-1/4}\|S(t)g\|_{L^4([0,\ell]\times\T)}\\
&\le C\eps^{-1/4}(\eps|I|)^{1/8}\|g\|_{L^2}\le C_L\eps^{-1/8}\|g\|_{L^2}.
\end{aligned}
\end{equation*}
Using the definition of the norm $\|\cdot\|_{\mathcal X_{\eps}}$, we have
\begin{align*}
\|T_{\eps}g\|_{\mathcal{X}_{\eps}}&=\|S(\eps(s-s_0))g\|_{C(I;L^2)}+\eps^{1/8}\|S(\eps(s-s_0)) g\|_{L^4(I\times\T)}\\
&\le\|g\|_{L^2}+C_L\|g\|_{L^2}\\
&\le (1+C_L)\|g\|_{L^2},
\end{align*}
which proves \eqref{eq:pre:homogeneous}.

\noindent\textbf{Step 2. The case $F\in L^1(I;L^2)$.} Let us define
\begin{equation*}
\mathcal D_\eps F(s):=\int_{s_0}^s S(\eps(s-r))F(r)\dd r.
\end{equation*}
Using the identity $S(\eps(s-s_0))S(\eps(s_0-r))=S(\eps(s-r))$, we obtain
\begin{equation*}
\mathcal D_\eps F(s)=S(\eps(s-s_0))\int_{s_0}^s S(-\eps(r-s_0))F(r)\dd r,
\end{equation*}
which implies that $\mathcal D_\eps F\in C(I;L^2)$ and $\|\mathcal D_\eps F\|_{C(I;L^2)}\le\|F\|_{L^1(I;L^2)}$. By Minkowski's inequality and \eqref{eq:pre:homogeneous} on $[r,s_1]$, we obtain
\begin{equation*}
\begin{aligned}
\eps^{1/8}\|\mathcal D_\eps F\|_{L^4(I\times\T)}&\le\int_I\eps^{1/8}\|S(\eps(s-r))F(r)\|_{L^4([r,s_1]\times\T)}\dd r\\
&\le C_L\|F\|_{L^1(I;L^2)}.
\end{aligned}
\end{equation*}
Using the definition of the norm $\|\cdot\|_{\mathcal X_{\eps}}$, we have \eqref{eq:pre:source-l1}.

\noindent\textbf{Step 3. The case $F\in L^{4/3}(I\times\T)$.} We follow the standard $TT^*$ argument (see \cite[proof of Theorem~2.3]{Tao2006Dispersive}).
\begin{equation*}
\|T_{\eps}^*\|_{L^{4/3}(I\times\T)\to L^2(\T)}=\|T_{\eps}\|_{L^2(\T)\to L^4(I\times\T)}\le C_L\eps^{-1/8}.
\end{equation*}
Suppose first that $F(s,\cdot)$ is smooth with finitely many Fourier modes. By Step 2, $\mathcal D_\eps F\in C(I;L^2)$. Since
\begin{equation*}
T_\eps^*F=\int_I S(-\eps(r-s_0))F(r)\dd r,\quad \mathcal D_\eps F(s)=S(\eps(s-s_0))T_\eps^*(\1_{[s_0,s]}F),
\end{equation*}
unitarity gives
\begin{equation*}
\|\mathcal D_\eps F\|_{C(I;L^2)}=\sup_{s\in I}\|T_\eps^*(\1_{[s_0,s]}F)\|_{L^2}\le C_L\eps^{-1/8}\|F\|_{L^{4/3}(I\times\T)}.
\end{equation*}
For the $L^4$ estimate, we use the bounds for $T_\eps$ and $T_\eps^*$ on the full interval $I$ to obtain
\begin{equation}\label{eq:pre:full-TTstar}
\left\|\int_I S(\eps(s-r))F(r)\dd r\right\|_{L^4(I\times\T)}=\|T_\eps T_\eps^*F\|_{L^4(I\times\T)}\le C_L\eps^{-1/4}\|F\|_{L^{4/3}(I\times\T)}.
\end{equation}
Let $E_m=\mathrm{span}\{e^{ikx}:|k|\le m\}$, equipped with the $L^{4/3}(\T)$ norm. Since $E_m$ is finite-dimensional,
\begin{equation*}
(s,r)\mapsto S(\eps(s-r))|_{E_m}\in C(I\times I;\mathcal L(E_m,L^4(\T))).
\end{equation*}
Applying the Christ--Kiselev lemma \cite[Lemma~2.4]{Tao2006Dispersive} to \eqref{eq:pre:full-TTstar} with $p=4/3<q=4$, we obtain
\begin{equation*}
\left\|\int_{s_0}^s S(\eps(s-r))F(r)\dd r\right\|_{L^4(I\times\T)}\le C_L\eps^{-1/4}\|F\|_{L^{4/3}(I\times\T)}
\end{equation*}
for every $F\in L^{4/3}(I;E_m)$, uniformly in $m$. Together with the preceding $C(I;L^2)$ estimate, this gives
\begin{equation*}
\|\mathcal D_\eps F\|_{\mathcal X_\eps(I)}\le C_L\eps^{-1/8}\|F\|_{L^{4/3}(I\times\T)}.
\end{equation*}
The conclusion follows by density.
\end{proof}

\begin{proof}[Proof of Lemma~\ref{lem:pre:forced-linear}]
Choose a partition $s_0=t_0<t_1<\cdots<t_N=s_1$ of $I$ such that 
\begin{equation*}
J_j=[t_{j-1},t_j],\quad C_LK|J_j|\le\frac12,\quad 1\le j\le N,
\end{equation*}
where $N$ depends only on $K$ and $L$.

On each $J=[a,b]$ of this partition, we have
\begin{equation*}
\|V_1z+V_2\overline z\|_{L^1(J;L^2)}\le K|J|\|z\|_{L^\infty(J;L^2)}.
\end{equation*}
For a fixed initial datum $z_a\in L^2(\T)$, we define the Duhamel map
\begin{equation*}
(\Gamma z)(s)=S(\eps(s-a))z_a-i\int_a^s S(\eps(s-r))\left(V_1z+V_2\overline z+F_2+F_3\right)(r)\dd r.
\end{equation*}
By Lemma~\ref{lem:pre:scaled}, $\Gamma$ maps $\mathcal X_\eps(J)$ into itself. Moreover, by \eqref{eq:pre:source-l1}, we obtain
\begin{equation*}
\|\Gamma z-\Gamma w\|_{\mathcal X_\eps(J)}\le C_LK|J|\|z-w\|_{\mathcal X_\eps(J)}\le\frac12\|z-w\|_{\mathcal X_\eps(J)}.
\end{equation*}
Hence, the contraction mapping theorem gives a unique solution $z\in\mathcal X_\eps(J)$ with $z(a)=z_a$.

Applying Lemma~\ref{lem:pre:scaled} again, we obtain
\begin{equation*}
\begin{aligned}
\|z\|_{\mathcal X_\eps(J)}\le C_L\left(\|z(a)\|_{L^2}+\|F_2\|_{L^1(J;L^2)}+\eps^{-1/8}\|F_3\|_{L^{4/3}(J\times\T)}\right)+\frac12\|z\|_{\mathcal X_\eps(J)}.
\end{aligned}
\end{equation*}
Consequently,
\begin{equation*}
\|z(b)\|_{L^2}\le\|z\|_{\mathcal X_\eps(J)}\le 2C_L\left(\|z(a)\|_{L^2}+\|F_2\|_{L^1(J;L^2)}+\eps^{-1/8}\|F_3\|_{L^{4/3}(J\times\T)}\right).
\end{equation*}

Starting from $z(t_0)=z_0$ and taking $z(t_j)$ as the initial datum on $J_{j+1}$ for $1\le j<N$, we obtain a unique solution $z\in\mathcal X_\eps(I)$. Iterating the preceding estimate, for every $1\le j\le N$, we have
\begin{equation*}
\begin{aligned}
\|z\|_{\mathcal X_\eps(J_j)}\le (2C_L)^j\|z_0\|_{L^2}+\sum_{k=1}^j(2C_L)^{j-k+1}\left(\|F_2\|_{L^1(J_k;L^2)}+\eps^{-1/8}\|F_3\|_{L^{4/3}(J_k\times\T)}\right).
\end{aligned}
\end{equation*}
H\"older's inequality yields
\begin{equation*}
\sum_{k=1}^N\|F_3\|_{L^{4/3}(J_k\times\T)}\le N^{1/4}\|F_3\|_{L^{4/3}(I\times\T)}.
\end{equation*}
Since $N$ depends only on $K$ and $L$, summing over $j$ yields
\begin{equation*}
\begin{aligned}
\|z\|_{\mathcal X_\eps(I)}\le\sum_{j=1}^N\|z\|_{\mathcal X_\eps(J_j)}\le C_{K,L}\left(\|z_0\|_{L^2}+\|F_2\|_{L^1(I;L^2)}+\eps^{-1/8}\|F_3\|_{L^{4/3}(I\times\T)}\right).
\end{aligned}
\end{equation*}
This proves \eqref{eq:pre:perturbed-estimate}.
\end{proof}

\subsection{Local translations and finite compositions}\label{app:pre:pulses}

\begin{proof}[Proof of Lemma~\ref{lem:pre:pulse}]
At first, we compute the control cost. 

\vspace{2mm}
Since $g=0$ almost everywhere outside $\omega$, by the definition in \eqref{eq:pre:pulse-control} and using the change of variable $r=t/\delta$, we obtain
\begin{align*}
\|f_\delta\|_{L^2((0,\delta)\times\omega)}^2
&=\delta^{-2}\int_0^\delta|\beta(t/\delta)|^2\dd t\int_\omega|g(x)|^2\dd x\\
&=\delta^{-1}\int_0^1|\beta(r)|^2\dd r\,\|g\|_{L^2}^2\\
&=\delta^{-1}\|\beta\|_{L^2(0,1)}^2\|g\|_{L^2}^2,
\end{align*}
which proves \eqref{eq:pre:pulse-cost}.

\noindent\textbf{Step 1. Rescaling and the linear part.} Fix $R>0$ and let the initial datum $z$ satisfy $\|z\|_{L^2}\le R$. For $0<\delta\le1$, we define a rescaled solution $U$ via $U(s)=u_\delta(\delta s)$. Then, using the form of $f_{\delta}$ in \eqref{eq:pre:pulse-control}, $U$ solves the following equation:
\begin{equation*}
i\partial_s U+\delta\partial_x^2U=\sigma\delta N(U)+i\beta(s)g,\text{ with } U(0)=z.
\end{equation*}
By Proposition~\ref{prop:pre:wellposed} and \eqref{eq:pre:bourgain-embeddings}, we can deduce that $U\in \mathcal X_\delta([0,1])$. By Duhamel's formula,
\begin{equation*}
U=Z_\delta-i\sigma\delta\mathcal D_\delta N(U),\text{ where } Z_\delta(s)=S(\delta s)z+\int_0^s\beta(r)S(\delta(s-r))g\dd r\text{ is the linear part}.
\end{equation*}
Applying \eqref{eq:pre:homogeneous} and \eqref{eq:pre:source-l1} with $\eps=\delta$ and $L=1$, we obtain
\begin{equation*}
\|Z_\delta\|_{\mathcal X_\delta([0,1])}\le C\left(\|z\|_{L^2}+\|\beta\|_{L^1(0,1)}\|g\|_{L^2}\right)\le C\left(R+\|\beta\|_{L^1(0,1)}\|g\|_{L^2}\right).
\end{equation*}
Taking $C\ge1$, we define a constant $B$ by
\begin{equation*}
B:=2C\left(R+\|\beta\|_{L^1(0,1)}\|g\|_{L^2}\right).
\end{equation*}
Then, we know that $\|Z_\delta\|_{\mathcal X_\delta([0,1])}\le\frac{B}{2}$. Using the fact that $\int_0^1\beta(r)\dd r=1$, we have
\begin{equation*}
Z_\delta(1)-z-g=(S(\delta)-\Id)z+\int_0^1\beta(r)(S(\delta(1-r))-\Id)g\dd r.
\end{equation*}
For fixed $z$ and $g$, the strong continuity of $S(t)$ on $L^2(\T)$ yields
\begin{equation*}
\lim_{\delta\to0^+}\|Z_\delta(1)-z-g\|_{L^2}=0.
\end{equation*}

\noindent\textbf{Step 2. Estimate of the nonlinear term.} For $0<s\le1$, applying the estimate \eqref{eq:pre:source-l43} with $\eps=\delta$, we obtain
\begin{align*}
\|U-Z_\delta\|_{\mathcal X_\delta([0,s])}&=|\sigma|\delta\left\|\int_{0}^s S(\eps(s-r))(|U|^2U)(r)\dd r\right\|_{\mathcal X_\delta([0,s])}\\
&\le C\delta\cdot\delta^{-1/8}\||U|^2U\|_{L^{4/3}([0,s]\times\T)}\\
&=C\delta^{7/8}\|U\|_{L^4([0,s]\times\T)}^3\\
&\le C\delta^{7/8}\left(\delta^{-1/8}\|U\|_{\mathcal X_\delta([0,s])}\right)^3\\
&=C\delta^{1/2}\|U\|_{\mathcal X_\delta([0,s])}^3,
\end{align*}
where we used $\delta^{1/8}\|U\|_{L^4([0,s]\times\T)}\le\|U\|_{\mathcal X_\delta([0,s])}$ by \eqref{eq:pre:scaled-norm}.

Choose $\delta$ small enough such that $C\delta^{1/2}B^2\le1/4$. Since $U(0)=z$, the map $s\mapsto\|U\|_{\mathcal X_\delta([0,s])}$ extends continuously to $s=0$ with value $\|z\|_{L^2}\le R<B$ (due to the definition of $B$). Suppose that $\|U\|_{\mathcal X_\delta([0,s_*])}=B$ for some $s_*\in(0,1]$. By the preceding estimate, we obtain
\begin{align*}
B=\|U\|_{\mathcal X_\delta([0,s_*])}&\le\|Z_\delta\|_{\mathcal X_\delta([0,s_*])}+\|U-Z_\delta\|_{\mathcal X_\delta([0,s_*])}\\
&\le\frac B2+C\delta^{1/2}B^3\\
&\le\frac{3B}4<B,
\end{align*}
which is a contradiction. Thus,
\begin{equation*}
\|U\|_{\mathcal X_\delta([0,1])}\le B,\quad
\|U-Z_\delta\|_{\mathcal X_\delta([0,1])}\le C\delta^{1/2}B^3.
\end{equation*}
Recall that $\mathcal P_{\delta,g}(z)=U(1)$. Combining the preceding estimate with Step 1, we obtain
\begin{align*}
\|\mathcal P_{\delta,g}(z)-z-g\|_{L^2}&\le\|U(1)-Z_\delta(1)\|_{L^2}+\|Z_\delta(1)-z-g\|_{L^2}\\
&\le C\delta^{1/2}B^3+\|Z_\delta(1)-z-g\|_{L^2}\to0,
\end{align*}
as $\delta\to0^+$.

\noindent\textbf{Step 3. Uniform Lipschitz estimate.} Let $\widetilde z$ satisfy $\|\widetilde z\|_{L^2}\le R$ and $\widetilde{U}$ satisfy
\begin{equation*}
i\partial_s\widetilde U+\delta\partial_x^2\widetilde U=\sigma\delta N(\widetilde U)+i\beta(s)g,\text{ with } \widetilde U(0)=\widetilde z.
\end{equation*}
By Step 2, we have
\begin{equation*}
\|U\|_{\mathcal X_\delta([0,1])}\le B,\text{ and }\|\widetilde U\|_{\mathcal X_\delta([0,1])}\le B.
\end{equation*}
Taking difference of the two Duhamel formulas, we obtain
\begin{equation*}
(U-\widetilde U)(s)=S(\delta s)(z-\widetilde z)-i\sigma\delta\int_0^s S(\delta(s-r))\left(|U|^2U-|\widetilde U|^2\widetilde U\right)(r)\dd r.
\end{equation*}
It is standard to use $|U|^2U-|\widetilde U|^2\widetilde U=(|U|^2+|\widetilde U|^2)(U-\widetilde U)+U\widetilde U\overline{(U-\widetilde U)}$. Combining with H\"older's inequality and \eqref{eq:pre:scaled-norm}, we obtain
\begin{align*}
&\||U|^2U-|\widetilde U|^2\widetilde U\|_{L^{4/3}([0,1]\times\T)}\\
&\quad\le C\left(\|U\|_{L^4([0,1]\times\T)}^2+\|\widetilde U\|_{L^4([0,1]\times\T)}^2\right)\|U-\widetilde U\|_{L^4([0,1]\times\T)}\\
&\quad\le C\delta^{-3/8}\left(\|U\|_{\mathcal X_\delta([0,1])}^2+\|\widetilde U\|_{\mathcal X_\delta([0,1])}^2\right)\|U-\widetilde U\|_{\mathcal X_\delta([0,1])}\\
&\quad\le 2C\delta^{-3/8}B^2\|U-\widetilde U\|_{\mathcal X_\delta([0,1])}.
\end{align*}
Applying \eqref{eq:pre:homogeneous} and \eqref{eq:pre:source-l43} with $\eps=\delta$, we obtain
\begin{align*}
\|U-\widetilde U\|_{\mathcal X_\delta([0,1])}
&\le C\|z-\widetilde z\|_{L^2}+C\delta\cdot\delta^{-1/8}\||U|^2U-|\widetilde U|^2\widetilde U\|_{L^{4/3}([0,1]\times\T)}\\
&\le C\|z-\widetilde z\|_{L^2}+C\delta^{1/2}B^2\|U-\widetilde U\|_{\mathcal X_\delta([0,1])}.
\end{align*}
Taking $\delta$ sufficiently small such that $C\delta^{1/2}B^2\le1/2$, we conclude that
\begin{align*}
\|\mathcal P_{\delta,g}(z)-\mathcal P_{\delta,g}(\widetilde z)\|_{L^2}&=\|U(1)-\widetilde U(1)\|_{L^2}\\
&\le\|U-\widetilde U\|_{\mathcal X_\delta([0,1])}\\
&\le2C\|z-\widetilde z\|_{L^2},
\end{align*}
where $C$ is independent of $\delta$, $z$ and $\widetilde z$.
\end{proof}

\begin{proof}[Proof of Proposition~\ref{prop:pre:finite}]
\textbf{Step 1. Reduction of local resets to translations.} Recall that, for a local reset, we have
\begin{equation*}
z_j=q_jz_{j-1}+(1-q_j)w_j,\text{ with }\supp(1-q_j)\subset\omega.
\end{equation*}
We can rewrite the above identity as
\begin{equation*}
z_j=z_{j-1}+\underbrace{(1-q_j)(w_j-z_{j-1})}_{\text{local translation}}.
\end{equation*}
Thus, for each local translation or reset, we define
\begin{equation*}
g:=z_j-z_{j-1}=\begin{cases}
g_j,&\text{for a local translation},\\
(1-q_j)(w_j-z_{j-1}),&\text{for a local reset}.
\end{cases}
\end{equation*}
In both cases, $\supp g\subset\omega$. Notice that $g$ is determined by the ideal states $z_{j-1}$ and $z_j$. In particular, for any $z\in L^2(\T)$, it is easy to verify that
\begin{align*}
\|z+g-z_j\|_{L^2}&=\|z+(z_j-z_{j-1})-z_j\|_{L^2}\\
&=\|z-z_{j-1}\|_{L^2}.
\end{align*}
This implies that applying the same translation to $z$ and $z_{j-1}$ preserves the error.

\noindent\textbf{Step 2. Construction of the control.} Fix a real function $\beta\in C_c^\infty(0,1)$ such that $\int_0^1\beta(r)\dd r=1$ as in Lemma~\ref{lem:pre:pulse}, and extend $\beta$ by zero outside $(0,1)$. Denote by $\Lambda_J$ the set of indices corresponding to local translations and resets. By definition, $\#\Lambda_J=m$.

For $\delta>0$, we define the time sequence $\{t_{\delta,j}\}_{j=0}^J$ by $t_{\delta,0}=0$ and
\begin{equation*}
t_{\delta,j}=t_{\delta,j-1}+\begin{cases}
\ell_j,&j\notin\Lambda_J,\\
\delta,&j\in\Lambda_J.
\end{cases}
\end{equation*}
Consequently, the total time $T_{\delta}$ is given by
\begin{equation*}
T_\delta:=t_{\delta,J}=\sum_{j\notin\Lambda_J}\ell_j+\sum_{j\in\Lambda_J}\delta=T_{\rm free}+m\delta.
\end{equation*}
Using \eqref{eq:pre:pulse-control} with the profiles defined in Step 1, we construct the control $f_\delta$ on $(0,T_\delta)\times\omega$ by
\begin{equation*}
f_\delta(t,x)=\frac{i}{\delta}\sum_{j\in\Lambda_J}\beta\left(\frac{t-t_{\delta,j-1}}{\delta}\right)(z_j-z_{j-1})(x).
\end{equation*}
More precisely, for $t_{\delta,j-1}<t<t_{\delta,j}$, we have
\begin{equation*}
f_\delta(t,x)=\begin{cases}
0,&\text{for a free evolution},\\
\dfrac{i}{\delta}\beta\left(\dfrac{t-t_{\delta,j-1}}{\delta}\right)g_j(x),&\text{for a local translation},\\
\dfrac{i}{\delta}\beta\left(\dfrac{t-t_{\delta,j-1}}{\delta}\right)(1-q_j(x))(w_j(x)-z_{j-1}(x)),&\text{for a local reset}.
\end{cases}
\end{equation*}
Since the pulse intervals are disjoint, by \eqref{eq:pre:pulse-cost}, we obtain
\begin{align*}
\|f_\delta\|_{L^2((0,T_\delta)\times\omega)}^2
&=\sum_{j\in\Lambda_J}\int_{t_{\delta,j-1}}^{t_{\delta,j}}\int_\omega|f_\delta(t,x)|^2\dd x\dd t\\
&=\frac{\|\beta\|_{L^2(0,1)}^2}{\delta}\sum_{j\in\Lambda_J}\|z_j-z_{j-1}\|_{L^2}^2<\infty.
\end{align*}

\noindent\textbf{Step 3. Convergence of the controlled states.} Let $u_\delta$ solve \eqref{eq:pre:signed-equation} with initial datum $z_0$ and control $f_\delta$ constructed in Step 2:
\begin{equation*}
\begin{cases}
i\partial_t u_\delta+\partial_x^2u_\delta=\sigma|u_\delta|^2u_\delta+\1_\omega f_\delta,& (t,x)\in(0,T_\delta)\times\T,\\
u_\delta(0,x)=z_0(x),& x\in\T.
\end{cases}
\end{equation*}
For $0\le j\le J$, we define
\begin{equation*}
z_{\delta,j}:=u_\delta(t_{\delta,j}).
\end{equation*} 

\vspace{2mm}
We claim that
\begin{equation*}
\lim_{\delta\to0^+}\|z_{\delta,j}-z_j\|_{L^2}=0,\quad 0\le j\le J.
\end{equation*}

\vspace{2mm}
We argue by induction. Clearly, $z_{\delta,0}=z_0$. Suppose that, for some $1\le j\le J$, we have
\begin{equation*}
\lim_{\delta\to0^+}\|z_{\delta,j-1}-z_{j-1}\|_{L^2}=0.
\end{equation*}
For the $j$th step, we have two different cases:

\noindent\textit{Case 1. Free evolution.} By the construction in Step 2,  for $t_{\delta,j-1}<t<t_{\delta,j}$, $f_{\delta}(t,\cdot)=0$. Thus, we have
\begin{equation*}
z_{\delta,j}=\Phi_{\ell_j}^\sigma(z_{\delta,j-1}),\text{ and }z_j=\Phi_{\ell_j}^\sigma(z_{j-1}).
\end{equation*}
By the continuity of $\Phi_{\ell_j}^\sigma$ on $L^2(\T)$ in Proposition~\ref{prop:pre:wellposed} and the induction hypothesis, we obtain
\begin{equation*}
\|z_{\delta,j}-z_j\|_{L^2}=\|\Phi_{\ell_j}^\sigma(z_{\delta,j-1})-\Phi_{\ell_j}^\sigma(z_{j-1})\|_{L^2}\rightarrow0
\end{equation*}
as $\delta\to0^+$.

\noindent\textit{Case 2. Local translation or reset.} Recall from Step 1 that $g=z_j-z_{j-1}$ is independent of $\delta$. By the definition of $\mathcal P_{\delta,g}$, we have
\begin{equation*}
z_{\delta,j}=\mathcal P_{\delta,g}(z_{\delta,j-1}),\text{ and }z_j=z_{j-1}+g.
\end{equation*}
By the induction hypothesis, for all sufficiently small $\delta$, we have
\begin{align*}
\|z_{\delta,j-1}\|_{L^2}&\le\|z_{\delta,j-1}-z_{j-1}\|_{L^2}+\|z_{j-1}\|_{L^2}\le1+\|z_{j-1}\|_{L^2}.
\end{align*}
Define the constant $R:=1+\|z_{j-1}\|_{L^2}$. Applying the uniform Lipschitz estimate in Lemma~\ref{lem:pre:pulse}, we obtain
\begin{equation*}
\|\mathcal P_{\delta,g}(z_{\delta,j-1})-\mathcal P_{\delta,g}(z_{j-1})\|_{L^2}\le C_j\|z_{\delta,j-1}-z_{j-1}\|_{L^2},
\end{equation*}
where $C_j$ is independent of $\delta$. Moreover, since both $z_{j-1}$ and $g$ are fixed, Lemma~\ref{lem:pre:pulse} also yields
\begin{equation*}
\lim_{\delta\to0^+}\|\mathcal P_{\delta,g}(z_{j-1})-z_{j-1}-g\|_{L^2}=0.
\end{equation*}
Combining the preceding two estimates, we obtain
\begin{align*}
\|z_{\delta,j}-z_j\|_{L^2}
&=\|\mathcal P_{\delta,g}(z_{\delta,j-1})-z_{j-1}-g\|_{L^2}\\
&\le\|\mathcal P_{\delta,g}(z_{\delta,j-1})-\mathcal P_{\delta,g}(z_{j-1})\|_{L^2}\\
&\quad+\|\mathcal P_{\delta,g}(z_{j-1})-z_{j-1}-g\|_{L^2}\\
&\le C_j\|z_{\delta,j-1}-z_{j-1}\|_{L^2}+\|\mathcal P_{\delta,g}(z_{j-1})-z_{j-1}-g\|_{L^2}\\
&\rightarrow0
\end{align*}
as $\delta\to0^+$. This closes the induction.

Taking $j=J$ and recalling that $u_\delta(T_\delta)=z_{\delta,J}$, we obtain
\begin{equation*}
\lim_{\delta\to0^+}\|u_\delta(T_\delta)-z_J\|_{L^2}=0.
\end{equation*}
Thus, for any $\eta,\gamma>0$, we may choose $\delta$ sufficiently small such that
\begin{equation*}
0<\delta<\frac{\gamma}{m},\quad\|u_\delta(T_\delta)-z_J\|_{L^2}<\eta.
\end{equation*}
\end{proof}

\subsection{Composition of Weyl operators on the torus}\label{app:pre:weyl}

\begin{proof}[Proof of Lemma~\ref{lem:lin:composition}]
We define
\begin{equation*}
R_\eps(p,b)=\Op^w_\eps(p)\Op^w_\eps(b)-\Op^w_\eps(pb).
\end{equation*}
Fix $k,\ell\in\Z$ and set $\xi=\eps(k+\ell)/2$. For each intermediate Fourier mode $n\in\Z$, write $m=k-n$ and $j=n-\ell$. Then
\begin{equation*}
m+j=k-\ell,\quad \frac{\eps(k+n)}{2}=\xi+\frac{\eps j}{2},\quad \frac{\eps(n+\ell)}{2}=\xi-\frac{\eps m}{2}.
\end{equation*}
By the definition of Weyl quantization,
\begin{equation*}
\begin{aligned}
[R_\eps(p,b)]_{k\ell}&=\sum_{m+j=k-\ell}\left(p_m(\xi+\eps j/2)b_j(\xi-\eps m/2)-p_m(\xi)b_j(\xi)\right)\\
&=\sum_{m+j=k-\ell}\left(p_m(\xi+\eps j/2)-p_m(\xi)\right)b_j(\xi-\eps m/2)\\
&\quad+\sum_{m+j=k-\ell}p_m(\xi)\left(b_j(\xi-\eps m/2)-b_j(\xi)\right).
\end{aligned}
\end{equation*}
Each diagonal $k-\ell=d$ meets every row and every column exactly once. By Schur's test and the local absolute continuity of $p_m$ and $b_j$,
\begin{equation*}
\begin{aligned}
\|R_\eps(p,b)\|_{L^2\to L^2}&\le\sum_{d\in\Z}\sup_{k-\ell=d}|[R_\eps(p,b)]_{k\ell}|\\
&\le\frac{\eps}{2}\sum_{m,j\in\Z}\left(|j|\|\partial_\xi p_m\|_{L^\infty}\|b_j\|_{L^\infty}+|m|\|p_m\|_{L^\infty}\|\partial_\xi b_j\|_{L^\infty}\right).
\end{aligned}
\end{equation*}
In view of \eqref{eq:lin:composition-seminorm}, this proves \eqref{eq:lin:composition-formula}.

For the commutator estimate, since $\Op^w_\eps(A)=M_A$ and $Ap=pA$, we have
\begin{equation*}
[M_A,\Op^w_\eps(p)]=R_\eps(A,p)-R_\eps(p,A).
\end{equation*}
Using $\partial_\xi A=0$, we obtain
\begin{equation*}
\begin{aligned}
\|[M_A,\Op^w_\eps(p)]\|_{L^2\to L^2}&\le\|R_\eps(A,p)\|_{L^2\to L^2}+\|R_\eps(p,A)\|_{L^2\to L^2}\\
&\le\eps\left(\sum_j|j|\,|A_j|\right)\left(\sum_m\|\partial_\xi p_m\|_{L^\infty}\right),
\end{aligned}
\end{equation*}
which proves \eqref{eq:lin:multiplier-commutator}.
\end{proof}

\subsection{Other proofs}\label{app:pre:other}
\begin{proof}[Proof of Lemma~\ref{lem:decay:coercivity}]
Since $z$ is continuous, there exists $x_0\in\T$ such that
\begin{equation*}
|z(x_0)|^2\le\frac{1}{2\pi}\int_\T|z(x)|^2\dd x\le\frac{R^2}{2\pi}.
\end{equation*}
Integrating $\partial_x|z|^2=2\Re(\overline z\,\partial_x z)$ from $x_0$ to $x$ and applying Cauchy--Schwarz gives
\begin{equation}\label{eq:decay:mass-interpolation}
\begin{aligned}
\|z\|_{L^\infty}^2&\le|z(x_0)|^2+2\int_\T|z|\,|\partial_x z|\dd x\le\frac{R^2}{2\pi}+2R\|\partial_x z\|_{L^2},\\
\|z\|_{L^4}^4&\le\|z\|_{L^2}^2\|z\|_{L^\infty}^2\le\frac{R^4}{2\pi}+2R^3\|\partial_x z\|_{L^2}.
\end{aligned}
\end{equation}
For $\sigma=-1$, it follows that
\begin{equation}\label{eq:decay:focusing-coercivity}
\begin{aligned}
E_{-1}(z)&\ge\frac12\|\partial_x z\|_{L^2}^2-\frac{R^3}{2}\|\partial_x z\|_{L^2}-\frac{R^4}{8\pi}\\
&=\frac14\|\partial_x z\|_{L^2}^2+\frac14\left(\|\partial_x z\|_{L^2}-R^3\right)^2-C_R.
\end{aligned}
\end{equation}
For $\sigma=1$, we have $E_{+1}(z)\ge\frac12\|\partial_x z\|_{L^2}^2$. Adding $C_R+1$ in both cases proves \eqref{eq:decay:shifted-energy}.
\end{proof}

\section{Linear estimates and observability}\label{app:rb:proofs}
In this section, we mainly prepare some lemmas for the linear local controllability part in Section~\ref{sec:rb}.

Fix $I=(0,T_0)$, $P=i\partial_t+\partial_x^2$, and $A,B\in L^2(I\times\T)$. We use the exponents $b=9/16$, $b'=3/8$, and $\alpha=1-b-b'=1/16$ of Section~\ref{sec:pre}. For $J\subset I$ with $|J|\le1$, \eqref{eq:pre:dual-l4}, H\"older's inequality, and \eqref{eq:pre:bourgain-embeddings} give
\begin{equation}\label{eq:rb:potential-estimate}
\|Az+B\overline z\|_{X_J^{0,-b'}}\le C\left(\|A\|_{L^2(J\times\T)}+\|B\|_{L^2(J\times\T)}\right)\|z\|_{X_J^{0,b}}.
\end{equation}

\begin{lemma}\label{lem:rb:linear-propagation}
Let $A,B\in L^2(I\times\T)$, $t_*\in[0,T_0]$, $z_*\in L^2(\T)$ and $F\in X_I^{0,-b'}$. The equation $Pz=Az+B\overline z+F$ with $z(t_*)=z_*$ has a unique solution $z\in X_I^{0,b}$ satisfying
\begin{equation}\label{eq:rb:linear-bound}
\|z\|_{X_I^{0,b}}+\|z\|_{C([0,T_0];L^2)}\le C\left(\|z_*\|_{L^2}+\|F\|_{X_I^{0,-b'}}\right).
\end{equation}
Here $C$ depends only on $T_0$ and the $L^2$ norms of $A,B$. The solution depends continuously on $z_*,F,A,B$ in these norms.
\end{lemma}

\begin{proof}
Let $J\subset I$ and $|J|\le1$, and let $t_1\in\overline J$. By \eqref{eq:pre:bourgain-duhamel} and \eqref{eq:rb:potential-estimate},
\begin{equation*}
\left\|\int_{t_1}^t S(t-r)(Az+B\overline z)(r)\dd r\right\|_{X_J^{0,b}}\le C|J|^{1/16}\left(\|A\|_{L^2(I\times\T)}+\|B\|_{L^2(I\times\T)}\right)\|z\|_{X_J^{0,b}}.
\end{equation*}
For $|J|$ sufficiently small,
\begin{equation*}
z\mapsto\int_{t_1}^t S(t-r)(Az+B\overline z)(r)\dd r \text{ is a contraction.}
\end{equation*}
Iterating forward and backward from $t_*$ and applying the gluing estimate of \cite[Lemma~1.5]{Laurent2010}, we conclude \eqref{eq:rb:linear-bound}. 

To prove continuous dependence, let $z_m$ and $z$ correspond to the data $(z_{*,m},F_m,A_m,B_m)$ and $(z_*,F,A,B)$, respectively. Define $w_m=z_m-z$. Then, we have
\begin{equation*}
Pw_m=A_mw_m+B_m\overline{w_m}+(A_m-A)z+(B_m-B)\overline z+F_m-F.
\end{equation*}
By \eqref{eq:rb:linear-bound} and the same argument as in \eqref{eq:rb:potential-estimate},
\begin{equation*}
\begin{aligned}
\|w_m\|_{X_I^{0,b}}+\|w_m\|_{C([0,T_0];L^2)}
&\le C\left(\|z_{*,m}-z_*\|_{L^2}+\|F_m-F\|_{X_I^{0,-b'}}\right)\\
&+C\left(\|A_m-A\|_{L^2(I\times\T)}+\|B_m-B\|_{L^2(I\times\T)}\right)\|z\|_{X_I^{0,b}},
\end{aligned}
\end{equation*}
which yields the continuous dependence.
\end{proof}

\begin{lemma}\label{lem:rb:unique-continuation}
Let $A,B\in L^2(I\times\T)$. If $z\in X_I^{0,b}$ satisfies $Pz=Az+B\overline z$ and vanishes almost everywhere on $I\times\omega$, then $z=0$ on $[0,T_0]\times\T$.
\end{lemma}

\begin{proof}
Let $x_0\in\omega$. We identify the torus $\T$ with the fundamental interval $J=[x_0,x_0+2\pi)$ and extend $z$ by zero outside $J$. Denote the extension by $w$. With $A,B$ also extended by zero outside $J$, we have
\begin{equation*}
Pw=Vw,\quad V(t,x)=\begin{cases}
A(t,x)+B(t,x)\dfrac{\overline{w(t,x)}}{w(t,x)},&w(t,x)\ne0,\\[4pt]
0,&w(t,x)=0.
\end{cases}
\end{equation*}
We have $w\in C([0,T_0];L^2(\R))\cap L^4(I\times\R)$ and $|V|\le|A|+|B|$. Since $I\times J$ has finite measure,
\begin{equation*}
V\in L^2(I\times J)\subset L^{3/2}(I\times J),\quad Pw=Vw\in L^{4/3}(I\times J)\subset L^{6/5}(I\times J).
\end{equation*}
Moreover, we have
\begin{equation*}
\|Pw\|_{L^{4/3}(I;L^1(\R))}\le T_0^{1/4}\|V\|_{L^2(I\times\R)}\|w\|_{L^\infty(I;L^2(\R))}.
\end{equation*}
Thus, in the notation of \cite{IonescuKenig2004}, we have $Pw\in X([0,T_0])$ and $w\in Z([0,T_0])\subset X'([0,T_0])$ by the estimate following (2.4) therein.

Then, we apply the linear case of \cite[Theorem~2.5]{IonescuKenig2004} to $w$ and the zero solution. The change of variables $(t,x)=(T_0s,\sqrt{T_0}\,y)$ reduces to the time interval $[0,1]$ with potential $T_0V(T_0s,\sqrt{T_0}\,y)$. Both $w(0)$ and $w(T_0)$ vanish on the half-line $(\sup J,\infty)$, since all the $L^2$ traces are supported in $\overline J$. The theorem gives $w=0$ on $[0,T_0]\times\R$, hence $z=0$ on $[0,T_0]\times\T$.
\end{proof}

\begin{lemma}[Laurent {\cite[Lemma~1.6 and Theorem~4.1]{Laurent2010}}]\label{lem:rb:laurent-input}
On $I$ the embeddings
\begin{equation*}
X_I^{0,b}\Subset X_I^{-1+b,-b},\quad X_I^{0,-b'}\Subset X_I^{-1+b,-b}
\end{equation*}
are compact. Suppose that $(z_n)$ is bounded in $X_I^{0,b}$ and
\begin{equation*}
\|z_n\|_{X_I^{-1+b,-b}}+\|Pz_n\|_{X_I^{-1+b,-b}}+\|z_n\|_{L^2(I\times\omega)}\rightarrow0.
\end{equation*}
Then $z_n\to0$ in $L^2(J\times\T)$ for every compact interval $J\subset I$.
\end{lemma}

\begin{proposition}\label{prop:rb:observability}
For each fixed $A,B\in L^2(I\times\T)$ there exists $C=C(A,B,T_0,\omega)$ such that every solution $z\in X_I^{0,b}$ of $Pz=Az+B\overline z$ satisfies
\begin{equation}\label{eq:rb:observation}
\|z(0)\|_{L^2}^2\le C\int_0^{T_0}\int_\omega|z(t,x)|^2\dd x\dd t.
\end{equation}
The same estimate holds with $\|z(T_0)\|_{L^2}^2$ on the left.
\end{proposition}
\begin{proof}
We follow the compactness argument of Laurent~\cite[Proposition~7.1]{MR2644360}. Suppose that \eqref{eq:rb:observation} fails. Then there exists a sequence of solutions of $Pz_n=Az_n+B\overline{z_n}$ such that
\begin{equation*}
\|z_n(0)\|_{L^2}=1,\quad \|z_n\|_{L^2(I\times\omega)}\rightarrow0.
\end{equation*}
By Lemma~\ref{lem:rb:linear-propagation},
\begin{equation*}
\|z_n\|_{X_I^{0,b}}\le C\|z_n(0)\|_{L^2}=C.
\end{equation*}
Up to a subsequence, we may assume that $z_n\rightharpoonup z$ in $X_I^{0,b}$. As in \eqref{eq:rb:potential-estimate}, using H\"older's inequality, \eqref{eq:pre:l4} and its dual, we can get
\begin{equation*}
\begin{aligned}
\|Av+B\overline v\|_{X_I^{0,-b'}}&\le C\|Av+B\overline v\|_{L^{4/3}(I\times\T)}\\
&\le C\left(\|A\|_{L^2(I\times\T)}+\|B\|_{L^2(I\times\T)}\right)\|v\|_{X_I^{0,b}}.
\end{aligned}
\end{equation*}
Since the map $v\mapsto Av+B\overline v$ is bounded and real-linear, we know that
\begin{equation*}
Pz_n=Az_n+B\overline{z_n}\rightharpoonup Az+B\overline z \text{ weakly in }X_I^{0,-b'}.
\end{equation*}
Passing to the limit in the equation and using $z_n\to0$ in $L^2(I\times\omega)$, we obtain
\begin{equation*}
Pz=Az+B\overline z\text{ in }I\times\T,\quad z=0\text{ on }I\times\omega.
\end{equation*}
Lemma~\ref{lem:rb:unique-continuation} gives $z=0$. Consequently,
\begin{equation*}
z_n\rightharpoonup0,\text{ weakly in }X_I^{0,b},\quad Pz_n=Az_n+B\overline{z_n}\rightharpoonup0,\text{ weakly in }X_I^{0,-b'}.
\end{equation*}
Using the compact embeddings
\begin{equation*}
X_I^{0,b}\Subset X_I^{-1+b,-b},\quad X_I^{0,-b'}\Subset X_I^{-1+b,-b}
\end{equation*}
in Lemma~\ref{lem:rb:laurent-input}, we obtain
\begin{equation*}
\|z_n\|_{X_I^{-1+b,-b}}+\|Pz_n\|_{X_I^{-1+b,-b}}\rightarrow0.
\end{equation*}
Fix a compact interval $J\Subset I$ with $|J|>0$. Since $\|z_n\|_{L^2(I\times\omega)}\rightarrow0$, we get
\begin{equation*}
\|z_n\|_{X_I^{-1+b,-b}}+\|Pz_n\|_{X_I^{-1+b,-b}}+\|z_n\|_{L^2(I\times\omega)}\rightarrow0.
\end{equation*}
Applying the propagation of compactness in Lemma~\ref{lem:rb:laurent-input}, we obtain
\begin{equation*}
\lim_{n\to\infty}\|z_n\|_{L^2(J\times\T)}=0.
\end{equation*}
On the other hand, for each $t\in J$, applying \eqref{eq:rb:linear-bound} with $t_*=t$, $z_*=z_n(t)$ and $F=0$, we have
\begin{equation*}
1=\|z_n(0)\|_{L^2}^2\le\|z_n\|_{C([0,T_0];L^2)}^2\le C\|z_n(t)\|_{L^2}^2,
\end{equation*}
where $C$ is independent of $t$ and $n$. Integrating over $J$, we obtain
\begin{equation*}
0<|J|\le C\int_J\|z_n(t)\|_{L^2}^2\dd t=C\|z_n\|_{L^2(J\times\T)}^2\rightarrow0,
\end{equation*}
which is a contradiction. This proves \eqref{eq:rb:observation}.

Finally, applying \eqref{eq:rb:linear-bound} with $t_*=0$ and $F=0$, together with \eqref{eq:rb:observation}, we obtain
\begin{equation*}
\|z(T_0)\|_{L^2}^2\le C\|z(0)\|_{L^2}^2\le C\int_0^{T_0}\int_\omega|z(t,x)|^2\dd x\dd t.\qedhere
\end{equation*}
\end{proof}

To prove Lemma~\ref{lem:rb:adjoint}, we first identify the adjoint of $R_{A,B}$. Since the equation for $z$ contains $B\overline z$, we regard $L^2(D;\C)$ as a real Hilbert space with the inner product
\begin{equation*}
(u,v)_{D,\R}=\Re\int_D u\overline v\dd\mu,
\end{equation*}
where $D=\T$, $\omega$ or $I\times\omega$ and $\mu$ denotes Lebesgue measure on $D$.

\begin{lemma}\label{lem:rb:real-adjoint}
Let $A,B\in L^2(I\times\T)$ and let $R_{A,B}$ be defined in Lemma~\ref{lem:rb:adjoint}. For $g\in L^2(\T)$, let $\varphi\in X_I^{0,b}$ solve
\begin{equation}\label{eq:rb:adjoint-system}
P\varphi=\overline A\varphi-B\overline{\varphi},\quad \varphi(T_0)=g.
\end{equation}
Then
\begin{equation*}
R_{A,B}^*g=i\varphi|_{I\times\omega}.
\end{equation*}
\end{lemma}

\begin{proof}
For $f\in L^2(I\times\omega)$, let $z$ solve
\begin{equation*}
Pz=Az+B\overline z+\1_\omega f,\quad z(0)=0.
\end{equation*}
By Lemma~\ref{lem:rb:linear-propagation}, both $z$ and $\varphi$ belong to $X_I^{0,b}$. Moreover, since $\|\1_\omega f\|_{X_I^{0,-b'}}\le C\|f\|_{L^2(I\times\omega)}$, \eqref{eq:rb:linear-bound} gives
\begin{equation*}
\|R_{A,B}f\|_{L^2}=\|z(T_0)\|_{L^2}\le C\|f\|_{L^2(I\times\omega)}.
\end{equation*}

Assume first that $A,B\in C^\infty([0,T_0]\times\T)$, $g\in C^\infty(\T)$ and $f\in C_c^\infty(I\times\omega)$. We are in a position to check the duality relation. Using the equations for $z$ and $\varphi$ and integrating by parts on $\T$, we obtain
\begin{align*}
\frac{\mathrm d}{\mathrm dt}(z(t),\varphi(t))_{\T,\R}
&=\Re\int_\T\left(\partial_t z\,\overline{\varphi}+z\,\overline{\partial_t\varphi}\right)\dd x\\
&=\Re\int_\T -i\left(B\overline z\,\overline{\varphi}+\overline B z\varphi\right)\dd x+\Re\int_\omega -if\overline{\varphi}\dd x\\
&=(f(t),i\varphi(t))_{\omega,\R}.
\end{align*}
Integrating over $I$ and using $z(0)=0$ and $\varphi(T_0)=g$, we get
\begin{equation}\label{eq:rb:real-duality}
(R_{A,B}f,g)_{\T,\R}=(f,i\varphi)_{I\times\omega,\R}.
\end{equation}
By a density argument and the continuous dependence on the coefficients and data in Lemma~\ref{lem:rb:linear-propagation}, \eqref{eq:rb:real-duality} extends to general $L^2$ coefficients and data. Consequently,
\begin{equation*}
R_{A,B}^*g=i\varphi|_{I\times\omega}.
\end{equation*}
\end{proof}

\begin{proof}[Proof of Lemma~\ref{lem:rb:adjoint}]
We apply the Hilbert uniqueness method of Lions~\cite{Lions-88}. For the Schr\"odinger equation, see also Laurent~\cite[Section~4.1]{LaurentSurvey2014}.

Let $g\in L^2(\T)$ and let $\varphi$ solve \eqref{eq:rb:adjoint-system}. Applying the terminal observability estimate of Proposition~\ref{prop:rb:observability} with coefficients $\overline A$ and $-B$ and using Lemma~\ref{lem:rb:real-adjoint}, we obtain
\begin{align*}
\|g\|_{L^2}^2=\|\varphi(T_0)\|_{L^2}^2
&\le C\int_0^{T_0}\int_\omega|\varphi(t,x)|^2\dd x\dd t\\
&=C\|R_{A,B}^*g\|_{L^2(I\times\omega)}^2
=C(R_{A,B}R_{A,B}^*g,g)_{\T,\R}.
\end{align*}
Thus $R_{A,B}R_{A,B}^*$ is bounded, self-adjoint and coercive on the real Hilbert space $L^2(\T;\C)$. By the Lax--Milgram theorem, it has a bounded inverse. Setting
\begin{equation*}
R_{\rm HUM}=R_{A,B}^*(R_{A,B}R_{A,B}^*)^{-1},
\end{equation*}
we obtain a bounded real-linear map from $L^2(\T)$ to $L^2(I\times\omega)$ satisfying
\begin{equation*}
R_{A,B}R_{\rm HUM}=R_{A,B}R_{A,B}^*(R_{A,B}R_{A,B}^*)^{-1}=\Id_{L^2(\T)}.
\end{equation*}
\end{proof}

\vspace{2mm}

\noindent {\bf A statement on the use of AI.} \; 
For many years, we have been working on (small-time) global control problems for nonlinear PDEs and on the control of nonlinear Schrödinger equations and related topics. Despite our experience with these problems, we saw no clear path to a proof of the main result of this paper. In early September 2026, we started exploring the problem addressed in this paper with ChatGPT (GPT-6). To our considerable surprise, it proposed an approach that eventually led to the proof presented here.

Most of our work since then has gone into understanding why the construction works, checking the details of the arguments, and rewriting the entire paper using methods familiar to us. In doing so, we have also sought to make the proof more accessible to researchers in PDEs and control theory. Throughout this process, we also benefited from the assistance of ChatGPT (GPT-6 and GPT-6.2).

We were already familiar with most of the ingredients appearing in the present proof, including Coron's return method, WKB approximation, power series expansion, normal forms and nonlinear smoothing, microlocal analysis, and propagation and observability of linearized equations. We knew of the idea of phase-induced transport only from a talk by Eugenio Pozzoli at Peking University in June 2026. What surprised us most was the way these seemingly different ideas were brought together to address the problem. In all honesty, we doubt that we would have come up with such a construction on our own.

\vspace{2mm}

\noindent {\bf Acknowledgments.} We would like to thank Yusheng Zhang for many helpful discussions as we worked through the proof.  During the preparation of the paper, we became aware of the ongoing preparation of \cite{Gagnon-NLS} on a related problem under a different setting. We acknowledged that the two papers were developed independently and use different approaches. We are pleased to acknowledge our friendly discussions about the two results. 
Shengquan Xiang is partially supported by NSFC 12571474, 12288101, and by the Shanghai Qiguang Natural Science Development Foundation. Jingrui Niu is partially supported by NSFC 12601860 and by the start-up funding of HIT(No. AUGA5610303426). Part of this work was done when Jingrui Niu was visiting Peking University. We would like to thank the hospitality and the financial support of these institutions.

\bibliographystyle{abbrv}
\bibliography{references}
\end{document}